\documentclass[10pt,a4paper]{article}
\usepackage{fontspec}
\usepackage{indentfirst}
\usepackage[margin=23mm,headheight=14pt]{geometry}
\usepackage{amsmath,amssymb,amsthm,mathtools,mathrsfs}
\usepackage{xcolor}
\usepackage{float}
\usepackage{caption}
\usepackage{tikz}
\usetikzlibrary{arrows.meta,calc,positioning,patterns,decorations.pathreplacing,backgrounds}
\usepackage[unicode,colorlinks=true,linkcolor=blue!45!black,citecolor=blue!45!black,urlcolor=blue!45!black]{hyperref}
\newcommand{\dd}{\mathrm d}
\providecommand{\widebar}[1]{\overline{#1}}
\newcommand{\rb}{r_b(t)}
\newcommand{\Rg}{R_g}
\newcommand{\cp}{c_p}
\newcommand{\cv}{c_v}
\newcommand{\Ra}{\widebar{\rho}_a}
\newcommand{\Pa}{\widebar{p}_a}
\newcommand{\Ta}{\widebar{\theta}_a}
\newcommand{\sa}{\widebar{\mathfrak{s}}_a}

\newtheorem{theorem}{Theorem}[section]
\newtheorem{proposition}[theorem]{Proposition}
\newtheorem{lemma}[theorem]{Lemma}
\newtheorem{corollary}[theorem]{Corollary}
\theoremstyle{definition}

\theoremstyle{remark}
\newtheorem{remark}[theorem]{Remark}

\numberwithin{equation}{section}
\allowdisplaybreaks[2]
\hypersetup{pdftitle={Viscous Asymptotic Profiles and Global Dynamics of Piston-Driven Spherical Shocks},pdfauthor={Feimin Huang, Xiaochun Wu, Qian Yuan}}
\hypersetup{linktoc=all}
\title{Viscous Asymptotic Profiles and Global Dynamics\\
of Piston-Driven Spherical Shocks}
\author{%
  Feimin Huang\textsuperscript{1,2}\qquad Xiaochun Wu\textsuperscript{3}\qquad Qian Yuan\textsuperscript{1}\\[0.8em]
  \small\textsuperscript{1}Academy of Mathematics and Systems Science, Chinese Academy of Sciences,\\
  \small Beijing 100190, China\\[0.2em]
  \small\textsuperscript{2}School of Mathematical Sciences, University of Chinese Academy of Sciences,\\
  \small Beijing 100049, China\\[0.2em]
  \small\textsuperscript{3}School of Mathematics and Statistics, HNP-LAMA, Central South University,\\
  \small Changsha 410083, China}
\date{}
\begin{document}
\maketitle
\begin{abstract}
We study spherical shocks driven by a uniformly expanding, thermally insulated piston in a viscous, heat-conducting ideal gas. For each prescribed piston speed and sufficiently large initial radius, we construct a smooth approximation to the Navier--Stokes--Fourier flow with fixed viscosity and thermal conductivity. We match the self-similar Euler shell to a viscous shock layer at the front and a thermal boundary layer at the piston. The shock layer has a planar leading profile with corrections due to spherical curvature, and the thermal layer resolves a possible singularity in the first outer entropy correction. For weak shocks, we prove global existence and uniqueness of strong solutions for compatible radial $H^2$ perturbations of the profile satisfying suitable smallness conditions. The perturbations decay uniformly in space at the rate $O(t^{-1})$, while the thermal layer at the piston generally produces a correction of order $t^{-5/6}$ to the gas temperature predicted by the self-similar Euler flow.

\smallskip
{\raggedright\noindent\textbf{Keywords.} Spherical piston problem, Navier--Stokes--Fourier equations, viscous shocks,\\thermal boundary layers, nonlinear stability.\par}
\end{abstract}

\insert\footins{\footnotesize\noindent\textit{Email addresses.}\enspace
  \href{mailto:fhuang@amt.ac.cn}{\nolinkurl{fhuang@amt.ac.cn}} (F.~Huang),\quad
  \href{mailto:xcwu22@csu.edu.cn}{\nolinkurl{xcwu22@csu.edu.cn}} (X.~Wu),\quad
  \href{mailto:qyuan@amss.ac.cn}{\nolinkurl{qyuan@amss.ac.cn}} (Q.~Yuan).\par}
\tableofcontents

\section{Introduction}\label{mod:section}
A spherical piston of radius $r_b(t)=r_0+at$, with $r_0>0$ and constant speed $a>0$, compresses the gas between its surface and an outgoing spherical shock. Taylor~\cite{Taylor1946} computed the self-similar Euler flow in this shell. For a slowly expanding sphere the predicted pressure jump is extremely small, a regime also studied by Lighthill~\cite{Lighthill1948}. Taylor observed that viscosity and heat conduction may then become appreciable even before the inviscid jump develops. The expanding sphere also serves as a model for the source of a pressure wave. For example, Hasegawa and Sato~\cite{HasegawaSato1983} represented an expanding flame by a spherical piston when interpreting overpressure measurements in the surrounding air.

We consider the spherical piston problem for a developed shock, with prescribed piston motion and a thermally insulated wall. In the Euler flow the shell has constant specific entropy, and the temperature has zero normal derivative at the piston. Even though the Euler profile already satisfies the insulation condition, viscosity and heat conduction change the gas temperature at the wall. We ask how large this change is and whether its leading coefficient survives perturbations of the initial flow. We answer these questions for the full Navier--Stokes--Fourier (NSF) equations at fixed transport coefficients and positive upstream pressure and temperature.

The gas occupies $\{\mathbf x\in\mathbb R^3:|\mathbf x|>r_b(t)\}$. Under spherical symmetry, write $r=|\mathbf x|$ and $\mathbf u(t,\mathbf x)=u(t,r)\mathbf x/r$. The density $\rho$ and absolute temperature $\theta$ are positive. We consider a polytropic ideal gas with
\begin{equation*}
 p=\Rg\rho\theta,\qquad e=\cv\theta,\qquad
 \cp=\cv+\Rg,\qquad\gamma=\cp/\cv>1,\qquad
 \mathfrak s=\cv\log\theta-\Rg\log\rho,
\end{equation*}
where $\Rg,\cv>0$ are fixed, $\Rg$ is the gas constant, $\cv$ and $\cp$ are the specific heats, and $\mathfrak s$ is the specific entropy up to an additive constant. The constant transport coefficients satisfy
\begin{equation}
 \mu>0,\qquad 2\mu+3\lambda\ge0,\qquad\kappa>0,
 \qquad\nu=2\mu+\lambda>0.
 \label{mod:coeff}
\end{equation}
For smooth positive states on $r>r_b(t)$, $t>0$, the NSF equations reduce under spherical symmetry to
\begin{equation}
 \left\{
 \begin{aligned}
 &\partial_t\rho+\partial_r(\rho u)+\frac{2\rho u}{r}=0,\\
 &\rho(\partial_tu+u\partial_ru)+\partial_rp
   =\nu\left(\partial_r^2u+\frac{2\partial_ru}{r}-\frac{2u}{r^2}\right),\\
 &\rho\theta(\partial_t\mathfrak s+u\partial_r\mathfrak s)
   =\kappa\left(\partial_r^2\theta+\frac{2\partial_r\theta}{r}\right)
    +2\mu\left((\partial_ru)^2+\frac{2u^2}{r^2}\right)
    +\lambda\left(\partial_ru+\frac{2u}{r}\right)^2.
 \end{aligned}
 \right.
 \label{mod:physical}
\end{equation}
The gas satisfies the no-slip and zero-heat-flux conditions at the piston, with a stationary far field and prescribed initial data,
\begin{equation}
 \begin{aligned}
 &u(t,r_b(t))=a,\qquad \partial_r\theta(t,r_b(t))=0,&&t\ge0,\\
 &(\rho,u,\theta)(t,r)\longrightarrow(\rho_+,0,\theta_+),&&r\to\infty,\\
 &(\rho,u,\theta)(0,r)=(\rho_0,u_0,\theta_0)(r),&&r>r_0,
 \end{aligned}
 \label{mod:bc}
\end{equation}
where $\rho_+,\theta_+>0$. Compatible initial data satisfy $u_0(r_0)=a$ and $\partial_r\theta_0(r_0)=0$.

The inviscid theory describes both the compressed shell and its leading shock. For isentropic spherical flow, Slemrod~\cite{Slemrod1996} constructed piston solutions by a self-similar viscous limit. Peng and Lien~\cite{PengLien2012} proved existence and uniqueness of the positive self-similar shell for a prescribed shock Mach number. Ha, Huang and Lien~\cite{HaHuangLien2014} established convergence to the self-similar flow under a structural condition and small perturbations of the piston speed relative to the shock strength. Chen, Chen, Wang and Wang~\cite{ChenChenWangWang2005} proved local existence of a shock front and global existence of entropy solutions for a multidimensional Euler piston problem. Zhou, Yu and Zhang~\cite{ZhouYuZhang2026} obtained global piecewise smooth spherical flows with a single shock under assumptions on the piston motion.

Earlier work also identifies dissipative effects at both ends of the shell. In the high-speed regime Mikhailova~\cite{Mikhailova1966} computed the first correction to the inviscid flow, including the expansion near the piston and the displacement of the spherical shock. For zero initial pressure, Shidlovsky~\cite{Shidlovsky1976} studied self-similar motions compatible with power-law piston speeds and transport coefficients, and described a thermal layer at the insulated piston. Moran and Shen~\cite{MoranShen1966} analyzed the formation of a weak plane shock in a viscous, heat-conducting gas after a piston starts impulsively. In a fixed annulus, Endres, Jenssen and Williams~\cite{EndresJenssenWilliams2010} constructed smooth profiles of stationary spherical and cylindrical shocks and established their small-viscosity limit. In the present flow the growing radius supplies a small parameter even with the transport coefficients fixed. It allows us to resolve both the propagating front and the thermal layer in a single time-dependent approximation.

For planar shocks, the energy estimates of Matsumura and Nishihara~\cite{MatsumuraNishihara1985} and Kawashima and Matsumura~\cite{KawashimaMatsumura1985} form a basis for nonlinear stability theory. Subsequent work treats composite waves on the line~\cite{KangVasseurWang2025} and planar shocks under multidimensional perturbations~\cite{Nguyen2009,WangWang2026,HuangXu2026}. Huang, Shi and Wang~\cite{HuangShiWang2010} proved stability of a one-dimensional viscous shock with prescribed normal stress and temperature at a material free boundary. Huang, Lee and Oh~\cite{HuangLeeOh} proved stability of a weak outgoing shock up to a shift on the half-line, including the case of an impermeable wall at prescribed temperature. For an insulating piston moving under the forces exerted by the gas in a finite cylinder, Feireisl, M\'acha, Ne\v{c}asov\'a and Tucsnak~\cite{FeireislEtAl2018} proved convergence to equilibrium. Here the prescribed piston motion sustains the leading shock. The gas in the intervening shell remains nonuniform, and its temperature at the piston is part of the solution.

On the line, a localized perturbation can select a permanent translation of a planar viscous shock. The conserved mass, momentum and energy perturbations enter the balance for both the translation and the outgoing diffusion waves~\cite{Liu1986}. A rightward translation by $h>0$ of a planar profile whose density drops by $\Delta\rho>0$ from left to right adds mass $h\Delta\rho$ per unit area. Moving a spherical interface between the same two constant densities from radius $R$ to $R+h$ adds mass $4\pi\Delta\rho\,[(R+h)^3-R^3]/3$. A fixed excess mass would thus give $h=O(R^{-2})$ if it were carried entirely by this displacement. In the spherical piston problem, matching fixes a common center for the viscous layer. The radial stability estimate below allows localized perturbations of nonzero total mass and rules out an additional permanent displacement relative to that center.

For every fixed piston speed and sufficiently large initial radius, we construct a viscous approximation to this entire flow. For a fixed weak shock we then prove global stability under small, compatible radial perturbations in the class of Theorem~\ref{st:global-theorem}. All such solutions have the same leading near-wall entropy profile. Its amplitude is generically of order $r_b(t)^{-5/6}$, with a coefficient determined by matching to the shocked gas. Corollary~\ref{st:exact-wall-asymptotics} gives the gas temperature at the wall through order $r_b(t)^{-1}$. With the Euler background, longitudinal viscosity and thermal conductivity fixed, the fractional term can vanish for at most one admissible value of the second viscosity.

\subsection{Construction of the asymptotic profile}\label{mod:construction-overview}
\begin{figure}[H]
\centering
\begingroup
\definecolor{nsfBlue}{RGB}{75,119,154}
\definecolor{nsfOrange}{RGB}{201,133,63}
\definecolor{nsfGreen}{RGB}{83,139,113}
\definecolor{nsfInk}{RGB}{47,61,72}
\begin{tikzpicture}[
  x=1cm,y=.88cm,
  font=\fontsize{9}{11.5}\selectfont,
  text=nsfInk,
  axis/.style={-{Stealth[length=1.7mm]},line width=.55pt,draw=nsfInk},
  velocity/.style={line width=1.25pt,draw=nsfBlue},
  guide/.style={densely dashed,line width=.5pt,draw=nsfInk!45},
  callout/.style={line width=.55pt,draw=nsfInk!50},
  overlap/.style={draw=nsfInk!48,densely dashed,line width=.5pt},
  insettitle/.style={font=\fontsize{9}{11.5}\selectfont\bfseries},
  every node/.style={inner sep=1.2pt}
]
\path[use as bounding box] (0,5.75) rectangle (16.4,10.58);
\fill[nsfBlue!10] (1.4,6.85) rectangle (11.8,9.7);
\fill[nsfOrange!23] (1.4,6.85) rectangle (2.85,9.7);
\fill[nsfGreen!23] (10.45,6.85) rectangle (12.7,9.7);
\fill[black!5] (1.06,6.85) rectangle (1.4,9.7);
\fill[pattern=north east lines,pattern color=black!25]
  (1.06,6.85) rectangle (1.4,9.7);
\draw[overlap] (2.45,6.85) rectangle (3.05,9.7);
\draw[overlap] (10.15,6.85) rectangle (10.75,9.7);
\draw[nsfInk!80,line width=.8pt] (1.4,6.85)--(1.4,9.7);
\draw[guide] (11.3,6.85)--(11.3,9.7);
\draw[nsfGreen!75,line width=.6pt] (11.8,6.85)--(11.8,9.7);
\draw[axis] (1.4,6.85)--(15.85,6.85) node[right] {$r$};
\draw[velocity] (1.4,9.15)
  .. controls (1.9,9.15) and (2.3,9.08) .. (2.85,8.98)
  .. controls (5.15,8.55) and (8.55,7.93) .. (10.45,7.9)
  .. controls (11.15,7.88) and (11.45,7.72) .. (11.8,7.3)
  .. controls (12.12,6.91) and (12.35,6.85) .. (12.95,6.85)
  --(15.45,6.85);
\fill[nsfBlue] (1.4,9.15) circle (1.4pt);
\node[anchor=east] at (1.0,9.15) {$a$};
\node[anchor=east] at (1.0,6.85) {$0$};
\node[text=nsfOrange!85!black,align=center,font=\fontsize{8}{9}\selectfont,anchor=south] at (2.13,9.74) {Thermal layer\\at the piston};
\node[text=nsfBlue!85!black] at (6.55,10.08) {Outer expansion in the shell};
\node[text=nsfGreen!75!black] at (11.62,10.08) {Shock layer};
\node at (14.0,9.05) {Far field};
\node at (14.0,8.47) {$(\rho_+,0,\theta_+)$};

\draw[{Stealth[length=1.5mm]}-{Stealth[length=1.5mm]},draw=nsfOrange!85!black]
  (2.17,7.48)--(3.34,7.48);
\node[anchor=west] at (3.55,7.48) {Matching overlap};
\draw[{Stealth[length=1.5mm]}-{Stealth[length=1.5mm]},draw=nsfGreen!80!black]
  (9.86,7.48)--(11.02,7.48);
\node[anchor=east] at (9.65,7.48) {Matching overlap};
\node[anchor=north] at (1.4,6.6) {$r_b(t)$};
\node[anchor=north] at (10.85,6.6) {$\bar{r}_s(t)$};
\draw[callout] (11.8,6.8)--(12.2,6.2)--(12.7,6.2);
\node[anchor=west,align=left,text width=3cm] at (12.72,6.2) {Viscous shock center\\$\tilde r_s(t)$};
\node[anchor=west] at (2.55,6.16) {Piston $\widetilde u=a,\quad \partial_r\widetilde\theta=0$};

\end{tikzpicture}
\endgroup
\caption{Regions used to construct the viscous approximation. The blue region is the compressed gas shell, the green region contains the smooth shock transition, and the orange region is the thermal layer at the piston. The curve schematically represents velocity; it does not display the temperature profile. Dashed boxes indicate the matching regions. Layer widths and the separation of the Euler and viscous shock centers are not drawn to scale.}
\label{fig:construction-overview}
\end{figure}
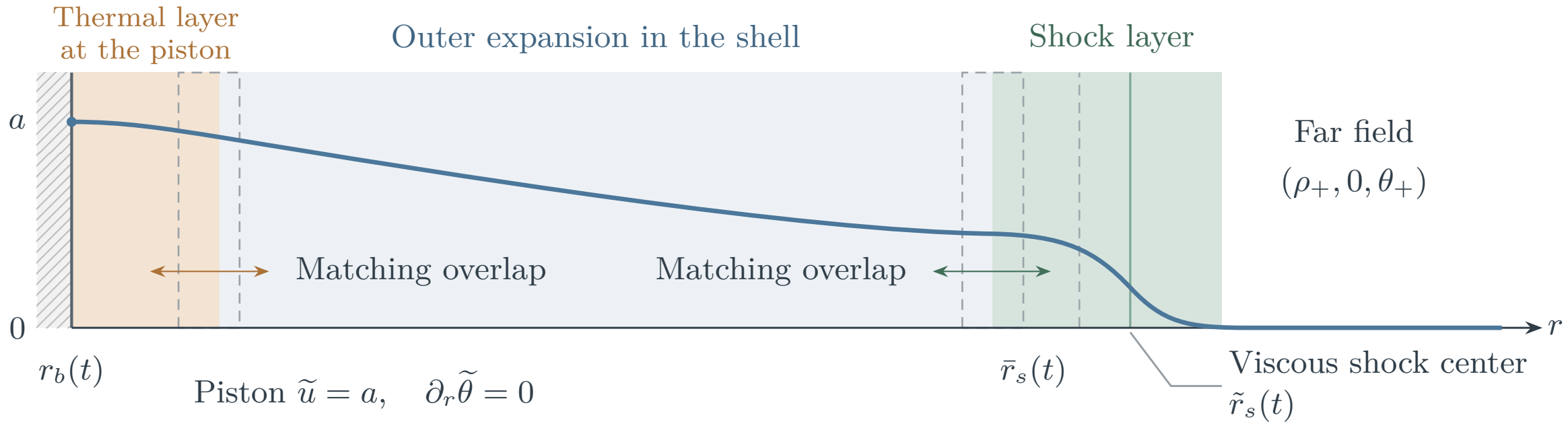

We write the conservative state as
\begin{equation*}
 Q=(\rho,m,E)^{\mathsf T},\qquad m=\rho u,\qquad
 E=\rho\cv\theta+\tfrac12\rho u^2,
\end{equation*}
where $E$ is the total-energy density. We use $Q$ in the shock layer and pressure, velocity and entropy in the shell and at the wall. Figure~\ref{fig:construction-overview} shows how the three regions overlap. Their scales are set by
\begin{equation}
 \xi=\frac{ar}{r_b(t)}=\frac{r}{t+r_0/a},\qquad
 d(t)=\frac{a\nu}{r_b(t)},\qquad d_0=\frac{a\nu}{r_0}.
 \label{mod:scales}
\end{equation}
For each fixed $a>0$, we choose $r_0$ large enough that $d_0$ is small. Then $d(t)$ decreases to zero as the piston expands.

\paragraph{The Euler shell.}
The leading shell state is $\widebar W(\xi)=(\widebar\rho(\xi),\widebar u(\xi),\widebar\theta(\xi))^{\mathsf T}$, with $\widebar p=\Rg\widebar\rho\widebar\theta$. For a candidate shock speed $\sigma$, the Rankine--Hugoniot relations give the downstream trace $(\rho_-,u_-,\theta_-)$. Integrating the Euler equations to the piston and imposing $\widebar u(a)=a$ selects a unique $\sigma>c_+$, where $c_+=\sqrt{\gamma\Rg\theta_+}$. Thus $\bar r_s(t)=\sigma r_b(t)/a$. Viscosity and heat conduction enter the shell through the subsequent outer corrections.

\paragraph{The viscous shock layer.}
At the spherical shock, the leading approximation is the planar viscous shock joining the downstream trace to the upstream gas. Morduchow and Libby~\cite{MorduchowLibby1949} computed the thermodynamic structure of a plane shock at Prandtl number $3/4$, and Gilbarg~\cite{Gilbarg1951} established existence and uniqueness up to translation of the shock layer for a general class of heat-conducting fluids. Here the downstream state varies across the shell. Matching the curvature corrections to this variation supplies the shock-end data for the outer equations. We denote the corrected shock profile in conservative variables by $I$ and its center by $\tilde r_s(t)$.

\paragraph{The thermal layer at the piston.}
Write $x=\xi-a$ and let $\mathfrak s_-=\cv\log\theta_- -\Rg\log\rho_-$ denote the entropy of the Euler shell. Since $\partial_\xi\widebar u(a)=-2$, the relative velocity $\xi-\widebar u$ vanishes as $3x+O(x^2)$. In the first outer entropy correction $d h_1(\xi)$, this degeneracy allows a term $dAx^{-1/3}$. Its coefficient $A=\lim_{x\downarrow0}x^{1/3}h_1(a+x)$ depends on the entropy datum at the shock and on the viscous heating and heat conduction across the shell, as seen in~\eqref{match:entropy1solution}. On the thermal scale $\eta=x/\sqrt d$, this term becomes $d^{5/6}A\eta^{-1/3}$. Its tail and the insulation condition select the smooth entropy profile $\mathcal S_{5/6}$ through
\begin{equation*}
 k_a\partial_\eta^2\mathcal S_{5/6}
 +\tfrac52\eta\,\partial_\eta\mathcal S_{5/6}
 +\tfrac56\mathcal S_{5/6}=0,\qquad
 \partial_\eta\mathcal S_{5/6}(0)=0,\qquad
 \lim_{\eta\to\infty}\eta^{1/3}\mathcal S_{5/6}(\eta)=A,
\end{equation*}
where $k_a=\kappa/(\nu\widebar\rho(a)\cp)$. In physical distance, $\eta/\sqrt{k_a}=(r-r_b(t))/\sqrt{\alpha_a(t+r_0/a)}$, with thermal diffusivity $\alpha_a=\kappa/(\widebar\rho(a)\cp)$. Thus the thermal layer widens on the diffusive scale while occupying a decreasing fraction of the shell. For each fixed weak shock, Corollary~\ref{st:exact-wall-asymptotics} shows that $d^{-5/6}(\mathfrak s-\mathfrak s_-)$ converges to $\mathcal S_{5/6}(\eta)$ on every bounded interval of $\eta$. This gives a limiting curve against which to compare radial NSF simulations. A positive $A$ gives a wall temperature above the Euler value at late times, and a negative $A$ gives one below it. We denote by $\mathcal O$ the conservative state obtained by matching the thermal layer to the outer shell.

\paragraph{Matching the regions.}
The piston velocity fixes the first displacement of the viscous front. At second order, the outer velocity must match the thermal layer, which requires a further correction to the front position. For an auxiliary front displacement proportional to $d^{\alpha-1}$, let $g_{\mathrm{ph}}(\alpha)$ denote the piston velocity response of the associated order-$d^\alpha$ outer correction. The response is analytic near the real interval $[1,2]$, with $g_{\mathrm{ph}}(1)=-2a/\sigma\ne0$. If $g_{\mathrm{ph}}$ has a zero of order $m$ at $\alpha=2$, differentiating $d^\alpha$ and its outer response $m$ times with respect to $\alpha$ yields a polynomial in $\log d$ with the required piston trace. This determines a phase correction on each fixed branch (Lemma~\ref{match:phase-solvability}).

Let $T_-$ be the expansion common to $I$ and $\mathcal O$ at the downstream end of the shock layer and $H_-$ a smooth cutoff equal to one on the shell side and zero in the shock core and ahead of it. A higher-order wall correction $Q_{\mathrm{bd}}$ enforces the piston conditions exactly. The complete approximation is
\begin{equation}
 \widetilde Q=I+H_-(\mathcal O-T_-)+Q_{\mathrm{bd}}.
 \label{intro:composite}
\end{equation}
We write $(\widetilde\rho,\widetilde u,\widetilde\theta)$ for the primitive state of $\widetilde Q$ and use tildes also for its pressure, specific entropy and total-energy density. The stability proof integrates the conservation laws in space. Matching must therefore control the spatial primitives of the residuals as well as the residuals themselves. Proposition~\ref{mod:main} bounds their weighted norms by $C d^{7/6}(1+|\log d|)^N$, which is integrable in time.

\subsection{Main result}
At each fixed time $t$, we use the weighted norm
\begin{equation}
 \|f(t,\cdot)\|_w^2=\int_{\rb}^{\infty}|f(t,r)|^2r^2\,\dd r,
 \label{mod:norm}
\end{equation}
and define the lower radial primitive by
\begin{equation}
 (\mathcal P f)(t,r)=r^{-2}\int_{\rb}^{r}f(t,y)y^2\,\dd y.
 \label{mod:lower-primitive}
\end{equation}
In estimates at fixed $t$, we abbreviate $\|f(t,\cdot)\|_w$ to $\|f\|_w$.
Write $\partial_t^{[a]}=\partial_t+a\partial_r$ for differentiation at a fixed distance $r-r_b(t)$ from the piston.
For an NSF solution $(\rho,u,\theta)$, define its perturbation in primitive variables by
\begin{equation*}
 U(t,r)=(q,v,\vartheta)(t,r)
 =(\rho-\widetilde\rho,\,u-\widetilde u,\,\theta-\widetilde\theta)(t,r),
 \qquad r\ge r_b(t).
\end{equation*}
At each time $t$, we use the radial Sobolev norms
\begin{equation}
 \|f(t,\cdot)\|_{H_w^k}^2
 =\sum_{i=0}^k\|\partial_r^i f(t,\cdot)\|_w^2,
 \qquad k=0,1,2,\ldots,
 \label{st:Hnorm}
\end{equation}
where $\|\cdot\|_w$ is given by~\eqref{mod:norm} and $H_w^0=L_w^2$. The squared norm of a vector is the sum of the squared component norms. All spatial norms at time $t$ are taken over $r>r_b(t)$, and time regularity is understood after the change of variables $y=r-r_b(t)$ to the fixed half-line $y>0$.
For the conservative perturbations and their lower radial primitives, set
\begin{equation}
 j=\rho u-\widetilde\rho\widetilde u,\qquad \mathfrak e=E-\widetilde E,\qquad
 (\phi,\psi,\omega)=(\mathcal Pq,\mathcal Pj,\mathcal P\mathfrak e).
 \label{st:raw}
\end{equation}
For initial data $(\rho_0,u_0,\theta_0)$, a subscript $0$ denotes the corresponding quantities at $t=0$. We measure the Euler shock strength by $\delta=(\rho_--\rho_+)/\rho_+$.
We call the initial data admissible if $\rho_0$ and $\theta_0$ have positive lower bounds and
\[
 U_0\in(H_w^2)^3,\qquad v_0(r_0)=0,\qquad \partial_r\vartheta_0(r_0)=0.
\]
The initial size, including the accumulated approximation error, is
\begin{equation}\label{st:global-input}
 \mathfrak I_0=\|U_0\|_{H_w^1}^2+\|(\phi_0,\psi_0,\omega_0)\|_w^2
                  +d_0^{1/3}(1+|\log d_0|)^N,
\end{equation}
where the integer $N\ge0$ is fixed sufficiently large to cover the logarithmic powers in the residual bounds. The last term tends to zero as $r_0\to\infty$.

\begin{theorem}\label{st:global-theorem}
Fix $\gamma>1$, a stationary upstream state with $\rho_+,\theta_+>0$, and transport coefficients satisfying~\eqref{mod:coeff}. There exists $\delta_*>0$ such that each Euler shock of Proposition~\ref{mod:euler} with $0<\delta\le\delta_*$ and corresponding piston speed $a>0$ admits constants $r_*\ge\max\{1,a\nu\}$ and $\varepsilon_*,c,C>0$ with the following property. If $r_0\ge r_*$ and admissible initial data satisfy
\[
 \|U_0\|_{H_w^1}+\|(\phi_0,\psi_0,\omega_0)\|_w\le\varepsilon_*,
\]
then the initial-boundary value problem~\eqref{mod:physical}--\eqref{mod:bc} has a unique global spherically symmetric strong solution with $c\le\rho,\theta\le C$. Relative to the approximation of Proposition~\ref{mod:main}, its perturbation satisfies, for every $T>0$,
\begin{equation}\label{st:global-strong-class}
 \begin{aligned}
 &U\in C([0,T];H_w^2),\qquad (v,\vartheta)\in L^2(0,T;H_w^3),\\
 &\partial_t^{[a]}q\in C([0,T];H_w^1),\qquad
 (\partial_t^{[a]}v,\partial_t^{[a]}\vartheta)\in C([0,T];L_w^2)\cap L^2(0,T;H_w^1).
 \end{aligned}
\end{equation}
Moreover,
\begin{equation}\label{st:quantitative-bound}
 \sup_{t\ge0}\|U(t)\|_{H_w^1}^2
 +\int_0^\infty\!\left(\|U\|_{H_w^1}^2
 +\|\partial_r^2(v,\vartheta),\partial_t^{[a]}(v,\vartheta)\|_w^2\right)\,\dd t
 \le C\mathfrak I_0,
\end{equation}
and
\begin{equation}\label{st:global-pointwise}
 \|U(t)\|_{L^\infty}\le\frac{C\sqrt{\mathfrak I_0}}{r_b(t)},\qquad t\ge0.
\end{equation}
The constants may depend on the fixed shock and physical coefficients, but are independent of $t\ge0$ and $r_0\ge r_*$.
\end{theorem}

\begin{corollary}[Near-wall entropy and wall temperature]\label{st:exact-wall-asymptotics}
Under the hypotheses of Theorem~\ref{st:global-theorem}, fix the shock and let $(\rho,u,\theta)$ be the corresponding global solution. Write $d=d(t)$. For each $K>0$, as $t\to\infty$,
\begin{equation}\label{st:exact-wall-entropy}
 \sup_{0\le\eta\le K}
 \left|d^{-5/6}\bigl[\mathfrak s(t,r_b(t)+\nu\eta/\sqrt d)-\mathfrak s_-\bigr]
                   -\mathcal S_{5/6}(\eta)\right|=O_K(d^{1/6}).
\end{equation}
Let $p_1(a)$ denote the piston trace of the coefficient of $d$ in the outer pressure expansion, and let $\mathcal S_1=-(12\mu-6\kappa/\cp)/(\nu\widebar\rho(a)\widebar\theta(a))$. Then the wall temperature satisfies
\begin{equation}\label{st:exact-wall-temperature}
 \begin{aligned}
 \theta(t,r_b(t))
 &=\widebar\theta(a)+\frac{\widebar\theta(a)}{\cp}
 \left[\mathcal S_{5/6}(0)d^{5/6}
       +\left(\mathcal S_1+\Rg\frac{p_1(a)}{\widebar p(a)}\right)d\right]+o(d),\\
 \mathcal S_{5/6}(0)
 &=A\left(\frac{5}{4k_a}\right)^{1/6}\frac{\Gamma(1/3)}{\sqrt{\pi}}.
 \end{aligned}
\end{equation}
The coefficient of $d^{5/6}$ in the wall temperature has the sign of $A$. With the Euler background, $\nu$ and $\kappa$ fixed, at most one admissible value of $\lambda$ gives $A=0$. Even in this exceptional case, \eqref{st:exact-wall-temperature} determines the coefficient of $d$.
\end{corollary}

\begin{remark}
Proposition~\ref{mod:main} applies to every fixed piston speed $a>0$ at sufficiently large $r_0$. For stability, the shock must be weak, and the threshold $r_*$ may depend on the fixed shock. The initial $H_w^2$ norm need only be finite. Small conservative primitives permit nonzero total perturbations of mass, momentum and energy, since $\mathcal Pf$ is a constant times $r^{-2}$ beyond the support of a compactly supported $f$. The residual of $\widetilde Q$ contributes to $\mathfrak I_0$ even when $U_0=0$. In similarity coordinates, the approximation converges to the discontinuous Euler background in $L^p$ for every $1\le p<\infty$ (Lemma~\ref{mod:euler-approximation}).

To locate the front, consider the velocity level $u_-/2$ in the shock core. Write $\zeta=(r-\tilde r_s(t))/\nu$ and let $u_{\rm sh}$ be the planar velocity profile normalized by $u_{\rm sh}(0)=u_-/2$. For a fixed weak shock, the inner expansion~\eqref{match:phase-adjusted-inner} and the gluing formula~\eqref{res:composite-final} give $\widetilde u=u_{\rm sh}(\zeta)+O(d(t))$ uniformly on $|\zeta|\le1$. By~\eqref{st:global-pointwise} the same holds for $u$. Since $u_{\rm sh}'<0$ there (Lemma~\ref{match:planeexist}), continuity gives a crossing for all sufficiently large $t$, and the mean value theorem places every such crossing in this core within $O(d(t))$ of $\tilde r_s(t)$ in physical radius. Relative to the Euler shock, the center itself has a possibly nonzero limiting offset fixed by matching, as given in~\eqref{match:logphase}.
\end{remark}

\paragraph{Outline of the stability proof.}
Integrating the radial momentum equation outwards from the piston introduces the unknown wall stress multiplied by $r_b(t)^2/r^2$. Its radial dependence suggests applying the operator
\begin{equation*}
 (\mathcal T f)(r)=f(r)-2\int_r^\infty f(y)\,\frac{\dd y}{y}
\end{equation*}
to the momentum primitive $\psi-\widetilde u\phi$. Since $\mathcal T(r^{-2})=0$, this removes the stress from the momentum estimate. The same calculation couples the compression in the viscous shock to that in the Euler shell through a spatial integral. In~\eqref{st:shock-J-euler} we bound this term by the geometric mean of the two compression dissipations times $C\sqrt{\delta/a^3}$. The Euler shell equations give $\delta/a^3\to0$ along the weak branch by~\eqref{st:eulerbase-weak-limits}, so the two dissipations absorb the coupling.

The pressure work and heat conduction together cancel the mixed temperature--entropy term in~\eqref{st:thermal-local-work} and yield positive entropy dissipation. An effective velocity then recovers the density derivative and closes the nonlinear estimate in $H_w^1$ (Section~\ref{st:nonlinear-section}). Finite-time $H_w^2$ bounds give continuation in Section~\ref{st:local-section}. There we also prove Corollary~\ref{st:exact-wall-asymptotics}. To identify the wall temperature through order $d$, we also use the time integrability in~\eqref{st:quantitative-bound} of the squared weighted norms of the temperature error and its time derivative at fixed distance from the piston. Together with the radial Sobolev inequality this gives $\|\theta-\widetilde\theta\|_\infty=o(d)$ for each fixed solution.

\section{Euler background and viscous approximation}\label{match:section}
We first construct the Euler shell and the viscous shock layer. The downstream expansions of the shock profiles provide the data for the outer corrections. The behavior of these corrections near the piston then determines the matching data for the thermal layer. We determine the constant and time-dependent phase shifts as the corresponding matching conditions arise. Finally, we join the local profiles and estimate the conservative residuals and their primitives.

Throughout, $r_b(t)=r_0+at$, $a,r_0>0$, and the upstream state $(\rho_+,0,\theta_+)$ is fixed, with $\rho_+,\theta_+>0$. The transport coefficients satisfy~\eqref{mod:coeff}.
Primes denote derivatives of one-variable profiles with respect to their displayed argument: $\xi$ for Euler and outer profiles, $z$ or the adjusted coordinate $\zeta$ for shock profiles, and $\eta$ for thermal profiles. Partial derivatives are retained for functions of several variables and for parameter derivatives.
We use the similarity variables~\eqref{mod:scales}.
The target boundary conditions are $u(t,r_b(t))=a$, $\partial_r\theta(t,r_b(t))=0$, and $(\rho,u,\theta)\to(\rho_+,0,\theta_+)$ as $r\to\infty$.
\subsection{Self-similar Euler shock background}\label{mod:euler-notation}
Taylor~\cite{Taylor1946} studied the Euler flow between an expanding spherical piston and the leading shock (Figure~\ref{fig:euler-background}), deriving self-similar equations and computing profiles by numerical matching.

\begin{figure}[H]
\centering
\begingroup
\definecolor{nsfBlue}{RGB}{75,119,154}
\definecolor{nsfInk}{RGB}{47,61,72}
\begin{tikzpicture}[
  x=1cm,y=.82cm,
  font=\fontsize{9}{11.5}\selectfont,
  text=nsfInk,
  axis/.style={-{Stealth[length=1.7mm]},line width=.55pt,draw=nsfInk},
  velocity/.style={line width=1.25pt,draw=nsfBlue},
  guide/.style={densely dashed,line width=.5pt,draw=nsfInk!45},
  every node/.style={inner sep=1.2pt}
]
\path[use as bounding box] (0,11.38) rectangle (16.4,15.95);
\fill[nsfBlue!9] (1.4,12.45) rectangle (11.3,15.65);
\fill[black!5] (1.06,12.45) rectangle (1.4,15.65);
\fill[pattern=north east lines,pattern color=black!25]
  (1.06,12.45) rectangle (1.4,15.65);
\draw[nsfInk!80,line width=.8pt] (1.4,12.45)--(1.4,15.65);
\draw[axis] (1.4,12.45)--(15.85,12.45) node[right] {$r$};
\draw[guide] (11.3,12.45)--(11.3,15.65);
\draw[velocity] (1.4,15.05)
  .. controls (3.4,14.98) and (7.9,13.65) .. (11.3,13.5);
\draw[velocity] (11.3,13.5)--(11.3,12.45)--(15.45,12.45);
\fill[nsfBlue] (1.4,15.05) circle (1.4pt);
\fill[nsfBlue] (11.3,13.5) circle (1.4pt);
\node[anchor=east] at (1.0,15.05) {$a$};
\node[anchor=east] at (1.0,12.45) {$0$};
\node at (6.05,15.28) {Compressed Euler shell};
\node[anchor=east] at (10.95,13.87) {$u_->0$};
\node at (13.45,14.7) {Stationary upstream state};
\node at (13.45,14.15) {$(\rho_+,0,\theta_+)$};
\node[anchor=north west] at (1.15,12.17) {$r_b(t)=r_0+at$};
\node[anchor=north,align=center] at (11.3,12.17) {$\bar{r}_s(t)=\dfrac{\sigma}{a}r_b(t)$};
\end{tikzpicture}
\endgroup
\captionsetup{justification=centering,labelsep=none}
\caption{}
\label{fig:euler-background}
\end{figure}

Fix $\gamma>1$, a positive stationary upstream state $(\rho_+,0,\theta_+)$, and a piston radius $r_b(t)=r_0+at$ with $r_0,a>0$. The curve in Figure~\ref{fig:euler-background} represents radial velocity. We seek a self-similar Euler flow in the compressed shell between the piston and the leading shock. Its velocity must agree with the piston speed at the inner boundary, while its outer trace must connect to the stationary upstream gas through the Rankine--Hugoniot relations.

With $\xi=r/(t+r_0/a)$, the piston lies at $\xi=a$. The unknowns are the shock position $\sigma$ in similarity coordinates and the shell profile $\widebar W(\xi)=(\widebar\rho,\widebar u,\widebar\theta)^{\mathsf T}$. We use
\[
 p=\Rg\rho\theta,\qquad \mathfrak s=\cv\log\theta-\Rg\log\rho,
 \qquad \cp=\cv+\Rg,\qquad \gamma=\cp/\cv,
\]
where $\Rg,\cv>0$, and set $p_+=\Rg\rho_+\theta_+$ and $c_+^2=\gamma\Rg\theta_+$. In the shell, the self-similar Euler equations are
\begin{equation}\label{match:EulerODE}
 \left\{
 \begin{aligned}
  &(\widebar u-\xi){\widebar\rho}'
       +\widebar\rho\,{\widebar u}'
       +\frac{2\widebar\rho\widebar u}{\xi}=0,\\
  &\widebar\rho(\widebar u-\xi){\widebar u}'
       +{\widebar p}'=0,\\
  &(\widebar u-\xi){\widebar{\mathfrak s}}'=0,
 \end{aligned}
 \right.
 \qquad a<\xi<\sigma,
\end{equation}
where $\widebar p=\Rg\widebar\rho\widebar\theta$ and
$\widebar{\mathfrak s}=\cv\log\widebar\theta-\Rg\log\widebar\rho$. The two boundary conditions are
\begin{equation}\label{mod:euler-profile-data}
 \widebar u(a)=a,\qquad
 \widebar W(\sigma-)=(\rho_-(\sigma),u_-(\sigma),\theta_-(\sigma))^{\mathsf T}.
\end{equation}
Here $\sigma-$ denotes the trace from the shell side. For each candidate $\sigma>c_+$, the downstream state is determined by the mass, momentum and total-energy jump relations:
\begin{equation}\label{match:RH}
 \begin{aligned}
 \rho_-&=\rho_+\frac{(\gamma+1)\sigma^2}{(\gamma-1)\sigma^2+2c_+^2},
 &u_-&=\frac{2}{\gamma+1}\left(\sigma-\frac{c_+^2}{\sigma}\right),\\
 p_-&=p_+\frac{2\gamma\sigma^2-(\gamma-1)c_+^2}{(\gamma+1)c_+^2},
 &\theta_-&=\frac{p_-}{\Rg\rho_-}.
 \end{aligned}
\end{equation}
We suppress the dependence on $\sigma$ in these trace values. With $c_-^2=\gamma\Rg\theta_-$, they satisfy
\[
 \rho_->\rho_+,\qquad 0<u_-<\sigma,\qquad
 c_-^2>(\sigma-u_-)^2,\qquad \mathfrak s_->\mathfrak s_+.
\]
The shock data therefore depend on $\sigma$. We select this speed by requiring that the resulting shell satisfy the piston condition.

Once this boundary-value problem is solved, joining the shell to the stationary upstream state gives the candidate global flow
\begin{equation}\label{mod:euler-constructed-state}
 \widebar W(t,r)=
 \begin{cases}
  \widebar W(\xi),&r_b(t)\le r<\bar r_s(t),\\
  (\rho_+,0,\theta_+)^{\mathsf T},&r>\bar r_s(t),
 \end{cases}
 \qquad
 \bar r_s(t)=\frac{\sigma}{a}r_b(t).
\end{equation}
In particular, $\partial_t\bar r_s=\sigma$. Its initial state is obtained by setting $t=0$ in~\eqref{mod:euler-constructed-state}; it already contains a compressed shell on $r_0\le r<\sigma r_0/a$.
Put $c_E^2=\gamma\Rg\widebar\theta$ and $\Delta_E=c_E^2-(\xi-\widebar u)^2$. The next proposition proves existence and uniqueness in the relatively subsonic class and gives the quantitative relation between piston and shock speeds.

\begin{proposition}\label{mod:euler}
Let $\gamma>1$ and fix a positive stationary upstream state. For every $a>0$, there is a unique speed $\sigma=\sigma(a)>c_+$ and a smooth profile on $[a,\sigma]$ satisfying \eqref{match:EulerODE}--\eqref{mod:euler-profile-data} in the class
\begin{equation}\label{mod:subsonic}
 \widebar\rho,\widebar\theta>0,\qquad \Delta_E>0\quad(a\le\xi\le\sigma),
 \qquad \widebar u<\xi\quad(a<\xi\le\sigma).
\end{equation}
For each $\sigma>c_+$, the shock-end solution has a unique first intersection $a(\sigma)$ with $\widebar u(\xi)=\xi$, with $u_-<a(\sigma)<\sigma$. This map is a smooth bijection from $(c_+,\infty)$ onto $(0,\infty)$, has a smooth inverse, and satisfies
\begin{equation*}
 a'(\sigma)>\frac{a(\sigma)}{\sigma}>0,\qquad
 \lim_{\sigma\downarrow c_+}a(\sigma)=0,\qquad
 \lim_{\sigma\to\infty}a(\sigma)=\infty.
\end{equation*}
For every $r_0>0$, \eqref{mod:euler-constructed-state} is a global piecewise smooth entropy solution of the full spherical Euler system with initial data given by its value at $t=0$. It satisfies the piston velocity condition, the stationary far field and all three shock jump relations. Uniqueness is asserted within the self-similar compressive class \eqref{mod:subsonic}.
\end{proposition}

\begin{proof}
Fix $\sigma>c_+$. At the shock, \eqref{match:RH} gives $w_E:=\xi-\widebar u>0$ and $\Delta_E>0$. Near this state, the entropy equation in~\eqref{match:EulerODE} yields $\widebar{\mathfrak s}=\mathfrak s_-$. Solving the mass and momentum equations on this isentropic branch gives
\begin{equation}\label{euler:velocity-derivative}
 {\widebar u}'=-\frac{2c_E^2\widebar u}{\xi\Delta_E}.
\end{equation}
The remaining derivatives are $\cp{\widebar\theta}'=w_E{\widebar u}'$ and ${\widebar\rho}'=(\widebar\rho w_E/c_E^2){\widebar u}'$. These relations form a smooth explicit ODE system near the shock state and hence give a unique local solution. As long as $w_E>0$ and $\Delta_E>0$, they imply
\begin{equation*}
 {\widebar u}'<0,\qquad
 w_E'=1-{\widebar u}'>1,\qquad
 {\Delta_E}'=w_E\bigl((\gamma+1){\widebar u}'-2\bigr)<0.
\end{equation*}
Consequently, inward integration preserves
\[
 \Delta_E\ge\Delta_E(\sigma)>0,\qquad
 u_-\le\widebar u<\xi\le\sigma.
\]
Moreover, $\partial_{\widebar u}(c_E^2)=(\gamma-1)w_E$ and constant entropy give
\begin{equation}\label{euler:continuation-bounds}
 c_-^2\le c_E^2\le c_-^2+(\gamma-1)\sigma^2,
 \qquad \widebar\rho=\rho_-\left(\frac{c_E}{c_-}\right)^{2/(\gamma-1)}.
\end{equation}
These bounds keep the explicit ODE system regular as long as $\xi\ge u_->0$ and $w_E\ge0$, so the solution continues to a zero of $w_E$ or to $\xi=u_-$; see \cite[Theorem~2.2 and Corollary~2.15]{Teschl2012}. In the latter case, strict inward increase of $\widebar u$ would give $\widebar u(u_-)>u_-$, contradicting $w_E\ge0$. Hence there is a unique first zero, and
\begin{equation*}
 u_-<a(\sigma)<\sigma,\qquad
 \widebar u(a(\sigma))=a(\sigma),\qquad
 (w_E')(a(\sigma))=3.
\end{equation*}
The isentropic branch extends smoothly to this point because the explicit ODE system remains regular when $w_E=0$ and $\Delta_E>0$; it satisfies \eqref{match:EulerODE} there by continuity. Equation~\eqref{euler:velocity-derivative} gives ${\widebar u}'=-2$ at the wall, so the intersection is transverse. The smooth dependence of ODE solutions on parameters and the implicit function theorem imply that $a(\sigma)$ depends smoothly on $\sigma$.

For each prescribed $a>0$, existence and uniqueness of $\sigma$ follow from strict monotonicity and the endpoint limits of $a(\sigma)$. Use the scale-invariant variables
\begin{equation*}
 \upsilon=\frac{\xi-\widebar u}{\widebar u},\qquad \mathfrak c=\frac{c_E^2}{\widebar u^2}.
\end{equation*}
The wall becomes the fixed endpoint $\upsilon=0$, relative subsonicity becomes $\mathfrak c>\upsilon^2$, and
\begin{equation}\label{euler:w-coordinate}
 \upsilon'=\frac{3\mathfrak c-\upsilon^2}{\widebar u(\mathfrak c-\upsilon^2)}>0.
\end{equation}
Thus $\upsilon$ is a valid independent variable. By the shock relations, its other endpoint is
\begin{equation*}
 \Omega(\sigma)=\frac{\sigma-u_-}{u_-}
 =\frac{\gamma-1}{2}+\frac{(\gamma+1)c_+^2}{2(\sigma^2-c_+^2)},
 \qquad \Omega'(\sigma)<0.
\end{equation*}
We may therefore parametrize the same family by $\Omega$ and write $\mathfrak c=\mathfrak c(\upsilon;\Omega)$. Using \eqref{euler:velocity-derivative}, \eqref{euler:w-coordinate} and $(c_E^2)'=(\gamma-1)w_E{\widebar u}'$, we obtain the scalar initial-value problem with shock-end data:
\begin{equation}\label{euler:scalar-ivp}
 \left\{
 \begin{aligned}
 \partial_\upsilon \mathfrak c&=\mathsf f(\upsilon,\mathfrak c):=\frac{2\mathfrak c(2\mathfrak c-(\gamma-1)\upsilon)}{(1+\upsilon)(3\mathfrak c-\upsilon^2)},
 &&0\le \upsilon\le\Omega,\\
 \mathfrak c(\Omega;\Omega)&=\mathsf g(\Omega),
 &\mathsf g(\upsilon)&:=\upsilon\left(\upsilon+\frac{\gamma+1}{2}\right).
 \end{aligned}
 \right.
\end{equation}
Its solution on $[0,\Omega]$ is the shell constructed above. Once $\mathfrak c$ is known, substituting it into~\eqref{euler:w-coordinate} and using $\xi=\widebar u(1+\upsilon)$ gives
\[
 \partial_\upsilon\log\xi=\mathsf k(\upsilon,\mathfrak c):=\frac{\mathfrak c-\upsilon^2}{(1+\upsilon)(3\mathfrak c-\upsilon^2)}.
\]
Since $\xi(0)=a(\sigma)$ and $\xi(\Omega)=\sigma$, this gives
\begin{equation*}
 a(\sigma)=\sigma e^{-\mathcal J_E(\Omega(\sigma))},\qquad
 \mathcal J_E(\Omega)=\int_0^\Omega \mathsf k(\upsilon,\mathfrak c(\upsilon;\Omega))\,\dd\upsilon.
\end{equation*}
This formula separates the shock scale $\sigma$ from the shell shape. Because $\Omega'(\sigma)<0$, the desired inequality $a'(\sigma)>a(\sigma)/\sigma$ will follow from $\mathcal J_E'(\Omega)>0$.

To prove this sign, differentiate $\mathfrak c$ with respect to $\Omega$ at fixed $\upsilon$. Differentiating the scalar ODE gives $\partial_\upsilon \partial_\Omega\mathfrak c=\partial_{\mathfrak c}\mathsf f(\upsilon,\mathfrak c)\partial_\Omega\mathfrak c$. Its endpoint value is obtained by differentiating $\mathfrak c(\Omega;\Omega)=\mathsf g(\Omega)$ along the moving initial point and using $\partial_\upsilon\mathfrak c=\mathsf f$:
\begin{equation*}
 \left.\partial_\Omega\mathfrak c(\upsilon;\Omega)\right|_{\upsilon=\Omega}=\mathsf g'(\Omega)-\mathsf f(\Omega,\mathsf g(\Omega))
 =\frac{(\gamma+1)(8\Omega+3(\gamma+1))}{2(4\Omega+3(\gamma+1))}>0.
\end{equation*}
The scalar linear equation preserves positivity, so $\partial_\Omega\mathfrak c>0$ on $[0,\Omega]$. Since $\mathsf k(\Omega,\mathsf g(\Omega))>0$ and
$\partial_{\mathfrak c}\mathsf k=2\upsilon^2/((1+\upsilon)(3\mathfrak c-\upsilon^2)^2)\ge0$, we obtain
\begin{align}
 \mathcal J_E'(\Omega)&=\mathsf k(\Omega,\mathsf g(\Omega))
 +\int_0^\Omega\partial_{\mathfrak c}\mathsf k(\upsilon,\mathfrak c(\upsilon;\Omega))\partial_\Omega\mathfrak c(\upsilon;\Omega)\,\dd\upsilon>0, \notag
\\
 a'(\sigma)&=a(\sigma)\left(\frac1\sigma-\mathcal J_E'(\Omega(\sigma))\Omega'(\sigma)\right)
 >\frac{a(\sigma)}\sigma>0. \notag
\end{align}

The upper endpoint follows from $a(\sigma)>u_-(\sigma)\to\infty$ as $\sigma\to\infty$. For the lower endpoint, \eqref{euler:continuation-bounds} bounds the wall sound speed as $\sigma\downarrow c_+$, while
\[
 a(\sigma)^2\mathfrak c(0;\Omega(\sigma))=c_E(a(\sigma))^2,
 \qquad \Omega(\sigma)\longrightarrow\infty.
\]
Thus we need a lower bound forcing $\mathfrak c(0;\Omega)\to\infty$. The factor $3\mathfrak c-\upsilon^2$ in~\eqref{euler:scalar-ivp} is canceled by differentiating $\sqrt{\mathfrak c}(\mathfrak c-\upsilon^2)$ with respect to $\mathfrak c$; the integrating factor $(1+\upsilon)^{-2}$ then yields
\begin{equation*}
 \partial_\upsilon\left(\frac{\sqrt{\mathfrak c}(\mathfrak c-\upsilon^2)}{(1+\upsilon)^2}\right)
 =-\frac{(\gamma+1)\upsilon\sqrt{\mathfrak c}}{(1+\upsilon)^3}.
\end{equation*}
The value of the expression in parentheses at $\upsilon=\Omega$ is positive. Integrating back to $\upsilon=0$ and using $\sqrt{\mathfrak c}>\upsilon$ therefore gives
\begin{equation*}
 \mathfrak c(0;\Omega)^{3/2}
 \ge(\gamma+1)\int_0^\Omega\frac{\upsilon^2}{(1+\upsilon)^3}\,\dd\upsilon
 \longrightarrow\infty.
\end{equation*}
The integral diverges logarithmically. Together with the bounded wall sound speed, this proves $a(\sigma)\to0$ as $\sigma\downarrow c_+$.
Strict monotonicity and the two endpoint limits prove that $a(\sigma)$ is a bijection onto $(0,\infty)$; its derivative is positive, so its inverse is smooth. The unique speed selected by $a(\sigma)=a$ and uniqueness of the shock-end ODE give the asserted unique shell.

Finally, the jump data ensure weak conservation across the shock, since the radial weight $r^2$ is continuous there. The entropy production is
\[
 \bar r_s(t)^2(-\rho_+\sigma)(\mathfrak s_+-\mathfrak s_-)>0,
\]
and the entropy flux relative to the moving piston vanishes because $\widebar u=a$. This proves the assertion about the physical Euler solution.
\end{proof}

For use below, write the same Euler profile in conservative variables as
\[
 \widebar Q=(\widebar\rho,\widebar\rho\widebar u,\widebar E)^{\mathsf T},
 \qquad \widebar E=\widebar\rho\cv\widebar\theta
                  +\tfrac12\widebar\rho\widebar u^2,
\]
and let $Q_\pm=(\rho_\pm,\rho_\pm u_\pm,E_\pm)^{\mathsf T}$, where $E_\pm=\rho_\pm\cv\theta_\pm+\rho_\pm u_\pm^2/2$ and $u_+=0$. Extend $\widebar Q$ by $Q_+$ beyond the shock. The wall values are
\[
 \Ra=\widebar\rho(a),\quad \Ta=\widebar\theta(a),\quad
 \Pa=\Rg\Ra\Ta,\quad \sa=\mathfrak s_-.
\]
In terms of pressure and specific entropy, the equations of state take the form
\begin{equation}\label{mod:exact-eos}
 \rho=\Ra(p/\Pa)^{1/\gamma}e^{-(\mathfrak s-\sa)/\cp},\qquad
 \theta=\Ta(p/\Pa)^{\Rg/\cp}e^{(\mathfrak s-\sa)/\cp}.
\end{equation}
The wall derivatives needed for matching are collected next.

\begin{lemma}\label{euler:wall-data}
The Euler profile extends smoothly to the piston. At $\xi=a$,
\[
 \begin{gathered}
 \widebar u'(a)=-2,\qquad \widebar u''(a)=\frac6a,\qquad
 \widebar\rho'(a)=\widebar p'(a)=\widebar\theta'(a)=0,\\
 \widebar\theta''(a)=-\frac6{\cp},\qquad
 \widebar\theta'''(a)=\frac{48}{a\cp}.
 \end{gathered}
\]
In particular, as $x=\xi-a\downarrow0$,
\begin{equation*}
 \begin{aligned}
 \widebar u(a+x)&=a-2x+\frac3a x^2+O(x^3),\\
 \widebar\theta(a+x)&=\Ta-\frac3{\cp}x^2+\frac8{a\cp}x^3+O(x^4),\\
 \xi-\widebar u(\xi)&=3x+O(x^2).
 \end{aligned}
\end{equation*}
\end{lemma}
\begin{proof}
The Euler system is regular at the piston by Proposition~\ref{mod:euler}. We obtain $\widebar u'(a)$ by evaluating~\eqref{euler:velocity-derivative} at $\xi=a$ with $\widebar u(a)=a$. Differentiating the same equation gives $\widebar u''(a)$. The identity $\cp\widebar\theta'=(\xi-\widebar u)\widebar u'$ gives the temperature derivatives. The constant entropy and the equation of state then give $\widebar\rho'(a)=\widebar p'(a)=0$. Taylor's formula now yields the expansions.
\end{proof}

\subsection{Construction of the viscous shock layer}\label{match:normalized}\label{match:plane-subsection}\label{match:inner-subsection}
In conservative variables $Q=(\rho,m,E)^{\mathsf T}$, the spherical NSF system takes the form
\begin{equation}\label{match:conservativeNSF}
 \partial_t Q+\partial_r \mathbf F(Q)+\frac{\mathbf G(Q)}{r}
 =\nu\left(\partial_r(\mathsf B(Q)\partial_r Q)+\frac{\partial_r \mathbf J(Q)}{r}+\frac{\mathcal C_0(Q)}{r^2}\right).
\end{equation}
Here $u=m/\rho$, $\theta=(E-m^2/(2\rho))/(\rho\cv)$, $p=\Rg\rho\theta$, and the coefficients are
\begin{equation}\label{match:coeff}
 \begin{aligned}
 \mathbf F(Q)&=(m,m^2/\rho+p,u(E+p))^{\mathsf T},\qquad
 \mathbf G(Q)=2(m,m^2/\rho,u(E+p))^{\mathsf T},\\
 \mathbf J(Q)&=(0,2u,(1+2\lambda/\nu)u^2+2\kappa\theta/\nu)^{\mathsf T},\qquad
 \mathcal C_0(Q)=(0,-2u,2\lambda u^2/\nu)^{\mathsf T},\\
 \mathsf B(Q)&=\frac1\rho
 \begin{pmatrix}
 0&0&0\\
 -u&1&0\\
 -u^2+\dfrac{\kappa}{\nu\cv}(u^2/2-\cv\theta)
 &(1-\dfrac{\kappa}{\nu\cv})u&\dfrac{\kappa}{\nu\cv}
 \end{pmatrix}.
 \end{aligned}
\end{equation}

Fix the Euler profile of Section~\ref{mod:euler-notation}, with shock speed $\sigma$, downstream trace $Q_-=\widebar Q(\sigma-)$ and stationary upstream state $Q_+$. The shock layer smooths the jump locally, while the nonconstant Euler shell remains the leading outer profile. Set
\[
 d=\frac{a\nu}{r_b(t)},\qquad
 z=\frac{r-\bar r_s(t)}{\nu}-\beta_{\mathrm{ph}},\qquad
 \xi=\sigma+d(z+\beta_{\mathrm{ph}}),\qquad
 \bar r_s(t)=\frac{\sigma}{a}r_b(t).
\]
Before introducing the time-dependent phase, define the preliminary local shock approximation in $(d,z)$ by
\begin{equation*}
 \hat I(d,z)
 =Q_0(z)+dQ_1(z)+d^2Q_2(z).
\end{equation*}
The constant $\beta_{\mathrm{ph}}$ is left free until matching with the outer solution at the piston. The phase-adjusted approximation $I(t,r)$ will be defined in~\eqref{match:phase-adjusted-inner} using the same profiles in the shifted coordinate. Throughout the construction $0<d\le d_0\le d_*$ for a sufficiently small $d_*$ on the fixed Euler branch; it suffices to take $r_0\ge a\nu/d_*$. All state derivatives below are taken in conservative variables, and primes on inner profiles denote $z$-derivatives.

For fixed $\beta_{\mathrm{ph}}$, the chain rule gives $\nu\partial_t=-d^2\partial_d-\sigma\partial_z$ and $\nu\partial_r=\partial_z$. Hence the residual of~\eqref{match:conservativeNSF} evaluated at $\hat I(d(t),z(t,r))$, multiplied by $\nu$, is
\begin{equation}\label{match:exactinnerres}
 \mathfrak R_d(\hat I)=\partial_z[\mathbf F(\hat I)-\sigma\hat I-\mathsf B(\hat I)\partial_z\hat I]+\frac d\xi[\mathbf G(\hat I)-\partial_z\mathbf J(\hat I)]-\frac{d^2}{\xi^2}\mathcal C_0(\hat I)-d^2\partial_d\hat I,
\end{equation}
where $\partial_d$ holds $z$ fixed. At fixed $z$, a Taylor expansion of the state functions about $Q_0$, together with $d/\xi=d/\sigma-d^2(z+\beta_{\mathrm{ph}})/\sigma^2+O(d^3)$, determines the profiles successively. These coefficient equations are local expansions; uniform overlap remainders are estimated after matching.

\paragraph{The leading profile $Q_0$.}
Write $(\rho_{\mathrm{sh}},u_{\mathrm{sh}},\theta_{\mathrm{sh}})$ for the density, velocity and temperature associated with the conservative profile $Q_0$; thus
\[
 Q_0=\bigl(\rho_{\mathrm{sh}},\rho_{\mathrm{sh}}u_{\mathrm{sh}},
       \rho_{\mathrm{sh}}\cv\theta_{\mathrm{sh}}+\tfrac12\rho_{\mathrm{sh}}u_{\mathrm{sh}}^2\bigr)^{\mathsf T}.
\]
The coefficient of $d^0$ in~\eqref{match:exactinnerres} gives the differential problem
\begin{equation}\label{match:plane-differential}
 \left\{\begin{aligned}
 &-\sigma Q_0'+\bigl(\mathbf F(Q_0)\bigr)'
       -\bigl(\mathsf B(Q_0)Q_0'\bigr)'=0,\\
 &Q_0(-\infty)=Q_-,\qquad Q_0(+\infty)=Q_+.
 \end{aligned}\right.
\end{equation}
Integration from $+\infty$, with $Q_0'(+\infty)=0$, yields
\begin{equation}\label{match:plane}
 \mathbf F(Q_0)-\sigma Q_0-\mathsf B(Q_0)Q_0'
 =\mathbf F(Q_+)-\sigma Q_+.
\end{equation}
The downstream constant agrees by the Rankine--Hugoniot relation
\[
 \mathbf F(Q_-)-\sigma Q_-=\mathbf F(Q_+)-\sigma Q_+.
\]
The mass component of~\eqref{match:plane} gives
$j_{\mathrm{sh}}:=\rho_{\mathrm{sh}}(u_{\mathrm{sh}}-\sigma)=-\sigma\rho_+<0$.
Eliminating density from the momentum and energy components yields
\begin{equation}\label{match:plane2D}
 \left\{\begin{aligned}
 \rho_{\mathrm{sh}}&=\frac{j_{\mathrm{sh}}}{u_{\mathrm{sh}}-\sigma},\\
 u_{\mathrm{sh}}'&=j_{\mathrm{sh}}u_{\mathrm{sh}}+\Rg\rho_{\mathrm{sh}}\theta_{\mathrm{sh}}-p_+,\\
 \frac\kappa\nu\theta_{\mathrm{sh}}'
 &=j_{\mathrm{sh}}\cv(\theta_{\mathrm{sh}}-\theta_+)-\frac{j_{\mathrm{sh}}}2u_{\mathrm{sh}}^2+p_+u_{\mathrm{sh}}.
 \end{aligned}\right.
\end{equation}
\begin{lemma}\label{match:planeexist}
For the Euler shock states $Q_-,Q_+$ of Section~\ref{mod:euler-notation}, the orbit~\eqref{match:plane} exists, is unique up to translation, and satisfies $u_{\mathrm{sh}}'<0$ and $\theta_{\mathrm{sh}}'<0$. The differences $Q_0-Q_\pm$ and their derivatives of any fixed order decay exponentially at the respective ends.
\end{lemma}
\begin{proof}
After eliminating density, write the last two equations of~\eqref{match:plane2D} as $\mathbf Y_0'=\mathsf V(\mathbf Y_0)$, where $\mathbf Y_0=(u_{\mathrm{sh}},\theta_{\mathrm{sh}})^{\mathsf T}$ and $\mathsf V$ is their right-hand side, with $j_{\mathrm{sh}}$ fixed.
The nullclines of~\eqref{match:plane2D} are
\[
 T_1(u)=\frac{(p_+-j_{\mathrm{sh}}u)(u-\sigma)}{\Rg j_{\mathrm{sh}}},\qquad
 T_2(u)=\theta_++\frac{u^2}{2\cv}-\frac{p_+u}{j_{\mathrm{sh}}\cv}.
\]
Indeed, $u_{\mathrm{sh}}'=R_g\rho_{\mathrm{sh}}(\theta_{\mathrm{sh}}-T_1)$ and $\theta_{\mathrm{sh}}'=(\nu j_{\mathrm{sh}}c_v/\kappa)(\theta_{\mathrm{sh}}-T_2)$.
They meet at $u=0,u_-$, and $T_2<T_1$ between them. The region $0<u<u_-$, $T_2(u)<\theta<T_1(u)$ is positively invariant. On the upper curve $u' =0$, $\theta' <0$, and on the lower curve $(\theta-T_2(u))' =-T_2'(u)u' >0$. Both components decrease in its interior.

To classify the endpoint equilibria, define
\begin{equation}\label{match:profile-jacobian}
 \mathsf M(u,\theta):=D\mathsf V(u,\theta),\qquad \mathsf M_\pm:=\mathsf M(u_\pm,\theta_\pm).
\end{equation}
At either endpoint, $p_+-j_{\mathrm{sh}} u_\pm=p_\pm$ and $j_{\mathrm{sh}}=\rho_\pm(u_\pm-\sigma)$ give
\[
 \det \mathsf M_\pm=\frac{\nu j_{\mathrm{sh}}^2\cv}{\kappa}
 \left(1-\frac{c_\pm^2}{(u_\pm-\sigma)^2}\right).
\]
The Rankine--Hugoniot states are subsonic downstream and supersonic upstream in the shock frame. Hence $\det \mathsf M_-<0$, so $\mathsf M_-$ has eigenvalues $\lambda_s<0<\lambda_u$; $\mathsf M_+$ has positive determinant, negative trace and positive off-diagonal entries. Thus $Q_-$ is a saddle and $Q_+$ is a stable node. At $Q_-$ the positive eigenvalue has eigenvector $(1,m_{\mathrm{eig}})$ with $T_1'(u_-)<m_{\mathrm{eig}}<T_2'(u_-)$, by linearization of~\eqref{match:plane2D}. The decreasing branch therefore enters the invariant region and stays bounded there. Both components have limits, which must form an equilibrium; strict decrease excludes $Q_-$. Thus the limit is $Q_+$. On the increasing branch the tangent components remain positive because the off-diagonal entries are positive for $u_-\le u<\sigma$, so this branch cannot reach $Q_+$. Every nonconstant orbit tending to $Q_-$ as $z\to-\infty$ lies on one of these two unstable branches. Only the decreasing branch can connect to $Q_+$; parametrizations of this branch differ by translation. The unstable manifold theorem therefore gives uniqueness up to translation \cite[Theorems~9.4--9.5]{Teschl2012}. Hyperbolicity gives exponential convergence, and differentiation of~\eqref{match:plane2D} gives the derivative bounds.
\end{proof}

We fix $Q_0$ by $u_{\mathrm{sh}}(0)=u_-/2$. This normalization selects a representative of the planar orbit, whereas $\beta_{\mathrm{ph}}$ locates that orbit relative to the Euler shock. The crossing is transverse, so the normalized profile depends smoothly on $\sigma$.

\paragraph{The first correction $Q_1$.}
The coefficient of $d$ in~\eqref{match:exactinnerres} gives
\begin{equation}\label{match:inner1-differential}
 (\mathcal L_{\mathrm{sh}}Q_1)'=-\frac{S_0}{\sigma},
\end{equation}
where
\[
 \mathcal L_{\mathrm{sh}}h:=[D\mathbf F(Q_0)-\sigma\mathrm{Id}]h-\mathsf B(Q_0)h'-D\mathsf B(Q_0)[h]Q_0',
 \qquad S_0:=\mathbf G(Q_0)-\bigl(\mathbf J(Q_0)\bigr)'.
\]
Integration with vanishing upstream correction gives
\begin{equation}\label{match:inner1-integrated}
 \mathcal L_{\mathrm{sh}}Q_1(z)=\frac1\sigma\int_z^\infty S_0(y)\,\dd y.
\end{equation}
For the linearization of $\mathbf Y_0'=\mathsf V(\mathbf Y_0)$, set
\[
 \mathbf f_1(z):=\frac1\sigma\int_z^\infty S_0(y)\,\dd y,\qquad
 \mathbf Y_1:=(D_Qu(Q_0)Q_1,D_Q\theta(Q_0)Q_1)^{\mathsf T}.
\]
The mass row gives $(u_{\mathrm{sh}}-\sigma)(Q_1)_\rho+\rho_{\mathrm{sh}}(\mathbf Y_1)_1=(\mathbf f_1)_{\rho}$.
Eliminating $(Q_1)_\rho$ from the momentum and energy rows yields
\begin{equation}\label{match:reduced-correction}
 \mathbf Y_1'=D\mathsf V(\mathbf Y_0(z))\mathbf Y_1+\mathsf T(z)\mathbf f_1,
 \qquad D\mathsf V(\mathbf Y_0(z))=\mathsf M(u_{\mathrm{sh}}(z),\theta_{\mathrm{sh}}(z)),
\end{equation}
where the known-source map is
\[
 \mathsf T(z)\mathbf f_1:=\begin{pmatrix}
 \left(u_{\mathrm{sh}}+\dfrac{\Rg\theta_{\mathrm{sh}}}{u_{\mathrm{sh}}-\sigma}\right)(\mathbf f_1)_{\rho}-(\mathbf f_1)_{m}\\[2mm]
 \dfrac\nu\kappa\left[\left(\cv\theta_{\mathrm{sh}}-\dfrac{u_{\mathrm{sh}}^2}{2}\right)(\mathbf f_1)_{\rho}+u_{\mathrm{sh}}(\mathbf f_1)_{m}-(\mathbf f_1)_{E}\right]
 \end{pmatrix}.
\]
Thus the coefficient matrix is the Jacobian already computed in Lemma~\ref{match:planeexist}, evaluated along the profile.

\begin{lemma}\label{match:Q1-solvability}
For the normalized $Q_0$, equation~\eqref{match:inner1-integrated} has a unique $Q_1\in C^\infty(\mathbb R;\mathbb R^3)$ satisfying
\begin{equation}\label{match:correction-normalization}
 (\mathbf Y_1)_1(0)=D_Qu(Q_0(0))Q_1(0)=0
\end{equation}
and
\[
 Q_1(z)=O(1+|z|)\quad(z\to-\infty),\qquad Q_1(z)\to0\quad(z\to+\infty).
\]
There are unique constant vectors $P_{1,1},P_{1,0}$ such that, for every fixed $N\ge0$ and suitable $c,C_N>0$,
\[
 \sum_{k=0}^N|\partial_z^k[Q_1(z)-zP_{1,1}-P_{1,0}]|\le C_Ne^{cz}\quad(z\le0),\qquad
 \sum_{k=0}^N|\partial_z^kQ_1(z)|\le C_Ne^{-cz}\quad(z\ge0).
\]
Moreover, $\partial_{\beta_{\mathrm{ph}}}Q_1=0$.
\end{lemma}
\begin{proof}
Exponential convergence of $Q_0$ gives, as $z\to-\infty$,
\[
 \mathbf f_1(z)=-\frac z\sigma \mathbf G(Q_-)+\mathbf f_{1,-}+O(e^{c_0z}),\qquad
 \mathbf f_{1,-}:=\frac1\sigma\left\{
 \int_{-\infty}^0[S_0(y)-\mathbf G(Q_-)]\,\dd y
 +\int_0^\infty S_0(y)\,\dd y\right\}.
\]
Put $A_-=D\mathbf F(Q_-)-\sigma\mathrm{Id}$ and $\mathsf B_-=\mathsf B(Q_-)$. Since $A_-$ is invertible by the Rankine--Hugoniot inequalities, comparison of the affine coefficients in $\mathcal L_{\mathrm{sh}}P_1^-=\mathbf f_1+O(e^{cz})$ uniquely determines
\begin{equation}\label{match:inner1-tail}
 P_{1,1}=-\frac1\sigma A_-^{-1}\mathbf G(Q_-),\qquad
 P_{1,0}=A_-^{-1}(\mathbf f_{1,-}+\mathsf B_-P_{1,1}),\qquad P_1^-(z):=zP_{1,1}+P_{1,0}.
\end{equation}
Consequently, $r_1:=\mathbf f_1-\mathcal L_{\mathrm{sh}}P_1^-$ decays exponentially at the left endpoint, after decreasing the decay rate to absorb polynomial factors.

Write $Q_1=P_1^-+Q_{1,\mathrm{rem}}$ on a left half-line and set
\[
 \mathbf y_1=(D_Qu(Q_0)Q_{1,\mathrm{rem}},D_Q\theta(Q_0)Q_{1,\mathrm{rem}})^{\mathsf T},\qquad
 \mathsf R_-(z)=\mathsf M(u_{\mathrm{sh}}(z),\theta_{\mathrm{sh}}(z))-\mathsf M_-.
\]
The reduction in~\eqref{match:reduced-correction} gives
\[
 \mathbf y_1'=(\mathsf M_-+\mathsf R_-)\mathbf y_1+\mathsf T(z)r_1,
 \qquad |\mathsf R_-|+|r_1|\le Ce^{c_1z}.
\]
By Lemma~\ref{match:planeexist}, $\mathsf M_-$ has eigenvalues $\lambda_s<0<\lambda_u$. Let $\Pi_u$ be its unstable spectral projection. For sufficiently negative $z_0$, impose $\Pi_u\mathbf y_1(z_0)=0$. The half-line integral equation~\cite[Theorem~9.18]{Teschl2012}, with weight $0<c<\min(c_1,\lambda_u)$, then gives $\mathbf y_1=O(e^{cz})$ and determines the complementary component at $z_0$. Since $u_{\mathrm{sh}}-\sigma$ is bounded away from zero, the mass row in the reduction recovers $Q_{1,\mathrm{rem}}=O(e^{cz})$ and supplies finite-point data for~\eqref{match:reduced-correction}.

Linear ODE continuation extends this particular solution to all $z\in\mathbb R$~\cite[Chapter~3]{Teschl2012}; denote it by $\mathbf Y_1^*$ and recover $Q_1^*$ from the mass row. At $+\infty$, the coefficient matrix converges exponentially to the stable matrix $\mathsf M_+$, and $\mathbf f_1$ decays exponentially. The exponential-dichotomy estimate~\cite[Theorem~3.1]{Sandstede2002} and variation of constants therefore give $\mathbf Y_1^*,Q_1^*=O(e^{-cz})$.

By the same dichotomy theorem, the homogeneous reduced solutions with at most polynomial growth at $-\infty$ form a one-dimensional space. Differentiating the profile equation shows that it is spanned by $\mathbf Y_0'$, which decays at both ends. Hence the complete family satisfying both far-field conditions is
\[
 \mathbf Y_1=\mathbf Y_1^*+c\mathbf Y_0',\qquad c\in\mathbb R.
\]
Since $u_{\mathrm{sh}}'(0)\ne0$, condition~\eqref{match:correction-normalization} determines $c$ uniquely. The resulting normalized solution is independent of the choice of $\mathbf Y_1^*$. The mass relation then determines $Q_1$.
Differentiating the reduced equation and mass relation gives the stated derivative estimates. Finally, the equation, far-field conditions and normalization are independent of $\beta_{\mathrm{ph}}$; uniqueness therefore gives $\partial_{\beta_{\mathrm{ph}}}Q_1=0$.
\end{proof}
The affine function $P_1^-$ supplies the matching data for the first outer correction.

\paragraph{The second correction $Q_2$.}
With $Q_0,Q_1$ fixed, the coefficient of $d^2$ in~\eqref{match:exactinnerres} gives
\begin{equation}\label{match:inner2-differential}
 (\mathcal L_{\mathrm{sh}}Q_2)'=Q_1-\frac{S_1}{\sigma}
 +\frac{(z+\beta_{\mathrm{ph}})S_0+\mathcal C_0(Q_0)}{\sigma^2}-N_2',
\end{equation}
where the known source terms are
\begin{equation}\label{match:innerdefs}
 \begin{aligned}
 S_1&:=D\mathbf G(Q_0)Q_1-\bigl(D\mathbf J(Q_0)Q_1\bigr)',\\
 N_2&:=\tfrac12D^2\mathbf F(Q_0)[Q_1,Q_1]
       -D\mathsf B(Q_0)[Q_1]Q_1'
       -\tfrac12D^2\mathsf B(Q_0)[Q_1,Q_1]Q_0'.
 \end{aligned}
\end{equation}
Here $D$ denotes differentiation with respect to the conservative state.
Taylor expansion identifies $S_1$ as the first variation of
$\mathbf G(Q)-(\mathbf J(Q))'$ and $N_2$ as the quadratic contribution of $Q_1$ to
$\mathbf F(Q)-\mathsf B(Q)Q'$.
Imposing $Q_2(+\infty)=0$, we obtain
\begin{equation}\label{match:inner2-integrated}
 (\mathcal L_{\mathrm{sh}}Q_2+N_2)(z)
 =-\int_z^\infty\left[
 Q_1(y)-\frac{S_1(y)}\sigma
 +\frac{(y+\beta_{\mathrm{ph}})S_0(y)+\mathcal C_0(Q_0(y))}{\sigma^2}
 \right]\,\dd y.
\end{equation}
The integral converges because $Q_1$ decays at the upstream end and $\mathbf G(Q_+)=\mathcal C_0(Q_+)=0$. Define $\mathbf f_2$ as the negative integral in~\eqref{match:inner2-integrated} minus $N_2(z)$, so that $\mathcal L_{\mathrm{sh}}Q_2=\mathbf f_2$. This source depends only on $Q_0,Q_1$ and the fixed phase $\beta_{\mathrm{ph}}$. The same reduction as for $Q_1$ gives
\[
 \mathbf Y_2'=D\mathsf V(\mathbf Y_0)\mathbf Y_2+\mathsf T(z)\mathbf f_2,\qquad
 \mathbf Y_2:=(D_Qu(Q_0)Q_2,D_Q\theta(Q_0)Q_2)^{\mathsf T}.
\]
Here $\mathbf Y_2$ denotes the linear image of the conservative coefficient $Q_2$; the full second-order primitive coefficient also contains the known quadratic Taylor term in $Q_1$.

\begin{lemma}\label{match:Q2-solvability}
Fix $\beta_{\mathrm{ph}}$ and the normalized $Q_1$ from Lemma~\ref{match:Q1-solvability}. Equation~\eqref{match:inner2-integrated} has a unique $Q_2\in C^\infty(\mathbb R;\mathbb R^3)$ satisfying
\begin{equation}\label{match:correction2-normalization}
 (\mathbf Y_2)_1(0)=D_Qu(Q_0(0))Q_2(0)=0
\end{equation}
and
\[
 Q_2(z)=O(1+|z|^2)\quad(z\to-\infty),\qquad Q_2(z)\to0\quad(z\to+\infty).
\]
There are unique constant vectors $P_{2,2},P_{2,1},P_{2,0}$ such that, for every fixed $N\ge0$ and suitable $c,C_N>0$,
\[
 \sum_{k=0}^N|\partial_z^k[Q_2(z)-z^2P_{2,2}-zP_{2,1}-P_{2,0}]|\le C_Ne^{cz}\quad(z\le0),\qquad
 \sum_{k=0}^N|\partial_z^kQ_2(z)|\le C_Ne^{-cz}\quad(z\ge0).
\]
Moreover,
\[
 Q_2(z;\beta_{\mathrm{ph}})=Q_2(z;0)-\frac{\beta_{\mathrm{ph}}}{\sigma}Q_1(z).
\]
\end{lemma}
\begin{proof}
The left-end expansions of $Q_0,Q_1$ give
\[
 \mathbf f_2(z)=R_2z^2+R_1z+R_0+O(e^{cz})\qquad(z\to-\infty),
\]
where $R_0$ includes the integration constant. Substituting
$Q_1=zP_{1,1}+P_{1,0}+O(e^{cz})$ into~\eqref{match:inner2-differential} and taking
the linear and constant terms of $\mathbf f_2'$ gives, with all state functions
and their derivatives evaluated at $Q_-$,
\[
\begin{aligned}
 2R_2&=P_{1,1}-\frac{D\mathbf G\,P_{1,1}}{\sigma}+\frac{\mathbf G}{\sigma^2}-D^2\mathbf F[P_{1,1},P_{1,1}],\\
 R_1&=P_{1,0}-\frac{D\mathbf G\,P_{1,0}-D\mathbf J\,P_{1,1}}{\sigma}
       +\frac{\beta_{\mathrm{ph}}\mathbf G+\mathcal C_0}{\sigma^2}
       -D^2\mathbf F[P_{1,1},P_{1,0}]+D\mathsf B[P_{1,1}]P_{1,1}.
\end{aligned}
\]
To cancel this quadratic forcing, set $P_2^-(z)=P_{2,2}z^2+P_{2,1}z+P_{2,0}$. Coefficient comparison in $\mathcal L_{\mathrm{sh}}P_2^-$ uniquely determines
\[
 P_{2,2}=A_-^{-1}R_2,\qquad
 P_{2,1}=A_-^{-1}(R_1+2\mathsf B_-P_{2,2}),\qquad
 P_{2,0}=A_-^{-1}(R_0+\mathsf B_-P_{2,1}).
\]
Thus $\mathbf f_2-\mathcal L_{\mathrm{sh}}P_2^-$ decays exponentially at $-\infty$. Since $\mathbf f_2$ also decays exponentially at $+\infty$, the argument of Lemma~\ref{match:Q1-solvability} gives existence, uniqueness under~\eqref{match:correction2-normalization}, and the stated derivative estimates, with smooth parameter dependence and uniform bounds on compact parameter sets within the fixed admissible branch.

Finally,~\eqref{match:inner2-integrated} gives $\mathbf f_2(\cdot;\beta_{\mathrm{ph}})-\mathbf f_2(\cdot;0)=-(\beta_{\mathrm{ph}}/\sigma)\mathbf f_1$. Thus $Q_2(\cdot;0)-\beta_{\mathrm{ph}}Q_1/\sigma$ satisfies the same equation, far-field conditions and normalization as $Q_2(\cdot;\beta_{\mathrm{ph}})$; uniqueness proves the phase dependence.
\end{proof}
For later use, the two tail estimates can be summarized as
\begin{equation}\label{match:innertails}
 Q_j(z)-P_j^-(z)=O(e^{cz})\quad(z\to-\infty),\qquad
 Q_j(z)=O(e^{-cz})\quad(z\to+\infty),\qquad j=1,2,
\end{equation}
also after any fixed number of $z$ derivatives.
This completes the unphased shock construction. The constant $\beta_{\mathrm{ph}}$ is still free; the next subsection selects it using the outer velocity at the piston. A later time-dependent phase will be added only after its wall matching condition has been derived.

\subsection{Outer expansion in the shell}\label{match:outer-subsection}\label{match:outer-complete}\label{match:phase-subsection}
Before the second-phase adjustment, the outer approximation in the shell $a<\xi<\sigma$ is written in conservative variables as
\[
 \hat Q(d,\xi)=\widebar Q(\xi)+dQ_{\mathrm{out},1}(\xi)
                       +d^2Q_{\mathrm{out},2}(\xi).
\]
Substitution into~\eqref{match:conservativeNSF} in $(d,\xi)$ coordinates
and comparison of powers of $d$ at fixed $\xi$ give the Euler equation
at leading order and successive linear equations for $Q_{\mathrm{out},1}$
and $Q_{\mathrm{out},2}$. Their data at $\sigma-$ come from matching with
$\hat I(d,z)$.

Set $\xi=\sigma+d(z+\beta_{\mathrm{ph}})$ and consider the overlap $z\to-\infty$, $d|z|\to0$. Taylor expansion at $\sigma-$ and the downstream tails of Lemmas~\ref{match:Q1-solvability} and~\ref{match:Q2-solvability} give the constant matching conditions
\begin{equation}\label{match:tailmatching}
\begin{aligned}
 Q_{\mathrm{out},1}(\sigma-)&=P_{1,0}-\beta_{\mathrm{ph}}\widebar Q'(\sigma-),\\
 Q_{\mathrm{out},2}(\sigma-)&=P_{2,0}-\tfrac12\beta_{\mathrm{ph}}^2\widebar Q''(\sigma-)
      -\beta_{\mathrm{ph}}Q_{\mathrm{out},1}'(\sigma-).
\end{aligned}
\end{equation}
The first line supplies the datum for the first outer equation. Once its
solution and the constant phase are fixed, the second line supplies the
second-order datum.
The coefficients of $dz$ and $d^2z^2$ agree because $P_{1,1}=\widebar Q'(\sigma-)$ and $2P_{2,2}=\widebar Q''(\sigma-)$. These identities follow by evaluating the conservative Euler equation and its derivative at $\sigma-$, using~\eqref{match:inner1-tail} and the formula for $R_2$ in Lemma~\ref{match:Q2-solvability}, and applying the invertibility of $A_-$.

For the $d^2z$ term, fix any constant phase $\beta_{\mathrm{ph}}$. Substituting
$\hat Q$ into~\eqref{match:conservativeNSF} and collecting the terms of
order $d$ in the scaled shell equations gives
\begin{equation}\label{match:outer1-conservative}
\bigl\{(D\mathbf F(\widebar Q)-\xi\mathrm{Id})Q_{\mathrm{out},1}\bigr\}'
 +\frac{D\mathbf G(\widebar Q)Q_{\mathrm{out},1}}\xi
 =\bigl(\mathsf B(\widebar Q)\widebar Q'\bigr)'+\frac{\bigl(\mathbf J(\widebar Q)\bigr)'}\xi
 +\frac{\mathcal C_0(\widebar Q)}{\xi^2}.
\end{equation}
Evaluate this equation at $\sigma-$, substitute the first datum
in~\eqref{match:tailmatching}, and add $\beta_{\mathrm{ph}}$ times the
differentiated Euler identity. Using $2P_{2,2}=\widebar Q''(\sigma-)$ and the
formula for $R_1$ in Lemma~\ref{match:Q2-solvability} gives
\[
 A_-\big[Q_{\mathrm{out},1}'(\sigma-)+\beta_{\mathrm{ph}}\widebar Q''(\sigma-)\big]
 =2\mathsf B_-P_{2,2}+R_1=A_-P_{2,1}.
\]
Since $A_-$ is invertible, the coefficients of $d^2z$ agree for every
fixed $\beta_{\mathrm{ph}}$.
The piston velocity condition below selects the phase.

To solve the shell equations from the shock data~\eqref{match:tailmatching},
we use the pressure, velocity and entropy vector $\mathbf W(Q)=(p,u,\mathfrak{s})^{\mathsf T}$. We reserve $W$ for the state in density, velocity and temperature variables.
Since the Euler entropy is constant in the shell, the first entropy correction
satisfies a scalar equation that can be solved before the pressure and velocity
equations. The first shock datum in these variables is
\[
 (p_1,v_1,h_1)^{\mathsf T}(\sigma-)
 =D_Q\mathbf W(Q_-)\,Q_{\mathrm{out},1}(\sigma-).
\]
Write $\mathbf W(t,r)=\check{\mathbf W}(d(t),\xi(t,r))$. Using $r=\nu\xi/d$ and $t=\nu/d-r_0/a$ gives
\begin{equation}\label{mod:radius-chain-rule}
 \partial_r=\frac d\nu\partial_\xi,\qquad
 \partial_t+u\partial_r=\frac d\nu\mathscr T,\qquad
 \mathscr T=-d\partial_d+(u-\xi)\partial_\xi,\qquad \partial_t d=-d^2/\nu.
\end{equation}
In these coordinates,~\eqref{match:conservativeNSF} and~\eqref{mod:exact-eos} give
\begin{equation}\label{mod:M}
 \left\{\begin{aligned}
 \mathscr Tp+\gamma p(\partial_\xi u+2u/\xi)
       &=(\gamma-1)d\mathcal H(\check{\mathbf W}),\\
 \rho\mathscr Tu+\partial_\xi p
       &=d\left(\partial_\xi^2u+\frac{2\partial_\xi u}{\xi}-\frac{2u}{\xi^2}\right),\\
 \rho\theta\mathscr T\mathfrak{s}&=d\mathcal H(\check{\mathbf W}),
 \end{aligned}\right.
\end{equation}
where
\begin{equation*}
 \mathcal H(\check{\mathbf W})=
 \frac{\kappa}{\nu}\left(\partial_\xi^2\theta+\frac{2\partial_\xi\theta}{\xi}\right)
 +\frac{2\mu}{\nu}\left((\partial_\xi u)^2+\frac{2u^2}{\xi^2}\right)
 +\frac{\lambda}{\nu}\left(\partial_\xi u+\frac{2u}{\xi}\right)^2.
\end{equation*}
In $a<\xi<\sigma$, the pressure, velocity and entropy corresponding to the preliminary conservative approximation $\hat Q$ form $\widehat{\mathbf W}_{\mathrm{out}}$, with expansion
\begin{equation}\label{simple:outer-outline}
 \widehat{\mathbf W}_{\mathrm{out}}(d,\xi)^{\mathsf T}
 =(\widebar p(\xi),\widebar u(\xi),\mathfrak{s}_-)
    +d(p_1,v_1,h_1)(\xi)+d^2(p_2,v_2,h_2)(\xi).
\end{equation}
Here the coefficients depend only on $\xi$. We reserve
$(\widetilde p_2,\widetilde v_2,\widetilde h_2)(\xi,L)$,
$L=\log d$, for the coefficients after the second-phase adjustment
in Lemma~\ref{match:phase-solvability}. The coordinate $\xi$ is
unchanged, and the adjusted approximation $\widetilde{\mathbf W}_{\mathrm{out}}$
is given in~\eqref{match:phase-adjusted-outer}.

Applying the equation of state~\eqref{mod:exact-eos} to $\widehat{\mathbf W}_{\mathrm{out}}$ gives its density $\widehat\rho_{\mathrm{out}}$ and temperature $\widehat\theta_{\mathrm{out}}$ at fixed $\xi$,
\[
\begin{aligned}
 \frac{\widehat\rho_{\mathrm{out}}(d,\xi)}{\widebar\rho(\xi)}
 &=1+d a_1+d^2\left(\frac{p_2}{\gamma\widebar p}-\frac{h_2}{c_p}+\chi_1\right)+O(d^3),\\
 \frac{\widehat\theta_{\mathrm{out}}(d,\xi)}{\widebar\theta(\xi)}&=1+d b_1+O(d^2),
\end{aligned}
\]
where
\[
 a_1=\frac{p_1}{\gamma\widebar p}-\frac{h_1}{c_p},\qquad
 b_1=\frac{(\gamma-1)p_1}{\gamma\widebar p}+\frac{h_1}{c_p},\qquad
 \chi_1=\frac{a_1^2}{2}-\frac{p_1^2}{2\gamma\widebar p^2}.
\]
Substituting these density coefficients and the pressure and velocity
expansions~\eqref{simple:outer-outline} into
$Q=(\rho,\rho u,p/(\gamma-1)+\rho u^2/2)^{\mathsf T}$ recovers
$Q_{\mathrm{out},1}$ and $Q_{\mathrm{out},2}$ in~\eqref{match:tailmatching}
as the coefficients of $d$ and $d^2$, respectively.

\paragraph{First outer correction.}
The $d$-coefficient of~\eqref{mod:M} gives
\begin{equation}
\left\{\begin{aligned}
 -w_E{v_1}' +({{\widebar{u}}}' -1)v_1+\frac{{p_1}' }{\widebar{\rho}}-\frac{{{\widebar{p}}}' }{\widebar{\rho}} a_1
   &=\frac{\mathcal M{\widebar{u}}}{{\widebar{\rho}}},\\
 -w_E{p_1}' +\gamma {\widebar{p}}({v_1}' +2v_1/\xi)+{{\widebar{p}}}' v_1+(\gamma\mathcal V-1)p_1
   &=(\gamma-1)\Psi_0,\\
 -w_E{h_1}' -h_1&=\frac{\Psi_0}{{\widebar{\rho}}{\widebar{\theta}}}.
\end{aligned}\right.
\label{match:outer1}
\end{equation}
Here
\[
 w_E:=\xi-\widebar u,\quad \mathcal V:=\widebar u'+2\widebar u/\xi,\quad
 \mathcal Mf:=f''+2f'/\xi-2f/\xi^2,\quad \Psi_0:=\mathcal H(\widebar{\mathbf W}),\quad
 \widebar{\mathbf W}:=(\widebar p,\widebar u,\mathfrak{s}_-)^{\mathsf T}.
\]
\begin{lemma}\label{match:outer1-solvability}
For each $\beta_{\mathrm{ph}}$, the first datum in~\eqref{match:tailmatching} and
system~\eqref{match:outer1} determine a unique smooth first outer correction
$(p_1,v_1,h_1)$ on $(a,\sigma]$. Both $p_1$ and $v_1$ extend continuously
to $a$, and the piston condition $v_1(a)=0$ uniquely determines
$\beta_{\mathrm{ph}}$.
\end{lemma}
\begin{proof}
Put $x=\xi-a$. Since $\bigl(\xi^2\widebar\rho(\xi-\widebar u)\bigr)' =3\xi^2\widebar\rho$, the entropy equation in~\eqref{match:outer1} has integrating factor
\begin{equation*}
 \omega_s(\xi)=\exp\left(-\int_\sigma^\xi\frac{\dd s}{(-w_E(s))}\right)
 =\left[\frac{\xi^2\widebar\rho(\xi)(\xi-\widebar u(\xi))}
             {\sigma^2\rho_-(\sigma-u_-)}\right]^{1/3}.
\end{equation*}
The solution with shock datum $h_1(\sigma)$ is
\begin{equation}\label{match:entropy1solution}
 h_1(\xi)=\frac{1}{\omega_s(\xi)}
  \left(h_1(\sigma)-\int_\xi^\sigma\frac{\omega_s(s)\Psi_0(s)}{(-w_E(s))\widebar\rho(s)\widebar\theta(s)}\,\dd s\right).
\end{equation}
As $x\downarrow0$, $(-w_E)=-3x+O(x^2)$ and $\omega_s\asymp x^{1/3}$.
The integrand in~\eqref{match:entropy1solution} is $O((s-a)^{-2/3})$, so the integral stays bounded as $\xi\downarrow a$.

The acoustic derivative matrix satisfies
\[
 \det\begin{pmatrix}(-w_E)&\widebar\rho^{-1}\\
                         \gamma\widebar p&(-w_E)\end{pmatrix}
 =w_E^2-c_E^2<0.
\]
Linear initial-value theory and uniqueness on overlapping intervals give a smooth solution on $(a,\sigma]$ \cite[Chapter~3]{Teschl2012}. The entropy formula gives
\[
 h_1=O(x^{-1/3}),\qquad
 \widebar p'=\widebar\rho w_E\widebar u'=O(x),\qquad
 \widebar p'h_1=O(x^{2/3}).
\]
The inverse derivative matrix and zero-order coefficients remain bounded at $a$, and the forcing is integrable. Variation of constants therefore gives finite limits $p_1(a),v_1(a)$.

To determine the change in wall velocity, compare the first outer corrections
for phases $\beta_{\mathrm{ph}}$ and zero. Their difference satisfies the homogeneous form of~\eqref{match:outer1-conservative}, since the forcing depends only on $\widebar Q$.
Multiplying the Euler equation by $\xi$ and differentiating shows that
$\xi\widebar Q'$ solves this homogeneous equation. Its shock trace is
$\sigma\widebar Q'(\sigma-)$, whereas the difference has trace
$-\beta_{\mathrm{ph}}\widebar Q'(\sigma-)$ by~\eqref{match:tailmatching}. Uniqueness gives
\[
 Q_{\mathrm{out},1}(\xi;\beta_{\mathrm{ph}})-Q_{\mathrm{out},1}(\xi;0)
 =-\frac{\beta_{\mathrm{ph}}}{\sigma}\,\xi\widebar Q'(\xi).
\]
The entropy correction is independent of phase since $\widebar{\mathfrak s}'=0$.
Taking the velocity variation at $a$ and using $\widebar u'(a)=-2$ gives
$v_1(a;\beta_{\mathrm{ph}})=v_1(a;0)+(2a/\sigma)\beta_{\mathrm{ph}}$.
Thus the piston condition $v_1(a;\beta_{\mathrm{ph}})=0$ uniquely selects
$\beta_{\mathrm{ph}}=-\sigma v_1(a;0)/(2a)$.
\end{proof}

\paragraph{Second outer correction.}
The second-order equations before the time-dependent phase are
\begin{equation}
\left\{\begin{aligned}
 -w_E\partial_\xi v_2 +({{\widebar{u}}}' -2)v_2+\frac{\partial_\xi p_2 }{\widebar{\rho}}-\frac{{{\widebar{p}}}' }{\widebar{\rho}}\left(\frac{p_2}{\gamma\widebar p}-\frac{h_2}{c_p}\right)
   &=
 \frac{\mathcal Mv_1-a_1\mathcal M{\widebar{u}}}{{\widebar{\rho}}}
 -v_1{v_1}'\\
 &\quad+\frac{a_1{p_1}'}{\widebar{\rho}}
 -\frac{(a_1^2-\chi_1){{\widebar{p}}}'}{\widebar{\rho}},\\
 -w_E\partial_\xi p_2 +\gamma {\widebar{p}}(\partial_\xi v_2 +2v_2/\xi)+{{\widebar{p}}}' v_2+(\gamma\mathcal V-2)p_2
   &=(\gamma-1)\Psi_1-v_1{p_1}'
      -\gamma p_1({v_1}' +2v_1/\xi),\\
 -w_E\partial_\xi h_2 -2h_2
   &=\frac{\Psi_1-(p_1/{\widebar{p}})\Psi_0}{{\widebar{\rho}}{\widebar{\theta}}}-v_1{h_1}'.
\end{aligned}\right.
\label{match:outer2}
\end{equation}
Here $\Psi_1$ is the coefficient of $d$ in the heating term $\mathcal H$ of~\eqref{mod:M},
\[
 \Psi_1=\frac{\kappa}{\nu}\left[(\widebar\theta b_1)''
       +\frac{2}{\xi}(\widebar\theta b_1)'\right]
       +\frac{4\mu}{\nu}\left(\widebar u'v_1'
       +\frac{2\widebar u v_1}{\xi^2}\right)
       +\frac{2\lambda}{\nu}\mathcal V\left(v_1'+\frac{2v_1}{\xi}\right).
\]

\begin{lemma}\label{match:outer2-solvability}
Once the first outer correction and the constant phase are fixed, the second datum in~\eqref{match:tailmatching} determines a unique smooth solution of~\eqref{match:outer2} on $(a,\sigma]$.
\end{lemma}
\begin{proof}
The sources depend only on the first correction and Euler profile. The entropy equation has integrating factor $\omega_s^2$, so its shock datum determines $h_2$ on every compact subinterval of $(a,\sigma]$. The acoustic derivative matrix is the same invertible matrix as in~\eqref{match:outer1}; Lemma~\ref{match:outer1-solvability} therefore applies. Letting the compact subinterval approach $a$ gives the asserted solution.
\end{proof}

To specify the data for wall matching, set $x=\xi-a$,
$c_a=c_E(a)=\sqrt{\gamma\Pa/\widebar\rho(a)}$, and
$k_a=\kappa/(\nu\widebar\rho(a)c_p)$. For $j=1,2$, the subscript
$\mathrm{reg}$ denotes the analytic part of the corresponding outer
coefficient, consisting of its nonnegative integer powers of
$x=\xi-a$. For example, $p_{1,\mathrm{reg}}$ is the analytic part of $p_1$
and $p_{1,\mathrm{reg}}(a)=p_1(a)$. All profiles in the displayed
expansions below are evaluated at $\xi=a+x$ unless an endpoint is shown.

\begin{lemma}\label{match:Frobenius}
With the first phase fixed by Lemma~\ref{match:outer1-solvability},
the two outer corrections before the time-dependent phase have the
expansions~\eqref{match:Frobeniusforms} with termwise differentiable
remainders.
\begin{subequations}\label{match:Frobeniusforms}
\begin{equation}\label{match:piston-first}
\begin{aligned}
 h_1 &= h_{1,\mathrm{reg}}
      +A x^{-1/3}-\frac{A}{3a}x^{2/3}
      +A\left(\frac1{9a^2}+\frac1{3c_a^2}\right)x^{5/3}+O(x^{8/3}),\\
 p_1 &= p_{1,\mathrm{reg}}+\frac{18\widebar\rho(a)A}{5c_p}x^{5/3}
       +O(x^{8/3}),\\
 v_1 &= v_{1,\mathrm{reg}}+\frac{81A}{10c_p c_a^2}x^{8/3}
       +O(x^{11/3}),\qquad v_{1,\mathrm{reg}}(a)=0.
\end{aligned}
\end{equation}
\begin{equation}\label{match:piston-second}
\begin{aligned}
 h_2 &= h_{2,\mathrm{reg}}
       +\frac{4k_a A}{45}x^{-7/3}+\frac{2k_a A}{135a}x^{-4/3}
       +B_{-2/3}x^{-2/3}\\
     &\quad
       +A\left[-\frac{v_1'(a)}3+\frac{172k_a}{405a^2}
                 +\frac{(208-270\gamma)k_a}{135c_a^2}\right]x^{-1/3}
       +O(x^{1/3}),\\
 p_2 &= p_{2,\mathrm{reg}}-\frac{8\widebar\rho(a)k_aA}{5c_p}x^{-1/3}
       +O(x^{2/3}),\\
 v_2 &= v_{2,\mathrm{reg}}-\frac{k_aA}{3c_p}x^{-4/3}
                     -\frac{2k_aA}{9ac_p}x^{-1/3}
       +O(x^{2/3}),
\end{aligned}
\end{equation}
\end{subequations}
where
\[
 A=\lim_{x\downarrow0}x^{1/3}h_1(a+x),\qquad
 B_{-2/3}=\lim_{x\downarrow0}x^{2/3}
 \left[h_2(a+x)-\frac{4k_aA}{45}x^{-7/3}
                 -\frac{2k_aA}{135a}x^{-4/3}\right].
\]
At fixed $\nu,\kappa$ and Euler background, $A$ is affine
in $\lambda$ with strictly negative slope. Hence $A$ vanishes for
at most one $\lambda\in[-\nu/2,\nu)$, where $\mu=(\nu-\lambda)/2$.
\end{lemma}

\begin{proof}
The integrand in~\eqref{match:entropy1solution} is $(s-a)^{-2/3}$ times a function analytic at $a$. Hence
\[
 \Delta:=\lim_{\xi\downarrow a}\omega_s(\xi)h_1(\xi)
 =h_1(\sigma-)-\int_a^\sigma
 \frac{\omega_s\Psi_0}{(-w_E)\widebar\rho\widebar\theta}\,\dd s,
\]
where $h_1(\sigma-)$ is fixed by~\eqref{match:tailmatching}. Write $\omega_s(a+x)=x^{1/3}k(x)$ with $k$ analytic and $k(0)>0$. Splitting the integral at $a$ shows that $h_1-\Delta/\omega_s$ is analytic, since integration of $x^{-2/3}$ times an analytic function produces $x^{1/3}$ times an analytic function. Thus the singular branch is $\Delta/\omega_s$, with
\[
 A=\frac{\Delta}{k(0)}
 =\Delta\left[\frac{\sigma^2\rho_-(\sigma-u_-)}{3a^2\widebar\rho(a)}\right]^{1/3}.
\]
Taylor expansion of~\eqref{match:EulerODE} at the piston, followed by coefficient comparison in $(-w_E\partial_x-1)(\Delta/\omega_s)=0$, gives the $x^{2/3}$ and $x^{5/3}$ terms in~\eqref{match:piston-first}.

The acoustic derivative matrix in~\eqref{match:outer1} is analytic and invertible at $a$, with determinant $w_E^2-c_E^2$. Using $\widebar p'=\widebar\rho w_E\widebar u'$ and the entropy expansion, coefficient comparison gives the first fractional powers $x^{5/3}$ in $p_1$ and $x^{8/3}$ in $v_1$, with the coefficients in~\eqref{match:piston-first}. The analytic velocity term vanishes at the piston by the first phase condition.

Write $f_2$ for the source in $(-w_E\partial_x-2)h_2=f_2$. Substitution of~\eqref{match:piston-first} into~\eqref{match:outer2} and comparison of the powers $x^{-7/3}$, $x^{-4/3}$ and $x^{-1/3}$ give the corresponding coefficients in~\eqref{match:piston-second}. For the homogeneous coefficient, let $h_{2,*}$
be $h_2$ with the $x^{-7/3}$ and $x^{-4/3}$ terms subtracted. Then
\[
 (\omega_s^2h_{2,*})'=\frac{\omega_s^2}{(-w_E)}(-w_E\partial_x-2)h_{2,*}=O(x^{-2/3}).
\]
This bound is integrable at zero, so $x^{2/3}h_{2,*}=\omega_s^2h_{2,*}/k(x)^2$
has the limit $B_{-2/3}$. The integrand $\omega_s^2 f_2/(-w_E)$ has no
$x^{-1}$ term, since its powers start at $-1/3$, $-8/3$ and $1$ with
nonnegative integer increments. Thus integration produces no logarithms.

The pressure equation determines the two leading terms of $v_2'$. In the momentum equation, the $x^{-4/3}$ terms of $-w_Ev_2'+(\widebar u'-2)v_2$ cancel, leaving $-\widebar p'h_2/c_p$ as the leading contribution to $p_2'$. Integrating these coefficients gives the stated velocity and pressure expansions in~\eqref{match:piston-second}.

The integrating-factor formula and analytic acoustic system preserve expansions in powers of $x$ times analytic functions. Termwise differentiation therefore gives remainders $O(x^{1/3-j})$ for $\partial_x^jh_2$ and $O(x^{2/3-j})$ for $\partial_x^j(p_2,v_2)$; each first-order remainder likewise loses at most one power per derivative. These are the bounds used in~\eqref{res:conormal-remainder}.

It remains to determine the dependence of $A$ on $\lambda$.
The planar profile is independent of $\lambda$ at fixed $\nu,\kappa$. Differentiating equation~\eqref{match:inner1-integrated} in $\lambda$ and taking its downstream constant gives
\begin{equation*}
 (\partial_Q\mathbf F(Q_-)-\sigma \mathrm{Id})\partial_\lambda P_{1,0}
      =(0,0,2u_-^2/(\nu\sigma))^{\mathsf T}.
\end{equation*}
Since $\partial_Q\mathfrak{s}\,\partial_Q\mathbf F=u\partial_Q\mathfrak{s}$ and $\partial_E\mathfrak{s}=1/(\rho\theta)$, the entropy trace has derivative
\begin{equation*}
 \partial_\lambda h_1(\sigma)=\frac{2u_-^2}{\nu \sigma j_{\mathrm{sh}}\theta_-}<0.
\end{equation*}
Since $2\mu=\nu-\lambda$, differentiating the formula for $\Delta$ above gives
\[
 \partial_\lambda\Delta
 =\frac{2u_-^2}{\nu\sigma j_{\mathrm{sh}}\theta_-}
 -\int_a^\sigma\frac{\omega_s}{(-w_E)}
 \frac{4\widebar u\widebar u'/\xi+2\widebar u^2/\xi^2}
      {\nu\widebar\rho\widebar\theta}\,\dd\xi <0.
\]
Indeed, $(-w_E)<0$ and $\widebar u'<-2\widebar u/\xi$ make the integrand positive.
This derivative is independent of $\lambda$. Hence $A$, a positive
constant multiple of $\Delta$, is affine with negative slope and vanishes
for at most one admissible $\lambda$.
\end{proof}

The thermal layer constructed below matches~\eqref{match:Frobeniusforms} and supplies the remaining piston velocity condition.

\subsection{Thermal layer and phase matching at the piston}\label{wall:sec}\label{match:thermalinverse}\label{wall:exact-subsec}\label{app:explicit-wall-profiles}\label{simple:principal-layer}\label{simple:recovery}
By Lemma~\ref{match:Frobenius}, the first outer entropy contains $Ax^{-1/3}$, while all three second outer components may be singular at $x=\xi-a=0$. The wall profiles must satisfy $u=a$, $\partial_r\theta=0$ and match these outer coefficients as $\eta\to\infty$, $\sqrt d\,\eta\to0$. Introduce
\begin{equation}\label{simple:variables}
 \eta=\frac{x}{\sqrt d}=\frac{r-r_b(t)}{\sqrt{\nu r_b(t)/a}},\qquad c_a^2=\frac{\gamma\Pa}{\Ra},\qquad k_a=\frac{\kappa}{\nu\Ra\cp},\qquad L=\log d.
\end{equation}
With $\xi=a+\sqrt d\,\eta$, the transport operator takes the form
\begin{equation}\label{wall:material}
 \mathscr T=-d\left.\frac{\partial}{\partial d}\right|_{\xi}+(u-\xi)\partial_\xi
 =-d\left.\frac{\partial}{\partial d}\right|_{\eta}+\left(\frac{u-a}{\sqrt d}-\frac{\eta}{2}\right)\partial_\eta.
\end{equation}
Then
\begin{equation*}
 \partial_r=\sqrt{\frac a{\nu r_b(t)}}\partial_\eta,\qquad
 \partial_t+u\partial_r=\frac a{r_b(t)}\mathscr T.
\end{equation*}
Multiplying the NSF equations by $\rb/a$ gives the exact wall equations
\begin{equation}\label{wall:exact-mass}
 \left\{\begin{aligned}
 \mathscr T\rho+\rho\left(d^{-1/2}u_\eta+\frac{2u}{\xi}\right)&=0,\\
 \rho\mathscr Tu+d^{-1/2}p_\eta
 &=u_{\eta\eta}+\frac{2\sqrt d}{\xi}u_\eta-\frac{2d}{\xi^2}u,\\
 \rho\theta\mathscr T\mathfrak s
 &=\frac\kappa\nu\left(\theta_{\eta\eta}
                  +\frac{2\sqrt d}{\xi}\theta_\eta\right)
   +u_\eta^2+\frac{4\lambda\sqrt d}{\nu\xi}uu_\eta
   +\frac{2(\nu+\lambda)d}{\nu\xi^2}u^2.
 \end{aligned}\right.
\end{equation}
The leading mass balance gives $u-a=-2\sqrt d\,\eta+\cdots$, with pressure and entropy equal to their outer wall values. At equation order $d^q$ in~\eqref{wall:exact-mass}, entropy determines $\mathcal S_q$ and the leading $d^{-1/2}$ derivatives determine $V_{q+1/2},\Pi_{q+1/2}$. Velocity has a piston datum, pressure a matching constant, and entropy both wall and matching data. Converting $d^jx^k=d^{j+k/2}\eta^k$ gives the following truncation for cancellation through equation order $d^2$.
\begin{equation}\label{simple:entropy-synthesis}
\begin{aligned}
 \mathfrak s^{\mathrm{wall}}={}&\sa+d^{5/6}\mathcal S_{5/6}+d\mathcal S_1+d^{4/3}\mathcal S_{4/3}+d^{3/2}\mathcal S_{3/2}
       +d^{5/3}\mathcal S_{5/3}+d^{11/6}\mathcal S_{11/6}+d^2\mathcal S_2,\\
 u^{\mathrm{wall}}={}&a+\sqrt d\,V_{1/2}+dV_1+d^{4/3}V_{4/3}+d^{3/2}V_{3/2}\\
 &\quad+d^{11/6}V_{11/6}+d^2V_2+d^{13/6}V_{13/6}
       +d^{7/3}V_{7/3}+d^{5/2}V_{5/2},\\
 p^{\mathrm{wall}}={}&\Pa+d\Pi_1+d^{3/2}\Pi_{3/2}+d^{11/6}\Pi_{11/6}
       +d^2\Pi_2+d^{7/3}\Pi_{7/3}+d^{5/2}\Pi_{5/2}.
\end{aligned}
\end{equation}
Here $\mathcal S_q$, $V_q$ and $\Pi_q$ are the full entropy, velocity and
pressure coefficients multiplying $d^q$, including their regular matching
parts. The subscript always records the power of $d$. Within each component's
displayed truncation range, omitted coefficients are zero. The
lowest-order coefficients are
\[
 V_{1/2}=-2\eta,\qquad V_1=\frac{3\eta^2}{a},\qquad
 \Pi_1=p_1(a)-3\widebar\rho(a)\eta^2.
\]
The remaining coefficients may depend polynomially on $L$; their second outer matching data await the phase choice in Lemma~\ref{match:phase-solvability}. Density and temperature follow from the quadratic Taylor expansion of~\eqref{mod:exact-eos}. Substitution in~\eqref{wall:exact-mass} determines the coefficients successively at fixed $\eta$.

\paragraph{Leading entropy layer and its velocity correction.}
Below $[d^q]$ extracts the coefficient of $d^q$, including any
logarithmic factors. For an endpoint expansion,
$\operatorname{FP}$ denotes the finite part: the constant term left after
subtracting the divergent powers and logarithms. Any dependence on
$L=\log d$ is held fixed when taking this endpoint finite part.
The Euler Taylor expansion and first outer traces give the regular terms through profile order $d$, with $v_1(a)=0$ by Lemma~\ref{match:outer1-solvability} and prescribed $p_1(a)$. At equation order $d^{1/2}$ the entropy balance vanishes, while mass and momentum give
\begin{equation}\label{wall:half-order-system}
 \left\{\begin{aligned}
 V_1'&=6\eta/a,\\
 \Pi_1'&=-6\widebar\rho(a)\eta,
 \end{aligned}\right.
\end{equation}
with the boundary and matching conditions
\[
 V_1(0)=0,\qquad
 \operatorname{FP}_{\eta=\infty}\Pi_1=p_1(a).
\]
The resulting quadratic coefficients are those in
\eqref{simple:entropy-synthesis}. The singular outer entropy
requires a wall profile at the next order.

At equation order $d^{5/6}$ the entropy, mass and momentum balances give
\begin{equation}\label{wall:leading-system}
 \left\{\begin{aligned}
 k_a\mathcal S_{5/6}''+\tfrac52\eta \mathcal S_{5/6}'+\tfrac56 \mathcal S_{5/6}&=0,\\
 V_{4/3}'&=-\frac{\frac56\mathcal S_{5/6}+\frac52\eta \mathcal S_{5/6}'}{c_p},\\
 \Pi_{4/3}'&=0,
 \end{aligned}\right.
\end{equation}
with the boundary and matching conditions
\[
 \begin{aligned}
 \mathcal S_{5/6}'(0)&=0,\qquad V_{4/3}(0)=0,\\
 \lim_{\eta\to\infty}\eta^{1/3}\mathcal S_{5/6}(\eta)&=A,\qquad
 \operatorname{FP}_{\eta=\infty}\Pi_{4/3}=0.
 \end{aligned}
\]
The wall data express insulation and piston velocity. The entropy tail follows from $dAx^{-1/3}=d^{5/6}A\eta^{-1/3}$, and the absence of an outer $d^{4/3}$ pressure constant gives $\Pi_{4/3}=0$.

Set
\begin{equation}\label{wall:heat-operator}
 \ell_q=\frac{2q}{5},\qquad
 \mathscr A_qU=k_aU''+\frac52\eta U'+qU.
\end{equation}
For a given source $f$, wall derivative $g$, and outer coefficient $c$,
consider the matching problem
\begin{equation}\label{match:thermal-data}
 \mathscr A_qU=f,\qquad U'(0)=g,\qquad
 \lim_{\eta\to\infty}\eta^{\ell_q}(U-U_{\mathrm{tail}})=c.
\end{equation}
Let $U_{\mathrm{tail}}$ be the finite asymptotic expansion forced by $f$ through
the accuracy of its prescribed remainder. In particular, it contains
the forced terms that must be subtracted to read off the free coefficient
of $\eta^{-\ell_q}$. We set the coefficient of the pure power
$\eta^{-\ell_q}$ in $U_{\mathrm{tail}}$ to zero and retain any forced logarithmic
terms at that power. For the homogeneous equation for $\mathcal S_{5/6}$, $U_{\mathrm{tail}}=0$.
For an integer $k\ge0$, define
\begin{equation}\label{match:thermal-symbol-norm}
 \|f\|_{k,N,M}
 =\max_{0\le j\le k}\sup_{\eta\ge0}
 \frac{(1+\eta)^{N+j}|f^{(j)}(\eta)|}
      {(1+\log(1+\eta))^M}.
\end{equation}

\begin{lemma}\label{match:Aqinverse}
Let $0<q<5/2$. Suppose $f$ is sufficiently smooth on every bounded subinterval of $[0,\infty)$, including the wall,
and has a finite expansion in powers of $\eta$ and $\log\eta$ with remainder
$f_{\mathrm{rem}}$ satisfying
\[
 \partial_\eta^j f_{\mathrm{rem}}
 =O\bigl(\eta^{-N-j}(1+\log\eta)^M\bigr),
 \qquad N>\ell_q,\quad M\ge0,
\]
for the derivative orders under consideration. For every prescribed wall
derivative $g$ and outer matching coefficient $c$, problem
\eqref{match:thermal-data} has a unique solution. With $U_{\mathrm{tail}}$ smoothly cut off to zero near
$\eta=0$, it is given by
\begin{equation}\label{match:thermal-solution}
 U=U_{\mathrm{tail}}+cY_q-gY_q(0)Z_q+\mathcal G_qf_*,\qquad
 f_*=f-\mathscr A_qU_{\mathrm{tail}}.
\end{equation}
Here $Y_q,Z_q$ are homogeneous solutions normalized by
\begin{equation}\label{match:thermal-basis-data}
 \begin{aligned}
 Y_q'(0)&=0,&\quad \lim_{\eta\to\infty}\eta^{\ell_q}Y_q(\eta)&=1,\\
 Z_q'(0)&=-1/Y_q(0),&\quad \lim_{\eta\to\infty}\eta^{\ell_q}Z_q(\eta)&=0.
 \end{aligned}
\end{equation}
The remainder satisfies $\partial_\eta^j\mathcal G_qf_*=O(\eta^{-N-j}(1+\log\eta)^M)$.
If $N>\sup_q\ell_q$ over the parameter interval, then
\begin{equation}
 \|\mathcal G_qf_*\|_{k,N,M}\le C\|f_*\|_{k,N,M},\qquad
 \mathcal G_qf_*=o(\eta^{-\ell_q}).
 \label{match:inverse-symbol-bound}
\end{equation}
The constant is locally uniform in $q$ and $k_a>0$ on fixed parameter intervals satisfying the displayed condition on $N$.
\end{lemma}
\begin{proof}
The normalized basis, forced-tail recursion and Green representation are constructed in Appendix~\ref{appendix:thermal-inverse}, where the differentiated bounds are proved.
\end{proof}

Lemma~\ref{match:Aqinverse} gives
\begin{equation}\label{simple:main-entropy}
 \mathcal S_{5/6}=AY_{5/6},\qquad \mathscr A_{5/6}\mathcal S_{5/6}=0,\qquad \mathcal S_{5/6}'(0)=0,\qquad
 \lim_{\eta\to\infty}\eta^{1/3}\mathcal S_{5/6}(\eta)=A.
\end{equation}
The integral representation~\eqref{match:Yq} yields
\[
 \mathcal S_{5/6}=A\eta^{-1/3}+\frac{4k_aA}{45}\eta^{-7/3}+O(\eta^{-13/3}),
 \qquad \eta\to\infty,
\]
with one extra power of decay per $\eta$ derivative. Using
$x=\sqrt d\,\eta$, the two displayed terms of $d^{5/6}\mathcal S_{5/6}$ match
$dAx^{-1/3}$ and $(4k_aA/45)d^2x^{-7/3}$ in
\eqref{match:piston-first}--\eqref{match:piston-second}.

The entropy equation gives $V_{4/3}'=(k_a/c_p)\mathcal S_{5/6}''$. Integrating with
$\mathcal S_{5/6}'(0)=V_{4/3}(0)=0$ gives
\begin{equation}\label{simple:velocity-recovery}
 V_{4/3}=\frac{k_a}{c_p}\mathcal S_{5/6}'.
\end{equation}
Its leading tail $-(k_aA/3c_p)\eta^{-4/3}$ matches the $d^2x^{-4/3}$
velocity term in~\eqref{match:piston-second}, since
$d^2x^{-4/3}=d^{4/3}\eta^{-4/3}$.

\paragraph{Balance at order $d$.}
The coefficient $\Pi_1$ is defined after~\eqref{simple:entropy-synthesis}. For the outer profiles,
$\mathrm{reg}$ denotes the analytic part at the piston.
The entropy, mass and momentum balances at equation order $d$ give
\begin{equation}\label{wall:regular-system}
 \left\{\begin{aligned}
 \mathscr A_1\mathcal S_1
    &=-\frac{12\mu-6\kappa/c_p}{\nu\widebar\rho(a)\widebar\theta(a)},\\
 V_{3/2}'&=-3(4/a^2+6/c_a^2)\eta^2+\mathfrak j,\\
 \Pi_{3/2}'&=24\widebar\rho(a)\eta^2/a,
 \end{aligned}\right.
 \qquad
 \mathfrak j=\frac{p_1(a)}{\gamma\Pa}-\frac{\mathcal S_1}{c_p},
\end{equation}
with the boundary and matching conditions
\[
 \begin{aligned}
 \mathcal S_1'(0)&=0,\qquad V_{3/2}(0)=0,\\
 \lim_{\eta\to\infty}\eta^{2/5}\bigl(\mathcal S_1(\eta)-h_{1,\mathrm{reg}}(a)\bigr)
 &=0,\qquad \operatorname{FP}_{\eta=\infty}\Pi_{3/2}=0.
 \end{aligned}
\]

Since $\Pi_1'(0)=0$, insulation gives $\mathcal S_1'(0)=0$. The outer data prescribe $h_{1,\mathrm{reg}}(a)$, zero free slow coefficient and zero pressure finite part. As $\mathscr A_1$ is the identity on constants, Lemma~\ref{match:Aqinverse} and direct integration give
\begin{equation}\label{wall:regular-basic}
 \mathcal S_1=-\frac{12\mu-6\kappa/c_p}{\nu\widebar\rho(a)\widebar\theta(a)},\qquad
 V_{3/2}=-\left(\frac4{a^2}+\frac6{c_a^2}\right)\eta^3+\mathfrak j\eta,\qquad
 \Pi_{3/2}=\frac{8\widebar\rho(a)}a\eta^3.
\end{equation}
The regular piston limit of~\eqref{match:outer1} gives the same $h_{1,\mathrm{reg}}(a)$, verifying the entropy match. Set $\mathfrak z=p_1(a)$.

\paragraph{Wall balance at order $d^{4/3}$.}
At equation order $d^{4/3}$, the entropy, mass and momentum balances give
\begin{equation}\label{wall:early-coefficient}
 \left\{\begin{aligned}
 \mathscr A_{4/3}\mathcal S_{4/3}&=(3\eta^2-2k_a)\mathcal S_{5/6}'/a,
 \\
 V_{11/6}'&=\frac{k_a}{c_p}\mathcal S_{4/3}'',\\
 \Pi_{11/6}'&=V_{4/3}''+\widebar\rho(a)\left(\frac{10}{3}V_{4/3}+\frac52\eta V_{4/3}'
                              +\frac{6\eta}{c_p}\mathcal S_{5/6}\right),
 \end{aligned}\right.
\end{equation}
with the boundary and matching conditions
\[
 \begin{aligned}
 \mathcal S_{4/3}'(0)&=0,\qquad V_{11/6}(0)=0,\\
 \lim_{\eta\to\infty}\eta^{8/15}\left(\mathcal S_{4/3}+\frac{A}{3a}\eta^{2/3}\right)
 &=0,\qquad \operatorname{FP}_{\eta=\infty}\Pi_{11/6}=0.
 \end{aligned}
\]
The leading term $-(A/a)\eta^{2/3}$ in the source forces
$-A\eta^{2/3}/(3a)$ in $\mathcal S_{4/3}$, matching the outer $dx^{2/3}$ term
with the same coefficient. An additional $\eta^{-8/15}$ tail would
give $d^{4/3}\eta^{-8/15}=d^{8/5}x^{-8/15}$ in outer coordinates.
This term is absent from the outer expansion, which fixes the
free slow coefficient to zero.

\begin{lemma}\label{wall:G-solvability}
The wall and matching data above determine $(\mathcal S_{4/3},V_{11/6},\Pi_{11/6})$ uniquely. The entropy profile satisfies
\begin{equation}\label{wall:G-tail}
 \mathcal S_{4/3}=-\frac{A}{3a}\eta^{2/3}+\frac{2k_aA}{135a}\eta^{-4/3}
       +O(\eta^{-10/3}),
\end{equation}
and the acoustic profiles are
\begin{equation}\label{wall:G-acoustic-solutions}
 V_{11/6}=\frac{k_a}{c_p}\mathcal S_{4/3}',\qquad
 \Pi_{11/6}=\frac{k_a(1-\widebar\rho(a)k_a)}{c_p}\mathcal S_{5/6}''
 +\frac{6\widebar\rho(a)}{c_p}\left(\frac35\eta^2\mathcal S_{5/6}+
                  \frac{6k_a}{25}\eta \mathcal S_{5/6}'-\frac{6k_a}{25}\mathcal S_{5/6}\right).
\end{equation}
Their far-field expansions are
\begin{equation}\label{wall:G-acoustic-tails}
 \begin{aligned}
 V_{11/6}&=-\frac{2k_aA}{9ac_p}\eta^{-1/3}+O(\eta^{-7/3}),\\
 \Pi_{11/6}&=\frac{18\widebar\rho(a)A}{5c_p}\eta^{5/3}
      -\frac{8\widebar\rho(a)k_aA}{5c_p}\eta^{-1/3}+O(\eta^{-7/3}).
 \end{aligned}
\end{equation}
Each remainder loses one power of $\eta$ per derivative.
\end{lemma}
\begin{proof}
The source for $\mathcal S_{4/3}$ is $-(A/a)\eta^{2/3}+(2k_aA/45a)\eta^{-4/3}
+O(\eta^{-10/3})$. Lemma~\ref{match:Aqinverse} and
\eqref{match:powerrecursion} give~\eqref{wall:G-tail}.
Integration gives $V_{11/6}$, and differentiation of~\eqref{wall:G-acoustic-solutions}
using $\mathscr A_{5/6}\mathcal S_{5/6}=0$ verifies the pressure equation and its finite part.
The asymptotic expansions follow from those of $\mathcal S_{4/3}$ and $\mathcal S_{5/6}$.
\end{proof}

Under $x=\sqrt d\,\eta$, these entropy, velocity and pressure profiles agree, in both powers and coefficients, with the corresponding outer terms in~\eqref{match:piston-first}--\eqref{match:piston-second}.

\paragraph{Wall balance at order $d^{3/2}$.}
Substituting~\eqref{simple:entropy-synthesis} into~\eqref{wall:exact-mass}
and collecting $d^{3/2}$ gives the entropy, mass and momentum equations
\begin{equation}\label{wall:three-half-system}
 \left\{\begin{aligned}
 \mathscr A_{3/2}\mathcal S_{3/2}
   &=-6\mathcal S_1\eta/a,\\
 V_2'&=4\left(\frac5{a^3}+\frac{51}{2ac_a^2}\right)\eta^3
       -\frac{2\mathfrak j}{a}\eta
       -\frac{\frac32\mathcal S_{3/2}
                +\frac52\eta\mathcal S_{3/2}'}{c_p},\\
 \partial_\eta\Pi_2&=-\frac{36}{c_a^2}\eta
       -4\widebar\rho(a)\left(\frac{31}{2a^2}+\frac{12}{c_a^2}\right)\eta^3,
 \end{aligned}\right.
\end{equation}
with the piston conditions
\[
 \mathcal S_{3/2}'(0)=0,\qquad V_2(0)=0.
\]
The entropy derivative follows from insulation and $\Pi_{3/2}'(0)=0$.
To match the wall and outer pressure expansions in the overlap, impose
\begin{equation}\label{wall:pressure-matching}
 \operatorname{FP}_{\eta=\infty}\Pi_2
 =\mathfrak y(L)=\operatorname{FP}_{\xi=a}\widetilde p_2(\xi,L).
\end{equation}
The adjusted pressure $\widetilde p_2$ may depend on $L$ through
the forthcoming phase correction; its finite part $\mathfrak y$
remains undetermined until that phase is fixed.

Since $\mathscr A_{3/2}\eta=4\eta$, the linear particular solution is $-3\mathcal S_1\eta/(2a)$. The regular $x$ coefficient of~\eqref{match:outer1} independently gives
\begin{equation}\label{simple:regular-data}
 \mathcal S_1=-\frac{12\mu-6\kappa/c_p}{\nu\Ra\Ta},\quad
 \mathfrak L:=h_{1,\mathrm{reg}}'(a)=-\frac{3\mathcal S_1}{2a},\quad
 \mathfrak z=p_1(a),\quad \mathfrak j=\frac{\mathfrak z}{\gamma\Pa}-\frac{\mathcal S_1}{c_p}.
\end{equation}
Thus $d^{3/2}\mathfrak L\eta=dx\,h_{1,\mathrm{reg}}'(a)$ is the common
linear term. With $\widehat{\mathcal S}_{3/2}=\mathcal S_{3/2}-\mathfrak L\eta$, the hat denoting the remainder after subtraction of the matched polynomial, the remaining
entropy equation is
\begin{equation}\label{wall:T}
 \mathscr A_{3/2}\widehat{\mathcal S}_{3/2}=0,
\end{equation}
with the boundary and matching conditions
\[
 \widehat{\mathcal S}_{3/2}'(0)=-\mathfrak L,\qquad
 \lim_{\eta\to\infty}\eta^{3/5}\widehat{\mathcal S}_{3/2}(\eta)=0.
\]
A free $\eta^{-3/5}$ term would contribute $d^{9/5}x^{-3/5}$, which
is absent from the outer expansion.

\begin{lemma}\label{wall:second-velocity-datum}
The entropy problem and the mass equation with $V_2(0)=0$ determine
$(\mathcal S_{3/2},V_2)$ uniquely. Let $Z_q$ denote the solution of
$\mathscr A_qU=0$ satisfying the normalized wall and matching conditions
in Lemma~\ref{match:Aqinverse}, and set $\mathcal Z_q=Z_q/Z_q'(0)$. Then
\begin{equation}\label{wall:T-explicit}
 \mathcal S_{3/2}=\mathfrak L\eta+\widehat{\mathcal S}_{3/2},\qquad
 \widehat{\mathcal S}_{3/2}=-\mathfrak L\mathcal Z_{3/2},
\end{equation}
\begin{equation}\label{wall:Z}
 V_2=\left(\frac5{a^3}+\frac{51}{2ac_a^2}\right)\eta^4
   -\left(\frac{2\mathfrak L}{c_p}+\frac{\mathfrak j}{a}\right)\eta^2
   +\frac{k_a}{c_p}\bigl(\widehat{\mathcal S}_{3/2}'+\mathfrak L\bigr),
\end{equation}
and the pressure equation gives the one-parameter family
\begin{equation}\label{wall:regular-pressure}
 \Pi_2=\mathfrak y(L)-\frac{18}{c_a^2}\eta^2
       -\widebar\rho(a)\left(\frac{31}{2a^2}+\frac{12}{c_a^2}\right)\eta^4.
\end{equation}
Here $\mathfrak y(L)$ is independent of $\eta$ and is the finite part
prescribed in~\eqref{wall:pressure-matching}. It remains free until the
second phase fixes the outer datum. Moreover,
\begin{equation}\label{wall:Z-finite-part}
 \operatorname{FP}_{\eta=\infty}V_2=\frac{k_a\mathfrak L}{c_p}.
\end{equation}
\end{lemma}
\begin{proof}
Lemma~\ref{match:Aqinverse} gives $\widehat{\mathcal S}_{3/2}$. Integrating the mass equation,
using $\mathscr A_{3/2}\widehat{\mathcal S}_{3/2}=0$ and $\widehat{\mathcal S}_{3/2}'(0)=-\mathfrak L$, gives~\eqref{wall:Z}.
The momentum equation gives~\eqref{wall:regular-pressure} with one free
integration constant. Its quadratic and quartic terms agree with those
obtained from $d p_{1,\mathrm{reg}}(a+x)$ and $\widebar p(a+x)$ under
$x=\sqrt d\,\eta$, by the first outer and Euler equations; the remaining
constant is matched by~\eqref{wall:pressure-matching}. Since
$\widehat{\mathcal S}_{3/2}'$ decays exponentially up to a polynomial
factor, its contribution to the velocity finite part vanishes.
\end{proof}

The velocity match therefore requires the adjusted second outer solution to satisfy
\begin{equation}\label{simple:second-trace}
 \operatorname{FP}_{\xi=a}\widetilde v_2
 =\operatorname{FP}_{\eta=\infty}V_2=\frac{k_a\mathfrak L}{c_p}.
\end{equation}
The outer correction is determined by its shock data, whose unadjusted
values need not give this piston trace. We therefore adjust the shock
position and use the resulting outer response to impose
\eqref{simple:second-trace}.

\paragraph{Second-phase matching at the shock and piston.}
To impose~\eqref{simple:second-trace}, the phase response must
remove the velocity discrepancy
\begin{equation}\label{match:phase-wall-response}
 R:=\frac{k_a\mathfrak L}{c_p}
       -\operatorname{FP}_{\xi=a}v_2.
\end{equation}
We allow a polynomial phase amplitude $F_{\mathrm{ph}}(L)$, $L=\log d$,
because the second-order velocity response may be degenerate;
finite logarithmic factors will then supply the missing trace.
This class includes constant amplitudes and satisfies
$dF_{\mathrm{ph}}(\log d)\to0$. With $\beta_{\mathrm{ph}}$ already fixed, set
\begin{equation}\label{match:logphase}
 \begin{aligned}
 \tilde r_s(t)&=\bar r_s(t)+\nu\beta_{\mathrm{ph}}-\nu dF_{\mathrm{ph}}(L),\\
 \partial_t\tilde r_s&=\sigma+d^2b_{\mathrm{ph}}(L),
 \qquad b_{\mathrm{ph}}=F_{\mathrm{ph}}+\partial_LF_{\mathrm{ph}}.
 \end{aligned}
\end{equation}
The shock coordinate changes to $\zeta$, whereas the outer coordinate
$\xi=ar/r_b(t)$ and the wall coordinate $\eta=(\xi-a)/\sqrt d$ retain
their definitions. Their matching relation is now
\begin{equation}\label{res:actual-phase}
 \zeta=\frac{r-\tilde r_s(t)}\nu=z+dF_{\mathrm{ph}}(L),
 \qquad
 \xi=\sigma+d(\zeta+\beta_{\mathrm{ph}})-d^2F_{\mathrm{ph}}(L).
\end{equation}

Let $q_{\mathrm{ph}}(\xi,L)$ denote the change in the second conservative
outer coefficient, so that
$\widetilde Q_{\mathrm{out},2}(\xi,L)
=Q_{\mathrm{out},2}(\xi)+q_{\mathrm{ph}}(\xi,L)$.
The corresponding outer state increment is $d^2q_{\mathrm{ph}}(\xi,L)$.
Repeating the shock--outer matching
with the new position and speed, and subtracting the previously
matched terms, gives its shock datum
\begin{equation}\label{match:phase-shock-data}
 q_{\mathrm{ph}}(\sigma,L)
 =F_{\mathrm{ph}}(L)\widebar Q'(\sigma-)
       +b_{\mathrm{ph}}(L)\partial_\sigma Q_-.
\end{equation}
The two terms account for displacement and speed change, respectively;
$\partial_\sigma Q_-$ is taken along~\eqref{match:RH} with the upstream
state fixed. Express the outer increment in velocity, entropy and
pressure variables, with coefficients
$v^{\mathrm{ph}},h^{\mathrm{ph}},\widebar\rho y^{\mathrm{ph}}$ after removal of $d^2$.
Thus $y^{\mathrm{ph}}$ is the pressure increment coefficient divided by
the background density. The forcing in~\eqref{match:outer2} depends
only on the unchanged Euler and first outer profiles. Subtracting
the outer equations and using
$d\partial_d(d^2f(\xi,L))=d^2(2+\partial_L)f$ gives
\begin{equation}\label{match:phase-outer-system}
 \left\{\begin{aligned}
 -w_E\partial_\xi h^{\mathrm{ph}}-(2+\partial_L)h^{\mathrm{ph}}&=0,\\
 -w_E\partial_\xi v^{\mathrm{ph}}+\partial_\xi y^{\mathrm{ph}}
       +(\widebar u'-2-\partial_L)v^{\mathrm{ph}}&=-\frac{w_E\widebar u'}{c_p}h^{\mathrm{ph}},\\
 c_E^2\partial_\xi v^{\mathrm{ph}}-w_E\partial_\xi y^{\mathrm{ph}}
       +((\gamma-1)\mathcal V-2-\partial_L)y^{\mathrm{ph}}
       +(w_E\widebar u'+2c_E^2/\xi)v^{\mathrm{ph}}&=0.
 \end{aligned}\right.
\end{equation}

For this phase, the shock approximation in the adjusted coordinate is
\begin{equation}\label{match:phase-adjusted-inner}
 I(t,r)=Q_0(\zeta)+dQ_1(\zeta)
       +d^2\bigl(Q_2(\zeta)+b_{\mathrm{ph}}(L)\partial_\sigma Q_0(\zeta)\bigr).
\end{equation}
Here $d=d(t)$ and $\zeta=\zeta(t,r)$; the profiles $Q_0,Q_1,Q_2$
are those used in $\hat I(d,z)$. The corresponding outer
approximation remains a function of $(d,\xi)$:
\begin{equation}\label{match:phase-adjusted-outer}
 \begin{aligned}
 \widetilde{\mathbf W}_{\mathrm{out}}(d,\xi)^{\mathsf T}
 &=(\widebar p,\widebar u,\mathfrak s_-)(\xi)
       +d(p_1,v_1,h_1)(\xi)
       +d^2(\widetilde p_2,\widetilde v_2,\widetilde h_2)(\xi,L),\\
 (\widetilde p_2,\widetilde v_2,\widetilde h_2)(\xi,L)
 &=(p_2,v_2,h_2)(\xi)
       +(\widebar\rho y^{\mathrm{ph}},v^{\mathrm{ph}},h^{\mathrm{ph}})(\xi,L).
 \end{aligned}
\end{equation}
The adjusted primitive coefficients satisfy~\eqref{match:outer2}
with every unknown $f$ replaced by $\widetilde f$ and each term
$-2f$ by $-(2+\partial_L)\widetilde f$, for $f=v_2,p_2,h_2$.
The right-hand sides are unchanged because the first outer
coefficients are unchanged.

\begin{samepage}
\begin{lemma}\label{match:phase-solvability}
There exist a polynomial $F_{\mathrm{ph}}(L)$ and an outer response
$q_{\mathrm{ph}}(\xi,L)$, polynomial in $L$ with coefficients smooth in
$a<\xi\le\sigma$, satisfying
\eqref{match:phase-shock-data}--\eqref{match:phase-outer-system} and
\[
 \operatorname{FP}_{\xi=a}\widetilde v_2=\frac{k_a\mathfrak L}{c_p}.
\]
The corresponding approximations
\eqref{match:phase-adjusted-inner}--\eqref{match:phase-adjusted-outer}
match at the shock through order $d^2$.
If $\mathcal R[I]$ denotes the residual of~\eqref{match:conservativeNSF}
evaluated at $I$, then, for each fixed $Z>0$,
\[
 \sup_{|\zeta|\le Z}\bigl|\nu\mathcal R[I]\bigr|
 \le C_Zd^3(1+|L|)^M
\]
for all sufficiently small $d>0$, with some $M\ge0$.
The same order holds after the finite derivatives used below.
\end{lemma}
\end{samepage}
\begin{proof}
We first verify the shock equation and shock--outer matching assuming
\eqref{match:phase-shock-data}--\eqref{match:phase-outer-system}.
We then construct a polynomial phase and an outer response satisfying
these conditions and the piston velocity match.
In the coordinates $(d,\zeta)$,
\[
 \nu\partial_t=-d^2\partial_d-(\sigma+d^2b_{\mathrm{ph}})\partial_\zeta,
 \qquad \nu\partial_r=\partial_\zeta,
\]
where $\partial_d$ holds $\zeta$ fixed and differentiates $L=\log d$.
By~\eqref{res:actual-phase},
$d/\xi=d/\sigma-d^2(\zeta+\beta_{\mathrm{ph}})/\sigma^2
+O(d^3(1+|L|)^M)$. Thus the coefficient equations through $d^2$
are the original shock equations, with the additional time term
$-d^2b_{\mathrm{ph}}Q_0'$. Differentiating the planar profile equation
with respect to its speed at fixed $Q_+$ gives
\begin{equation}\label{match:innerphaseidentities}
 \mathcal L_{\mathrm{sh}}\partial_\sigma Q_0=Q_0-Q_+.
\end{equation}
Thus the added profile $d^2b_{\mathrm{ph}}\partial_\sigma Q_0$ contributes
\[
 d^2b_{\mathrm{ph}}\bigl(\mathcal L_{\mathrm{sh}}\partial_\sigma Q_0\bigr)'
 =d^2b_{\mathrm{ph}}Q_0',
\]
which cancels the additional time term. The time variation of its
coefficient enters at order $d^3$, since
$-d^2\partial_d(d^2b_{\mathrm{ph}})
=-d^3(2b_{\mathrm{ph}}+\partial_Lb_{\mathrm{ph}})$.
The original profile bounds and their speed derivatives give the
stated residual estimate and its required derivative bounds.

At order $d^2$, the coordinate displacement in~\eqref{res:actual-phase}
and the outer response in~\eqref{match:phase-shock-data} give the
additional outer constant
\[
 -F_{\mathrm{ph}}\widebar Q'(\sigma-)+q_{\mathrm{ph}}(\sigma,L)
 =b_{\mathrm{ph}}\partial_\sigma Q_-.
\]
This is exactly the downstream constant supplied by the speed correction
in~\eqref{match:phase-adjusted-inner}, where $\partial_\sigma Q_-$ is
taken along the Rankine--Hugoniot curve with $Q_+$ fixed.
Hence the adjusted inner and outer expansions match through order $d^2$.

It remains to impose the piston velocity condition. Introduce the auxiliary unit shifts
$d^{\alpha-1}$ and their conservative outer increments
$d^\alpha q_\alpha(\xi)$. Their velocity, entropy and normalized
pressure coefficients
$(v_\alpha^{\mathrm{ph}},h_\alpha^{\mathrm{ph}},y_\alpha^{\mathrm{ph}})$ solve
\eqref{match:phase-outer-system} with $2+\partial_L$ replaced by
$\alpha$ and shock datum
$q_\alpha(\sigma)=\widebar Q'(\sigma-)+(\alpha-1)\partial_\sigma Q_-$.
For the analytic-dependence argument, we allow the auxiliary parameter
$\alpha$ to be complex; differentiation at the real value $\alpha=2$
generates the logarithms used in the final correction.
Define the piston velocity response by
\begin{equation}\label{match:phase-response-function}
 g_{\mathrm{ph}}(\alpha)=\lim_{\xi\downarrow a}v_\alpha^{\mathrm{ph}}(\xi).
\end{equation}
To show that finitely many logarithmic terms suffice, we establish
that $g_{\mathrm{ph}}$ is analytic and not identically zero.
On $[a+\varepsilon,\sigma]$ the solution depends analytically on
$\alpha$ by linear ODE theory. To pass to the piston, solve the
entropy equation and invert the acoustic derivative matrix. Its
entropy-dependent forcing is
\[
 \frac{(-w_E)\widebar u'}{c_p(w_E^2-c_E^2)}
       \begin{pmatrix}(-w_E)\\-c_E^2\end{pmatrix}h_\alpha^{\mathrm{ph}},
 \qquad h_\alpha^{\mathrm{ph}}=h_\alpha^{\mathrm{ph}}(\sigma)\omega_s^{-\alpha}.
\]
Since $(-w_E)=-3x+O(x^2)$ and $\omega_s\asymp x^{1/3}$ as
$x=\xi-a\downarrow0$, its $j$th parameter derivative is bounded
locally uniformly by
$C_jx^{1-\operatorname{Re}\alpha/3}(1+|\log x|)^j$.
This bound is integrable for $\operatorname{Re}\alpha<6$; the
remaining acoustic coefficients are regular at $a$.
Variation of constants gives locally uniform convergence, also for
parameter derivatives, so $g_{\mathrm{ph}}$ is analytic in this half-plane.
The first-phase calculation in
Lemma~\ref{match:outer1-solvability} gives
$q_1=(\xi/\sigma)\widebar Q'$ and $g_{\mathrm{ph}}(1)=-2a/\sigma\ne0$.
Hence $g_{\mathrm{ph}}$ has finite vanishing order $m_{\mathrm{ph}}\ge0$ at $2$, with $m_{\mathrm{ph}}=0$
when $g_{\mathrm{ph}}(2)\ne0$.
We therefore choose
\begin{equation}\label{match:phase-choice}
 \begin{aligned}
 F_{\mathrm{ph}}(L)&=\frac{R}{g_{\mathrm{ph}}^{(m_{\mathrm{ph}})}(2)}L^{m_{\mathrm{ph}}},\\
 q_{\mathrm{ph}}(\xi,L)&=\left.\frac{R}{g_{\mathrm{ph}}^{(m_{\mathrm{ph}})}(2)}d^{-2}
       \partial_\alpha^{m_{\mathrm{ph}}}\bigl(d^\alpha q_\alpha(\xi)\bigr)
       \right|_{\alpha=2}.
 \end{aligned}
\end{equation}
The product rule makes $q_{\mathrm{ph}}$ polynomial in $L$ with smooth coefficients on $a<\xi\le\sigma$; both functions in~\eqref{match:phase-choice} are real because the auxiliary family is real for real $\alpha$. To check~\eqref{match:phase-shock-data}--\eqref{match:phase-outer-system}, we differentiate the auxiliary response.
Since $\partial_\alpha$ commutes with $d\partial_d$ and $\partial_\xi$,
the identities
\[
 d\partial_d(d^\alpha q_\alpha)=\alpha d^\alpha q_\alpha,
 \qquad
 d\partial_d(d^2q_{\mathrm{ph}})=d^2(2+\partial_L)q_{\mathrm{ph}}
\]
show that differentiating the auxiliary equations gives
\eqref{match:phase-outer-system}.
Under the operation in~\eqref{match:phase-choice}, the shock-data
factors $d^\alpha$ and $(\alpha-1)d^\alpha=(d\partial_d-1)d^\alpha$
become $F_{\mathrm{ph}}$ and $(1+\partial_L)F_{\mathrm{ph}}=b_{\mathrm{ph}}$,
respectively. Thus~\eqref{match:phase-shock-data} also holds.
Finally, the piston velocity increment is
\[
 \lim_{\xi\downarrow a}v^{\mathrm{ph}}(\xi,L)
 =\left.\frac{R}{g_{\mathrm{ph}}^{(m_{\mathrm{ph}})}(2)}d^{-2}
       \partial_\alpha^{m_{\mathrm{ph}}}\bigl(d^\alpha g_{\mathrm{ph}}(\alpha)\bigr)
       \right|_{\alpha=2}=R,
\]
because the derivatives of $g_{\mathrm{ph}}$ below order $m_{\mathrm{ph}}$ vanish at $2$. Since $\widetilde v_2=v_2+v^{\mathrm{ph}}$, the definition of $R$ in~\eqref{match:phase-wall-response} gives the required finite-part match.
\end{proof}

With the phase selected by~\eqref{match:phase-choice}, $I$ and
$\widetilde{\mathbf W}_{\mathrm{out}}$ are fixed. The remaining wall matching
data are taken from $(\widetilde p_2,\widetilde v_2,\widetilde h_2)$,
including $\mathfrak y(L)$ in~\eqref{wall:pressure-matching}.
The wall coordinate $\eta$ is unchanged, as are $\mathcal S_{3/2}$
and $V_2$, which depend only on the first outer data. We now
complete the wall expansion with these matching data.

\paragraph{Balance at order $d^{5/3}$.}
In the entropy balance, $V_{4/3}\mathcal S_{5/6}'$
cancels the square-gradient contribution from quadratic heat
diffusion. Collecting the terms of order $d^{5/3}$ in the entropy,
mass and momentum equations, allowing polynomial dependence on
$L=\log d$, gives
\begin{equation}\label{simple:N-log}
 \left\{\begin{aligned}
 (\mathscr A_{5/3}+\partial_L)\mathcal S_{5/3}&=-\frac{k_a}{c_p}\mathcal S_{5/6}\mathcal S_{5/6}'',\\
 \partial_\eta V_{13/6}&=\frac{k_a}{c_p}
   \left(\partial_\eta^2\mathcal S_{5/3}+\frac{(\mathcal S_{5/6}')^2+\mathcal S_{5/6}\mathcal S_{5/6}''}{c_p}\right),\\
 \Pi_{13/6}'&=0,
 \end{aligned}\right.
\end{equation}
with the boundary and matching conditions
\[
 \begin{aligned}
 \partial_\eta \mathcal S_{5/3}(0,L)&=0,\qquad V_{13/6}(0,L)=0,\\
 \lim_{\eta\to\infty}\eta^{2/3}(\mathcal S_{5/3}-\mathcal S_{5/3}^{\mathrm{out}})&=0,\qquad
 \operatorname{FP}_{\eta=\infty}\Pi_{13/6}=0,
 \end{aligned}
\]
where $\mathcal S_{5/3}^{\mathrm{out}}$ is the known far-field matching term
obtained by extracting the coefficient of $d^{5/3}$, including logarithmic
factors, from $d^2\widetilde h_2$ under $x=\sqrt d\,\eta$.
The adjusted outer entropy coefficient $\widetilde h_2$ has been fixed
by Lemma~\ref{match:phase-solvability}.

\begin{samepage}
\begin{lemma}\label{wall:N-solvability}
With $\mathcal S_{5/3}^{\mathrm{out}}$ fixed as above, the boundary-value
problem~\eqref{simple:N-log} admits a unique solution
$(\mathcal S_{5/3},V_{13/6},\Pi_{13/6})(\eta,L)$, smooth for $\eta\ge0$
and polynomial in $L$. Moreover,
\[
 V_{13/6}=\frac{k_a}{c_p}\left(\partial_\eta\mathcal S_{5/3}
       +\frac{\mathcal S_{5/6}\mathcal S_{5/6}'}{c_p}\right),
 \qquad \Pi_{13/6}=0.
\]
\end{lemma}
\end{samepage}
\begin{proof}
For $(\mathscr A_q+\partial_L)U=f$, write
$U=\sum_{j=0}^J L^jU_j$ and $f=\sum_{j=0}^J L^jf_j$.
Comparison of powers of $L$ gives
\begin{equation}\label{match:inverse-log-triangle}
 \mathscr A_q U_j=f_j-(j+1)U_{j+1},\qquad
 U_{J+1}=0,\quad j=J,\ldots,0.
\end{equation}
The wall and matching conditions are compared in the same powers.
For the entropy equation in~\eqref{simple:N-log}, take $q=5/3$ and
$f=-(k_a/c_p)\mathcal S_{5/6}\mathcal S_{5/6}''$.
This source is independent of $L$ and is $O(\eta^{-8/3})$ at infinity.
Lemma~\ref{match:Aqinverse} therefore gives a smooth particular solution
with zero wall derivative and zero $\eta^{-2/3}$ coefficient.
The unadjusted outer branch in~\eqref{match:piston-second} is matched by
adding $B_{-2/3}Y_{5/3}$.
To match the remaining increment $\widetilde h_2-h_2=h^{\mathrm{ph}}$,
recall from the proof of Lemma~\ref{match:phase-solvability} that
$h_\alpha^{\mathrm{ph}}=h_\alpha^{\mathrm{ph}}(\sigma)\omega_s^{-\alpha}$.
Since $\omega_s(a+x)=x^{1/3}k(x)$ with $k(0)>0$, its leading branch
is proportional to $x^{-\alpha/3}$. The corresponding full outer term
has the wall scaling
\[
 d^\alpha x^{-\alpha/3}=d^{5\alpha/6}\eta^{-\alpha/3},
 \qquad x=\sqrt d\,\eta.
\]
As $Y_{5\alpha/6}\sim\eta^{-\alpha/3}$, removing the profile factor
$d^{5/3}$ gives the matching family
\begin{equation}\label{simple:N-Mellin}
 d^{5\alpha/6-5/3}Y_{5\alpha/6}(\eta).
\end{equation}
Its wall derivative vanishes, and $\mathscr A_{5/3}+\partial_L$
annihilates it because $\mathscr A_{5\alpha/6}Y_{5\alpha/6}=0$.
The integral representation~\eqref{match:Yq} and the differentiated
expansion~\eqref{match:Yq-series} justify differentiation of $Y_q$ and
its tail with respect to $q$.
Apply $R\partial_\alpha^{m_{\mathrm{ph}}}/g_{\mathrm{ph}}^{(m_{\mathrm{ph}})}(2)$ at $\alpha=2$ to
\eqref{simple:N-Mellin} multiplied by the leading $x^{-\alpha/3}$
coefficient of $h_\alpha^{\mathrm{ph}}$.
This is the same amplitude and parameter differentiation as
in~\eqref{match:phase-choice}; it supplies a homogeneous wall correction
with exactly the matching data from $h^{\mathrm{ph}}$, including its
logarithms. Adding it constructs $\mathcal S_{5/3}$ with the prescribed data.

Uniqueness follows by applying Lemma~\ref{match:Aqinverse} to the homogeneous difference in~\eqref{match:inverse-log-triangle}, descending from the highest power of $L$. Integrating the mass equation with the zero wall data gives the stated $V_{13/6}$; the pressure equation and zero finite part give $\Pi_{13/6}=0$.
\end{proof}

\paragraph{Balance at order $d^{11/6}$.}
Collecting the terms of order $d^{11/6}$ in~\eqref{wall:exact-mass}
and using the entropy equation in the mass balance gives
\begin{equation}\label{wall:H-system}
 \left\{\begin{aligned}
 \mathscr A_{11/6}\mathcal S_{11/6}&=F_{11/6},\\
 V_{7/3}'&=\frac{k_a}{c_p}\mathcal S_{11/6}''+G_{7/3},\\
 \Pi_{7/3}'&=r_{7/3},
 \end{aligned}\right.
\end{equation}
with the boundary and matching conditions
\[
 \begin{aligned}
 \mathcal S_{11/6}'(0)&=0,\qquad V_{7/3}(0)=0,\\
 \lim_{\eta\to\infty}\eta^{11/15}
     (\mathcal S_{11/6}-\mathcal S_{11/6}^{\mathrm{out}})&=0,\qquad
 \operatorname{FP}_{\eta=\infty}\Pi_{7/3}=0.
 \end{aligned}
\]
\begin{samepage}
Here $F_{11/6},G_{7/3},r_{7/3}$ are smooth known sources determined
by the lower-order profiles. Let $\mathcal E_\rho,\mathcal E_u,\mathcal E_s$
denote the left-hand sides minus the right-hand sides of
\eqref{wall:exact-mass}, with the first and third divided by $\rho$
and $\rho\theta$, respectively. Evaluate these residuals on the
expansion formed from the previously constructed profiles in
\eqref{simple:entropy-synthesis}, with density and temperature
recovered from~\eqref{mod:exact-eos}. Extracting the indicated powers
of $d$ gives, for $q=11/6,2$,
\begin{equation}\label{wall:source-extraction}
 F_q=[d^q]\mathcal E_s,\qquad
 G_{q+1/2}=-[d^q](\mathcal E_\rho+\mathcal E_s/c_p),\qquad
 r_{q+1/2}=-[d^q]\mathcal E_u.
\end{equation}
Here $[d^q]$ extracts the full coefficient of $d^q$, including its
$L$-dependence, and all $L$ derivatives are retained in the residuals.
The combination defining $G_{q+1/2}$ eliminates the entropy transport term.
\end{samepage}

The known matching term $\mathcal S_{11/6}^{\mathrm{out}}$ comes from
the $dx^{5/3}$ and $d^2x^{-1/3}$ entropy terms in
\eqref{match:piston-first}--\eqref{match:piston-second} under
$x=\sqrt d\,\eta$. It contains the powers $\eta^{5/3}$ and
$\eta^{-1/3}$ and no free $\eta^{-11/15}$ term.
The phase entropy has powers $x^{-2/3+n}$, $n=0,1,\ldots$, up to
logarithms, so these data are unchanged by the phase adjustment.

\begin{lemma}\label{wall:H-solvability}
The boundary-value problem~\eqref{wall:H-system} has a unique smooth
solution $(\mathcal S_{11/6},V_{7/3},\Pi_{7/3})$ on $[0,\infty)$.
For every fixed derivative order $j\ge0$,
\begin{equation}\label{simple:H-two-term-tail}
 \partial_\eta^j(\mathcal S_{11/6}-\mathcal S_{11/6}^{\mathrm{out}})
 =O(\eta^{-7/3-j}),\qquad
 \operatorname{FP}_{\eta=\infty}V_{7/3}=0,\qquad
 \Pi_{7/3}'(0)=0.
\end{equation}
\end{lemma}
\begin{proof}
Insert the lower-order tails from~\eqref{match:Yq-series},
\eqref{wall:G-tail} and~\eqref{wall:G-acoustic-tails} into
\eqref{wall:source-extraction}. The first two entropy powers agree
with $\mathcal S_{11/6}^{\mathrm{out}}$ by the outer coefficient equations
and $v_1'(a)=\mathfrak j$, leaving
$\partial_\eta^j(F_{11/6}-\mathscr A_{11/6}
\mathcal S_{11/6}^{\mathrm{out}})=O(\eta^{-7/3-j})$.
Subtract the matching term with a smooth cutoff vanishing near the
wall. Since $7/3>11/15$, Lemma~\ref{match:Aqinverse} gives the unique
remainder with zero wall derivative and zero free slow coefficient,
with the stated differentiated bound.

Integrating the mass equation from $0$ fixes $V_{7/3}$; its finite
part is therefore a compatibility condition. Multiply
$\mathscr A_{5/6}\mathcal S_{5/6}=0$ by $1$ and $\eta^2$ and
integrate from the wall. The integral coefficients are nonzero,
the boundary terms have zero finite part, and
$\mathcal S_{5/6}'(0)=0$, so
$\operatorname{FP}_{\eta=\infty}\int_0^\eta
t^j\mathcal S_{5/6}(t)\,\dd t=0$ for $j=0,2$.
Equation~\eqref{wall:G-acoustic-solutions} then gives
$\operatorname{FP}_{\eta=\infty}\int_0^\eta
\Pi_{11/6}(t)\,\dd t=0$.
Integration by parts in the mass source now yields
\begin{equation}\label{wall:velocity-source-finite-part}
 \begin{aligned}
 \operatorname{FP}_{\eta=\infty}\int_0^\eta G_{7/3}(t)\,\dd t
 ={}&\frac{6\widebar\rho(a)R_g k_a}{c_p^2\Pa}
       \operatorname{FP}_{\eta=\infty}
       \int_0^\eta\mathcal S_{5/6}(t)\,\dd t\\
 &-\frac{2}{3\gamma\Pa}\operatorname{FP}_{\eta=\infty}
       \int_0^\eta\Pi_{11/6}(t)\,\dd t=0.
 \end{aligned}
\end{equation}
The omitted boundary expressions have zero wall value and zero
finite part. Since $\mathcal S_{11/6}'$ also has zero finite part,
the velocity satisfies the required match.

The pressure source has powers $\eta^{5/3-2n}$, so its primitive
has a finite part; prescribing it fixes the pressure constant.
Differentiating the lower-order entropy equation at the wall gives
$V_{11/6}''(0)=-2V_{4/3}'(0)/a$, hence
$r_{7/3}(0)=V_{11/6}''(0)+2V_{4/3}'(0)/a=0$.
Finally, coefficient comparison in the mass and momentum equations
identifies the two outer acoustic powers. Their remaining sources
are $O(\eta^{-7/3-j})$ after $j$ derivatives; integration, with the
matched constants just established, gives remainders
$O(\eta^{-4/3-j})$.
\end{proof}

\paragraph{Balance at order $d^2$.}
The next balance determines $\mathcal S_2$ and the acoustic profiles
$V_{5/2},\Pi_{5/2}$. It takes the same triangular form:
\begin{equation}\label{wall:PiT}
 \left\{\begin{aligned}
 \mathscr A_2\mathcal S_2&=F_2,\\
 V_{5/2}'&=\frac{k_a}{c_p}\mathcal S_2''+G_{5/2},\\
 \Pi_{5/2}'&=r_{5/2},
 \end{aligned}\right.
\end{equation}
with the boundary and matching conditions
\[
 \begin{aligned}
 \mathcal S_2'(0)&=0,\qquad V_{5/2}(0)=0,\\
 \lim_{\eta\to\infty}\eta^{4/5}
       (\mathcal S_2-\mathcal S_2^{\mathrm{out}})&=0,\qquad
 \operatorname{FP}_{\eta=\infty}\Pi_{5/2}=0.
 \end{aligned}
\]
Here $F_2,G_{5/2},r_{5/2}$ are defined by~\eqref{wall:source-extraction}. The known matching polynomial is
\[
 \mathcal S_2^{\mathrm{out}}=\mathfrak M\eta^2+\mathfrak B_2,\qquad
 \mathfrak M=\tfrac12 h_{1,\mathrm{reg}}''(a),\qquad
 \mathfrak B_2=\operatorname{FP}_{x=0}\widetilde h_2(a+x,L).
\]
The phase entropy has no constant term, so $\mathfrak B_2$ is
independent of $L$. Set
$\widehat{\mathcal S}_2=\mathcal S_2-\mathcal S_2^{\mathrm{out}}$.

\begin{lemma}\label{wall:constant-lemma}
The boundary-value problem~\eqref{wall:PiT} has a unique solution
$(\mathcal S_2,V_{5/2},\Pi_{5/2})$, smooth on $[0,\infty)$ and
polynomial in $L$. Its entropy coefficient is independent of $L$ and,
for every fixed $j\ge0$ and $N>0$,
\begin{equation}\label{wall:K-decay}
 |\partial_\eta^j\widehat{\mathcal S}_2(\eta)|
 \le C_{j,N}(1+\eta)^{-N},\qquad
 \operatorname{FP}_{\eta=\infty}V_{5/2}=0,\qquad
 \Pi_{5/2}'(0,L)=0.
\end{equation}
\end{lemma}
\begin{proof}
The regular parts of the first and second outer entropy equations
identify the quadratic part of $F_2$ as
$\mathscr A_2\mathcal S_2^{\mathrm{out}}$. The remaining curvature term is
\begin{equation}\label{wall:K}
 F_2-\mathscr A_2\mathcal S_2^{\mathrm{out}}
 =\frac{3\eta^2-2k_a}{a}\widehat{\mathcal S}_{3/2}'.
\end{equation}
Only derivatives of $\Pi_2$ enter $F_2$, so this source and the
entropy matching data are independent of $L$.
By~\eqref{wall:T-explicit}, the right-hand side of~\eqref{wall:K}
decays faster than every algebraic power, together with its
derivatives. Lemma~\ref{match:Aqinverse} gives the unique
$\widehat{\mathcal S}_2$ with zero wall derivative and zero slow
coefficient, with the bound for every $N$. The descent in powers
of $L$ used in~\eqref{match:inverse-log-triangle} excludes
nonconstant logarithmic coefficients.

In the mass source, substituting
$\mathscr A_{3/2}\widehat{\mathcal S}_{3/2}=0$ cancels the fast terms
and leaves $G_{5/2}$ even and polynomial of degree at most four in
$\eta$, with coefficients polynomial in $L$. Its constant term
retains the contribution $\partial_L\mathfrak y/(\gamma\Pa)$.
Integration gives
$V_{5/2}=(k_a/c_p)\mathcal S_2'+\int_0^\eta G_{5/2}(t,L)\,\dd t$.
Thus the velocity is an odd polynomial plus
$(k_a/c_p)\widehat{\mathcal S}_2'$, and it has both zero wall value
and zero finite part. The regular mass balance identifies this
polynomial with the $d^{5/2}$ outer velocity coefficient.

The momentum source is an even polynomial plus a rapidly decaying
term. Its polynomial coefficients agree with the regular outer
momentum balance, and the prescribed finite part fixes its primitive
uniquely. Differentiating the lower-order wall equations gives
$V_2''(0)=-2V_{3/2}'(0)/a$, whence
$r_{5/2}(0,L)=V_2''(0)+2V_{3/2}'(0)/a=0$.
This proves the pressure wall condition and matching; both acoustic
profiles depend polynomially on $L$.
\end{proof}

Together with the lower-order momentum equation, the two lemmas give
the pressure traces needed for insulation:
\begin{equation}\label{simple:pressure-recovery}
 \Pi_{11/6}'(0)=\Pi_{7/3}'(0)=\Pi_{5/2}'(0)=0.
\end{equation}

\begin{proposition}\label{wall:solvability}
The first two outer corrections with the trace~\eqref{simple:second-trace} and the pressure matching constants determine the critical wall profiles uniquely in their prescribed finite logarithmic class.
\end{proposition}
\begin{proof}
The construction is triangular: the first outer data determine the profiles through $\mathcal S_{3/2}$ and the required second velocity trace; Lemma~\ref{match:phase-solvability} then fixes the remaining matching data. At each entropy order $q<5/2$, Lemma~\ref{match:Aqinverse} and, when needed,~\eqref{match:inverse-log-triangle} give a unique profile. Integration fixes velocity by its wall value and pressure by its matching constant. Lemmas~\ref{wall:H-solvability} and~\ref{wall:constant-lemma} supply the remaining velocity compatibility, completing existence and uniqueness in the prescribed logarithmic class and phase convention.
\end{proof}

\paragraph{Cancellation and differentiated tails.}
Substitution of~\eqref{simple:entropy-synthesis} into the exact wall
equations, with density and temperature recovered from
\eqref{mod:exact-eos}, retains all quadratic products and $L$
derivatives. The coefficient equations defining the profiles then
give
\begin{equation}\label{res:all-critical-zero}
[d^{j/6}]\mathcal E_\rho=[d^{j/6}]\mathcal E_u=[d^{j/6}]\mathcal E_s=0,
\qquad 0\le j\le12.
\end{equation}
The power recursion for the thermal inverse and the acoustic equations give differentiated tails; the estimates for the actual, rather than formal, remainder follow after the composite is defined.

\subsection{Composite approximation and estimates}\label{res:tail-symbol}\label{app:boundary-lift}\label{res:actual-composite}
With the local profiles fixed, we construct a smooth global approximation and establish the residual and coefficient bounds needed for the stability analysis.

\subsubsection{Gluing and exact boundary conditions}
We first combine the wall profiles~\eqref{simple:entropy-synthesis} with the adjusted outer approximation~\eqref{match:phase-adjusted-outer}, then insert the shock approximation~\eqref{match:phase-adjusted-inner} and remove the remaining piston defects. In each overlap we subtract the common part of the adjacent expansions. In the wall overlap, a monomial $d^j x^k$ from the Euler Taylor series or the outer expansions~\eqref{match:Frobeniusforms} supplemented by~\eqref{match:phase-choice}, with $j=0,1,2$ and possible logarithms, has order $d^q$ at $x=\sqrt d\,\eta$. Retain the finite set
\begin{equation}\label{res:jet-criterion}
 0<q=j+k/2<3.
\end{equation}
In the ordered variables $(p,u,\mathfrak s)$, write $\mathbf W_q^{\mathrm{out}}(\eta,L)$ for the retained outer coefficient and $\mathbf W_q^{\mathrm{wall}}(\eta,L)$ for its wall counterpart. At the constructed orders, $\mathbf W_q^{\mathrm{wall}}=(\Pi_q,V_q,\mathcal S_q)^{\mathsf T}$, with absent scalar coefficients set to zero. The Euler trace supplies the order-zero term. Through $q=2$ in entropy and $q=5/2$ in pressure and velocity, use the wall profiles of Section~\ref{wall:sec}. A wall derivative $\partial_x=d^{-1/2}\partial_\eta$ lowers the power by one half, which accounts for the higher acoustic order. For a component beyond its respective truncation order, set the corresponding entry of $\mathbf W_q^{\mathrm{wall}}$ equal to $\chi_0$ times that of $\mathbf W_q^{\mathrm{out}}$, with $\chi_0(\eta)$ smooth, zero on $\eta\le1$ and one on $\eta\ge2$. Absent outer terms have zero coefficient. To localize the wall correction, we need the following derivative bounds on its difference from the common outer expansion.

\begin{lemma}\label{res:profile-tail}
For each retained $q$ and each fixed derivative order $k$ needed below, there are $C_{k}>0$ and an integer $M\ge0$ such that
\begin{equation}\label{res:tail-derivative}
 |\partial_\eta^n\partial_L^b(\mathbf W_q^{\mathrm{wall}}-\mathbf W_q^{\mathrm{out}})|\le
 C_{k}(1+|L|+\log\eta)^M\eta^{2q-6-n},
 \qquad \eta\ge2,\quad n,b\ge0,\quad n+b\le k.
\end{equation}
\end{lemma}
\begin{proof}
The wall coefficient powers follow by applying~\eqref{match:powerrecursion} to the lower-order sources. After subtracting the matching part of each entropy profile, the remaining forcing of its scalar equation has order $\eta^{-m}$ with $m=6-2q$, up to finite logarithms and with the differentiated bounds. For example, the first two powers of $\mathcal S_{5/6}$ are $-1/3,-7/3$ and the next is $-13/3$; $\mathcal S_{5/6}\mathcal S_{5/6}''$ in the equation for $\mathcal S_{5/3}$ starts at $-8/3$. For $q\le2$ one has $m>2q/5$. Outer matching fixes the free slow tail, so the remainder is the Green solution~\eqref{match:Green} with a possible fast homogeneous term. The derivative estimate~\eqref{match:inverse-symbol-bound} gives~\eqref{res:tail-derivative}; polynomial dependence on $L$ is handled by~\eqref{match:inverse-log-triangle}. The acoustic equations integrate the corresponding power expansions. In particular, the leading term of
$d^{13/6}V_{13/6}$ has order $d^3x^{-5/3}$, up to the specified
logarithmic factors, and lies beyond the retained second outer order. Their pressure constants are matched by construction, and Lemmas~\ref{wall:H-solvability} and~\ref{wall:constant-lemma} exclude independent constant tails in the velocity. For the higher smooth extensions $\mathbf W_q^{\mathrm{wall}}-\mathbf W_q^{\mathrm{out}}$ vanishes on $\eta\ge2$.
\end{proof}

Lemma~\ref{res:profile-tail} controls the error from cutting off the wall--outer difference. We use it first to form a downstream field that incorporates the wall profiles near the piston and agrees with the adjusted outer approximation away from it. Choose $0<3\delta_0<\min(1,\sigma-a)$ within the range of~\eqref{match:Frobeniusforms} and decrease $d_*$ so that $2\sqrt{d_*}<\delta_0$. Let $\chi_w(x)$ be smooth, equal to one on $x\le\delta_0$ and zero on $x\ge2\delta_0$. With $U_{\mathrm{rem}}$ the unselected terms of the first two outer corrections in this collar, the downstream composite in primitive variables is
\begin{equation*}
 \widetilde{\mathbf W}_{\mathrm{wall}}(t,r)=\widetilde{\mathbf W}_{\mathrm{out}}(d(t),\xi(t,r))
 +\chi_w(x)\left[\sum_{0<q<3}d^q(\mathbf W_q^{\mathrm{wall}}-\mathbf W_q^{\mathrm{out}})
                  -(1-\chi_0(\eta))U_{\mathrm{rem}}\right].
\end{equation*}
Subtracting $\mathbf W_q^{\mathrm{out}}$ avoids counting the common terms twice, while the term containing $U_{\mathrm{rem}}$ removes the unmatched outer remainder near the wall. The resulting field extends smoothly to $x=0$ and retains the full Euler field. Up to logarithms, the two unselected remainders start at $dx^4$ and $d^2x^2$. Thus their cutoff correction is supported on $x\le2\sqrt d$ and satisfies
\begin{equation}\label{res:high-jet-amplitude}
 |\chi_w(1-\chi_0)U_{\mathrm{rem}}|\le Cd^3(1+|L|)^M.
\end{equation}
An $x$ derivative on the transition costs $d^{-1/2}$, preserving the wall balances through $d^2$. The resulting field equals $\widetilde{\mathbf W}_{\mathrm{out}}$ on $x\ge2\delta_0$ and stays within $O(d^{5/6}(1+|L|)^M)$ of the Euler shell. Denote its conservative state by $\mathcal O(t,r)$.

To join this downstream field to the shock approximation $I(t,r)$ in~\eqref{match:phase-adjusted-inner}, we again subtract their common part. Let $P_1^-,P_2^-$ be the downstream polynomials of $Q_1,Q_2$ from~\eqref{match:innertails}. The common downstream part in the coordinate $\zeta$ is
\[
 T_-(d,\zeta,L)=Q_-+dP_1^-(\zeta)
       +d^2\bigl(P_2^-(\zeta)+b_{\mathrm{ph}}(L)\partial_\sigma Q_-\bigr).
\]
Using the coordinate relation~\eqref{res:actual-phase} in $\mathcal O$, the phase matching in Lemma~\ref{match:phase-solvability} cancels the displacement contribution through~\eqref{match:phase-shock-data}. For fixed $L_0>|\beta_{\mathrm{ph}}|+2$, Taylor expansion at fixed $\zeta,L$ gives
\begin{equation}\label{res:shock-overlap-difference}
 \mathcal O-T_-=O\bigl(d^3(1+|L|)^M\bigr),\qquad -L_0-1\le\zeta\le-L_0.
\end{equation}
The same bound holds after any required finite number of $\partial_\zeta$, $\partial_L$ and $d\partial_d$ derivatives in the independent variables $(d,\zeta,L)$. Choose a smooth cutoff $H_-$ equal to one for $\zeta\le-L_0-1$ and zero for $\zeta\ge-L_0$. Set
\begin{equation}\label{res:actual-global}
 \widetilde Q^*(t,r)=I(t,r)+H_-(\zeta)\{\mathcal O(t,r)-T_-(d,\zeta,L)\}.
\end{equation}
The second term denotes zero where $H_-=0$. Elsewhere, $|dF_{\mathrm{ph}}(L)|<1$ for small $d_*$ gives $\xi<\sigma$, where $\mathcal O$ is defined. Far downstream $I-T_-$ is exponentially small by~\eqref{match:innertails}. On each fixed $|\zeta|\le Z$, the Taylor expansion gives $\widetilde Q^*-Q_0=O(d(1+|L|)^M)$ in $C^1$, while upstream $I$ tends exponentially to $Q_+$. Choosing $Z$ large and then $d_*$ small gives uniform positive lower and upper bounds for density and temperature.

The composite is now defined on the whole domain. To impose the piston conditions exactly, let $(\widetilde\rho^*,\widetilde u^*,\widetilde\theta^*)$ be the primitive variables of $\widetilde Q^*$, set $\widetilde p^*=\Rg\widetilde\rho^*\widetilde\theta^*$, and denote the remaining defects by $g_u(d)=\widetilde u^*(t,r_b(t))-a$ and $g_\theta(d)=(\nu/\sqrt d)\partial_r\widetilde\theta^*(t,r_b(t))$. Fix a smooth cutoff $\chi_b(\eta)$ equal to one on $\eta\le1$ and zero on $\eta\ge2$.

\begin{lemma}\label{res:boundary-lift-solvability}
For sufficiently small $d_*>0$, there are constants $C_j>0$ and an integer $M\ge0$ such that, for $0<d\le d_*$ and $0\le j\le3$,
\begin{equation}\label{res:wall-trace-bounds}
 |(d\partial_d)^j g_u|\le C_j d^{8/3}(1+|L|)^M,\qquad
 |(d\partial_d)^j g_\theta|\le C_j d^{13/6}(1+|L|)^M.
\end{equation}
The derivatives include the dependence $L=\log d$. Define
\begin{equation}\label{res:exact-wall-lift}
 \widetilde u=\widetilde u^*-g_u(d)\chi_b(\eta),\qquad
 \widetilde p=\widetilde p^*,\qquad
 \widetilde\theta=\widetilde\theta^*-g_\theta(d)\eta\chi_b(\eta).
\end{equation}
Then $\widetilde u(t,r_b(t))=a$, $\partial_r\widetilde\theta(t,r_b(t))=0$, and $\widetilde\rho=\widetilde p/(\Rg\widetilde\theta)$ and $\widetilde\theta$ remain positive. The correction vanishes for $\eta\ge2$ and leaves the approximation unchanged on every fixed compact shock interval for sufficiently small $d_*$.
\end{lemma}
\begin{proof}
Equations~\eqref{simple:second-trace}, \eqref{wall:Z}, \eqref{simple:pressure-recovery} and Lemmas~\ref{wall:H-solvability}--\ref{wall:constant-lemma} cancel the velocity traces through $d^{5/2}$ and the $\eta$-derivative traces of entropy through $d^2$ and pressure through $d^{5/2}$. The higher matching terms and cutoff outer remainders vanish on $\eta\le1$, while the remaining Euler Taylor terms start at $x^6$ and have zero value and first derivative at the wall. These cancellations give the algebraic bounds in~\eqref{res:wall-trace-bounds}; the identity $\partial_\eta\theta/\theta=(R_g/c_p)\partial_\eta p/p+\partial_\eta\mathfrak s/c_p$ transfers the derivative estimate to temperature. The piston is a fixed positive similarity distance from the shock, so the trace of $I-T_-$ and its first three total scale derivatives are bounded by a negative power of $d$ times $e^{-c/d}$. This proves~\eqref{res:wall-trace-bounds}.

The identities $\chi_b(0)=(\eta\chi_b)'(0)=1$ and $\partial_r\eta=\sqrt d/\nu$ give the exact piston conditions. By~\eqref{res:wall-trace-bounds}, the temperature correction tends uniformly to zero, preserving positivity. Its support $\xi-a\le2\sqrt d$ is disjoint from every fixed compact shock interval for small $d$.
\end{proof}
The corresponding conservative approximation is
\begin{equation}\label{res:composite-final}
\widetilde Q=I+H_-(\mathcal O-T_-)+Q_{\mathrm{bd}},
\end{equation}
where $Q_{\mathrm{bd}}$ is the conservative-state change induced by~\eqref{res:exact-wall-lift}. This completes the smooth global construction, with exact piston conditions and far-field state $Q_+$. We next estimate its residual, including the boundary correction.
We use the norms~\eqref{mod:norm}, \eqref{st:Hnorm}, the previously defined derivative $\partial_t^{[a]}$, and the lower primitive~\eqref{mod:lower-primitive}. Define the upper primitive by
\begin{equation}\label{mod:primitives}
 (\mathcal If)(t,r)=\int_r^\infty f(t,y)\,\dd y.
\end{equation}
\subsubsection{Residual bounds}\label{res:section}\label{res:equations}\label{res:differentiated-certificate}\label{res:integrability}
Having enforced the piston and far-field conditions, we estimate the defect of~\eqref{res:composite-final} in the NSF equations~\eqref{match:conservativeNSF}. Define the conservative residuals by
\begin{equation}
 \begin{aligned}
 \mathcal R_\rho(t,r)={}&\partial_t\widetilde\rho
       +\frac1{r^2}\partial_r(r^2\widetilde\rho\widetilde u),\\
 \mathcal R_m(t,r)={}&\partial_t(\widetilde\rho\widetilde u)
       +\frac1{r^2}\partial_r(r^2\widetilde\rho\widetilde u^2)
       +\partial_r\widetilde p
       -\nu\left(\partial_r^2\widetilde u+\frac2r\partial_r\widetilde u
                         -\frac{2\widetilde u}{r^2}\right),\\
 \mathcal R_E(t,r)={}&\partial_t\widetilde E
       +\frac1{r^2}\partial_r\{r^2\widetilde u(\widetilde{E}+\widetilde p)\}
       -\frac1{r^2}\partial_r\left\{r^2\left(\nu\widetilde u\partial_r\widetilde u
                     +\frac{2\lambda\widetilde u^2}{r}
                     +\kappa\partial_r\widetilde\theta\right)\right\}.
 \end{aligned}
 \label{res:conserved-definition}
\end{equation}

We estimate the residuals of the completed approximation, including its cutoff and boundary corrections. We retain $x=\xi-a$, $\eta=x/\sqrt d$ and $L=\log d$. Unless uniformity over weak shocks is stated explicitly, constants may depend on the fixed piston speed, upstream state and physical coefficients, uniformly in $t\ge0$ and all sufficiently large $r_0$. The logarithmic exponent $N$ may increase between estimates.
We use the radial operators and material derivative
\begin{equation*}
 \operatorname{div}_r=\partial_r+\frac2r,\qquad
 \mathcal L=\partial_r\operatorname{div}_r,\qquad
 \mathcal L_0=\operatorname{div}_r\partial_r,\qquad
 \partial_t^{[w]}=\partial_t+w\partial_r,
\end{equation*}
and the viscous heating
\begin{equation*}
 \Phi(w)=\nu(\partial_rw)^2+\frac{4\lambda}r w\partial_rw
                         +\frac{4(\mu+\lambda)}{r^2}w^2.
\end{equation*}
Write $\widetilde W=(\widetilde\rho,\widetilde u,\widetilde\theta)^{\mathsf T}$. Set $M=\mathcal R_\rho$ and define the velocity and temperature residuals by
\begin{equation}\label{st:residual-conversion}
 F_m=\mathcal R_m-\widetilde uM,\qquad
 F_T=\mathcal R_E-\widetilde u\mathcal R_m
                     +(\widetilde u^2/2-\cv\widetilde\theta)M.
\end{equation}
These residuals give the background equations used in the perturbation analysis:
\begin{equation}\label{st:background}
 \begin{aligned}
 \partial_t\widetilde\rho+\operatorname{div}_r(\widetilde\rho\widetilde u)&=M,\\
 \widetilde\rho\partial_t^{[\widetilde u]}\widetilde u
               +\partial_r\widetilde p-\nu\mathcal L\widetilde u&=F_m,\\
 \widetilde\rho\cv\partial_t^{[\widetilde u]}\widetilde\theta
       +\widetilde p\operatorname{div}_r\widetilde u
       -\kappa\mathcal L_0\widetilde\theta-\Phi(\widetilde u)&=F_T.
 \end{aligned}
\end{equation}
For the entropy $\widetilde{\mathfrak s}=\cv\log\widetilde\theta-\Rg\log\widetilde\rho$ of the approximation, the temperature defect satisfies
\begin{equation}\label{st:actual-entropy-defect}
 \mathfrak T_\Theta
 =\partial_t^{[\widetilde u]}\widetilde\theta
                         +(\gamma-1)\widetilde\theta\operatorname{div}_r\widetilde u
 =\frac{\widetilde\theta}{\cv}
   \left(\partial_t^{[\widetilde u]}\widetilde{\mathfrak s}
                           +\frac{\Rg M}{\widetilde\rho}\right).
\end{equation}

The following estimates control the residuals and their derivatives, together with the weighted spatial moment needed to bound their primitives.
\begin{lemma}\label{res:corner-lemma}
For the composite~\eqref{res:composite-final}, there exist $C>0$ and an integer $N\ge0$, independent of $t\ge0$ and all sufficiently large $r_0$, such that, for $j\in\{\rho,m,E\}$,
\begin{equation}\label{res:weighted-residual-bounds}
 \begin{aligned}
 \sum_{k=0}^2\sum_{\ell=0}^1
 \|\partial_r^k(\partial_t^{[a]})^{\ell}\mathcal R_j\|_w
 &\le Cd^{23/12}(1+|\log d|)^N,\\
 \int_{r_b(t)}^\infty|\mathcal R_j(t,r)|r^{3/2}\,\dd r
 &\le Cd^{7/6}(1+|\log d|)^N.
 \end{aligned}
\end{equation}
\end{lemma}
\begin{proof}
We obtain pointwise bounds in the wall, outer and shock regions and then integrate with the radial weights. Let $R_p,R_u,R_{\mathfrak s}$ be the left-minus-right residuals of the three equations in~\eqref{mod:M}, multiplied respectively by $a/r_b$, $a/(r_b\rho)$ and $a/(r_b\rho\theta)$. Thus they are physical pressure, velocity and entropy residuals. When $L$ is independent, use $\mathscr T=-d\partial_d-\partial_L+(u-\xi)\partial_\xi$ before setting $L=\log d$. Evaluated at $(\widetilde p,\widetilde u,\widetilde{\mathfrak s})$, they give
\begin{equation}\label{res:bounded-transform}
 \mathcal R_\rho=\widetilde\rho\left(\frac{R_p}{\gamma\widetilde p}-\frac{R_{\mathfrak s}}{\cp}\right),\qquad
 \mathcal R_m=\widetilde\rho R_u+\widetilde u\mathcal R_\rho,\qquad
 \mathcal R_E=\frac{R_p}{\gamma-1}+\widetilde\rho\widetilde uR_u+\tfrac12\widetilde u^2\mathcal R_\rho.
\end{equation}
The residuals contain at most two profile derivatives. Taking $k=5$ in Lemma~\ref{res:profile-tail}, together with smoothness on bounded $\eta$ intervals and the differentiated shock tails, supplies all derivatives needed for $k\le2$, $\ell\le1$ below.

Near the piston, $x\le2\sqrt d$, expand the normalized residuals in $d^{1/6}$ at fixed $\eta,L$. Equations~\eqref{res:all-critical-zero} and~\eqref{res:high-jet-amplitude} cancel the coefficients through degree twelve; Taylor's remainder and its first three $\eta$ and total scale derivatives are $O(d^{13/6}(1+|L|)^N)$. For the boundary lift, write $\Delta u=\widetilde u-\widetilde u^*$ and $\Delta\theta=\widetilde\theta-\widetilde\theta^*$. Equation~\eqref{res:wall-trace-bounds} gives $\Delta u=O(d^{8/3}(1+|L|)^N)$ and $\Delta\theta=O(d^{13/6}(1+|L|)^N)$ with the required derivatives. Since pressure stays fixed, the smooth state relations transfer these bounds to density and entropy. In the normalized equations~\eqref{mod:M}, the lowest new orders are
\begin{equation*}
 \partial_\xi\Delta u=d^{-1/2}\partial_\eta\Delta u
     =O(d^{13/6}(1+|L|)^N),\qquad
 d\partial_\xi^2\Delta\theta=\partial_\eta^2\Delta\theta
     =O(d^{13/6}(1+|L|)^N).
\end{equation*}
Indeed, $\widetilde u^*-a=O(\sqrt d)$, $\partial_\eta\widetilde p^*=O(d)$ and $\partial_\eta\widetilde{\mathfrak s}^*=O(d^{5/6}(1+|L|)^N)$; the transport coefficient at fixed $\eta$ is bounded, and $\rho\theta=p/R_g$ is unchanged by the lift. The remaining products have no lower order. The shock tail here is exponentially small in $1/d$, including all required derivatives.

In the overlap $2\sqrt d\le x\le\delta_0$, the wall cutoff is one and the boundary correction vanishes. Set $\varpi=x^{1/3}$ and $\vartheta_c=d/x^2=\eta^{-2}\le1/4$. The variable $\varpi$ makes the fractional outer powers integral, while $\vartheta_c$ measures the distance into the wall tail. Lemma~\ref{res:profile-tail} gives
\begin{equation}\label{res:joint-profile-symbol}
 d^q(\mathbf W_q^{\mathrm{wall}}-\mathbf W_q^{\mathrm{out}})=\varpi^{6q}\vartheta_c^3\mathbf B_q(\vartheta_c,L),\qquad
 |(\vartheta_c\partial_{\vartheta_c})^n\partial_L^b\mathbf B_q|
 \le C(1+|\log\vartheta_c|+|L|)^N,
\end{equation}
for $n+b\le5$, where $\mathbf B_q(\vartheta_c,L)=\vartheta_c^{q-3}(\mathbf W_q^{\mathrm{wall}}-\mathbf W_q^{\mathrm{out}})(\vartheta_c^{-1/2},L)$. Treating $\varpi,\vartheta_c,L$ as independent gives
\begin{equation}\label{res:corner-operators}
 x\partial_x=\frac{\varpi}{3}\partial_\varpi-2\vartheta_c\partial_{\vartheta_c},\quad
 d\partial_d=\vartheta_c\partial_{\vartheta_c},\quad
 \partial_r=\frac d\nu\partial_x,\quad
 \partial_t^{[a]}=-\frac d\nu(d\partial_d+x\partial_x+\partial_L).
\end{equation}
Here $\partial_x$ fixes $d,L$ and $\partial_d$ fixes $x,L$. The derivative $\partial_x$ lowers the $\varpi$-degree by three, whereas $d\partial_x^2$ preserves it. These operators preserve factors of $\vartheta_c^3$ under the weighted derivative bounds in~\eqref{res:joint-profile-symbol}.

Let $\mathcal F_i$ denote the normalized residual $(r_b/a)R_i$ of the wall--outer composite, and let $\mathcal F_i^{\mathrm{out}}$ denote the same residual of the adjusted outer approximation. At fixed $\varpi,L$, with the spatial logarithms still fixed, the outer equations cancel the coefficients through $\vartheta_c^2$. Hence
\begin{equation}\label{res:outer-z-remainder}
 \mathcal F_i^{\mathrm{out}}(\varpi,\vartheta_c,L)
 =\frac{\vartheta_c^3}{2}\int_0^1(1-t)^2
       (\partial_{\vartheta_c}^3\mathcal F_i^{\mathrm{out}})(\varpi,t\vartheta_c,L)\,\dd t.
\end{equation}
Moreover, each term in $\mathcal F_i-\mathcal F_i^{\mathrm{out}}$ contains a wall--outer difference or one of its derivatives. The smooth state relations,~\eqref{res:joint-profile-symbol} and~\eqref{res:corner-operators} therefore retain the same factor $\vartheta_c^3$ in the full normalized residual.

To use the wall cancellation without losing this factor, work with the quotient $\vartheta_c^{-3}\mathcal F_i$. Rewrite the explicit spatial logarithms as $\log \varpi=(L-\log\vartheta_c)/6$. The Frobenius coefficient functions are analytic in $x=\varpi^3$, and the wall terms in~\eqref{res:joint-profile-symbol} are integer powers of $\varpi$ with coefficient functions of $\vartheta_c,L$. The normalized equations thus give a Taylor expansion of this quotient in $\varpi$. Its coefficient functions and the derivatives needed for the Taylor remainder are bounded by a fixed power of $1+|L|+|\log\vartheta_c|$, uniformly for $0<\vartheta_c\le1/4$. Indeed, $\partial_x$ lowers the lowest nonzero profile-difference degree by at most three, $d\partial_x^2$ introduces no negative degree, and the state variables stay in a fixed positive neighborhood along the Taylor segments. Ordinary $\varpi$ derivatives act only on the analytic coefficients and integer powers; the remaining derivatives are controlled by~\eqref{res:joint-profile-symbol}.

For fixed $\vartheta_c$, the identity $\varpi^n=d^{n/6}\vartheta_c^{-n/6}$ identifies these Taylor coefficients through degree twelve with the wall residual coefficients in~\eqref{res:all-critical-zero}, up to nonzero powers of $\vartheta_c$. They consequently vanish as functions of $\vartheta_c,L$:
\[
 \partial_\varpi^n\bigl(\vartheta_c^{-3}\mathcal F_i\bigr)(0,\vartheta_c,L)=0,
 \qquad 0\le n\le12.
\]
Here evaluation at $\varpi=0$ refers to the extension just defined by rewriting the logarithms. The unselected profile terms have degree at least eighteen by~\eqref{res:jet-criterion}; even a first $x$ derivative leaves degree at least fifteen, so they do not affect this cancellation. Taylor's integral formula applied to the quotient gives, for $i=p,u,\mathfrak s$ and $m+n+b\le3$,
\begin{equation}\label{res:conormal-remainder}
 \frac{r_b}{a}R_i=\varpi^{13}\vartheta_c^3B_i(\varpi,\vartheta_c,L),\quad
 |(\varpi\partial_\varpi)^m(\vartheta_c\partial_{\vartheta_c})^n\partial_L^bB_i|
 \le C(1+|L|+|\log \varpi|+|\log\vartheta_c|)^N.
\end{equation}
The derivative bound follows by differentiating the integral remainder up to three times. The analytic coefficient functions supply the ordinary $\varpi$ derivatives, while~\eqref{res:joint-profile-symbol} controls the at most five weighted derivatives of the wall profiles, including those already present in the residual. The physical operators in~\eqref{res:corner-operators} preserve $L=6\log \varpi+\log\vartheta_c$. On this set $|\log \varpi|+|\log\vartheta_c|\le C|L|$ and $\varpi^{13}\vartheta_c^3=d^3x^{-5/3}$. The exponentially small shock tail obeys the same bounds.

Combining the overlap bound with the wall-core estimate and~\eqref{res:corner-operators} yields, for $0\le k\le2$ and $0\le\ell\le1$,
\begin{equation}\label{res:differentiated-wall-envelope}
 |\partial_r^k(\partial_t^{[a]})^{\ell}\mathcal R_j|
 \le Cd^{4+k+\ell}(x+\sqrt d)^{-5/3-k}(1+|L|)^N,
 \qquad 0\le x\le2\delta_0.
\end{equation}
On the cutoff interval $\delta_0\le x\le2\delta_0$, this follows directly from~\eqref{res:tail-derivative}, since the profile difference is $O(d^3(1+|L|)^N)$ there. The conversion~\eqref{res:bounded-transform} preserves the bound: its coefficients satisfy
\begin{equation*}
 |\partial_r^k(\partial_t^{[a]})^{\ell}A(\widetilde W)|
 \le Cd^{k+\ell}(x+\sqrt d)^{-k}(1+|L|)^N,
\end{equation*}
and Leibniz's rule gives the stated powers. For the boundary lift use $\partial_r\eta=\sqrt d/\nu$ and $\partial_t^{[a]}\eta=-d\eta/(2\nu)$. Both contributions obey~\eqref{res:differentiated-wall-envelope}.

Away from the wall, the outer equations give residual derivatives bounded by $Cd^{4+k+\ell}(1+|L|)^N$ on a region of length $O(r_b)$. At the shock,
\begin{equation*}
 \nu\partial_t=-d^2\partial_d-(\sigma+d^2b_{\mathrm{ph}})\partial_\zeta-d\partial_L,
 \qquad
 \partial_t^{[a]}\zeta=(a-\sigma-d^2b_{\mathrm{ph}})/\nu.
\end{equation*}
The inner equations and phase identities cancel the coefficients through $d^2$. The cutoff derivatives multiply $\mathcal O-T_-$, which is $O(d^3(1+|L|)^N)$ on their compact support by~\eqref{res:shock-overlap-difference}. Where $H_-=0$, use the exponential decay of $I-Q_+$. Where $H_-=1$, subtracting the outer residual leaves Taylor remainder terms containing $I-T_-$ or its derivatives. The tails~\eqref{match:innertails} absorb polynomial factors in $|\zeta|$ and, away from the shock, every fixed power of $d^{-1}$. The shock remainder and its required derivatives are consequently bounded by $Cd^3(1+|L|)^Ne^{-c|\zeta|}$; time differentiation gives no extra power of $d$ there.

Integrate with the physical measure, using $r\asymp r_b\asymp d^{-1}$ and $\dd r=(r_b/a)\,\dd x$ in the wall collar. The elementary bound $\int_0^{2\delta_0}(x+\sqrt d)^{-p}\,\dd x\le C_pd^{(1-p)/2}$ for $p>1$, and $\dd r=\nu\,\dd\zeta$, $r\le Cr_b(1+|\zeta|)$ at the shock, give the required radial integrals. The wall, regular and shock contributions give respectively
\begin{equation*}
 \begin{aligned}
 \|\partial_r^k(\partial_t^{[a]})^{\ell}\mathcal R_j\|_w
 &\le C(1+|L|)^N
       \bigl(d^{23/12+k/2+\ell}+d^{5/2+k+\ell}+d^2\bigr),\\
 \int_{r_b}^\infty|\mathcal R_j|r^{3/2}\,\dd r
 &\le C(1+|L|)^N\bigl(d^{7/6}+d^{3/2}\bigr).
 \end{aligned}
\end{equation*}
Since $d\le1$, these imply~\eqref{res:weighted-residual-bounds}.
\end{proof}

The completed construction and the preceding residual estimates yield the following summary.
\begin{proposition}\label{mod:main}
Let $\gamma>1$, fix a stationary upstream state $(\rho_+,0,\theta_+)$ with $\rho_+,\theta_+>0$, and assume~\eqref{mod:coeff}. For any piston speed $a>0$, let $\sigma=\sigma(a)>c_+$ be the Euler shock speed and $\widebar Q$ the corresponding self-similar Euler solution from Proposition~\ref{mod:euler}. There exist $r_*\ge a\nu$, $C>0$ and an integer $N\ge0$ such that, for every $r_0\ge r_*$, there exists a smooth NSF approximation $\widetilde Q(t,r)$ of $\widebar Q$, with positive density and temperature, defined for $t\ge0$ and $r\ge r_b(t)$. It satisfies $\widetilde u(t,r_b(t))=a$ and $\partial_r\widetilde\theta(t,r_b(t))=0$ at the piston and approaches $(\rho_+,0,\theta_+)$ in primitive variables as $r\to\infty$. For every $t\ge0$ and $j\in\{\rho,m,E\}$, its NSF residuals~\eqref{res:conserved-definition} satisfy
\begin{equation}
 \begin{aligned}
 &\sum_{k=0}^2\sum_{\ell=0}^1\|\partial_r^k \bigl(\partial_t^{[a]}\bigr)^{\ell}\mathcal R_j\|_w
   +\|\mathcal P\mathcal R_j\|_w+\|\mathcal I\mathcal R_j\|_w\\
 &\qquad+\int_{\rb}^\infty|\mathcal R_j(t,r)|r^{3/2}\,\dd r
   \le C d^{7/6}(1+|\log d|)^N.
 \end{aligned}
 \label{mod:resbound}
\end{equation}
The constant $C$ may depend on $a$, the upstream state and the fixed physical coefficients, and is uniform for all $t\ge0$ and $r_0\ge r_*$. The right-hand side is integrable in time.
\end{proposition}
\begin{proof}
The gluing formula~\eqref{res:composite-final} and Lemma~\ref{res:boundary-lift-solvability} give smoothness, positivity, the exact piston conditions and the prescribed far-field state. Choose $r_*\ge a\nu$ so that $d(0)=a\nu/r_0\le d_*$ for all $r_0\ge r_*$. The construction and all preceding estimates are then uniform in $t\ge0$ and $r_0\ge r_*$.

Lemma~\ref{res:corner-lemma} controls the residual derivatives and their weighted spatial moments. For the primitives~\eqref{mod:lower-primitive} and~\eqref{mod:primitives}, Minkowski's inequality gives
\begin{equation}\label{res:two-primitive-inequalities}
 \|\mathcal Pf\|_w\le\int_{r_b}^\infty|f(y)|y^{3/2}\,\dd y,
 \qquad
 \|\mathcal If\|_w\le\frac1{\sqrt3}\int_{r_b}^\infty|f(y)|y^{3/2}\,\dd y.
\end{equation}
No vanishing total integral is required. Combining this with~\eqref{res:weighted-residual-bounds} and $23/12>7/6$ proves~\eqref{mod:resbound}. For $p>1$, $n\ge0$ and $d_0=d(0)\le1$, the identity $\partial_t d=-d^2/\nu$ gives
\begin{equation}\label{res:time-integral}
 \int_0^\infty d(t)^p(1+|\log d(t)|)^n\,\dd t
 =\nu\int_0^{d_0}y^{p-2}(1+|\log y|)^n\,\dd y
 \le C_{p,n}d_0^{p-1}(1+|\log d_0|)^n.
\end{equation}
Taking $p=7/6$ and $n=N$ bounds the integrated residual by $Cd_0^{1/6}(1+|\log d_0|)^N$, which tends to zero as $r_0\to\infty$.
\end{proof}

The product rule in~\eqref{st:residual-conversion} and Lemma~\ref{res:corner-lemma} also give
\begin{equation}\label{st:high-residual-integrable}
 \|M,\partial_rM,F_m,F_T\|_w^2
       \le Cd^{23/6}(1+|\log d|)^N.
\end{equation}
For later coefficient estimates, the same bounds give
$\|M,F_m\|_{H_w^1}\le Cd^{23/12}(1+|\log d|)^N$.
Integrating $\partial_r(f^2)$ from $r$ to infinity and applying Cauchy--Schwarz yields
$\|f\|_\infty^2\le2r_b^{-2}\|f\|_w\|\partial_rf\|_w$.
Together with $r_bd=a\nu$, this implies
\begin{equation}\label{res:residual-coefficient-kernels}
 \begin{aligned}
 \|M,F_m\|_\infty
 &\le Cr_b^{-1}\|M,F_m\|_{H_w^1}
   \le Cd^{35/12}(1+|\log d|)^N,\\
 \int_{r_b}^\infty r(|M|^2+|F_m|^2)\,\dd r
 &\le r_b^{-1}\|M,F_m\|_w^2
   \le Cd^{29/6}(1+|\log d|)^N.
 \end{aligned}
\end{equation}

\subsubsection{Coefficients for the perturbation estimates}\label{res:profile-bounds}
The residual bounds control the forcing in the perturbation equations. For the weak-shock stability argument in Section~\ref{st:setting}, we now estimate the background coefficients: the Euler and planar shock compression provide the reference terms, while the wall and matching corrections must be controlled as coefficient errors.
In the Euler shell, the sound speed $c_E$ and the positive subsonic gap $\Delta_E$ are given by
\[
 c_E=\sqrt{\gamma R_g\widebar\theta},\qquad
 w_E=\xi-\widebar u,\qquad \Delta_E=c_E^2-w_E^2>0.
\]
The isentropic Euler equations~\eqref{match:EulerODE} give
\begin{equation}\label{st:eulerbase-ode}
 \widebar u'=-\frac{2c_E^2\widebar u}{\xi\Delta_E},\qquad
 \widebar\rho'=\frac{\widebar\rho w_E}{c_E^2}\widebar u',\qquad
 c_E'=\frac{(\gamma-1)w_E\widebar u'}{2c_E}.
\end{equation}
\begin{lemma}\label{st:eulerbase-weak}
As the shock strength $\delta=\rho_-/\rho_+-1\downarrow0$,
\begin{equation}\label{st:eulerbase-weak-limits}
 a\to0,\qquad \delta/a^3\to0,\qquad
 \|\widebar\rho-\rho_+\|_{L^\infty(a,\sigma)}+\|\widebar u\|_{L^\infty(a,\sigma)}\to0.
\end{equation}
For all sufficiently weak branches, uniformly in the strength,
\begin{equation}\label{st:eulerbase-weak-bounds}
 \begin{gathered}
 ca^3\le-\widebar u'\le C,\qquad \xi^2\widebar u\le a^3,\\
 \int_a^\sigma\xi\{(\widebar u')^2+(\widebar\rho')^2\}\,\dd\xi\le Ca^2,\qquad
 \int_a^\sigma(-\widebar u')\xi^4\,\dd\xi\le Ca^3.
 \end{gathered}
\end{equation}
For every fixed $K>0$, on $\sigma-K\delta\le\xi\le\sigma$,
\begin{equation}\label{st:eulerbase-collar}
 \widebar u\asymp\delta,\quad \Delta_E\asymp\delta,\quad
 -\widebar u'\asymp1,\quad w_E,\widebar\rho,c_E\asymp1,
\end{equation}
with constants that may depend on $K$ but not on $\delta$.
\end{lemma}
\begin{proof}
Normalize $\rho_+=c_+=1$. The jump relations and Proposition~\ref{mod:euler} give $\sigma\to1$, $u_-=\widebar u(\sigma)\asymp\delta$ and $a\to0$. Set $\Lambda=c_E^2/w_E^2-1$ on $(a,\sigma]$. At the shock,
\begin{equation}\label{st:eulerbase-endpoint}
 \Delta_E(\sigma)=\frac{(\gamma+1)\delta}
 {(1+\delta)(2-(\gamma-1)\delta)},\qquad
 \Lambda(\sigma)=\frac{c_E(\sigma)^2}{(\sigma-u_-)^2}-1
 =\frac{\gamma+1}{2}\delta.
\end{equation}
The constant Euler entropy is at least the upstream entropy and converges to it as $\delta\to0$. Hence $c_E^2/\widebar\rho^{\gamma-1}\ge1$ and this ratio tends to one. Since $\widebar\rho\ge1+\delta$, we have $c_E^2\ge1$.

Use the strictly monotone velocity $\widebar u$ as a coordinate. Equation~\eqref{st:eulerbase-ode} yields
\begin{equation}\label{st:eulerbase-Lambda}
 \partial_{\widebar u}(c_E^2)=(\gamma-1)w_E,\qquad
 \partial_{\widebar u}(\xi^2\widebar u)=\frac{\xi^2w_E^2}{c_E^2},\qquad
 \partial_{\widebar u}(\Lambda/\widebar u)=\frac{\gamma+1+3\Lambda}{\widebar u w_E}.
\end{equation}
The second identity and $\widebar u(a)=a$ give $\xi^2\widebar u\le a^3$. Thus $w_E\le\xi\le a^{3/2}\widebar u^{-1/2}$, and the first identity implies
\[
 0\le c_E(a)^2-c_E(\sigma)^2
 =(\gamma-1)\int_{u_-}^a w_E\,\dd\widebar u
 \le2(\gamma-1)a^2.
\]
Together with $0<\widebar u\le a$, this proves the uniform convergence of $c_E,\widebar\rho$ to one and of $\widebar u$ to zero.

To prove the stronger limit $\delta/a^3\to0$, fix $0<\xi_0<1$. If $\widebar u(\xi_0)/\delta$ were bounded along a sequence, then $w_E\ge\xi_0/2$ and $\Lambda$ would be uniformly bounded on $[\xi_0,\sigma]$. The last identity in~\eqref{st:eulerbase-Lambda} and~\eqref{st:eulerbase-endpoint} would give
\[
 \frac{\Lambda(\xi_0)}{\widebar u(\xi_0)}
 \le\frac{\Lambda(\sigma)}{u_-}
   +C\int_{u_-}^{\widebar u(\xi_0)}\frac{\dd\widebar u}{\widebar u}
 \le C.
\]
This contradicts $\Lambda(\xi_0)\to\xi_0^{-2}-1>0$. Consequently,
\[
 \frac{\widebar u(\xi_0)}\delta\to\infty,\qquad
 \frac{\delta}{a^3}\le\frac{\delta}{\xi_0^2\widebar u(\xi_0)}\to0.
\]

We next bound $-\widebar u'$. On $\xi\le1/2$, the inequalities $\Delta_E\ge1-\xi^2$ and $\widebar u\le\xi$ give $-\widebar u'\le C$. On $\xi\ge1/2$, the same conclusion follows from
\[
 -\widebar u'=\frac{2\widebar u}{\xi}+\frac{2}{\xi(\Lambda/\widebar u)},\qquad
 \frac{\Lambda}{\widebar u}\ge\frac{\Lambda(\sigma)}{u_-}\ge c.
\]
For the lower bound, integrate
\[
 \partial_\xi\log(\xi^2\widebar u)
 =-\frac{2w_E^2}{\xi\Delta_E}\ge-\frac{2\xi}{1-\xi^2},\qquad a\le\xi<1,
\]
and use the first identity in~\eqref{st:eulerbase-Lambda}, $c_E(\sigma)^2-1=O(\delta)$ and $\widebar u\ge u_-\asymp\delta$ to obtain
\[
 \widebar u\ge\frac{a^3(1-\xi^2)}{(1-a^2)\xi^2}\quad(\xi<1),\qquad
 \Delta_E\le1-\xi^2+C\widebar u.
\]
Substitution in $-\widebar u'=2c_E^2\widebar u/(\xi\Delta_E)$ yields $-\widebar u'\ge ca^3$ for $\xi<1$ and $-\widebar u'\ge c$ for $\xi\ge1$.

Integration by parts with $\widebar u\le\min(a,a^3/\xi^2)$ gives $\int_a^\sigma\xi(-\widebar u')\,\dd\xi\le2a^2$ and $\int_a^\sigma\xi^4(-\widebar u')\,\dd\xi\le Ca^3$. Since $|\widebar\rho'|\le C(-\widebar u')$ and $-\widebar u'\le C$, these prove~\eqref{st:eulerbase-weak-bounds}. Finally,
\[
 \Delta_E'=w_E\{(\gamma+1)\widebar u'-2\}.
\]
The uniform derivative bounds and the shock data $\Delta_E(\sigma),u_-\asymp\delta$ imply $\Delta_E,\widebar u\asymp\delta$ on each interval of width $K\delta$. There $w_E,\widebar\rho,c_E\asymp1$, so~\eqref{st:eulerbase-ode} also gives $-\widebar u'\asymp1$.
\end{proof}

The leading profile $Q_0$, with primitive components defined in Section~\ref{match:plane-subsection}, supplies the shock compression. Evaluating those components at the corrected coordinate $\zeta$ from~\eqref{res:actual-phase}, define
\[
 h_{\mathrm{sh}}(t,r)=-\frac{u_{\mathrm{sh}}'(\zeta)}{\nu},\qquad
 \Sigma_{\mathrm{sh}}(t,r)=c_v\log\theta_{\mathrm{sh}}(\zeta)-R_g\log\rho_{\mathrm{sh}}(\zeta).
\]
Write $U_{\mathrm{sh}}=u_{\mathrm{sh}}(\zeta)-u_-H_-(\zeta)$, with $H_-$ from~\eqref{res:actual-global} and the downstream polynomials $P_i^-$ from~\eqref{match:innertails}. In physical derivatives, the planar profiles are composed with $\zeta(t,r)$.
\begin{lemma}\label{res:shock-profile-bounds}
For sufficiently weak shocks,
\begin{equation}\label{st:actual-profile-tangent}
 0<h_{\mathrm{sh}}\le C\delta^2,\qquad
 |\partial_r h_{\mathrm{sh}}|+|\partial_r\Sigma_{\mathrm{sh}}|
 \le C\delta h_{\mathrm{sh}}.
\end{equation}
On each fixed such branch, for $i=1,2$ and every fixed $j\ge0$,
\begin{equation}\label{st:actual-matched-tail-ratio}
 \begin{aligned}
 |(Q_i-P_i^-)^{(j)}(z)|&\le C_{\mathrm{fix}}(1+|z|)^N|Q_0'(z)|,\qquad z<-L_0-1,\\
 |Q_i^{(j)}(z)|&\le C_{\mathrm{fix}}(1+|z|)^N|Q_0'(z)|,\qquad z>L_0.
 \end{aligned}
\end{equation}
The same bounds hold for $\partial_\sigma Q_0$, with $\partial_\sigma Q_-$ subtracted at the left end. For sufficiently large $r_0$,
\begin{equation}\label{res:shock-radial-moments}
 |U_{\mathrm{sh}}|\le C_{\mathrm{fix}}h_{\mathrm{sh}},\qquad
 \int_{r_b(t)}^\infty h_{\mathrm{sh}}(t,r)r^{-k}\,\dd r
 \le C\delta(r_b/a)^{-k},\qquad k=1,4.
\end{equation}
Here $C$ is independent of the strength; $C_{\mathrm{fix}},N$ and the radius threshold may depend on the fixed branch and derivative order.
\end{lemma}
\begin{proof}
With $\mathsf M=D\mathsf V$ from~\eqref{match:profile-jacobian}, differentiation of the profile equation gives $\mathbf Y_0''=\mathsf M \mathbf Y_0'$. Hence the slope $\ell_{\mathrm{sh}}=\theta_{\mathrm{sh}}'/u_{\mathrm{sh}}'$ satisfies
\[
 \ell_{\mathrm{sh}}'=\mathsf M_{21}+(\mathsf M_{22}-\mathsf M_{11})\ell_{\mathrm{sh}}-\mathsf M_{12}\ell_{\mathrm{sh}}^2.
\]
At zero strength its positive stationary slope is $\ell_0=(\gamma-1)\theta_+/c_+$, and the derivative of the right-hand side with respect to $\ell_{\mathrm{sh}}$ is strictly negative there. The coefficients differ from their limits by $O(\delta)$. Thus $[\ell_0-C\delta,\ell_0+C\delta]$ is invariant and contains the downstream unstable slope, giving
\[
 \ell_{\mathrm{sh}}=\ell_0+O(\delta),\qquad
 \left|\frac{u_{\mathrm{sh}}''}{u_{\mathrm{sh}}'}\right|
 =|\mathsf M_{11}+\mathsf M_{12}\ell_{\mathrm{sh}}|\le C\delta.
\]
The logarithmic derivative bound makes $-u_{\mathrm{sh}}'$ comparable on intervals of length $\delta^{-1}$. Since $\int_{\mathbb R}(-u_{\mathrm{sh}}')\,\dd z=u_-=O(\delta)$, it follows that $-u_{\mathrm{sh}}'\le C\delta^2$. Moreover,
\[
 \frac{\partial_r\Sigma_{\mathrm{sh}}}{\partial_r u_{\mathrm{sh}}}
 =\frac{c_v\ell_{\mathrm{sh}}}{\theta_{\mathrm{sh}}}-\frac{R_g}{\sigma-u_{\mathrm{sh}}}
 =O(\delta),
\]
which completes~\eqref{st:actual-profile-tangent}.

For the correction tails, hyperbolicity gives asymptotic eigendirections at both endpoints; see \cite[Theorem~3.1]{Sandstede2002}. The downstream coefficient in the unique unstable direction is nonzero. At the upstream node the fast eigenvector has components of opposite signs, whereas $u_{\mathrm{sh}}',\theta_{\mathrm{sh}}'<0$; thus the slow coefficient is nonzero. Consequently $|Q_0'|\asymp e^{\lambda_-z}$ as $z\to-\infty$ and $|Q_0'|\asymp e^{\lambda_+z}$ as $z\to\infty$, for the corresponding rates $\lambda_->0>\lambda_+$ on the fixed branch.
After subtraction of $P_i^-$, the forcing in~\eqref{match:inner1-integrated}, \eqref{match:inner2-integrated} is a polynomial times the same exponential, first for $Q_1$ and then for $Q_2$. Variation of constants, with the growing modes excluded by matching, proves~\eqref{st:actual-matched-tail-ratio}; resonance increases only the polynomial degree. Parameter differentiation of the profile equation gives the same bound for $\partial_\sigma Q_0$ after subtracting $\partial_\sigma Q_-$, and spatial differentiation gives the stated derivative bounds.

The same endpoint asymptotics compare the velocity tails with $h_{\mathrm{sh}}$, while positivity on the compact cutoff interval gives $|U_{\mathrm{sh}}|\le C_{\mathrm{fix}}h_{\mathrm{sh}}$. For the moments, put $\ell_p=r_b/a$. On $r\ge\sigma\ell_p/2$, use $r^{-k}\le C\ell_p^{-k}$ and $\int h_{\mathrm{sh}}\,\dd r\le u_-\le C\delta$. On the remaining interval, the exponential downstream tail gives
\[
 \int_{r_b}^{\sigma\ell_p/2}h_{\mathrm{sh}}r^{-k}\,\dd r
 \le C_{\mathrm{fix}}a^{-k}\ell_p^{-k}e^{-c_{\mathrm{fix}}\ell_p}.
\]
For the fixed branch, increasing $r_0$ makes $C_{\mathrm{fix}}a^{-k}e^{-c_{\mathrm{fix}}\ell_p}\le\delta$ for $k=1,4$, proving~\eqref{res:shock-radial-moments} with $C$ independent of the strength.
\end{proof}

These tails also allow the phase and matching errors to be absorbed into the planar compression: for fixed integers $n_1,n_2\ge0$ and $\varepsilon>0$, there is $d_*>0$ such that
\begin{equation}\label{st:actual-tail-splitting}
 C_{\mathrm{fix}}d(1+|\log d|)^{n_1}(1+|\zeta|)^{n_2}h_{\mathrm{sh}}
 \le\varepsilon h_{\mathrm{sh}}+C_{\mathrm{fix},\varepsilon}d^2,\qquad 0<d\le d_*.
\end{equation}
Indeed, on $|\zeta|\le C_{\mathrm{fix}}(1+|\log d|)$ the coefficient of $h_{\mathrm{sh}}$ tends to zero. Choose $C_{\mathrm{fix}}$ so that the complementary exponential tail, including its polynomial factors, is $O_{\mathrm{fix}}(d^3)$, and then decrease $d_*$.

Away from the shock, the remaining coefficients are controlled by the difference from the Euler state. Fix $a<\xi_1<\sigma$ and set
\[
 \Delta W=(\widetilde\rho-\widebar\rho,\widetilde u-\widebar u,
                 \widetilde\theta-\widebar\theta).
\]
In the next lemma all norms and integrals are over $r_b(t)\le r\le(r_b(t)/a)\xi_1$, $x=\xi-a$, and $\partial_t$ is taken at fixed physical $r$.
\begin{lemma}\label{res:wall-coefficients}
For sufficiently large $r_0$, there exist $C>0$ and an integer $N\ge0$, depending only on $\xi_1$ and the fixed branch, such that
\begin{equation}\label{st:actual-wall-symbols}
 \begin{aligned}
 |\partial_r^j\Delta W|&\le C(1+|\log d|)^N d^{1+j}(x+\sqrt d)^{-1/3-j},\qquad j=0,1,2,\\
 |\partial_t\partial_r\Delta W|&\le C(1+|\log d|)^N d^3(x+\sqrt d)^{-7/3}.
 \end{aligned}
\end{equation}
In particular,
\begin{equation}\label{st:actual-wall-norm-table}
 \begin{gathered}
 \|\Delta W\|_\infty^2\le C(1+|\log d|)^N d^{5/3},\qquad
 \|\partial_r\Delta W\|_\infty\le C(1+|\log d|)^N d^{4/3},\\
 \int r\bigl\{|\partial_r(\widetilde\rho^{-1}-\widebar\rho^{-1})|^2
               +|\widetilde\rho\partial_r\widetilde{\mathfrak s}|^2\bigr\}\,\dd r
 \le C(1+|\log d|)^N(d^{7/6}+d^2),\\
 \left(\int r|\partial_t\partial_r(\widetilde\rho^{-1}-\widebar\rho^{-1})|^2\,\dd r\right)^{1/2}
 \le C(1+|\log d|)^N(d^{13/12}+d^2),\\
 \int r|\mathfrak T_\Theta|^2\,\dd r
 \le C(1+|\log d|)^N(d^{13/6}+d^2).
 \end{gathered}
\end{equation}
The bounds are uniform in $t\ge0$ and all larger $r_0$.
\end{lemma}
\begin{proof}
For the difference $\Delta f(t,r)$ of a smooth scalar state function evaluated at the approximate and Euler states, write $\Delta f^\sharp(d,x)=\Delta f(\nu/d-r_0/a,\nu(a+x)/d)$. The profile expansions and Lemma~\ref{res:profile-tail} give
\begin{equation}\label{st:wall-time-symbol-audit}
 |\partial_x^j(d\partial_d)^\ell \Delta f^\sharp|
 \le C(1+|\log d|)^N d(x+\sqrt d)^{-1/3-j},
 \qquad j\ge0,\quad j+\ell\le2,\quad 0\le\ell\le1.
\end{equation}
Here $d$ derivatives fix $x$. On $x\le2\sqrt d$, this follows from the thermal orders $q\ge5/6$ and
\[
 d\partial_d\{d^qf(\eta,L)\}
 =d^q(q+\partial_L-\tfrac12\eta\partial_\eta)f.
\]
In the overlap use the matched tails and $d^2x^{-7/3}\le dx^{-1/3}$. The cutoffs and higher-order boundary corrections preserve the bounds. Outside the wall collar the differences are regular $O(d)$; the shock tails are exponentially small since $\xi\le\xi_1<\sigma$. Smooth state functions obey the same estimates by the chain rule.

The passage to physical derivatives is given by
\begin{equation}\label{st:wall-time-chain-audit}
 \partial_r\Delta f=\frac d\nu\partial_x\Delta f^\sharp,\quad
 \partial_t\Delta f=-\frac d\nu(d\partial_d+\xi\partial_x)\Delta f^\sharp,\quad
 \partial_t\partial_r\Delta f=-\frac{d^2}{\nu^2}\{(1+d\partial_d)\partial_x\Delta f^\sharp+\xi\partial_x^2\Delta f^\sharp\}.
\end{equation}
Thus~\eqref{st:wall-time-symbol-audit} gives~\eqref{st:actual-wall-symbols} and the two $L^\infty$ bounds. In particular, the mixed derivative retains the wall-translation term $a\partial_x^2\Delta f^\sharp$. For material derivatives, the exact piston velocity and bounded $\xi$ derivative imply $|\widetilde u-\xi|\le Cx$, so
\[
 |\partial_t^{[\widetilde u]}\Delta f|\le C(1+|\log d|)^N d^2(x+\sqrt d)^{-1/3},\qquad
 |\partial_t^{[\widetilde u]}\partial_r\Delta f|\le C(1+|\log d|)^N d^3(x+\sqrt d)^{-4/3}.
\]

For the weighted bounds, use $r\,\dd r=\nu^2d^{-2}\xi\,\dd\xi$ and $\int_0^{2\delta_0}(x+\sqrt d)^{-p}\,\dd x\le C_pd^{(1-p)/2}$ for $p>1$. For $\Delta f=\widetilde\rho^{-1}-\widebar\rho^{-1}$, the choices $p=8/3$ and $p=14/3$ in the physical derivative bounds yield
\begin{equation}\label{st:wall-time-integrated-audit}
 \int r|\partial_r\Delta f|^2\,\dd r
 \le C(1+|\log d|)^Nd^{7/6},\qquad
 \int r|\partial_t\partial_r\Delta f|^2\,\dd r
 \le C(1+|\log d|)^Nd^{13/6}.
\end{equation}
The regular-shell contributions have higher orders and are included in these bounds. Applying the first estimate to the entropy difference gives the same spatial bound, since the Euler entropy is constant and $\widetilde\rho$ is bounded. This proves the spatial and mixed-time coefficient bounds in~\eqref{st:actual-wall-norm-table}; the same calculation applies to velocity-gradient differences and smooth multipliers.

Finally, using the radial scalar Laplacian $\mathcal L_0=\partial_r^2+2r^{-1}\partial_r$ from Section~\ref{res:section}, the approximate temperature equation gives
\begin{equation}\label{st:wall-Etheta-exact-audit}
 \mathfrak T_\Theta
 =\frac{\kappa\mathcal L_0\widetilde\theta+\Phi(\widetilde u)+F_T}
        {\widetilde\rho c_v}.
\end{equation}
In the squared $r\,\dd r$ norm, the Euler and viscous-heating terms contribute $O(d^2)$, while~\eqref{st:wall-time-symbol-audit} gives $O(d^{13/6}(1+|\log d|)^N)$ for the thermal correction. The forcing is of higher order by~\eqref{st:high-residual-integrable}. These prove the last bound in~\eqref{st:actual-wall-norm-table}. Differentiated heat coefficients obey the same estimates, by the chain rule and the preceding first- and second-derivative bounds.
\end{proof}

For the acceleration, the exact wall velocity supplies an additional factor of $x$ and yields a sharper estimate.
\begin{lemma}\label{res:acceleration-coefficients}
On the same fixed interval $a\le\xi\le\xi_1<\sigma$, let $e_u(t,r)=\widetilde u(t,r)-\widebar u(t,r)$ and write $e_u^\sharp(d,x)=e_u(\nu/d-r_0/a,\nu(a+x)/d)$. Write $\mathcal A=\partial_t^{[\widetilde u]}\widetilde u$ and $\mathcal A_E=\partial_t^{[\widebar u]}\widebar u$ for the material accelerations of the approximate and Euler velocities. Then
\begin{equation}\label{st:velocity-symbol-acceleration-audit}
 \begin{aligned}
 |e_u^\sharp|+|d\partial_de_u^\sharp|
 &\le C(1+|\log d|)^N x\{d+d^2(x+\sqrt d)^{-7/3}\},\\
 |\partial_xe_u^\sharp|
 &\le C(1+|\log d|)^N\{d+d^2(x+\sqrt d)^{-7/3}\},
 \end{aligned}
\end{equation}
with the same constant dependence as in Lemma~\ref{res:wall-coefficients}, and
\begin{equation}\label{st:acceleration-wall-bound-audit}
 |\mathcal A-\mathcal A_E|\le C(1+|\log d|)^N\{d^2x+d^3x(x+\sqrt d)^{-7/3}\},\quad
 \|\mathcal A-\mathcal A_E\|_\infty\le C(1+|\log d|)^Nd^2.
\end{equation}
\end{lemma}
\begin{proof}
The leading thermal velocity $d^{4/3}(k_a/c_p)\mathcal S_{5/6}'(\eta)$ from~\eqref{simple:velocity-recovery} has derivative tail $O(d^2x^{-7/3})$, and $v_1(a)=0$ makes the analytic first correction $O(dx)$. The regular constant and fast layer cancel at the wall; all remaining nonanalytic, smoothing and boundary terms have higher order. Integrating from the wall for $x\le\sqrt d$, and using the matched tails for $x\ge\sqrt d$, proves~\eqref{st:velocity-symbol-acceleration-audit}, also after $d\partial_d$.

The fixed-$r$ chain rule gives the exact identity
\begin{equation}\label{st:acceleration-difference-exact-audit}
 \mathcal A-\mathcal A_E
 =\frac d\nu\bigl\{-d\partial_de_u^\sharp
   +(\widebar u-\xi)\partial_xe_u^\sharp
   +e_u^\sharp{\widebar u}'
   +e_u^\sharp\partial_xe_u^\sharp\bigr\}.
\end{equation}
Since $\widebar u-\xi=O(x)$, the first three terms obey~\eqref{st:acceleration-wall-bound-audit}; the last is smaller because $\|\partial_xe_u^\sharp\|_\infty\to0$ as $d\to0$. Moreover, $\sup_{x\ge0}x(x+\sqrt d)^{-7/3}\le Cd^{-2/3}$, so its singular contribution to the acceleration is $O(d^{7/3})$. Since $d^{1/3}(1+|\log d|)^N$ is bounded, this gives the stated $L^\infty$ estimate. Moreover,
\begin{equation}\label{st:acceleration-wall-kernel-audit}
 \int\frac{|\mathcal A-\mathcal A_E|^2}{r}\,\dd r
 =\int_a^{\xi_1}\frac{|\mathcal A-\mathcal A_E|^2}{\xi}\,\dd\xi
 \le C(1+|L|)^N(d^4+d^{31/6}).
\end{equation}
The regular shell contributes $O(d^4)$; the shock tails on this interval are smaller than any fixed power of $d$.
\end{proof}

Combining the wall and shock bounds gives the weighted estimates for geometric velocity and acceleration errors across the full domain.
\begin{lemma}\label{res:shock-coefficient-moments}
Write $H_-=H_-(\zeta)$, evaluate the planar profiles at $\zeta$, and set
\begin{equation*}
 \mathcal A_{\mathrm{sh}}=(u_{\mathrm{sh}}-\sigma)\partial_ru_{\mathrm{sh}},\qquad
 e_J=\widetilde u-u_{\mathrm{sh}}-H_-(\widebar u-u_-).
\end{equation*}
Products with $H_-$ use the downstream Euler state and are zero where $H_-=0$. On each fixed weak branch, for sufficiently large $r_0$,
\begin{equation}\label{res:shock-coefficient-moment-bounds}
 \begin{aligned}
 &\left(\int_{r_b}^\infty\frac{|\partial_re_J+(\partial_rH_-)(\widebar u-u_-)-e_J/r|^2}{r}\,\dd r\right)^{1/2}
 +\left(\int_{r_b}^\infty\frac{|\mathcal A-H_-\mathcal A_E-\mathcal A_{\mathrm{sh}}|^2}{r}\,\dd r\right)^{1/2}\\
 &\hspace{25mm}\le C(1+|\log d|)^N(d^{3/2}+d^{19/12}+d^2).
 \end{aligned}
\end{equation}
\end{lemma}
\begin{proof}
On a fixed interval $a\le\xi\le\xi_1<\sigma$, the planar tails are exponentially small. The extra factor $r^{-1}=O(d)$ in the first coefficient converts the spatial bound~\eqref{st:actual-wall-norm-table} into $O(d^{19/12}(1+|\log d|)^N)$. The term $e_J/r^2$ is $O(d^2(1+|\log d|)^N)$ in this norm by~\eqref{st:actual-wall-symbols}, since $\int_0^{2\delta_0}(x+\sqrt d)^{-2/3}\,\dd x\le C$. Equation~\eqref{st:acceleration-wall-kernel-audit} gives $O(d^2(1+|\log d|)^N)$ for the acceleration coefficient. The regular shell has the same $O(d^2)$ bound.

In the shock region, the composite formula~\eqref{res:actual-global} and the relative tails~\eqref{st:actual-matched-tail-ratio} leave, after subtraction of the Euler and principal planar parts, coefficient differences bounded by $Cd(1+|\log d|)^N(1+|\zeta|)^Nh_{\mathrm{sh}}$, together with the regular-shell terms just estimated. The phase-speed term $d^2b_{\mathrm{ph}}\partial_ru_{\mathrm{sh}}$ is higher order. Since $r^{-1}\le r_b^{-1}=d/(a\nu)$ and $h_{\mathrm{sh}}$ has finite exponential moments, these coefficient differences are $O(d^{3/2}(1+|\log d|)^N)$ in the stated weighted norm. On the compact matching interval, $\widebar u-u_-=O(d(1+|\log d|)^N)$, $r\asymp d^{-1}$ and the physical length is bounded, giving the same order for $(\partial_rH_-)(\widebar u-u_-)$. The other compact matching terms obey the same bound by~\eqref{res:shock-overlap-difference}. Combining these estimates proves the claim.
\end{proof}

\subsubsection{Comparison with the Euler shock}\label{res:euler-comparison}
The stability theorem compares the NSF solution with the smooth viscous approximation $\widetilde Q$. Here we compare $\widetilde Q$ with the Euler profile $\widebar Q$. Under $\xi=ar/r_b(t)$, the fixed physical shock width becomes a similarity width of order $d(t)$, and the approximation converges to the Euler flow in finite $L^p$ norms on this scale.
\begin{lemma}\label{mod:euler-approximation}
For $\Delta Q=\widetilde Q-\widebar Q$ and every $1\le p<\infty$,
\begin{equation}\label{mod:euler-approximation-similarity}
 \left(\int_a^\infty
   \bigl|\Delta Q(t,r_b(t)\xi/a)\bigr|^p(1+\xi^2)\,\dd\xi\right)^{1/p}
 \le C_p d(t)^{1/p}.
\end{equation}
Changing variables $r=r_b(t)\xi/a$ gives the equivalent physical-coordinate bounds
\[
 \|\Delta Q(t,\cdot)\|_{L^p(\dd r)}\le C_p,\qquad
 \|\Delta Q(t,\cdot)\|_{L^p(r^2\,\dd r)}\le C_p r_b(t)^{2/p}.
\]
The constants are independent of $t\ge0$ and $r_0\ge r_*$. Moreover,
\[
 \liminf_{d(t)\to0}\|\Delta Q(t,\cdot)\|_{L^p(\dd r)}>0,\qquad
 \|\Delta Q(t,\cdot)\|_\infty\ge\tfrac12|Q_--Q_+|.
\]
\end{lemma}
\begin{proof}
Recall $\Delta Q=\widetilde Q-\widebar Q$. On the downstream shell, the first outer correction has size $O(1+x^{-1/3})$ and contains no logarithms. The second has size $O((1+x^{-7/3})(1+|L|)^N)$ for $x\ge\sqrt d$, by~\eqref{match:Frobeniusforms}. For $2\sqrt d\le x\le2\delta_0$,~\eqref{res:tail-derivative} bounds each nonzero wall remainder by $Cd^3 x^{2q-6}(1+|L|)^N$ with $q\ge5/6$. Since $x$ is bounded and $d\le x^2$, these remainders are bounded by $Cd^2 x^{-7/3}(1+|L|)^N$. On $x\le2\sqrt d$, the correction to the Euler state is $O(d^{5/6})$ by~\eqref{simple:entropy-synthesis} and the velocity and pressure recovery formulas. The smoothing and boundary corrections~\eqref{res:high-jet-amplitude}, \eqref{res:exact-wall-lift} are of higher order on their supports. The change to conservative variables has bounded derivatives on the range of the profiles.

By~\eqref{match:logphase}, $|\tilde r_s(t)-\bar r_s(t)|\le C\nu$. Hence the exponential tails in~\eqref{match:innertails} and the composite formula~\eqref{res:actual-global} give
\begin{equation}\label{res:euler-global-difference}
 |\Delta Q(t,r)|\le C e^{-c|\xi-\sigma|/d}
 +C\mathbf1_{\{a\le\xi<\sigma\}}
 \left(\frac{d}{(x+\sqrt d)^{1/3}}
       +\frac{d^2(1+|L|)^N}{(x+\sqrt d)^{7/3}}\right).
\end{equation}
For both weights $1$ and $\xi^2$, integration of~\eqref{res:euler-global-difference} gives an $O(d)$ similarity $L^1$ error: the wall terms contribute $O(d)+O(d^{4/3}(1+|L|)^N)$ and the exponential contributes $O(d)$. Uniform boundedness of the states then gives~\eqref{mod:euler-approximation-similarity} by $L^1$--$L^\infty$ interpolation. The change of variables $r=(r_b/a)\xi$, with $r_bd=a\nu$, yields the two physical-coordinate bounds.

For the lower bound in physical coordinates, use $z=(r-\bar r_s(t))/\nu-\beta_{\mathrm{ph}}$. As $d\to0$, on bounded $z$ intervals the approximation tends to $Q_0(z)$, while the Euler state tends almost everywhere to the step from $Q_-$ to $Q_+$ at $z=-\beta_{\mathrm{ph}}$. Choose a fixed bounded interval on which the continuous profile differs from this step on a set of positive measure. Dominated convergence on this interval, with $\dd r=\nu\,\dd z$, gives $\liminf_{d\to0}\|\Delta Q(t,\cdot)\|_{L^p(\dd r)}>0$. At every time the two Euler traces also give $\|\Delta Q(t,\cdot)\|_\infty\ge |Q_--Q_+|/2$.
\end{proof}

\section{Weighted antiderivative estimates}\label{st:setting}
We derive the linear energy estimate from the perturbation equations, retaining the compression and thermal terms needed to control the conservative primitives. The nonlinear estimates are given in Section~\ref{st:nonlinear-section}.

\subsection{Perturbation equations and conservative primitives}\label{st:energy-identities}
We first record the exact identities for positive strong solutions in~\eqref{st:global-strong-class} satisfying the piston conditions.
Write $\beta=\operatorname{div}_r\widetilde u$ and $\pi=p-\widetilde p=\Rg(\widetilde\theta q+\rho\vartheta)$.
Subtracting~\eqref{st:background} from the NSF equations gives
\begin{equation}\label{st:physical}
 \begin{aligned}
 \partial_t^{[u]} q+\rho\operatorname{div}_r v&=-M-v\partial_r \widetilde\rho -q\beta,\\
 \rho \partial_t^{[u]} v-\nu\mathcal Lv+\partial_r \pi &=f,\\
 \rho\cv \partial_t^{[u]} \vartheta-\kappa\mathcal L_0\vartheta+p\operatorname{div}_r v&=f_\vartheta,
 \end{aligned}
\end{equation}
with $v(t,\rb)=(\partial_r \vartheta) (t,\rb)=0$ and
\begin{equation}\label{st:fg}
 \begin{aligned}
 f&=-F_m-q\partial_t^{[\widetilde u]} \widetilde u-\rho v\partial_r \widetilde u,\\
 f_\vartheta&=-F_T-\cv q\partial_t^{[\widetilde u]} \widetilde\theta-\rho\cv v\partial_r \widetilde\theta
       -\pi\beta+\Phi(\widetilde u+v)-\Phi(\widetilde u).
 \end{aligned}
\end{equation}
The heating term separates into its linear part and $\Phi(v)$,
\begin{equation}\label{st:heating}
 \Phi(\widetilde u+v)-\Phi(\widetilde u)
=2\nu(\partial_r \widetilde u) \partial_r v
 +\frac{4\lambda}{r}(\widetilde u \partial_r v +(\partial_r \widetilde u) v)
 +\frac{8(\mu+\lambda)}{r^2}\widetilde u v+\Phi(v).
\end{equation}

Write $\varrho=\rho/\widetilde\rho$, $\ell_\theta=\log(\theta/\widetilde\theta)$ and $e_{\mathrm{rel}}=\rho v^2/2+\mathscr H$, where
\begin{equation}\label{st:relative-density}
 \mathscr H=\cv\rho\widetilde\theta(e^{\ell_\theta}-1-\ell_\theta)
       +\Rg\widetilde\rho\widetilde\theta(\varrho\log\varrho-\varrho+1).
\end{equation}
The physical relative energy is
\begin{equation}\label{st:physical-energy}
 \mathscr E_{\mathrm{phys}}=\int_{r_b(t)}^\infty e_{\mathrm{rel}}r^2\,\dd r.
\end{equation}
For its balance, set $A_\theta=\varrho\ell_\theta-(\gamma-1)(\varrho\log\varrho-\varrho+1)$.
\begin{lemma}\label{st:relative-identity}
For positive strong solutions in the class~\eqref{st:global-strong-class} satisfying the piston conditions, the following identity holds in integrated form:
\begin{equation}\label{st:relative-law}
 \partial_t \int_{\rb}^\infty e_{\mathrm{rel}} r^2\,\dd r
 +\int_{\rb}^\infty\!\left[\nu((\partial_r v)^2+2v^2/r^2)
                    +\kappa\widetilde\theta(\partial_r \ell_{\theta})^2\right]r^2\,\dd r
=\int_{\rb}^\infty(\mathscr Q_1+\mathscr Q_2+\mathscr S)r^2\,\dd r,
\end{equation}
where
\begin{equation}\label{st:relative-sources}
 \begin{aligned}
 \mathscr Q_1={}&-\rho(\partial_r \widetilde u)v^2-(\gamma-1)\mathscr H\beta
   -\rho(\cv\ell_\theta-\Rg\log\varrho)v\partial_r\widetilde\theta-\nu(q/\widetilde\rho)v\mathcal L\widetilde u,\\
 \mathscr Q_2={}&(1-e^{-\ell_\theta})[\Phi(\widetilde u+v)-\Phi(\widetilde u)]
   +(1-e^{-\ell_\theta}-A_\theta)\Phi(\widetilde u)
   +\kappa(\ell_\theta-A_\theta)\mathcal L_0\widetilde\theta,\\
 \mathscr S={}&-(\rho/\widetilde\rho)vF_m-A_\theta F_T
                   -\Rg\widetilde\theta(q/\widetilde\rho)M.
 \end{aligned}
\end{equation}
\end{lemma}
\begin{proof}
Apply $\partial_t(\rho f)+\operatorname{div}_r(\rho u f)=\rho\partial_t^{[u]}f$ to $f=e_{\mathrm{rel}}/\rho$ and use~\eqref{st:physical}. The relation $e^{-\ell_\theta}\partial_r\theta-\partial_r\widetilde\theta=\widetilde\theta\partial_r\ell_\theta$ gives the thermal square, while integration by parts in the radial viscous term gives $\nu((\partial_rv)^2+2v^2/r^2)$. The remaining terms are~\eqref{st:relative-sources}, and the local energy flux is
\[
 \mathscr F_{\mathrm{rel}}=u e_{\mathrm{rel}}+v\pi-\nu v\partial_rv
 -\kappa(1-e^{-\ell_\theta})\partial_r\theta
 +\kappa\ell_\theta\partial_r\widetilde\theta.
\]
At the moving piston,
\[
 r_b(t)^2(\mathscr F_{\mathrm{rel}}-a e_{\mathrm{rel}})(t,r_b(t))=0
\]
because $u=a$, $v=0$ and $\partial_r\theta=\partial_r\widetilde\theta=0$. Spatial integration proves~\eqref{st:relative-law}; truncation and time averaging give the identity for strong solutions.
\end{proof}
On a fixed positive state neighborhood, $\mathscr E_{\mathrm{phys}}\asymp\|U\|_w^2$. The factors $\ell_\theta-A_\theta$ and $1-e^{-\ell_\theta}-A_\theta$ in~\eqref{st:relative-sources} vanish to second order at $U=0$.

The gradient dissipation in~\eqref{st:relative-law} is supplemented below by estimates of the conservative primitives~\eqref{st:raw}. Their equations retain the stress exerted by the moving piston. Set
\begin{equation}\label{st:primitive-flux}
 \begin{aligned}
 \mathcal F_{\mathrm{kin}}&=\rho u^2-\widetilde\rho\widetilde u^2,\qquad
 H=u(E+p)-\widetilde u(\widetilde E+\widetilde p),\\
 \mathfrak t(w)&=\nu \partial_r w +2\lambda w/r,\qquad
 \mathcal W=\kappa\partial_r \vartheta +u\mathfrak t(u)-\widetilde u\mathfrak t(\widetilde u).
 \end{aligned}
\end{equation}
At each finite $r$, integrate the conservative perturbation equations over $[r_b(t),r]$, retaining the contribution from the moving lower endpoint. This gives
\begin{equation}\label{st:primitive-evolution}
 \begin{aligned}
 \partial_t \phi &=-j-\mathcal P M,\\
 \partial_t \psi &=-\mathcal F_{\mathrm{kin}}-\pi+\nu \partial_r v +2\mathcal P(\pi/r-\nu v/r^2)
                   +\rb^2\mathfrak f_p/r^2-\mathcal P\mathcal R_m,\\
 \partial_t \omega &=-H+\mathcal W+a\rb^2\mathfrak f_p/r^2-\mathcal P\mathcal R_E,
 \end{aligned}
\end{equation}
where $\mathfrak f_p=(\pi-\nu\partial_rv)(t,r_b(t))$. Here the wall identities are $j=aq$, $\mathcal F_{\mathrm{kin}}=a^2q$, $H=a(\mathfrak e+\pi)$ and $\mathcal W=a\nu\partial_rv$; integration of $\partial_r\pi$ and $\mathcal Lv$ supplies the two curvature terms.

These equations preserve the initial primitive condition on every finite interval of existence. Indeed, let $U\in C([t_0,t_1];H_w^2)$ and $(\phi,\psi,\omega)(t_0)\in L_w^2$. The fluxes in~\eqref{st:primitive-flux} belong to $C_tH_w^2$, except for $\mathcal W\in C_tH_w^1$. The wall stress is continuous by the radial Sobolev inequality
\begin{equation}
 |f(t,r)|^2\le 2r^{-2}\|f(t,\cdot)\|_w\,\|\partial_r f(t,\cdot)\|_w
 \qquad(r\ge r_b(t)),
 \label{st:closure-weighted-sobolev}
\end{equation}
and $\|r_b(t)^2/r^2\|_w=r_b(t)^{3/2}$. The integral terms are controlled by~\eqref{res:two-primitive-inequalities} and the Hardy and kernel bounds
\[
 \|\mathcal P(f/r)\|_w\le2\|f\|_w,\qquad
 \|\mathcal P(cf)\|_w\le\left(\int_{r_b(t)}^\infty y|c(y)|^2\,\dd y\right)^{1/2}\|f\|_w.
\]
The smooth residuals have uniform exponential tails on $[t_0,t_1]$, so their moment norms are continuous after pullback to $y=r-r_b(t)$. Thus all three right-hand sides of~\eqref{st:primitive-evolution} lie in $C_tL_w^2$.

At fixed $y$, integrating the equation for $r(\phi,\psi,\omega)$ with the nonnegative coefficient $a/r$ gives
\begin{equation}\label{st:primitive-propagation}
 \|(\phi,\psi,\omega)(t)\|_w
 \le\|(\phi,\psi,\omega)(t_0)\|_w
 +\int_{t_0}^t\|(\partial_t(\phi,\psi,\omega)+a(q,j,\mathfrak e))(\tau)\|_w\,\dd\tau.
\end{equation}
The time derivative on the right is the explicit expression~\eqref{st:primitive-evolution}, defined locally before any global primitive bound is used. Its continuous forcing gives $(\phi,\psi,\omega)\in C([t_0,t_1];L_w^2)$. Differentiating $\partial_r\mathcal Pf=f-2\mathcal Pf/r$ twice then gives $C_tH_w^3$ regularity; the same identity applied to~\eqref{st:primitive-evolution} gives $\partial_t^{[a]}(\phi,\psi,\omega)\in C_tH_w^1$.

\subsection{Corrected variables, energy and coercivity}\label{st:low-variables}
We now construct the energy used to estimate the primitive equations. The operator $\mathcal T$ converts radial divergence into an ordinary derivative; the corresponding momentum and thermal primitives are
\begin{equation}\label{st:corrected-variables}
 \begin{aligned}
 Z_m&=\psi-\widetilde u\phi,\qquad B=\mathcal TZ_m,\qquad
 (\mathcal Tf)(t,r)=f(t,r)-2\int_r^\infty f(t,y)y^{-1}\,\dd y,\\
 F&=\omega-\widetilde u\psi+(\widetilde u^2/2-\cv\widetilde\theta)\phi
          +\mathcal P((\partial_r \widetilde u) Z_m-\beta B).
 \end{aligned}
\end{equation}
These choices give
\begin{equation}\label{st:nonlinear-recovery}
 \partial_r B=\rho v-(\partial_r \widetilde u) \phi,\qquad
 \operatorname{div}_r F=\rho\cv\vartheta+\rho v^2/2-\beta B-\cv(\partial_r \widetilde\theta) \phi,
\end{equation}
and the bounded transformation
\begin{equation}\label{st:primitive-forward}
 \|\phi,B,F\|_w\le C\|\phi,\psi,\omega\|_w.
\end{equation}
The derivative identities recover velocity and temperature, while~\eqref{st:primitive-forward} transfers the initial primitive bound to $(\phi,B,F)$. Both follow from the calculation in Lemma~\ref{st:low-positive-verified}.

To separate the linear energy estimate from the nonlinear fluxes, we introduce the linearized velocity $V$, temperature $T$ and entropy $s$. We define these variables, the linearized pressure $p_L$ and the corrected pressure primitive $\Pi$ by
\begin{equation*}
 \begin{aligned}
 \widetilde\rho V&=j-\widetilde u q,&
 \widetilde\rho\cv T&=\mathfrak e-\widetilde u j+(\widetilde u^2/2-\cv\widetilde\theta)q,\\
 s&=\cv T/\widetilde\theta-\Rg q/\widetilde\rho,&
 p_L&=\Rg(\widetilde\theta q+\widetilde\rho T),\qquad
 \Pi=\Rg\widetilde\theta\phi+(\gamma-1)F.
 \end{aligned}
\end{equation*}
These expressions are linear in the conservative perturbations $(q,j,\mathfrak e)$. For the actual physical perturbation they give the exact identities
\begin{equation}\label{st:linear-physical-variables}
 V=\frac{\rho}{\widetilde\rho}v,\qquad
 T=\frac{\rho}{\widetilde\rho}\left(\vartheta+\frac{v^2}{2\cv}\right).
\end{equation}
Thus $V-v$ and $T-\vartheta$ are nonlinear terms, which we estimate in Section~\ref{st:nonlinear-section}. We use $s$ for the linearized entropy and $\mathfrak s$ for the specific entropy of the gas. We next correct the entropy primitive and then the acoustic velocity. These corrections are used in the rear shell and turned off before the shock. Fix a small collar constant $c_*>0$ and nonincreasing cutoffs $\chi_v(\xi),\chi(\xi)$ decreasing from one to zero on
\[
 [\sigma-4c_*\delta,\sigma-3c_*\delta],\qquad
 [\sigma-2c_*\delta,\sigma-c_*\delta],
\]
respectively. Their physical transition intervals are denoted by $I_{\chi_v},I_\chi$; the acoustic cutoff vanishes before the entropy cutoff changes.

\begin{subequations}\label{st:low-transform-explicit}
The natural entropy combination and its background coefficient term are
\begin{equation}
 \mathcal S=F/\widetilde\theta-R_g\phi,\qquad
 G=\frac{\beta B}{\widetilde\theta}
   +\frac{(\partial_r\widetilde\theta)F}{\widetilde\theta^2}
   +\frac{c_v(\partial_r\widetilde\theta)\phi}{\widetilde\theta}.
\end{equation}
The recovery identities give $\operatorname{div}_r\mathcal S=\widetilde\rho s-G$. To obtain the entropy source $\widetilde\rho s$ without this extra term where $\chi=1$, set
\begin{equation}\label{st:entropy-correction-recovery}
 S_\chi=-\mathcal P(\chi G),\qquad
 K_\chi=\mathcal S-S_\chi,\qquad
 \operatorname{div}_rK_\chi=\widetilde\rho s-(1-\chi)G.
\end{equation}
For the acoustic variables put $\widetilde c^2=\gamma R_g\widetilde\theta$ and
\begin{equation}
 \Phi_\chi=\phi+K_\chi/c_p,\qquad
 X_\chi=\Phi_\chi/\widetilde\rho,\qquad V_B=B/\widetilde\rho.
\end{equation}
This combination gives $\Pi=\widetilde c^2\Phi_\chi+(\gamma-1)\widetilde\theta S_\chi$, separating the acoustic pressure contribution from the entropy correction. The momentum equation also contains upper integrals from spherical geometry. Their leading Euler contribution where $\chi_v=1$ is removed by
\begin{equation}
 \mathcal V_{\chi_v}=\mathcal I\!\left\{\chi_v\left(
    \frac{(\partial_r\widetilde\rho)B}{\widetilde\rho^2}
    +(\partial_r\widetilde u)X_\chi\right)\right\},\qquad
 Y_{\chi_v}=V_B-\mathcal V_{\chi_v}.
\end{equation}
\end{subequations}
The cancellation and the terms produced by the acoustic cutoff are derived in~\eqref{st:eulerbase-corrected-system}. All quantities in~\eqref{st:low-transform-explicit} are determined by $(\phi,B,F)$ and the background; their role is to construct a coercive energy for the original perturbation.

For the linear equations, $\mathscr E_{\mathrm{phys}}$ denotes the quadratic part of~\eqref{st:physical-energy}:
\[
 \mathscr E_{\mathrm{phys}}=\frac12\int_{r_b(t)}^\infty
 \left(\widetilde\rho V^2+\frac{R_g\widetilde\theta}{\widetilde\rho}q^2
       +\frac{c_v\widetilde\rho}{\widetilde\theta}T^2\right)r^2\,\dd r.
\]
Integrals without limits below are over $r_b(t)<r<\infty$. For a positive bounded weight $g$, $0<\vartheta_*<1$, an entropy multiplier $m_s>1$ and a physical multiplier $A_*>0$, set
\begin{equation}
 \mathscr E_{\mathrm{ac}}=\frac{\gamma R_g}{2}\int_{\rb}^\infty g
 \left\{{\widetilde{\rho}}X_\chi^2+\frac {\widetilde{\rho}}{\widetilde c^2}
 [\vartheta_* V_B^2+(1-\vartheta_*)Y_{\chi_v}^2]\right\}r^2\,\dd r.
 \label{st:ac-full-functional}
\end{equation}
The full low-order energy is
\begin{equation}
 \mathscr E_0=\mathscr E_{\mathrm{ac}}
 +\frac{m_s}{2}\int_{\rb}^\infty\frac{gK_\chi^2}{{\widetilde{\rho}}c_p}r^2\,\dd r
 -\int_{\rb}^\infty c_{\mathrm{th}}B\operatorname{div}_r K_\chi\,r^2\,\dd r
 +A_*\mathscr E_{\mathrm{phys}},\qquad
 c_{\mathrm{th}}=\frac{g\kappa(m_s-1)}{{\widetilde{\rho}}^2c_p^2{\widetilde{\theta}}}.
 \label{st:low-full-functional}
\end{equation}
For the quadratic energy, the acoustic and entropy squares control the corrected primitives, while the physical term controls $(q,V,T)$. The thermal cross term is chosen to cancel a mixed temperature--entropy term and produce entropy dissipation; Lemma~\ref{st:thermal-dissipation} gives that calculation. Lemma~\ref{st:low-positive-verified} below shows that the cross term preserves coercivity.

The primitive equations provide zeroth-order viscous and thermal control, while the physical relative energy supplies gradient control. Accordingly, the linear physical dissipation is
\begin{equation}\label{st:physical-dissipation}
 \mathscr D_{\mathrm{phys}}=\nu\|V\|_w^2+\kappa\|T,s\|_w^2
       +A_*\{\nu\|\partial_r V,V/r\|_w^2+\kappa\|\partial_r T \|_w^2\}.
\end{equation}
Using the Euler coefficients in~\eqref{st:eulerbase-ode}, define
\begin{equation}
 H_{\mathrm{Sch}}=\frac{(3\gamma+1)w_E^2}{6c_E^2}
 +\left(1-\frac{\widebar u}{\xi\widebar u'}\right)\frac{a^3}{3\xi^3}.
 \label{st:eulerbase-Schur-weight}
\end{equation}
Take the physical collar
\begin{equation*}
 I_{\mathrm{col}}(t)=\left[\frac{r_b(t)}a(\sigma-4c_*\delta),
                         \frac{r_b(t)}a\sigma\right],
 \qquad Z=(\Phi_\chi,B,K_\chi).
\end{equation*}
For sufficiently large $r_0$, it contains both cutoff bands and the matching transition into the shock profile. With $\zeta,h_{\mathrm{sh}}$ as defined before Lemma~\ref{res:shock-profile-bounds}, set
\begin{equation*}
 h_E=-H_-(\zeta)\frac a{r_b}\widebar u',
\end{equation*}
where $H_-$ is the matching cutoff in~\eqref{res:actual-global}. Thus $h_E$ vanishes on the shock core and ahead of it. The regional dissipations are
\begin{equation*}
 \begin{aligned}
 \mathscr D_E&=\int h_E\left(\widebar\rho X_\chi^2+
       \frac{H_{\mathrm{Sch}}}{\widebar\rho \widetilde c^2}B^2+
       \frac{K_\chi^2}{\widebar\rho c_p}\right)r^2\,\dd r,\\
 \mathscr D_{\mathrm{col}}&=\frac a{r_b}\int_{I_{\mathrm{col}}}|Z|^2r^2\,\dd r,\qquad
 \mathscr D_{\mathrm{sh}}=\int h_{\mathrm{sh}}|Z|^2r^2\,\dd r.
 \end{aligned}
\end{equation*}
In $\mathscr D_E$, $\widetilde c$ is the sound speed of the viscous approximation defined above. For a fixed $k_w>0$ and a fixed forward displacement $\Delta r_{\mathrm{f}}$, set $\xi_*=a(r-\Delta r_{\mathrm{f}})/r_b$ and, for $\xi_*\ge\sigma$, define
\begin{equation*}
 (\partial_\xi \omega_{\mathrm{f}}) (\xi_*)=\frac{k_w}{\xi_*\sqrt{\xi_*-c_+}},\qquad
 \mathscr D_{\mathrm{out}}=\frac a{r_b}\int_{\xi_*\ge\sigma}
       (\xi_*-c_+)\partial_\xi \omega_{\mathrm{f}} |Z|^2r^2\,\dd r.
\end{equation*}
The four regional terms measure compression in the Euler shell, the transition region, the shock and the forward field. The forward displacement and weights are chosen in the proof of Lemma~\ref{st:regional-compression}. Together with the physical dissipation, these four terms give
\begin{equation}\label{st:low-complete-budget}
 \mathscr D_{\mathrm{low}}=\mathscr D_E+\mathscr D_{\mathrm{col}}+\mathscr D_{\mathrm{sh}}+\mathscr D_{\mathrm{out}}+\mathscr D_{\mathrm{phys}}.
\end{equation}

The coefficient bounds needed for coercivity follow from the constructed background. Lemma~\ref{st:eulerbase-weak} gives $O(a^2)$ for the Euler contributions to the weighted integrals below, and Lemma~\ref{res:wall-coefficients} makes the wall corrections small as $r_0\to\infty$. Since both cutoffs vanish before the shock core, weakening the branch and then increasing $r_0$ gives, uniformly in time,
\begin{equation}
 \int_{\rb}^\infty r\chi^2
 (\beta^2+(\partial_r {\widetilde{\theta}})^2)\,\dd r\le\eta_*^2,
 \qquad \int_{\rb}^\infty r\chi_v^2((\partial_r {\widetilde{\rho}})^2+(\partial_r {\widetilde{u}})^2)\,\dd r\le C_*,
 \label{st:low-transform-coeff}
\end{equation}
with $\eta_*$ as small as needed and $C_*$ fixed. The same choice, using Lemma~\ref{res:shock-profile-bounds} in the shock region, makes $\|\beta,\partial_r\widetilde\theta\|_\infty$ small. These are properties of the background, independent of the perturbation. We specify the order of these choices in the proof of Lemma~\ref{st:regional-compression}.

\begin{lemma}\label{st:low-positive-verified}
For the constructed background with~\eqref{st:low-transform-coeff}, fixed positive bounds on $\widetilde\rho,\widetilde\theta,g$, fixed $m_s,\vartheta_*,C_*$ and sufficiently large $A_*$, the quadratic energy satisfies
\begin{equation}
 c\{\|\phi,B,F\|_w^2+\|q,V,T\|_w^2\}
 \le\mathscr E_0
 \le C\{\|\phi,B,F\|_w^2+\|q,V,T\|_w^2\}.
 \label{st:low-positive-bound}
\end{equation}
\end{lemma}
\begin{proof}
The fixed positive background bounds give $\mathscr E_{\mathrm{phys}}\asymp\|q,V,T\|_w^2$. We estimate the corrected primitives and the thermal cross term.

Since $\partial_r B=\operatorname{div}_r Z_m$ and $\operatorname{div}_r \mathcal P f=f$, differentiating~\eqref{st:corrected-variables} gives~\eqref{st:nonlinear-recovery}. Integrating $\partial_r B=\operatorname{div}_r Z_m$ from the piston, where $Z_m=0$, gives
\begin{equation}\label{st:T-recovery}
 Z_m=B-\frac{\rb^2}{r^2}B(t,\rb)-2\mathcal P(B/r).
\end{equation}
The forward transformation has a bound uniform in $r_0$. In fact, $(\partial_r \widetilde u) Z_m-\beta B=\operatorname{div}_r [\widetilde u(Z_m-B)]$, so
\begin{equation*}
 \mathcal P((\partial_r \widetilde u) Z_m-\beta B)=\widetilde u(Z_m-B)
       -a\frac{\rb^2}{r^2}(Z_m-B)(t,\rb).
\end{equation*}
Hardy and Cauchy--Schwarz give
\[
 \|Z_m-B\|_w+\rb^{3/2}|(Z_m-B)(t,\rb)|\le C\|Z_m\|_w.
\]
Together with $\|\rb^2/r^2\|_w=\rb^{3/2}$, this proves~\eqref{st:primitive-forward} uniformly in $r_0$.

Let $\mathscr E_{\mathrm{pr}}$ be the sum of the acoustic and entropy squares in~\eqref{st:low-full-functional}. The kernel bounds give
\begin{equation*}
 \|S_\chi\|_w\le C\eta_*\|\phi,B,F\|_w,\qquad
 \|\mathcal V_{\chi_v}\|_w\le C(C_*)\|X_\chi,B\|_w.
\end{equation*}
The inverse identities $\phi=\Phi_\chi-K_\chi/c_p$ and $F=\widetilde\theta(R_g\Phi_\chi+c_vK_\chi/c_p+S_\chi)$, with $C\eta_*\le1/2$, absorb the $S_\chi$ term. The $\vartheta_*V_B^2$ term controls $B$, and the potential bound gives the reverse estimate:
\begin{equation*}
 c_{\mathrm{pr}}\|\phi,B,F\|_w^2
 \le\mathscr E_{\mathrm{pr}}\le C_{\mathrm{pr}}\|\phi,B,F\|_w^2.
\end{equation*}
Using~\eqref{st:entropy-correction-recovery} and
$\|G\|_w\le C\|\beta,\partial_r \widetilde\theta \|_\infty\|\phi,B,F\|_w$, Young's inequality gives, for any $\varepsilon>0$,
\begin{equation*}
 \left|\int c_{\mathrm{th}}B\operatorname{div}_r K_\chi r^2\,\dd r\right|
 \le(\varepsilon+C\|\beta,\partial_r \widetilde\theta \|_\infty)\|\phi,B,F\|_w^2
       +C_\varepsilon\|s\|_w^2,
 \qquad \|s\|_w^2\le C\mathscr E_{\mathrm{phys}}.
\end{equation*}
Choose $\varepsilon+C\|\beta,\partial_r \widetilde\theta \|_\infty<c_{\mathrm{pr}}/2$, then $A_*$ larger than the physical-energy coefficient on the right. This proves the lower bound in~\eqref{st:low-positive-bound}; the same estimates give the upper bound.
\end{proof}

For use in Section~\ref{st:nonlinear-section}, the same coercivity bound holds for the full nonlinear energy whenever $\|U\|_{L^\infty}$ is sufficiently small. Indeed, Taylor expansion of~\eqref{st:physical-energy} and the exact relations~\eqref{st:linear-physical-variables} give $\mathscr E_{\mathrm{phys}}\asymp\|U\|_w^2\asymp\|q,V,T\|_w^2$, and the remaining proof is unchanged. This smallness condition concerns only the nonlinear extension.

\subsection{Euler-shell compression and entropy coupling}\label{st:low-audited}\label{st:eulerbase-section}\label{st:compression-partition}\label{st:parameter-order}\label{st:app-compression}\label{st:actual-comparison}
We record the working equations and two integral estimates for the Euler shell. They are used in the regional compression estimate below; its proof combines the acoustic and entropy equations with the transition and shock regions.
Write the equations for the same conservative perturbation $(q,j,\mathfrak e)$ as a linear principal part with source terms. Using the previously defined $V,T,p_L$, set
\[
 \mathfrak e_L=\cv(\widetilde\rho T+\widetilde\theta q)
             =\mathfrak e-\widetilde u j+\frac{\widetilde u^2}{2}q.
\]
For prescribed conservative sources $f_\rho,f_m,f_E$, the system is
\begin{equation}
 \begin{aligned}
 \partial_t q +\operatorname{div}_r ({\widetilde{u}}q+{\widetilde{\rho}}V)&=f_\rho,\\
 \partial_t j +\operatorname{div}_r ({\widetilde{u}}^2q+2{\widetilde{\rho}}{\widetilde{u}}V)+\partial_r p_L -\nu\mathcal LV&=f_m,\\
 \partial_t \mathfrak e_L +\operatorname{div}_r ({\widetilde{u}}\mathfrak e_L+{\widetilde{\rho}}c_v{\widetilde{\theta}} V)+R_g{\widetilde{\rho}}{\widetilde{\theta}}\operatorname{div}_r V+\beta p_L
 &=\kappa\operatorname{div}_r \partial_r T +\Phi_{\mathrm{lin}}+f_i,
 \end{aligned}
 \label{st:specified-linear-sources}
\end{equation}
where
\[
 \begin{aligned}
 \Phi_{\mathrm{lin}}&=4\mu((\partial_r\widetilde u)\partial_rV+2\widetilde uV/r^2)
                 +2\lambda\beta\operatorname{div}_rV,\\
 f_i&=f_E-\widetilde u f_m+(\widetilde u^2/2)f_\rho
              -(\mathcal R_m-\widetilde u\mathcal R_\rho)V.
 \end{aligned}
\]
In Section~\ref{st:nonlinear-section}, these sources collect the negative approximation residuals and the nonlinear remainders. Applying the primitive transformations gives
\begin{equation}
 \begin{aligned}
 f_B&=\mathcal T(\mathcal Pf_m-{\widetilde{u}}\mathcal Pf_\rho),\\
 f_F&=\mathcal Pf_E-a\mathcal Pf_m
 +(a{\widetilde{u}}-{\widetilde{u}}^2/2-c_v{\widetilde{\theta}})\mathcal Pf_\rho
 -({\widetilde{u}}-a)f_B-2a\mathcal P(f_B/r),\\
 \mathcal F_s&=f_F/{\widetilde{\theta}}-R_g\mathcal Pf_\rho.
 \end{aligned}
 \label{st:specified-antiderivative-sources}
\end{equation}
In the nonlinear estimate, we combine the heat terms in these sources before taking the wall trace (Proposition~\ref{st:nonlinear-sources}).

To isolate the shell compression, use the Euler background $c_E,w_E,\widebar\rho,\widebar u$ from~\eqref{st:eulerbase-ode} and first consider the homogeneous acoustic part, with entropy, viscosity and external sources suppressed. The entropy inputs are specified below.
In this reference system, let $\Phi_E$ be the density primitive and define $X=\Phi_E/\widebar\rho$. With $B$ the corrected momentum primitive from~\eqref{st:corrected-variables}, set $V_E=B/\widebar\rho$ and apply the same acoustic correction as in~\eqref{st:low-transform-explicit}:
\begin{equation*}
 \mathfrak q_E=\frac{\partial_r {\widebar{\rho}}}{{\widebar{\rho}}}V_E+(\partial_r {\widebar{u}}) X,
 \qquad \mathcal V_E=\mathcal I(\chi_v\mathfrak q_E),\qquad
 Y_E=V_E-\mathcal V_E.
\end{equation*}
The cutoff $\chi_v$ defined above decreases on an Euler collar before the shock. The homogeneous system is
\begin{equation*}
 \partial_t^{[\widebar u]} X+\partial_r B /{\widebar{\rho}}=0,\qquad
 \partial_t B +\mathcal T({\widebar{u}}\partial_r B)+c_E^2\operatorname{div}_r ({\widebar{\rho}}X)+\mathcal T(\mathcal A_E {\widebar{\rho}}X)=0.
\end{equation*}
The geometric source arising in its second equation is
\begin{equation*}
 \mathfrak J=-2\mathcal I\left\{
       (\partial_r {\widebar{u}} /r-{\widebar{u}}/r^2)B-\mathcal A_E\Phi_E/r\right\},\qquad
 \mathfrak J_{0,E}=(\partial_r {\widebar{u}}) V_E-\mathcal A_E X+\mathfrak J/{\widebar{\rho}}.
\end{equation*}
The homogeneous system and the Euler relations give the companion identities
\[
 \partial_t^{[\widebar u]}V_E
       +\frac{c_E^2}{\widebar\rho}\operatorname{div}_r\Phi_E=\mathfrak J_{0,E},
 \qquad
 \partial_t\mathfrak q_E+\partial_r(\widebar u\mathfrak q_E)
       =-\partial_r\mathfrak J_{0,E}.
\]
The second identity cancels the local source when differentiating $\mathcal V_E$. Using $\partial_t\chi_v=-\xi\partial_r\chi_v$ and
\[
 (\widebar u-\xi)\mathfrak q_E+\mathfrak J_{0,E}
       =\frac{\mathfrak J}{\widebar\rho}-\frac{2\widebar uV_E}{r},
\]
we obtain the corrected acoustic equations
\begin{equation}
 \begin{aligned}
 \partial_t \Phi_E +{\widebar{u}}\partial_r \Phi_E +2{\widebar{u}}\Phi_E/r+{\widebar{\rho}}\partial_r Y_E &=-{\widebar{\rho}}(1-\chi_v)\mathfrak q_E,\\
 \partial_t^{[\widebar u]} Y_E+c_E^2\operatorname{div}_r\Phi_E/{\widebar{\rho}}&=(1-\chi_v)\mathfrak J_{0,E}-\mathfrak C_{\chi_v},
 \end{aligned}
 \label{st:eulerbase-corrected-system}
\end{equation}
where
\[
 \mathfrak C_{\chi_v}(t,r)=\int_r^\infty(\partial_\ell \chi_v)
                  (\mathfrak J/{\widebar{\rho}}-2{\widebar{u}}V_E/\ell)\,\dd\ell.
\]
Thus the correction removes the local geometric source where $\chi_v=1$; the remaining upper integral involves the cutoff band and is estimated together with the transition terms below.

The Euler version of~\eqref{st:ac-full-functional} is $\gamma R_g\int ge_{\chi_v}r^2\,\dd r$, with density
\[
 e_{\chi_v}=\frac{\widebar\rho}{2}
 \left\{X^2+\frac{\vartheta_*V_E^2+(1-\vartheta_*)Y_E^2}{c_E^2}\right\}.
\]

The geometric source in~\eqref{st:eulerbase-corrected-system} splits into momentum and density contributions. With entropy suppressed, the Euler part of the geometric integral $J$ below equals $-\mathfrak J/2$. Splitting off contributions outside the smooth Euler shell gives
\begin{equation*}
 \begin{aligned}
 \mathfrak J(t,r)&=2\int_r^{{\rb}\sigma/a}
 \left(\frac{a (-\widebar u'(a\ell/{\rb}))}{{\rb}\ell}+\frac{{\widebar{u}}(a\ell/{\rb})}{\ell^2}\right)
 B(t,\ell)\,\dd\ell\\
 &\quad+2\int_r^{{\rb}\sigma/a}
 \frac{a{\widebar{\rho}}(a\ell/{\rb})w_E(a\ell/{\rb})(-\widebar u'(a\ell/{\rb}))}{{\rb}\ell}
 X(t,\ell)\,\dd\ell+\mathfrak J_{\mathrm{tail}}(t,r).
 \end{aligned}
\end{equation*}
The next lemma estimates the two shell integrals and shows that the momentum integral leaves the positive weight $H_{\mathrm{Sch}}$ defined in~\eqref{st:eulerbase-Schur-weight}. We retain the tail for the regional estimate.
In integrals with respect to $\xi$, we evaluate the fields at $r=\rb\xi/a$ and indicate this evaluation by $[t]$ when needed.
Put $\mathscr D_X=\int\widebar\rho (-\widebar u') X^2\xi^2\,\dd\xi$ and $\mathscr D_B=\int (-\widebar u') H_{\mathrm{Sch}}B^2\xi^2/(\widebar\rho c_E^2)\,\dd\xi$ over $[a,\sigma]$.
\begin{lemma}\label{st:eulerbase-Schur}
Let $g$ be nondecreasing with fixed positive bounds and set $w_{\mathrm{Sch}}=g\omega_E\xi^2/(\widebar\rho c_E^2)$, where $\omega_E=1-(1-\vartheta_*)\chi_v$. With all fields evaluated at $r=r_b(t)\xi/a$,
\[
 \begin{aligned}
 &\int_a^\sigma w_{\mathrm{Sch}}(-\widebar u')
       \left(1+\frac{(\gamma-1)w_E^2}{2c_E^2}\right)B^2\,\dd\xi
 -2\int_a^\sigma w_{\mathrm{Sch}}(\xi)B(\xi)
       \int_\xi^\sigma\left(-\frac{\widebar u'}\eta+\frac{\widebar u}{\eta^2}\right)B(\eta)\,\dd\eta\,\dd\xi\\
 &\hspace{25mm}\ge\int_a^\sigma w_{\mathrm{Sch}}(-\widebar u')H_{\mathrm{Sch}}B^2\,\dd\xi.
 \end{aligned}
\]

\noindent The density integral satisfies
\begin{equation*}
 \left|2\int_a^\sigma\frac{\xi^2B}{{\widebar{\rho}}c_E^2}
             \int_\xi^\sigma\frac{{\widebar{\rho}}w_E(-\widebar u') X}{\eta}\,\dd\eta\,\dd\xi\right|
 \le C\sqrt{\mathscr D_X\mathscr D_B}.
\end{equation*}
\end{lemma}
\begin{proof}
Set $k_{\mathrm{Sch}}=(-\widebar u')/\xi+\widebar u/\xi^2=-\partial_\xi (\widebar u/\xi)$. Applying $2B(\xi)B(s)\le B(\xi)^2+B(s)^2$ and changing the order of integration bounds the double term by $\int w_{\mathrm{Sch}} SB^2\,\dd\xi$, where
\begin{equation*}
 S=\int_\xi^\sigma k_{\mathrm{Sch}}(s)\,\dd s+\frac{k_{\mathrm{Sch}}(\xi)}{w_{\mathrm{Sch}}(\xi)}\int_a^\xi w_{\mathrm{Sch}}(s)\,\dd s
 \le \frac{\widebar u}{\xi}+\frac{(-\widebar u')+\widebar u/\xi}{3}(1-a^3/\xi^3).
\end{equation*}
The bound uses monotonicity of $w_{\mathrm{Sch}}/\xi^2$: $g,\omega_E$ are nondecreasing and $\widebar\rho,c_E$ are nonincreasing. Since $(-\widebar u')-2\widebar u/\xi=(-\widebar u') w_E^2/c_E^2$,
\begin{equation*}
 (-\widebar u')\left(1+\frac{(\gamma-1)w_E^2}{2c_E^2}\right)-S
 \ge\frac{(3\gamma+1)(-\widebar u')w_E^2}{6c_E^2}
       +\left(-\widebar u'+\frac{\widebar u}{\xi}\right)\frac{a^3}{3\xi^3}
 =(-\widebar u')H_{\mathrm{Sch}}.
\end{equation*}

For the density integral we use the following two-weight Hardy inequality, which will also apply to the entropy input. For positive weights $p,q$ and coefficients $b,c$ on $(a,\sigma)$, set
\begin{equation*}
 \mathcal H_bB(x)=\int_x^\sigma bB\,\dd y,\quad
 A_H(x)=\int_a^x\frac{c^2}{q}\,\dd y,\quad
 G_H(x)=\int_x^\sigma\frac{b^2}{p}\,\dd y,\quad
 H_*=\sup_x A_H(x)G_H(x).
\end{equation*}
For $H_*<\infty$, Cauchy--Schwarz and Fubini, using $-\partial_xG_H=b^2/p$ and $\int_a^y\sqrt{G_H}\,\dd A_H\le2\sqrt{H_*A_H(y)}$, give
\[
 \|\mathcal H_bB\|_{L^2(\dd A_H)}\le2\sqrt{H_*}\|B\|_{L^2(p)},\qquad
 \left|\int_a^\sigma cV\mathcal H_bB\,\dd x\right|
 \le2\sqrt{H_*}\|V\|_{L^2(q)}\|B\|_{L^2(p)}.
\]
Truncation covers vanishing endpoint weights.

The three factors needed in the Hardy products satisfy
\begin{equation}
 \int_a^x\frac{\xi^2}{(-\widebar u') H_{\mathrm{Sch}}}\,\dd\xi\le C\frac{x^2}{{\widebar{u}}(x)},
 \quad
 \int_x^\sigma\frac{(-\widebar u')^3}{\xi^2}\,\dd\xi\le C\frac{{\widebar{u}}(x)}{x^2},
 \quad
 \int_x^\sigma\frac{(-\widebar u') w_E^2}{\xi^4}\,\dd\xi\le C\frac{{\widebar{u}}(x)}{x^2}.
 \label{st:euler-hardy-three-bounds}
\end{equation}
For the first bound, use $(-\widebar u'),H_{\mathrm{Sch}}\ge c$ on $[a,2a]$. On $[2a,x]$, $w_E\ge7\xi/8$ and $H_{\mathrm{Sch}}\ge c\xi^2$, while $(-\widebar u')\ge2\widebar u/\xi\ge2\widebar u(x)/\xi$. The other bounds follow from $(-\widebar u')\le C$, $w_E\le\xi$ and $\int_x^\sigma (-\widebar u')\le\widebar u(x)$. These bounds give the second assertion, also with uniformly bounded positive weights.
\end{proof}

For the entropy input, set $K_E=\mathcal P(\widebar\rho s)$ and $X=(\phi+K_E/\cp)/\widebar\rho$. The inputs to the $X$ and $B$ equations are $(\partial_r\widebar u)K_E/(\widebar\rho c_p)$ and $\mathcal T(\mathcal A_EK_E)/c_p$. In the acoustic reference, the geometric integral uses $\Phi_E=\phi+K_E/c_p$; the contribution from $\phi-\Phi_E=-K_E/c_p$ is included in the latter entropy input.
Denote the $r^2\,\dd r$ variational gradients of $\mathscr E_{\mathrm{ac}}$ by $\partial_X\mathscr E_{\mathrm{ac}},\partial_B\mathscr E_{\mathrm{ac}}$. Put $\mathscr D_{\mathrm{ac},E}=\int (-\widebar u')(X^2+H_{\mathrm{Sch}}V_E^2)\xi^2\,\dd\xi$ and $\mathscr D_s=\int (-\widebar u')K_E^2\xi^2\,\dd\xi$ on the shell, with the upper-integral inputs restricted to the shell. Cross-region tails are retained in the following subsection.

\begin{lemma}\label{st:euler-entropy-hardy}
For fixed $\vartheta_*$ and $g$ in~\eqref{st:param-weight-window}, pairing in $r^2\,\dd r$ gives
\begin{equation}
 \frac1{c_p}\left|\left\langle \partial_X\mathscr E_{\mathrm{ac}},\frac{(\partial_r\widebar u)K_E}{\widebar\rho}\right\rangle
       +\left\langle \partial_B\mathscr E_{\mathrm{ac}},\mathcal T(\mathcal A_EK_E)\right\rangle\right|
 \le C ({\rb}/a)^2\sqrt{\mathscr D_{\mathrm{ac},E}\mathscr D_s}.
 \label{st:euler-entropy-uniform}
\end{equation}
The constant is independent of the shock strength in the weak family.
\end{lemma}
\begin{proof}
Apply the entropy inputs in the $X$ and $B$ equations to the acoustic energy. Their contribution, after spatial integration, is
\begin{equation}\label{st:euler-entropy-work}
 \left.\frac{\dd\mathscr E_{\mathrm{ac}}}{\dd t}\right|_{\mathrm{entropy}}
 =\frac1{c_p}\left\{
 \left\langle\partial_X\mathscr E_{\mathrm{ac}},
 \frac{(\partial_r\widebar u)K_E}{\widebar\rho}\right\rangle
 +\left\langle\partial_B\mathscr E_{\mathrm{ac}},\mathcal T(\mathcal A_EK_E)\right\rangle\right\}.
\end{equation}
The homogeneous Euler entropy equation is $(\partial_t+\widebar u\operatorname{div}_r)K_E=0$. Testing it by $m_sgK_E/(\widebar\rho c_p)$ gives
\[
 \partial_t\!\left(\frac{m_sgK_E^2}{2\widebar\rho c_p}\right)
 +\operatorname{div}_r\!\left(\frac{m_sg\widebar uK_E^2}{2\widebar\rho c_p}\right)
 +\frac{m_s}{\widebar\rho c_p}
 \left(-g\partial_r\widebar u-\frac12\partial_t^{[\widebar u]}g\right)K_E^2=0.
\]

Since the weighted adjoint of $\mathcal I$ is $\mathcal P$, differentiating the acoustic energy gives
\begin{equation}
 \begin{aligned}
 \partial_X\mathscr E_{\mathrm{ac}}/(\gamma R_g)
 &=g{\widebar{\rho}}X-(1-\vartheta_*)\chi_v (\partial_r {\widebar{u}}) \mathcal P(g{\widebar{\rho}}Y_E/c_E^2),\\
 \partial_B\mathscr E_{\mathrm{ac}}/(\gamma R_g)
 &=\frac g{c_E^2}(\vartheta_*V_E+(1-\vartheta_*)Y_E)
 -(1-\vartheta_*)\chi_v\frac{\partial_r {\widebar{\rho}}}{{\widebar{\rho}}^2}\mathcal P(g{\widebar{\rho}}Y_E/c_E^2).
 \end{aligned}
 \label{st:ac-functional-gradients}
\end{equation}
Write $\mathcal JY=\xi^{-2}\int_a^\xi(g\widebar\rho/c_E^2)Y(s)s^2\,\dd s$. Applying the Hardy bound with~\eqref{st:euler-hardy-three-bounds} to $\mathcal J$ and to the integral part of $\mathcal T$ gives
\begin{equation}
 \begin{gathered}
 \int_a^\sigma(-\widebar u')^3|\mathcal JY|^2\xi^2\,\dd\xi
 \le C\int_a^\sigma(-\widebar u')H_{\mathrm{Sch}}Y^2\xi^2\,\dd\xi,\\
 \|\mathcal T((-\widebar u')w_E K_E)\|_{L^2(\xi^2/((-\widebar u')H_{\mathrm{Sch}}))}
 \le C\|K_E\|_{L^2((-\widebar u')\xi^2)}.
 \end{gathered}
 \label{st:euler-two-operators}
\end{equation}
The multiplication part uses $w_E^2\le CH_{\mathrm{Sch}}$. The potential equals $-\int_\xi^\sigma\chi_v (-\widebar u')(X+w_E V_E/c_E^2)\,\dd s$. Its squared kernel norm into $L^2((-\widebar u') H_{\mathrm{Sch}}\xi^2\,\dd\xi)$ is bounded by $C\int (-\widebar u') H_{\mathrm{Sch}}\widebar u\,\dd\xi\le Ca^2$, using $\int_\xi^\sigma (-\widebar u'(s))s^{-2}\,\dd s\le\widebar u(\xi)/\xi^2$. Thus, with all the following norms taken in $\xi$,
\begin{equation*}
 \|Y_E\|_{L^2((-\widebar u') H_{\mathrm{Sch}}\xi^2)}
 +\|(-\widebar u')\mathcal JY_E\|_{L^2((-\widebar u')\xi^2)}
 \le C \mathscr D_{\mathrm{ac},E}^{1/2}.
\end{equation*}
Insert these bounds into~\eqref{st:ac-functional-gradients} and apply Cauchy's inequality. The source factor $a/\rb$ and measure factor $(\rb/a)^3$ give~\eqref{st:euler-entropy-uniform}. The entropy identity above supplies $m_s\int g(-\partial_r\widebar u)K_E^2/(\widebar\rho c_p)\,r^2\,\dd r$ on regions where $g$ is constant. The weight terms are retained in the regional compression estimate.
\end{proof}

\subsection{Transitions, shock compression and thermal dissipation}
The Euler estimate must now be combined with the transition, shock and forward regions. We first retain the cutoff and diffusion terms in the equations for~\eqref{st:low-transform-explicit}, then control the integral tails connecting these regions and choose a common energy weight. The thermal estimate completes the physical dissipation afterward.

For the linear calculation, impose $(\partial_r T)(t,\rb)=0$. Put $\mathcal K=\partial_t+\widetilde u\operatorname{div}_r$, $K_s=\mathcal P(\widetilde\rho s)$, $w=\xi-\widetilde u$ and $q_\chi=1-\chi$. Use $\widetilde c=\sqrt{\gamma\Rg\widetilde\theta}$ and the temperature defect~\eqref{st:actual-entropy-defect}.
To express all entropy terms through $(\Phi_\chi,B,K_\chi)$, eliminate $F,\phi$ using~\eqref{st:low-transform-explicit}:
\begin{equation}
 G=\frac\beta{\widetilde{\theta}} B+\frac{\cp\partial_r {\widetilde{\theta}}}{{\widetilde{\theta}}}\Phi_\chi
                      +\frac{\partial_r {\widetilde{\theta}}}{{\widetilde{\theta}}}S_\chi,
 \qquad
 \operatorname{div}_r S_\chi+\chi\frac{\partial_r {\widetilde{\theta}}}{{\widetilde{\theta}}}S_\chi
=-\chi\left(\frac\beta{\widetilde{\theta}} B
                  +\frac{\cp\partial_r {\widetilde{\theta}}}{{\widetilde{\theta}}}\Phi_\chi\right).
 \label{st:actual-S-resolvent}
\end{equation}
The second equation determines $S_\chi$ from its zero value at the piston. Its integrating factor and inverse are uniformly bounded since $\int|\chi\partial_r \widetilde\theta /\widetilde\theta|\,\dd r\le C$. We retain changes in these coefficients among the composite-reference defects.

Set $J=\mathcal I\{(\partial_r\widetilde u/r-\widetilde u/r^2)B-\mathcal A\phi/r\}$ for the geometric integral. With $X_\chi=\Phi_\chi/\widetilde\rho$, the equations for the same corrected variables are
\begin{equation}
 \begin{gathered}
 \partial_t^{[\widetilde u]}X_\chi+\frac{\partial_rB}{\widetilde\rho}
 =\frac{(\partial_r\widetilde u)K_\chi}{\widetilde\rho c_p}
 +\frac{\kappa\partial_rT}{\widetilde\rho c_p\widetilde\theta}
 +\frac{\mathcal H_\chi}{\widetilde\rho c_p}
 -\frac M{\widetilde\rho}X_\chi+\frac{\mathcal Pf_\rho}{\widetilde\rho},\\
 \partial_tB+\mathcal T\!\left(\widetilde u\partial_rB+\mathcal A\left(\widetilde\rho X_\chi-\frac{K_\chi}{c_p}\right)\right)
 +\widetilde c^2\operatorname{div}_r(\widetilde\rho X_\chi)
 =-\frac{\widetilde c^2}{c_p}(1-\chi)G+\nu\operatorname{div}_rV+f_B,\\
 (\partial_t+\widetilde u\operatorname{div}_r)K_\chi
 =\frac{\kappa\partial_rT}{\widetilde\theta}+\mathcal H_\chi,
 \end{gathered}
 \label{st:actual-transformed-list}
\end{equation}
where the source terms and coefficients are defined by
\begin{equation}
 \begin{aligned}
 \mathcal H_\chi={}&(1-\chi)H_s+\mathcal P\{(\partial_r\chi)(H_s-wG)\}
                       +\mathcal P(\chi\mathcal R_K),\\
 H_s={}&\frac{\beta\Pi-\mathcal AB}{\widetilde\theta}
       -\frac{\mathfrak T_\Theta\Pi}{(\gamma-1)\widetilde\theta^2}
       +\frac{b_{\mathrm{visc}}V}{\widetilde\theta}+\frac{2\widetilde uJ}{\widetilde\theta}
       -\frac{2ar_b^2J(t,r_b)}{\widetilde\theta r^2}+\mathcal F_s,\\
 \Pi={}&\widetilde c^2\Phi_\chi+(\gamma-1)\widetilde\theta S_\chi,
 \qquad b_{\mathrm{visc}}=\nu\partial_r\widetilde u+(4\lambda-2\nu)\widetilde u/r,\\
 \mathcal R_K={}&\kappa(\partial_r\widetilde\theta)\partial_rT/\widetilde\theta^2
       -\widetilde\rho(\partial_r\widetilde{\mathfrak{s}})V
       -\frac{c_v\mathfrak T_\Theta}{\widetilde\theta}(q+\widetilde\rho T/\widetilde\theta)
       +(\Phi_{\mathrm{lin}}+f_i)/\widetilde\theta-c_pf_\rho.
 \end{aligned}
 \label{st:actual-HL-RK-list}
\end{equation}
We defined $\Phi_{\mathrm{lin}}$ and $f_i$ after~\eqref{st:specified-linear-sources} and $\mathcal F_s$ in~\eqref{st:specified-antiderivative-sources}. Equation~\eqref{st:actual-potential-defect-exact} accounts for the difference between the viscous and Euler coefficients in $\mathcal V_{\chi_v}$.

The entropy equation follows from $\mathcal K\mathcal S=\kappa \partial_r T /\widetilde\theta+H_s$, $\mathcal KK_s=\kappa \partial_r T /\widetilde\theta+\mathcal P\mathcal R_K$, and $\operatorname{div}_r(\mathcal S-K_s)=-G$, together with $\partial_t\chi=-\xi\partial_r\chi$.
Regard $Z$ as a column vector. The local part of~\eqref{st:actual-transformed-list} has the symmetrizer and transport matrix
\[
 \mathsf H=\operatorname{diag}\!\left(
 \frac{\widetilde c^2}{\widetilde\rho\widetilde\theta},
 \frac1{\widetilde\rho\widetilde\theta},
 \frac{m_s}{\widetilde\rho c_p}\right),\qquad
 \mathsf A_0=\begin{pmatrix}\widetilde u&1&0\\
 \widetilde c^2&\widetilde u&0\\0&0&\widetilde u\end{pmatrix}.
\]
Extracting the local $(\Phi_\chi,B)$ terms from $\mathcal H_\chi$ leaves
\begin{equation}\label{st:regional-remaining-source}
 \begin{aligned}
 \mathcal H_\chi^{\mathrm{rem}}={}&(1-\chi)\left[
 \left((\gamma-1)\beta-\frac{\mathfrak T_\Theta}{\widetilde\theta}\right)S_\chi
 +\frac{b_{\mathrm{visc}}V+2\widetilde uJ}{\widetilde\theta}
 -\frac{2ar_b^2J(t,r_b)}{\widetilde\theta r^2}+\mathcal F_s\right]\\
 &+\mathcal P\{(\partial_r\chi)(H_s-wG)\}
 +\mathcal P(\chi\mathcal R_K).
 \end{aligned}
\end{equation}
Write $\mathsf QZ$ for the remaining local zeroth-order terms; the entries of $\mathsf Q$ are given in Appendix~\ref{st:energy-algebra}. Define its compression matrix by
\begin{equation}\label{st:actual-compression-definition}
 \mathsf C=-\frac12\left\{\partial_t(g\mathsf H)
 +\partial_r(g\mathsf H\mathsf A_0)+\frac{2g}{r}\mathsf H\mathsf A_0
 +g(\mathsf H\mathsf Q+\mathsf Q^{\mathsf T}\mathsf H)\right\}.
\end{equation}

On the near-shock Euler collar, $\chi_v=0$. In the following local estimate, evaluate $\mathsf C$ at the Euler coefficients and use a similarity weight $g=g(\xi)$. Put $\mathfrak m=w_E/c_E$, $q_\chi=1-\chi$, $b=c_E\Phi_\chi$ and $k_s=\sqrt{m_s\widebar\theta/\cp}\,K_\chi$.

\begin{lemma}\label{st:collar-three-positive}
Given $m_s$, choose $k_2$ sufficiently large. If $k_2\le\partial_r g/(gh_E)\le C_{k_2}$, then, for all sufficiently weak shocks,
\[
 Z^{\mathsf T}\mathsf CZ\ge ch_E(b^2+B^2+k_s^2).
\]
\end{lemma}
\begin{proof}
Substituting the Euler coefficients into~\eqref{st:actual-compression-definition} and using $\operatorname{div}_r \widebar u=-h_E\mathfrak m^2$, $\partial_t^{[\widebar u]} \widebar u=w_E h_E$ and $\partial_r \widebar\theta=-w_E h_E/\cp$ gives $Z^{\mathsf T}\mathsf CZ=Q_{\mathrm{loc}}+Q_g$, where
\begin{equation}
 \begin{aligned}
 Q_{\mathrm{loc}}={}&\frac{g h_E}{{\widebar{\rho}}{\widebar{\theta}}}\biggl\{
 q_\chi(\gamma-1)\mathfrak m^2b^2
 +\left[1+\frac{\gamma-1}{2}\mathfrak m^2-q_\chi(\gamma-1)\mathfrak m^2\right]B^2+k_s^2\\
 &\qquad+\sqrt{\frac{\gamma-1}{m_s}}
           (1+m_sq_\chi \mathfrak m^2)b k_s
 -\sqrt{\frac{\gamma-1}{m_s}}\,
           \mathfrak m(1-m_sq_\chi)Bk_s\biggr\}.
 \end{aligned}
 \label{st:collar-full-matrix}
\end{equation}
\begin{equation*}
 Q_g=\frac{\partial_r g}{2{\widebar{\rho}}{\widebar{\theta}}}
       \{w_E(b^2+B^2+k_s^2)-2c_E\,b B\}.
\end{equation*}
For the collar weight, $\partial_t g=-\xi\partial_r g$. We treat the shock and forward weights separately.

At $\mathfrak m=1$, put $b_\pm=(b\pm B)/\sqrt2$, $\lambda_{\mathrm{ac}}=(\gamma+1)/4$ and $\ell=c_E\partial_r g/(gh_E)$. Dividing the form by $gh_E/(\widebar\rho\widebar\theta)$ gives
\begin{equation*}
 \begin{aligned}
 &\lambda_{\mathrm{ac}}b_+^2
 +2b_+\left\{[q_\chi(\gamma-1)-\lambda_{\mathrm{ac}}]b_-
                  +q_\chi\sqrt{m_s(\gamma-1)/2}\,k_s\right\}\\
 &\quad +(\lambda_{\mathrm{ac}}+\ell)b_-^2
       +2\sqrt{(\gamma-1)/(2m_s)}\,b_-k_s
       +(1+\ell/2)k_s^2\\
 &\ge \frac{\lambda_{\mathrm{ac}}}{2}b_+^2
          +[ck_2-C(1+m_s)](b_-^2+k_s^2).
 \end{aligned}
\end{equation*}
Young's inequality gives the last line uniformly for $0\le q_\chi\le1$. Choose $k_2\ge C(1+m_s)$ large enough to make its last coefficient positive. The perturbation from $|\mathfrak m-1|\le C\delta$ has matrix norm at most $C_{m_s,k_2}\delta$ and is absorbed by weakening the branch.
\end{proof}

The regional weights have the form $g=g_{\mathrm{col}}g_{\mathrm{sh}}\omega_{\mathrm{f}}$ with $g_{\mathrm{sh}}=\exp(k_0(u_--u_{\mathrm{sh}}(\zeta)))$. The nondecreasing factor $g_{\mathrm{col}}$ starts at one and has slopes $k_1\chi_{g,1}+k_2\chi_{g,2}$ in $\xi$, with smooth nonnegative compactly supported $\chi_{g,i}$. Its slopes on $I_{\chi_v},I_\chi$ are comparable to $k_1,k_2$, respectively. We choose $k_1$, $k_2$ and the forward displacement $\Delta r_{\mathrm{f}}$ in the proof of Lemma~\ref{st:regional-compression}.

The geometric integral couples the shock to the Euler and forward regions. Separate its reference contributions using $H_-=H_-(\zeta)$ and $U_{\mathrm{sh}},\mathcal A_{\mathrm{sh}}$ from Section~\ref{res:profile-bounds}:
\begin{equation*}
 \begin{aligned}
 J_E&=\mathcal I\left\{H_-\left[
       (\partial_r \widebar u /r-\widebar u/r^2)B-\mathcal A_E\phi/r\right]\right\},\\
 J_{\mathrm{sh}}&=\mathcal I\left\{(\partial_ru_{\mathrm{sh}}/r-U_{\mathrm{sh}}/r^2)B
                                      -\mathcal A_{\mathrm{sh}}\phi/r\right\},\qquad
 \Delta J=J-J_E-J_{\mathrm{sh}}.
 \end{aligned}
\end{equation*}
Thus $U_{\mathrm{sh}}=u_{\mathrm{sh}}-u_-$ behind the fixed transition and $U_{\mathrm{sh}}=u_{\mathrm{sh}}$ ahead; cutoff-transition errors belong to $\Delta J$. The next lemma bounds the shock contribution to $J$ outside the core and the entropy tail $S_\chi$ entering the shock. These are reference estimates; $\Delta J$ is retained as a coefficient defect.

\begin{lemma}\label{st:shock-J-global}
In the following pairing, the Euler region is $\{H_-=1\}$. In the forward region let $\mathscr D_{\mathrm{out}}^*$ denote the dual space for the norm $\mathscr D_{\mathrm{out}}^{1/2}$ under the $r^2\,\dd r$ pairing. Then
\begin{align}
 \big|\langle\partial_B\mathscr E_{\mathrm{ac}},J_{\mathrm{sh}}\rangle_{\mathrm{Euler}}\big|
 &\le C\sqrt{\delta/a^3}\,(\mathscr D_E \mathscr D_{\mathrm{sh}})^{1/2},\label{st:shock-J-euler}\\
 \|J_{\mathrm{sh}}\|_{\mathscr D_{\mathrm{out}}^*}^2&\le C_{\mathrm{fix}}\rb^{-1}\mathscr D_{\mathrm{sh}}.\label{st:shock-J-front}
\end{align}
For the Euler reference part of the accumulated moment $N_\chi=r^2S_\chi$ one has
\begin{equation}\label{st:moment-tail-physical}
 |N_\chi|^2\le Ca^3(\rb/a)^2\mathscr D_E,\qquad
 \int h_{\mathrm{sh}}S_\chi^2r^2\,\dd r\le C\delta a^3\mathscr D_E.
\end{equation}
\end{lemma}
\begin{proof}
Put $\ell_p=\rb/a$. By~\eqref{res:shock-radial-moments} and the radius choice~\eqref{st:param-tail-radius}, each coefficient of $J_{\mathrm{sh}}$ is bounded by $Ch_{\mathrm{sh}}/r$. Cauchy's inequality and the moment with $k=4$ give
\begin{equation*}
 \sup_r|J_{\mathrm{sh}}|^2\le C \mathscr D_{\mathrm{sh}}\int_{\rb}^\infty h_{\mathrm{sh}}(y)y^{-4}\,\dd y
 \le C\delta\ell_p^{-4}\mathscr D_{\mathrm{sh}}.
\end{equation*}
By~\eqref{st:eulerbase-weak-bounds} and~\eqref{st:eulerbase-Schur-weight}, $\int_a^\sigma\xi^2/((-\widebar u') H_{\mathrm{Sch}})\,\dd\xi\le Ca^{-3}$. This bounds the integral of the local part of $|\partial_B\mathscr E_{\mathrm{ac}}|$ by $C\ell_p^2a^{-3/2}\mathscr D_E^{1/2}$. For its lower integral in~\eqref{st:ac-functional-gradients}, exchange the integrations. The extra factor on $Y_{\chi_v}^{[t]}(s)$ is at most $\int_s^\sigma|\partial_\xi \widebar\rho |/\widebar\rho^2\,\dd\xi\le C$. The same bound follows from~\eqref{st:euler-two-operators}, proving~\eqref{st:shock-J-euler}.

On a fixed core $\mathcal C$ containing the transition and excluded from the Euler pairing, $\chi_v=0$, $h_{\mathrm{sh}}\ge h_{\min}>0$ and $\int_{\mathcal C}r^2\,\dd r\le C_{\mathrm{fix}}\ell_p^2$. The supremum bound and Cauchy--Schwarz therefore give
\[
 |\langle\partial_B\mathscr E_{\mathrm{ac}},J_{\mathrm{sh}}\rangle_{\mathcal C}|
 \le C_{\mathrm{fix}}\ell_p^{-1}\mathscr D_{\mathrm{sh}}.
\]
Here the acoustic gradient is local, so increasing $r_0$ absorbs this term.

For $r\ge r_{\mathrm{f}}=\sigma\ell_p+\Delta r_{\mathrm{f}}$ put $H_{\mathrm{out}}(\xi)=(\xi-c_+)(\partial_\xi \omega_{\mathrm{f}}) (\xi)$. The squared kernel norm into the forward dual space is bounded by
\begin{equation*}
 C_{\mathrm{fix}}\ell_p\int_{r_{\mathrm{f}}}^\infty\frac{r^2}{H_{\mathrm{out}}(\xi_*)}
       \int_r^\infty h_{\mathrm{sh}}(y)y^{-4}\,\dd y\,\dd r
 \le C_{\mathrm{fix}}\ell_p^{-1}\int_{r_{\mathrm{f}}}^\infty(y-r_{\mathrm{f}})h_{\mathrm{sh}}(y)\,\dd y.
\end{equation*}
Exchange the integrations and use $H_{\mathrm{out}}^{-1}\le C_{\mathrm{fix}}(1+r/\ell_p)^{1/2}$. The last moment is bounded by the exponential tail at the prescribed phase, giving~\eqref{st:shock-J-front}.

To prove~\eqref{st:moment-tail-physical}, we evaluate the equation for $S_\chi$ in~\eqref{st:actual-S-resolvent} at the Euler coefficients and multiply by $r^2$. This gives
\begin{equation*}
 \partial_r (r^2S_\chi) +\chi(\partial_r \widebar\theta /\widebar\theta)r^2S_\chi
=-r^2\chi\{(\operatorname{div}_r \widebar u) B/\widebar\theta
                +\cp(\partial_r \widebar\theta) \Phi_\chi/\widebar\theta\}.
\end{equation*}
The integrating factor and its inverse are bounded. Using $\operatorname{div}_r\widebar u=-h_Ew_E^2/c_E^2$ and $\partial_r\widebar\theta=-w_E h_E/\cp$, Cauchy's inequality gives
\begin{equation*}
 \begin{aligned}
 \sup_r|N_\chi|^2
 &\le C\left[\int_{\rb}^{\bar r_s}r^2h_E
                \left(w_E^2+\frac{w_E^4}{H_{\mathrm{Sch}}}\right)\,\dd r\right]\mathscr D_E
 \le C\ell_p^2\left(\int_a^\sigma (-\widebar u')\xi^4\,\dd\xi\right)\mathscr D_E
 \le Ca^3\ell_p^2\mathscr D_E,\\
 \int h_{\mathrm{sh}}S_\chi^2r^2\,\dd r
 &\le \sup_r|N_\chi|^2
       \left(\int h_{\mathrm{sh}}\,\dd r\right)^{1/2}
       \left(\int h_{\mathrm{sh}}r^{-4}\,\dd r\right)^{1/2}
 \le C\delta a^3\mathscr D_E.
 \end{aligned}
\end{equation*}
Here $w_E^2\le CH_{\mathrm{Sch}}$, $w_E\le\xi$, and~\eqref{res:shock-radial-moments} were used.
\end{proof}

Let $\mathscr Q_{\mathrm{ref}}$ denote the hyperbolic acoustic--entropy form from~\eqref{st:eulerbase-corrected-system} and~\eqref{st:actual-transformed-list}, using the Euler, planar-shock and forward reference coefficients. Compression is placed on the left, including all geometric, entropy and cutoff couplings and their cross-region tails; diffusion, prescribed sources and composite-reference coefficient defects remain separate. The next lemma chooses the weights and proves coercivity.

\begin{lemma}\label{st:regional-compression}
There exist weights as in~\eqref{st:low-full-functional}, with fixed positive bounds on $g$, $0<\vartheta_*<1<m_s$, and $c_{\mathrm{ref}}>0$, such that
\[
 \mathscr Q_{\mathrm{ref}}
 \ge c_{\mathrm{ref}}\bigl(\mathscr D_E+\mathscr D_{\mathrm{col}}
                    +\mathscr D_{\mathrm{sh}}+\mathscr D_{\mathrm{out}}\bigr),
 \qquad t\ge0,
\]
for a sufficiently weak shock branch and sufficiently large $r_0$. The weight parameters and $c_{\mathrm{ref}}$ are fixed before the branch, and $r_0$ is chosen last.
\end{lemma}
\begin{proof}
We begin with the Euler acoustic equations. Test~\eqref{st:eulerbase-corrected-system} by $X$ and $\widebar\rho Y_E/c_E^2$. Combine this acoustic identity with its uncorrected counterpart, using weights $1-\vartheta_*$ and $\vartheta_*$, respectively, and multiply by $g$. The Euler relations~\eqref{st:eulerbase-ode} and the product rule give the local energy identity
\begin{equation}\label{st:eulerbase-energy-balance}
 \partial_t(ge_{\chi_v})
 +\operatorname{div}_r\!\left\{g\left[\widebar u e_{\chi_v}
       +\widebar\rho X\bigl(\vartheta_*V_E+(1-\vartheta_*)Y_E\bigr)\right]\right\}
 +\mathcal Q_{\chi_v,g}=\mathcal R_{\chi_v,g},
\end{equation}
where $\mathcal Q_{\chi_v,g}$ collects the local compression and weight-derivative terms, while $\mathcal R_{\chi_v,g}$ contains the geometric integrals and cutoff couplings. With the notation fixed above, these quadratic expressions are
\begin{subequations}\label{st:eulerbase-local-forms}
\begin{equation}\label{st:eulerbase-compression-form}
 \begin{aligned}
 \mathcal Q_{\chi_v,g}={}&g\widebar\rho(-\partial_r\widebar u)
 \left[(1-\vartheta_*)\chi_vX^2+\frac{\omega_EV_E^2}{c_E^2}
 +\frac{(\gamma-1)w_E^2}{2c_E^4}
       \bigl(\vartheta_*V_E^2+(1-\vartheta_*)Y_E^2\bigr)\right]\\
 &-(\partial_t^{[\widebar u]}g)e_{\chi_v}
       -(\partial_rg)\widebar\rho X\bigl(\vartheta_*V_E+(1-\vartheta_*)Y_E\bigr),
 \end{aligned}
\end{equation}
\begin{equation}\label{st:eulerbase-integral-form}
 \begin{aligned}
 \mathcal R_{\chi_v,g}={}&\frac g{c_E^2}
     [\omega_EV_E-(1-\vartheta_*)(1-\chi_v)\mathcal V_E]\mathfrak J
 -\frac{(1-\vartheta_*)g\widebar\rho}{c_E^2}Y_E\mathfrak C_{\chi_v}\\
 &+\frac{(1-\vartheta_*)g(1-\chi_v)\widebar\rho(-\partial_r\widebar u)}{c_E^2}
                \mathcal V_E(V_E+w_E X).
 \end{aligned}
\end{equation}
\end{subequations}
The positive factor $-\partial_r\widebar u$ supplies the shell compression; the weight terms and the integrals in $\mathcal R_{\chi_v,g}$ are estimated below. Integrating~\eqref{st:eulerbase-energy-balance} up to a moving interface $r=\Gamma(t)$ produces the flux
\begin{equation}
 \Gamma^2g\left\{(\widebar u-\partial_t\Gamma)e_{\chi_v}+\widebar\rho X\bigl(\vartheta_*V_E+(1-\vartheta_*)Y_E\bigr)\right\}_{r=\Gamma}.
 \label{st:eulerbase-interface}
\end{equation}
It vanishes at the piston since $X(t,r_b(t))=0$ and $\widebar u(t,r_b(t))=a$; internal interface fluxes cancel when the regional identities are summed.

For the full corrected system~\eqref{st:actual-transformed-list}, multiply the local equations by $g\mathsf HZ$ and integrate on a moving interval $I(t)$. Integration by parts gives
\begin{equation}\label{st:regional-working-energy}
 \begin{aligned}
 &\frac12\frac{\dd}{\dd t}\int_{I(t)}gZ^{\mathsf T}\mathsf HZr^2\,\dd r
 +\int_{I(t)}Z^{\mathsf T}\mathsf CZr^2\,\dd r
 +\left[\frac{r^2g}{2}Z^{\mathsf T}\mathsf H
       (\mathsf A_0-\dot\Gamma\,\mathrm{Id})Z\right]_{\partial I(t)}\\
 &\quad=\left\langle\frac{gB}{\widetilde\rho\widetilde\theta},
 -2J-\frac{\widetilde c^2}{c_p}(1-\chi)
 \frac{\partial_r\widetilde\theta}{\widetilde\theta}S_\chi
 +\nu\operatorname{div}_rV+f_B\right\rangle_{I(t)}\\
 &\qquad+\left\langle\frac{g(\gamma R_g\Phi_\chi+m_sK_\chi)}{\widetilde\rho c_p},
 \mathcal H_\chi^{\mathrm{rem}}+\frac{\kappa\partial_rT}{\widetilde\theta}\right\rangle_{I(t)}
 +\left\langle\frac{g\widetilde c^2\Phi_\chi}{\widetilde\rho\widetilde\theta},
 \mathcal Pf_\rho\right\rangle_{I(t)}.
 \end{aligned}
\end{equation}
Here the pairings use $r^2\,\dd r$, and the boundary bracket is the right endpoint contribution minus the left one, with $\Gamma(t)$ the corresponding endpoint. At the piston it is zero because $\widetilde u=a$ and $\Phi_\chi=K_\chi=0$; no condition on $B(t,r_b)$ is needed.

Where $\chi_v=0$, the energy in~\eqref{st:regional-working-energy} is exactly the acoustic and entropy part of~\eqref{st:low-full-functional}. On the rear shell, its acoustic part is replaced by~\eqref{st:eulerbase-energy-balance}, with the entropy work from~\eqref{st:euler-entropy-work}. Equivalently, the nonlocal correction to the local energy is
\[
 \frac{\gamma R_g(1-\vartheta_*)}{2}
 \int\frac{g\widetilde\rho}{\widetilde c^2}
       (Y_{\chi_v}^2-V_B^2)r^2\,\dd r.
\]
Its Euler contribution has already been evaluated in~\eqref{st:eulerbase-local-forms}; the coefficient defect is retained in~\eqref{st:actual-potential-defect-exact}. Thus the regional calculation treats the same energy throughout, and internal interface fluxes cancel.

The left-hand sides provide the local compression. The right-hand sides identify the terms to control: the geometric integral $J$, the entropy correction $S_\chi$, the cutoff and wall contributions in~\eqref{st:regional-remaining-source}. The local collar positivity is supplied by Lemma~\ref{st:collar-three-positive}; we estimate the integral and boundary contributions below. The diffusive, coefficient-difference and prescribed-source terms remain outside $\mathscr Q_{\mathrm{ref}}$ in the full energy identity.
Multiply~\eqref{st:eulerbase-energy-balance} by $\gamma R_g$ and add the entropy identity proved in Lemma~\ref{st:euler-entropy-hardy}. Sum it with~\eqref{st:regional-working-energy} after $\chi_v$ vanishes. The resulting reference hyperbolic form is $\mathscr Q_{\mathrm{ref}}$. Interface fluxes cancel before the reference and composite coefficients are separated.

On $\chi_v=1$, Lemma~\ref{st:eulerbase-Schur} leaves $(1-\vartheta_*)\mathscr D_X+\vartheta_*\mathscr D_B$. Let $C_{\mathrm{den}}$ be the weighted constant in the density bound and choose $4C_{\mathrm{den}}^2\vartheta_*\le1-\vartheta_*$; Young's inequality then gives
\[
 C_{\mathrm{den}}\vartheta_*\sqrt{\mathscr D_X\mathscr D_B}
 \le\tfrac14\bigl((1-\vartheta_*)\mathscr D_X+\vartheta_*\mathscr D_B\bigr).
\]
Thus the density term is absorbed independently of the weak shock strength.

For the entropy input in~\eqref{st:regional-working-energy}, first combine the cutoff and wall contributions to $\mathcal H_\chi$. At the moving wall, $\mathcal S(t,r_b(t))=K_s(t,r_b(t))=0$, so $(H_s-\mathcal P\mathcal R_K)(t,r_b(t))=0$. Evaluating $H_s$, $G$ and $J$ at the Euler coefficients and using $w_E=\xi-\widebar u$, we obtain
\begin{equation*}
 H_s-w_EG=-\frac{2{\widebar{u}}w_E}{r{\widebar{\theta}}}B+\frac{2{\widebar{u}}}{{\widebar{\theta}}}J
                  -\frac{2a{\rb}^2J(t,{\rb})}{{\widebar{\theta}} r^2}.
\end{equation*}
Combining the wall terms in~\eqref{st:actual-transformed-list} by integration by parts gives
\begin{equation}
 \frac{2a{\rb}^2J(t,{\rb})}{r^2}
       \int_{\rb}^r\frac{(1-\chi)\partial_y {\widetilde{\theta}}}{{\widetilde{\theta}}^2}\,\dd y.
 \label{st:rank-merged}
\end{equation}
This term vanishes before $I_\chi$, and the principal temperature variation from $I_\chi$ to the forward field is $O(\delta)$.

The forward weight $\omega_{\mathrm{f}}$ starts at one and is smoothed only on a fixed interval in the shock layer. Direct integration gives $\|\omega_{\mathrm{f}}\|_\infty\le1+\pi k_w/\sqrt{c_+}$ and
$\int_\sigma^\infty\omega_{\mathrm{f}}^2/[(\xi-c_+)(\partial_\xi \omega_{\mathrm{f}}) \xi^2]\,\dd\xi\le\pi\|\omega_{\mathrm{f}}\|_\infty^2/(k_w\sqrt{c_+})$.
For the phase polynomial $b_{\mathrm{ph}}$ in~\eqref{match:logphase},
\begin{equation}
 \frac{\partial_t g_{{\mathrm{sh}}} +\sigma \partial_r g_{{\mathrm{sh}}}}{g_{\mathrm{sh}}}
=-k_0d^2b_{\mathrm{ph}}(\log d)h_{\mathrm{sh}},\qquad
 (\partial_t+\sigma\partial_r)h_{\mathrm{sh}}
=-d^2b_{\mathrm{ph}}(\log d)\partial_rh_{\mathrm{sh}}.
 \label{st:audit-phase-weight-exact}
\end{equation}
The phase-speed error is $C_{\mathrm{fix}}d^2(1+|\log d|)^N \mathscr D_{\mathrm{sh}}$, also bounded by that order times $\mathscr E_0$ since $h_{\mathrm{sh}}$ is bounded. The profile coordinate retains $dF_{\mathrm{ph}}$. On $|\zeta|\le C_{\mathrm{fix}}(1+|\log d|)$, the identities $\partial_t g_{{\mathrm{col}}} +\xi \partial_r g_{{\mathrm{col}}}=0$, $\xi-\sigma=d(\zeta+\beta_{\mathrm{ph}})-d^2F_{\mathrm{ph}}$ and $\partial_r g_{{\mathrm{col}}}=O_{\mathrm{fix}}(d)$ give
\begin{equation*}
 |\partial_t g_{{\mathrm{col}}} +\sigma \partial_r g_{{\mathrm{col}}} |
 \le C_{\mathrm{fix}}d^2(1+|\log d|)^N.
\end{equation*}
Outside this interval downstream, use exact Euler similarity derivatives. The fixed inner-cutoff errors are $C_{\mathrm{fix}}d(1+|\log d|)^N$, absorbed by~\eqref{st:param-core-radius}; the additional phase-speed error remains $O_{\mathrm{fix}}(d^2(1+|\log d|)^N)$.

Fix $0<\varepsilon<1$ and take $z_f$ so $u_{\mathrm{sh}}(z)+\sqrt{\gamma\Rg\theta_{\mathrm{sh}}(z)}\le c_++\frac\varepsilon2(\sigma-c_+)$ for $z\ge z_f$, then $\Delta r_{\mathrm{f}}$ with $(\Delta r_{\mathrm{f}}-\nu\beta_{\mathrm{ph}})/\nu\ge z_f+2$. Choose $r_0$ so
\begin{equation*}
 \sup_{0<d\le d(0)}|dF_{\mathrm{ph}}(\log d)|\le1,\qquad
 C_{\mathrm{fix}}
   \sup_{0<d\le d(0)}d(1+|\log d|)^N
       \le\frac\varepsilon2(\sigma-c_+).
\end{equation*}
For $r\ge\sigma\rb/a+\Delta r_{\mathrm{f}}$, this gives $\widetilde u+\widetilde c\le c_++\varepsilon(\sigma-c_+)$ and $\partial_t\xi_*+\xi_*\partial_r\xi_*=0$. The characteristic gap is at least $(1-\varepsilon)(\xi_*-c_+)$, yielding a fixed fraction of $\mathscr D_{\mathrm{out}}$. On the fixed smoothing interval, $\inf h_{\mathrm{sh}}>0$ throughout the phase window, so its $O_{\mathrm{fix}}(d)$ errors are absorbed by increasing $r_0$. The forward tail moment in~\eqref{st:shock-J-front} is then uniform in time.

The cutoff term in~\eqref{st:regional-remaining-source} contributes to the second pairing in~\eqref{st:regional-working-energy}. For an input $f$ supported in $I_\chi$, the definition of $\mathcal P$ gives
\begin{equation}\label{st:cutoff-work-product}
 \left|\left\langle
 \frac{g(\gamma R_g\Phi_\chi+m_sK_\chi)}{\widetilde\rho c_p},
 \mathcal Pf\right\rangle_w\right|
 \le C_{\mathrm{fix}}\left(\int_{I_\chi}r^2|f|\,\dd r\right)
          \left(\int_{\inf I_\chi}^\infty|Z|\,\dd r\right).
\end{equation}
We estimate these two factors for the displayed Euler expression of $H_s-wG$, keeping its wall term combined as in~\eqref{st:rank-merged}.
On $I_\chi$, $r\asymp {\rb}/a$, $|\partial_r \chi |\le Ca/(\delta{\rb})$, ${\widebar{u}}\le C\delta$, and $w_E,{\widebar{\theta}}\asymp1$. Therefore
\begin{equation*}
 \left(\int_{I_\chi}r^2
  \left|(\partial_r \chi) \frac{2{\widebar{u}}w_E}{r{\widebar{\theta}}}B\right|\,\dd r\right)^2
 \le C\delta \mathscr D_{\mathrm{col}}.
\end{equation*}
Indeed, the squared Cauchy coefficient integral is bounded by $C({\rb}/a)\int_{I_\chi}(\partial_r \chi)^2{\widebar{u}}^2\,\dd r\le C\delta$. Splitting $J$ into contributions from the nearby Euler shell and the shock gives
\begin{equation}
 \sup_{I_\chi}|J|\le C\sqrt{\delta}(a/{\rb})^2
           (\mathscr D_{\mathrm{col}}+\mathscr D_{\mathrm{sh}})^{1/2},
 \quad
 \left(\int_{I_\chi}r^2|\partial_r \chi {\widebar{u}}J|\,\dd r\right)^2
 \le C\delta^3(\mathscr D_{\mathrm{col}}+\mathscr D_{\mathrm{sh}}).
 \label{st:sender-J-bound}
\end{equation}
These reference-kernel bounds use the Euler collar length $O(\delta\rb/a)$, $h_E\asymp a/\rb$ and the shock integral $\int h_{\mathrm{sh}}\,\dd r\le C\delta$.
\begin{equation}
 \left(\int_{\inf I_\chi}^\infty |Z|\,\dd r\right)^2
 \le C\{\delta \mathscr D_{\mathrm{col}}
       +C_{\mathrm{fix}}{\rb}^{-2}\mathscr D_{\mathrm{sh}}+\mathscr D_{\mathrm{out}}\}.
 \label{st:receiver-bound}
\end{equation}
Substituting the preceding input bounds and~\eqref{st:receiver-bound} into~\eqref{st:cutoff-work-product} bounds the cutoff contribution by $C\sqrt{\delta}\,(\mathscr D_{\mathrm{col}}+\mathscr D_{\mathrm{sh}}+\mathscr D_{\mathrm{out}})$. Fixing the wave and then enlarging $r_0$ makes the fixed-profile constants uniform. The new sender kernel vanishes on the support of $\chi_v$, while the nonlocal functional gradient~\eqref{st:ac-functional-gradients} has external factor $\chi_v$, so its extra action on the acoustic potential is exactly zero.

For the combined wall term~\eqref{st:rank-merged} in the same pairing, the Euler part satisfies
\begin{equation*}
 |J_E(t,{\rb})|\le C(a/{\rb})^2a^{-3/2}\mathscr D_E^{1/2},
 \qquad |J_{\mathrm{sh}}(t,{\rb})|\le C(a/{\rb})^2\sqrt{\delta} \mathscr D_{\mathrm{sh}}^{1/2}.
\end{equation*}
The key Euler integral is $\int_a^\sigma (-\widebar u')/(H_{\mathrm{Sch}}\xi^4)\,\dd\xi\le Ca^{-3}$. On $\xi\le\xi_0<c_+$ use $(-\widebar u')\le Ca^3/\xi^3$, $H_{\mathrm{Sch}}\ge a^3/(3\xi^3)$, and elsewhere $H_{\mathrm{Sch}}\ge c\xi^2$, $\int (-\widebar u')\le a$. Combining~\eqref{st:rank-merged} and~\eqref{st:receiver-bound}, the principal pairing coefficient is
\begin{equation*}
 C\{\delta a^{3/2}+\delta^{3/2}a^3\}.
\end{equation*}

On $I_{\chi_v}$, $\chi=1$ and $\mathcal V_{\chi_v}$ integrates a kernel of size $O(a/\rb)$ over a length $O(\delta\rb/a)$. Hence
\begin{equation*}
 \|\mathcal V_{\chi_v}\|_{L^2(I_{\chi_v},r^2\,\dd r)}
 \le C\delta\|(X_\chi,V_B)\|_{L^2(I_{\chi_v},r^2\,\dd r)}.
\end{equation*}
Up to $O(\delta)\mathscr D_{\mathrm{col}}$ from these potential terms, the quadratic form $\mathcal Q_{\chi_v,g}$ in~\eqref{st:eulerbase-compression-form} divided by $g\widebar\rho h_E/c_E^2$ is, with $b_X=c_E X_\chi$ and $\ell_1=(\partial_r g)c_E/(gh_E)$,
\begin{equation*}
 (1-\vartheta_*)\chi_v b_X^2+
 \left(1-(1-\vartheta_*)\chi_v+\tfrac{\gamma-1}{2}\mathfrak m^2\right)V_B^2
 +\tfrac{\ell_1}{2}\{\mathfrak m(b_X^2+V_B^2)-2b_X V_B\}.
\end{equation*}
At $\mathfrak m=1$ the last term is $\ell_1(b_X-V_B)^2/2$ and the $V_B^2$ coefficient is at least $(\gamma-1)/2+\vartheta_*$. Thus the form dominates $ck_1(b_X^2+V_B^2)$ for $\ell_1\asymp k_1$ and $0<k_1\ll\vartheta_*$. By~\eqref{st:eulerbase-collar} and the gap bound, $|\mathfrak m-1|\le C\delta$, giving an error at most $C(1+k_1)\delta(b_X^2+V_B^2)$. Fixing $k_1$ first permits its absorption.

The second term of~\eqref{st:eulerbase-integral-form}, containing $\mathfrak C_{\chi_v}$, also reaches the rear shell. Equation~\eqref{st:sender-J-bound}, $\|\partial_r \chi_v \|_1\le C$ and $\widebar u=O(\delta)$ on $I_{\chi_v}$ give $|\mathfrak C_{\chi_v}|\le C\sqrt{\delta}(a/\rb)^2(\mathscr D_{\mathrm{col}}+\mathscr D_{\mathrm{sh}})^{1/2}$. The receiver estimate in~\eqref{st:shock-J-euler} then gives
\begin{equation*}
 \left|\int \frac{g{\widebar{\rho}}}{c_E^2}Y_{\chi_v}\mathfrak C_{\chi_v} r^2\,\dd r\right|
 \le C\sqrt{\delta/a^3}
       \{\mathscr D_E(\mathscr D_{\mathrm{col}}+\mathscr D_{\mathrm{sh}})\}^{1/2}.
\end{equation*}
Its coefficient tends to zero by~\eqref{st:eulerbase-weak-limits}.

Let $\xi_c=\sigma-4c_*\delta$ and $\xi_z=\sigma-3c_*\delta$, and write $r_c=(\rb/a)\xi_c$, $r_z=(\rb/a)\xi_z$. Apply the Schur bound up to $r_c$ and the cutoff matrices beyond it. If $\mathscr D_E^{\mathrm{rear}}$ denotes the restriction of $\mathscr D_E$ to $[\rb,r_c]$, the uniform collar bounds give $\mathscr D_E^{\mathrm{rear}}+\mathscr D_{\mathrm{col}}\asymp \mathscr D_E+\mathscr D_{\mathrm{col}}$. The energy is integrated on the whole domain, so the two interface fluxes~\eqref{st:eulerbase-interface} cancel. The cross-region terms in the acoustic potential and geometric sources are bounded by
\begin{equation*}
 C\left(\delta+\sqrt{\delta/a^3}\right)
       (\mathscr D_E^{\mathrm{rear}}+\mathscr D_{\mathrm{col}}+\mathscr D_{\mathrm{sh}}+\mathscr D_{\mathrm{out}}).
\end{equation*}

On $r<r_c$ truncate only the Schur and Hardy integrals at $r_c$. This shortens their positive kernel integrals and leaves $\mathscr D_{\mathrm{col}}$ available on $r\ge r_c$. The contribution from $r_c<r<r_z$ in $\mathcal V_{\chi_v}$ is constant on the rear interval. By Cauchy's inequality,
\begin{equation*}
 |V_{\mathrm{tail}}|^2\le C\delta(a/\rb)^2\mathscr D_{\mathrm{col}},\qquad
 \int_{\rb}^{r_c}h_EH_{\mathrm{Sch}}|\mathcal V_{\chi_v}-V_{\mathrm{tail}}|^2r^2\,\dd r
 \le Ca^2 \mathscr D_E^{\mathrm{rear}}.
\end{equation*}
The second bound is the restricted potential-kernel estimate in the proof of Lemma~\ref{st:euler-entropy-hardy}. In the integral involving $Y_{\chi_v}$, the constant tail therefore contributes at most $C\sqrt{\delta}(\rb/a)^2\sqrt{\mathscr D_{\mathrm{col}}}$. Combining this with the internal bound $C(\rb/a)^2a^{-3/2}\sqrt{\mathscr D_E^{\mathrm{rear}}}$ and~\eqref{st:sender-J-bound} gives
\begin{equation*}
 C\sqrt{\delta/a^3}\sqrt{\mathscr D_E^{\mathrm{rear}}(\mathscr D_{\mathrm{col}}+\mathscr D_{\mathrm{sh}})}
 +C\delta\sqrt{\mathscr D_{\mathrm{col}}(\mathscr D_{\mathrm{col}}+\mathscr D_{\mathrm{sh}})}.
\end{equation*}
The potential is not split in the energy, so its trace agrees across $r_c(t)$ and the interface fluxes cancel.

To estimate the entropy input, fix $k_w$ and use the weight range
\begin{equation}\label{st:param-weight-window}
 1\le g\le2(1+\pi k_w/\sqrt{c_+}).
\end{equation}
Since~\eqref{st:ac-functional-gradients} contains $g$ but not its derivatives, the Hardy constant $C_H$ is independent of the slopes and $m_s$. On $[\rb,r_z]$ we have $\chi=1$ and $K_\chi=K_s$. Write $\mathscr D_A^-,\mathscr D_K^-$ for the physical acoustic and entropy dissipations on this interval, with integrands $h_E(X_\chi^2+H_{\mathrm{Sch}}V_B^2)$ and $h_EK_\chi^2$ against $r^2\,\dd r$. Use the Euler acceleration $\mathcal A_E$ on the shell. The two entropy sources restricted to $[\rb,r_z]$ are
\begin{equation*}
 f_X^-=\frac{(\partial_r \widebar u) K_\chi}{\widebar\rho c_p},\qquad
 f_B^-=\frac1{c_p}\left(\mathcal A_E K_\chi
                 -2\int_r^{r_z}\mathcal A_E K_\chi\,\frac{\dd y}{y}\right).
\end{equation*}
Evaluating the integrand at $(t,y)$ and truncating the Hardy integrals at $r_z$, where $\chi_v=0$, gives
\begin{equation}\label{st:param-internal-entropy-pair}
 \big|\langle\partial_X\mathscr E_{\mathrm{ac}},f_X^-\rangle_{[\rb,r_z]}
       +\langle\partial_B\mathscr E_{\mathrm{ac}},f_B^-\rangle_{[\rb,r_z]}\big|
       \le C_H\sqrt{\mathscr D_A^-\mathscr D_K^-}.
\end{equation}
All pairings use $r^2\,\dd r$. With the original shock matching cutoff, the complementary source is
\begin{equation*}
 f_B^{\mathrm{tail}}=-\frac2{c_p}\int_{r_z}^\infty(H_-\mathcal A_E+\mathcal A_{\mathrm{sh}})(t,y)K_\chi(t,y)\,\frac{\dd y}{y}.
\end{equation*}
 Cauchy's inequality, the collar length $O(\delta\rb/a)$ and $\int h_{\mathrm{sh}}\,\dd r\le C\delta$ give
\begin{equation*}
 |f_B^{\mathrm{tail}}|\le C\sqrt{\delta}(a/\rb)^2
                               (\mathscr D_{\mathrm{col}}+\mathscr D_{\mathrm{sh}})^{1/2}.
\end{equation*}
Since $\int_a^{\xi_z}\xi^2/((-\widebar u') H_{\mathrm{Sch}})\,\dd\xi\le Ca^{-3}$, the full gradient satisfies
\begin{equation*}
 \int_{\rb}^{r_z}|\partial_B\mathscr E_{\mathrm{ac}}|r^2\,\dd r
 \le C_H(\rb/a)^2a^{-3/2}(\mathscr D_A^-)^{1/2}.
\end{equation*}
For the potential term exchange the integrals in~\eqref{st:ac-functional-gradients} and use the total variation of $\widebar\rho$, as in the proof of Lemma~\ref{st:shock-J-global}. It follows that
\begin{equation*}
 |\langle\partial_B\mathscr E_{\mathrm{ac}},f_B^{\mathrm{tail}}\rangle_{[\rb,r_z]}|
 \le C_H\sqrt{\delta/a^3}\,(\mathscr D_A^-)^{1/2}
                                (\mathscr D_{\mathrm{col}}+\mathscr D_{\mathrm{sh}})^{1/2}.
\end{equation*}

Choose $\vartheta_*$ small enough to absorb the density kernel in the Schur bound and then $0<k_1\ll\vartheta_*$. Before the weak-branch errors, the acoustic forms on $[\rb,r_z]$ retain $\mu_A \mathscr D_A^-$ with $\mu_A=c\min(\vartheta_*,k_1)$, while the entropy energy supplies $c_Km_s\mathscr D_K^-$. Young's inequality in~\eqref{st:param-internal-entropy-pair} uses at most $\mu_A \mathscr D_A^-/4+(C_H^2/\mu_A)\mathscr D_K^-$. Take
\begin{equation}\label{st:param-ms-threshold}
 m_s\ge\max\left\{2,\frac{C_{\mathrm{br}}}{k_1},
                          \frac{4C_H^2}{c_K\mu_A}\right\}.
\end{equation}
Here $C_{\mathrm{br}}$ is the Young inequality constant for the entropy cross term where $\chi=1$ and the weight slope is still of order $k_1$. Beyond that interval choose $k_2$ sufficiently large for Lemma~\ref{st:collar-three-positive}. On the planar reference, $q_\chi=1$, $(\sigma-u_{\mathrm{sh}})/\sqrt{\gamma R_g\theta_{\mathrm{sh}}}=1+O(\delta)$ and $\partial_r g_{\mathrm{sh}}/g_{\mathrm{sh}}=k_0h_{\mathrm{sh}}$. The same Schur complement with slope $k_0$, together with~\eqref{st:actual-profile-tangent}, gives shock compression up to an $O(\delta h_{\mathrm{sh}})$ matrix error. Choose $k_0$ large enough first and then weaken the shock to absorb that error. The two collar slopes are joined on intervals of length $O(\delta)$ as described below. Finally choose $A_*$ large enough for~\eqref{st:low-positive-bound} and for the gradient terms below. These choices leave a coefficient $c_{\mathrm{ref}}>0$ in the reference dissipation, independent of the weak branch.

Choose $\chi_{g,1},\chi_{g,2}$ smooth, nonnegative and compactly supported. Take $\chi_{g,1}=1$ on the acoustic cutoff and a following connector of length $3c_*\delta/8$, raising it smoothly on the Euler collar immediately left of $\xi_c$. There $(-\widebar u'),H_{\mathrm{Sch}}\asymp1$, so the extra weight derivative costs at most $Ck_1$ times acoustic compression and is absorbed by the fixed $k_1\ll\vartheta_*$. Set $\chi_{g,2}=0$ on $\xi\le\xi_z$, rising smoothly on $\xi_z<\xi<\xi_z+c_*\delta/4$ to $1$. During the rise $\chi_{g,1}$ preserves the positive slope lower bound; $\chi_{g,1}$ decreases only after $\chi_{g,2}$ has reached $1$. On this interval, $\chi=1$ but the total slope has not yet reached $k_2$, so we cannot yet apply Lemma~\ref{st:collar-three-positive}. Here $\chi_v=0$, $q_\chi=0$, and the full three-component sonic-limit form is
\begin{equation*}
 \frac{\gamma+1}{2}B^2+k_s^2
 +\sqrt{\frac{\gamma-1}{m_s}}(b-B)k_s
 +\frac{\ell_1}{2}\{(b-B)^2+k_s^2\},
 \qquad \ell_1=\frac{(\partial_r g)c_E}{gh_E}.
\end{equation*}
Here $b=c_E\Phi_\chi$ and $\ell_1\ge c k_1$; raising it to fixed $O(k_2)$ only adds a nonnegative square. Young's inequality gives
\begin{equation*}
 \sqrt{\frac{\gamma-1}{m_s}}|b-B||k_s|
 \le\frac{ck_1}{4}(b-B)^2+
                   \frac{C}{m_sk_1}k_s^2.
\end{equation*}
The condition $m_s\ge C_{\mathrm{br}}/k_1$ in~\eqref{st:param-ms-threshold} gives the lower bound $c k_1(b^2+B^2+k_s^2)$. Weakening the branch absorbs the $C_{m_s,k_2}\delta$ matrix error. Since $\chi_{g,2}=1$ before $\chi$ changes, the $k_2$ matrix bound applies there.

Keep $\chi_{g,2}=1$ through $\xi=\sigma+c_*\delta$, and decrease it smoothly, remaining nonnegative, only in $\sigma+c_*\delta<\xi<\sigma+2c_*\delta$, setting it to zero afterward. Define
\begin{equation*}
 g_{\mathrm{col}}=1+\int_a^\xi(k_1\chi_{g,1}+k_2\chi_{g,2})\,\dd\eta.
\end{equation*}
This weight is positive, nondecreasing and constant beyond the slope support. On the decreasing-slope interval the reference state is stationary and $\xi-\sigma\ge c_*\delta$. Fix the branch and enlarge $r_0$ until $\widetilde u+\widetilde c\le c_++(\sigma-c_+)/2<\sigma$. Since $\partial_t g_{{\mathrm{col}}}=-\xi \partial_r g_{{\mathrm{col}}}$, the weight matrix
\begin{equation*}
 \frac{\partial_r g_{{\mathrm{col}}}}{2{\widetilde{\rho}}{\widetilde{\theta}}}
 \{(\xi-{\widetilde{u}})(b^2+B^2+k_s^2)-2\widetilde c\,b B\}
\end{equation*}
is nonnegative; it contains no derivative of the slope $\chi_{g,2}$.

On the fixed core, $\chi_{g,2}$ is constant, $\xi-\sigma=O_{\mathrm{fix}}(d(1+|\log d|)^N)$ and $\partial_r g_{{\mathrm{col}}}=O_{\mathrm{fix}}(d)$. The difference between the similarity and planar speeds therefore costs $C_{\mathrm{fix}}d^2(1+|\log d|)^N\mathscr E_0$. The weak planar matrix error is absorbed by the preceding choice of $k_0$ and $\delta$; any remaining $C_{\mathrm{fix}}d|Z|^2$ core term is absorbed by $\varepsilon \mathscr D_{\mathrm{sh}}$ using $\inf h_{\mathrm{sh}}>0$ on that core and sufficiently large $r_0$. Outside the core use Euler compression behind and forward characteristic positivity ahead. Derivatives $\partial_\xi \chi_{g,1},\partial_\xi \chi_{g,2}$ occur only in the diffusion companion and cost $C_{\mathrm{fix}}r_b^{-2}$.

With the weights fixed, weaken the branch as required for~\eqref{st:low-transform-coeff} and impose the compression condition
\begin{equation}\label{st:param-single-weak-condition}
 C_{\mathrm{wt}}\left(a^2+\delta+\sqrt{\delta/a^3}\right)
          \le\frac{\min(1,c_{\mathrm{ref}})}{64}.
\end{equation}
Here $C_{\mathrm{wt}}$ includes the fixed weight constants. The variation of the collar weight is $O((k_1+k_2)\delta)$ and $\log g_{\mathrm{sh}}=O(k_0\delta)$, so further decreasing the strength realizes~\eqref{st:param-weight-window}. With $a$ now fixed, take $\varepsilon$ to be a small fraction of $c_{\mathrm{ref}}$. On the chosen compact shock core let $h_{\min}=\inf h_{\mathrm{sh}}>0$. Increase $r_0$ until~\eqref{st:low-transform-coeff} holds and the phase, tail and coefficient errors satisfy
\begin{align}
 C_{\mathrm{fix}}\sup_{0<y\le d(0)}y(1+|\log y|)^N
       &\le\varepsilon h_{\min}, \label{st:param-core-radius}\\
 C_{\mathrm{fix}}/r_0&\le1,\qquad C_{\mathrm{fix}}(r_0^{-1}+r_0^{-2})\le\varepsilon.
 \label{st:param-tail-radius}
\end{align}
Here $C_{\mathrm{fix}}$ includes the tail constant in~\eqref{res:shock-radial-moments}; the first bound gives $|U_{\mathrm{sh}}|/r^2\le h_{\mathrm{sh}}/r$. This constant and $h_{\min}$ may depend on the fixed branch. The chosen parameters absorb the coupling and core errors and give the asserted lower bound.\qedhere
\end{proof}

For the composite background, denote by $\mathfrak R_{\mathrm{actual}}\ge0$ the sum of the absolute values of the coefficient-difference terms in the local compression, acoustic potential, geometric integral, entropy correction and thermal work. Differences are taken with the corrected shock center and perturbation variables fixed, after primitive integration by parts, exact cancellations and combination of the wall terms. The prescribed-source contribution is the directional derivative of the quadratic energy with the background fixed:
\[
 \mathfrak R_{\mathrm{src}}
 =\left.\frac{\dd}{\dd\epsilon}
 \mathscr E_0\bigl[(q,j,\mathfrak e)+\epsilon(f_\rho,f_m,f_E)\bigr]
 \right|_{\epsilon=0}.
\]
Here $f_\rho,f_m,f_E$ are the prescribed conservative sources; background residuals multiplying the perturbation remain in $\mathfrak R_{\mathrm{actual}}$.

Compression controls the primitives, but the low-order estimate also requires the physical variables $q,V,T$. We add the physical energy and thermal cross term in~\eqref{st:low-full-functional} to obtain the following estimate with the coefficient and forcing errors still retained.
\begin{lemma}\label{st:thermal-dissipation}
Fix the preceding weights and take $A_*$ sufficiently large. For a sufficiently weak shock branch and sufficiently large $r_0$, the linear system~\eqref{st:actual-transformed-list} with $V(t,r_b)=(\partial_rT)(t,r_b)=0$ satisfies, for some $c,C>0$,
\begin{equation}\label{st:diffusion-remainder-budget}
 \partial_t\mathscr E_0+c\mathscr D_{\mathrm{low}}
 \le(C\delta^2+C_{\mathrm{fix}}r_b^{-1})(\mathscr D_E+\mathscr D_{\mathrm{col}}+\mathscr D_{\mathrm{sh}})
 +C_{\mathrm{fix}}r_b^{-2}\mathscr E_0+\mathfrak R_{\mathrm{actual}}+|\mathfrak R_{\mathrm{src}}|.
\end{equation}
The coefficient and prescribed-source contributions are retained on the right.
\end{lemma}
\begin{proof}
Use the local energy multipliers $g\gamma R_g\Phi_\chi$, $gB/(\widetilde\rho\widetilde\theta)$ and $gm_sK_\chi/(\widetilde\rho c_p)$ in~\eqref{st:actual-transformed-list}, and integrate with measure $r^2\,\dd r$. To include the thermal cross term, put $F_B=\partial_t^{[\widetilde u]}B$ and $F_K=\mathcal K K_\chi$ for the full right-hand sides, including the prescribed sources. Differentiation and integration by parts give
\begin{equation}\label{st:thermal-companion-exact}
 -\partial_t\int c_{\mathrm{th}} B\operatorname{div}_r K_\chi r^2\,\dd r
=\int\{-(\partial_t^{[\widetilde u]} c_{\mathrm{th}})B\operatorname{div}_r K_\chi
              -c_{\mathrm{th}} F_B\operatorname{div}_r K_\chi+(\partial_r (c_{\mathrm{th}} B)) F_K\}r^2\,\dd r.
\end{equation}
Indeed, $\partial_t^{[\widetilde u]} \operatorname{div}_r K_\chi=\operatorname{div}_r F_K-\beta\operatorname{div}_r K_\chi$. The $\beta$ term cancels the derivative of the transported measure, and $F_K(t,\rb)=\partial_t^{[a]} K_\chi(t,\rb)=0$. Unless otherwise indicated, the integrals below use $r^2\,\dd r$ over $r\ge\rb$.

Set $b_{\mathrm{th}}=g/(\widetilde\rho c_p\widetilde\theta)$. The pressure part of $F_B$ is $-p_L$, where $p_L=\widetilde\rho c_pT-\widetilde\rho\widetilde\theta s$. We combine its contribution in~\eqref{st:thermal-companion-exact} with the local viscous and heat terms before estimating any of them. Integration by parts and~\eqref{st:entropy-correction-recovery} give the working identity
\begin{equation}\label{st:thermal-local-work}
 \begin{aligned}
 &\int\left\{\nu c_pb_{\mathrm{th}}B\operatorname{div}_rV
   +\kappa b_{\mathrm{th}}(\gamma R_g\Phi_\chi+m_sK_\chi)\partial_rT
   +c_{\mathrm{th}}p_L\operatorname{div}_rK_\chi\right\}\\
 &=-\int\frac g{\widetilde\theta}\left(\nu V^2
        +\frac{\kappa}{\widetilde\theta}T^2
        +\frac{\kappa(m_s-1)\widetilde\theta}{c_p^2}s^2\right)
 +\nu c_p\int V\{b_{\mathrm{th}}(\partial_r\widetilde u)\phi-(\partial_rb_{\mathrm{th}})B\}\\
 &\quad+\kappa\int\left\{b_{\mathrm{th}}(1-\chi)G
 \left(\gamma T+\frac{(m_s-1)\widetilde\theta}{c_p}s\right)
 -(\partial_rb_{\mathrm{th}})(\gamma R_g\Phi_\chi+m_sK_\chi)T\right\}.
 \end{aligned}
\end{equation}
The boundary terms vanish since $V=\Phi_\chi=K_\chi=0$ at the piston. The mixed $Ts$ term cancels between the entropy heat and companion pressure terms. The resulting squares control $V,T,s$, hence $q$ by its defining entropy relation. The quadratic part of~\eqref{st:relative-law}, multiplied by $A_*$, supplies the gradient terms in $\mathscr D_{\mathrm{phys}}$.

The remaining local terms are the viscous product in the second line and the thermal products in the third line of~\eqref{st:thermal-local-work}. They are combined with the nonlocal parts of the gradients~\eqref{st:ac-functional-gradients} paired with the diffusion terms in~\eqref{st:actual-transformed-list}, and the part of~\eqref{st:thermal-companion-exact} left after its pressure term is removed:
\begin{equation*}
 \int\left\{-(\partial_t^{[\widetilde u]}c_{\mathrm{th}})B\operatorname{div}_rK_\chi
   -c_{\mathrm{th}}(F_B+p_L)\operatorname{div}_rK_\chi
   +\partial_r(c_{\mathrm{th}}B)F_K\right\}.
\end{equation*}
Here $F_B+p_L$ and $F_K$ are given by~\eqref{st:actual-transformed-list}. Together with the source work in the regional and physical identities, the prescribed-source terms give $\mathfrak R_{\mathrm{src}}$. In each remaining pairing, retain the absolute value of the composite--reference coefficient difference in $\mathfrak R_{\mathrm{actual}}$; the estimates below concern the reference terms.

We use two elementary kernel bounds. For $\mathfrak n(c)^2=\int r|c|^2\,\dd r$, the weighted kernels of the primitive operators give
\begin{equation}\label{st:ledger-HS}
 \|\mathcal Q(cf)\|_w\le\mathfrak n(c)\|f\|_w,\qquad \mathcal Q=\mathcal P,\mathcal I.
\end{equation}
Under $f\mapsto rf$, the kernels are $r^{-1}c(y)y\mathbf1_{y<r}$ and $rc(y)y^{-1}\mathbf1_{r<y}$; their squared integrals prove~\eqref{st:ledger-HS}. If $\mathscr D_{\mathrm{phys}}$ controls the input and $\mathscr E_0$ controls $Z_0$, Young's inequality gives
\begin{equation}\label{st:ledger-physical-pair}
 |\langle Z_0,\mathcal Q(cf)\rangle_w|
 \le\varepsilon\mathscr D_{\mathrm{phys}}+C_\varepsilon\mathfrak n(c)^2\mathscr E_0.
\end{equation}
For the viscous product in~\eqref{st:thermal-local-work},~\eqref{st:actual-profile-tangent} bounds its planar contribution by $\varepsilon\nu\|V\|_w^2+C_\varepsilon\delta^2\mathscr D_{\mathrm{sh}}$. The local reference coefficients and their derivatives are bounded in the Euler shell by their stated similarity scales.

Young's inequality bounds the products $\operatorname{div}_rV\,s$ and $V\partial_rT$ by $\varepsilon\|s,V\|_w^2+C_\varepsilon\|\partial_rV,V/r,\partial_rT\|_w^2$. Fix $\varepsilon$ below the zeroth-order coercivity constant, then choose $A_*>2C_\varepsilon$ to absorb the gradient terms. Terms in the acoustic potential with $\partial_r T,\partial_r V$ are integrated by parts before applying Young's inequality. For instance, with $a_{\chi_v}=\chi_v\partial_r \widetilde u /(\widetilde\rho c_p\widetilde\theta)$ and $b_Y=g\widetilde\rho Y_{\chi_v}/\widetilde c^2$,
\begin{equation*}
 -\int a_{\chi_v}\,\mathcal P b_Y\,\partial_r T
=\int T\{a_{\chi_v} b_Y+(\partial_r a_{\chi_v}) \mathcal P b_Y\}.
\end{equation*}
The boundary terms vanish since $\mathcal P b_Y(t,\rb)=0$ and $\chi_v$ has bounded support. For the lower integral terms of~\eqref{st:actual-transformed-list} and~\eqref{st:actual-HL-RK-list}, the corresponding endpoints vanish by $V(t,\rb)=(\partial_r \widetilde\theta) (t,\rb)=0$. The Euler and shock kernels defined above satisfy
\begin{equation}\label{st:heat-companion-J}
 \|J_E\|_w^2\le C_{\mathrm{fix}}\rb^{-1}\mathscr D_E,\qquad
 \|J_{\mathrm{sh}}\|_w^2\le C_{\mathrm{fix}}\delta d\mathscr D_{\mathrm{sh}}.
\end{equation}
For the Euler bound, $H_-|\partial_r \widebar u -\widebar u/r|\le Ch_E$, $H_-|\mathcal A_E|=w_Eh_E$ and $\phi=\Phi_\chi-K_\chi/c_p$. The squared weighted kernels therefore give
\begin{equation*}
 \|J_E\|_w^2
 \le C\left(\int\frac{h_E}{rH_{\mathrm{Sch}}}\,\dd r
                     +\int\frac{w_E^2h_E}{r}\,\dd r\right)\mathscr D_E
 \le C_{\mathrm{fix}}\rb^{-1}\mathscr D_E.
\end{equation*}
On $\operatorname{supp}H_-$, the substitution $r=\rb\xi/a$ leaves finite fixed-branch integrals on $[a,\sigma]$, with the same cutoff in the source and $\mathscr D_E$. For the shock term, the coefficient bound of Lemma~\ref{st:shock-J-global} gives $\|J_{\mathrm{sh}}\|_w^2\le C(\int h_{\mathrm{sh}}/r\,\dd r)\mathscr D_{\mathrm{sh}}$; the $k=1$ moment in~\eqref{res:shock-radial-moments} yields the second bound in~\eqref{st:heat-companion-J}. Pair~\eqref{st:heat-companion-J} with $s$ by Young's inequality. For the reference $G$ terms in~\eqref{st:thermal-local-work} and the pairing of $J$ with $(1-\chi)G$ in the companion remainder,~\eqref{st:moment-tail-physical} and $h_{\mathrm{sh}}\le C\delta^2$ give
\begin{equation*}
 \|G\|_w^2\le C_{\mathrm{fix}}\rb^{-1}\mathscr D_E+C\delta^2\mathscr D_{\mathrm{sh}}
 +C\delta^3a^3\mathscr D_E.
\end{equation*}
It remains to bound the coefficient-derivative terms in~\eqref{st:thermal-local-work} and the displayed companion remainder. Their local reference coefficient squares are bounded by $C_{\mathrm{fix}}\rb^{-2}$ in the Euler shell and $C\delta^2h_{\mathrm{sh}}$ on the shock. Apply~\eqref{st:ledger-physical-pair} to second-derivative kernels and combine rank-one terms by~\eqref{st:rank-merged}. Fixing $A_*$ before the branch and then enlarging $r_0$ absorbs the corresponding reference background terms of~\eqref{st:relative-law}. The viscous and thermal squares retain a fixed fraction of $\mathscr D_{\mathrm{phys}}$. Add the regional compression estimate of Lemma~\ref{st:regional-compression} and substitute the preceding bounds into~\eqref{st:thermal-local-work},~\eqref{st:thermal-companion-exact} and the physical energy identity. Taking the Young parameters sufficiently small gives~\eqref{st:diffusion-remainder-budget}, with the coefficient differences and forcing left as $\mathfrak R_{\mathrm{actual}}$ and $\mathfrak R_{\mathrm{src}}$.
\end{proof}

\subsection{Coefficient errors and the linear estimate}
The coefficient and prescribed-source terms retained in~\eqref{st:diffusion-remainder-budget} are estimated separately below to close the linear estimate.
For a fixed integer $N\ge0$ covering the logarithmic powers in the coefficient estimates, set
\begin{equation}\label{st:energy-coefficient}
 \mathfrak a(t)=C_{\mathrm{fix}}d^{13/12}(1+|\log d|)^N.
\end{equation}
We measure the prescribed residuals by
\begin{equation}\label{st:residual-budget}
 B_{\mathrm{res}}(t)=C_{\mathrm{fix}}\sum_{i\in\{\rho,m,E\}}
  \left(\|\mathcal R_i\|_w+\int_{\rb}^\infty|\mathcal R_i(t,r)|r^{3/2}\,\dd r\right)
 \le C_{\mathrm{fix}}d^{7/6}(1+|\log d|)^N.
\end{equation}

\begin{lemma}\label{st:actual-comparison-bound}
Fix the weights as above. For each $\varepsilon>0$, a sufficiently weak branch and then sufficiently large $r_0$ give
\begin{equation*}
 \mathfrak R_{\mathrm{actual}}\le\varepsilon \mathscr D_{\mathrm{low}}
   +C_{\mathrm{fix},\varepsilon}d^{13/12}(1+|\log d|)^N\mathscr E_0.
\end{equation*}
Here $\mathfrak R_{\mathrm{actual}}$ is the coefficient-error sum retained in~\eqref{st:diffusion-remainder-budget}.
\end{lemma}
\begin{proof}
We apply the coefficient comparison to~\eqref{st:regional-working-energy}, the acoustic balance~\eqref{st:eulerbase-energy-balance} and the thermal identity~\eqref{st:thermal-local-work}. Keep the corrected shock center and the variables $Z$ fixed. A prefixed $\Delta$ denotes an actual coefficient minus its stated Euler or planar reference. The local compression difference is
\[
 \int Z^{\mathsf T}\Delta\mathsf C Z\,r^2\,\dd r,
\]
where $\mathsf C$ is given by~\eqref{st:actual-compression-definition}. The remaining differences arise in the acoustic potential, the geometric integral $J$, the entropy resolvent and the thermal terms of~\eqref{st:thermal-companion-exact} and~\eqref{st:thermal-local-work}. We first record the equations that identify these terms, so that the estimates below are applied to specified sources. All constants are uniform in $t,r_0$ on the fixed branch.

To identify the errors in the acoustic potential, use $\chi=1$ on $\operatorname{supp}\chi_v$. Set $n=\partial_r\widetilde\rho/\widetilde\rho$, $m_\rho=M/\widetilde\rho$, and
\begin{equation*}
 \begin{aligned}
 \eta_a&=\operatorname{div}_r ({\widetilde{\rho}}X_\chi),\qquad
 \mathfrak q=nV_B+(\partial_r\widetilde u) X_\chi,\\
 \mathfrak J_A&=-2\mathcal I\{((\partial_r\widetilde u)/r-{\widetilde{u}}/r^2)B-\mathcal A {\widetilde{\rho}}X_\chi/r\},\qquad
 \mathfrak J_0=(\partial_r\widetilde u) V_B-\mathcal A X_\chi+\mathfrak J_A/{\widetilde{\rho}}.
 \end{aligned}
\end{equation*}
Here $\mathcal F_B=\mathcal T(\mathcal A K_\chi)/c_p+\nu\operatorname{div}_rV+f_B$, and $f_X$ is the right-hand side of the first equation in~\eqref{st:actual-transformed-list} except $-m_\rho X_\chi$. On this interval, the acoustic equations are
\begin{equation*}
 \partial_t^{[\widetilde u]} X_\chi+\partial_r B /{\widetilde{\rho}}=f_X-m_\rho X_\chi,\qquad
 \partial_t^{[\widetilde u]} V_B+\widetilde c^2\eta_a/{\widetilde{\rho}}=\mathfrak J_0-m_\rho V_B+\mathcal F_B/{\widetilde{\rho}}.
\end{equation*}
The geometric term $\mathfrak J_A$ depends on $B$ and $\widetilde\rho X_\chi$. The entropy terms enter through the displayed sources. Using $\partial_t^{[\widetilde u]} n+(\partial_r\widetilde u) n=\partial_r m_\rho -\partial_r \beta$ and $\partial_t^{[\widetilde u]} (\partial_r\widetilde u)+(\partial_r\widetilde u)^2=\partial_r \mathcal A$, differentiation gives
\begin{equation}
 \begin{aligned}
 \partial_t \mathfrak q +\partial_r ({\widetilde{u}}\mathfrak q)
  &=-\partial_r(\mathfrak J_0-m_\rho V_B)+\mathfrak F,\\
 \mathfrak F
 &=-m_\rho\left(V+\frac{(\partial_r\widetilde u)K_\chi}{\widetilde\rho c_p}\right)
 -\frac{\mathfrak P\eta_a}{\widetilde\rho}
 +\frac n{\widetilde\rho}\left(\frac{\mathcal T(\mathcal AK_\chi)}{c_p}
       +\nu\operatorname{div}_rV+f_B\right)\\
 &\quad+\frac{\partial_r\widetilde u}{\widetilde\rho c_p}
       \left((\partial_r\widetilde u)K_\chi
       +\frac\kappa{\widetilde\theta}\partial_rT
       +\mathcal H_\chi+c_p\mathcal Pf_\rho\right),\\
 \mathfrak P&=\mathcal A+\widetilde c^2n
=\frac{\nu\mathcal L{\widetilde{u}}+F_m}{{\widetilde{\rho}}}-(\gamma-1){\widetilde{\theta}}\partial_r {\widetilde{\mathfrak{s}}}.
 \end{aligned}
 \label{st:actual-potential-defect-exact}
\end{equation}
The momentum equation gives the last identity. The total derivative $\partial_r(m_\rho V_B)$ removes $\partial_rM$ from the error and leaves the physical velocity $V$. Since $\chi=1$,~\eqref{st:entropy-correction-recovery} gives $\eta_a=q+\widetilde\rho s/c_p$; hence the $\mathfrak P$ term has a physical input and uses~\eqref{st:ledger-physical-pair}.

Integrating the first identity in~\eqref{st:actual-potential-defect-exact} gives the evolution of $\mathcal V_{\chi_v}$; with $\partial_t^{[\xi]}=\partial_t+\xi\partial_r$, it reads
\begin{equation*}
 \partial_t^{[\widetilde u]}\mathcal V_{\chi_v}
 =\chi_v(\mathfrak J_0-m_\rho V_B)+\mathcal I\!\left[\chi_v\mathfrak F+(\partial_r\chi_v)
 \left\{\frac{\mathfrak J_A}{\widetilde\rho}
 -\left(\frac{2\widetilde u}{r}+\partial_t^{[\xi]}\log\widetilde\rho\right)V_B
 -(\partial_t^{[\xi]}\widetilde u)X_\chi\right\}\right].
\end{equation*}
For Euler coefficients the two similarity derivatives vanish, recovering the reference cutoff commutator. Thus the new terms to estimate are the displayed coefficient differences in $\mathfrak F$ and the two similarity derivatives in the cutoff integral.

The geometric integral also samples the shock beyond $\operatorname{supp}\chi_v$. To retain its decay, use $J=J_E+J_{\mathrm{sh}}+\Delta J$ and $e_J$ from Lemma~\ref{res:shock-coefficient-moments}, with exact correction
\begin{equation*}
 \Delta J=\mathcal I\left\{
 \left[\frac{\partial_r e_J +(\partial_r H_-) (\widebar u-u_-)}r-\frac{e_J}{r^2}\right]B
 -\frac{\mathcal A-H_-\mathcal A_E-\mathcal A_{\mathrm{sh}}}r\phi\right\}.
\end{equation*}
Finally, the entropy correction itself changes with the background. Let $S_E$ solve~\eqref{st:actual-S-resolvent} with Euler coefficients, zero lower-end value and the same $(\Phi_\chi,B)$. Set $\Delta S=S_\chi-S_E$ and $\Delta N=r^2\Delta S$, which is independent of $r$ beyond the support of $\chi$. The exact difference equation is
\begin{equation*}
 \begin{aligned}
 (\operatorname{div}_r+\chi\partial_r\log\widetilde\theta)\Delta S
 &=-\chi\left\{\Delta(\beta/\widetilde\theta)B
       +\Delta(\partial_r\log\widetilde\theta)(c_p\Phi_\chi+S_E)\right\},\\
 \Delta S(t,r_b(t))&=0.
 \end{aligned}
\end{equation*}
Physical inputs use~\eqref{st:ledger-physical-pair}. For two energy factors,~\eqref{st:ledger-HS} and coercivity instead give
\[
 |\langle Z_0,\mathcal Q(cZ_1)\rangle_w|
 \le C\mathfrak n(c)\mathscr E_0,
\]
so the unsquared kernel norm must be integrable.

For the local compression difference, evaluating the expansion~\eqref{st:actual-compression-expanded} at the Euler coefficients gives~\eqref{st:collar-full-matrix}, controlled by Lemma~\ref{st:collar-three-positive}. The planar part is controlled by the Schur-complement estimate in Lemma~\ref{st:regional-compression}. We transfer these reference bounds to the composite coefficients.

By~\eqref{st:actual-tail-splitting}, the nonintegrable $dh_{\mathrm{sh}}$ error is absorbed by compression. Its constant remainder is used only in local forms; nonlocal kernels retain the exponential tails. The downstream glued state $\mathcal O+(I-T_-)$ has Euler plus planar derivatives up to~\eqref{st:actual-tail-splitting} and $O_{\mathrm{fix}}(d^2(1+|\log d|)^N)$. On the cutoff interval $-L_0-1<\zeta<-L_0$, the positive lower bound for $h_{\mathrm{sh}}$ absorbs the $O_{\mathrm{fix}}(d)$ terms; elsewhere behind the core retain $h_E\asymp_{\delta}a/r_b$. Use the sonic matrix only on $\xi\ge\sigma-C\delta$ after the acoustic cutoff, and the full Euler-shell estimate further downstream.

On the entropy cutoff and downstream collar, $\partial_r g_{{\mathrm{col}}} /g_{\mathrm{col}}\asymp k_2h_E$; the fixed inner transition is instead controlled by $\mathscr D_{\mathrm{sh}}$. Also $\partial_r g_{{\mathrm{sh}}} /g_{\mathrm{sh}}=k_0h_{\mathrm{sh}}$, with total logarithmic variation $O((k_0+k_2)\delta)$. The similarity-speed error on the fixed core is $O_{\mathrm{fix}}(d^2(1+|\log d|)^N)$, and the planar factor has the phase-speed error~\eqref{st:audit-phase-weight-exact}. The forward slope uses characteristic positivity. On the collar where $\chi_v=0$ and on the fixed shock core, fixing $m_s,k_2,k_0$, then the weak branch, then $r_0$, gives
\begin{equation}
 Z^{\mathsf T}\mathsf C Z
 \ge \frac{c_{\mathrm{ref}}}2(h_E+h_{\mathrm{sh}})|Z|^2
      -C_{\mathrm{fix}} d^2(1+|\log d|)^N|Z|^2.
 \label{st:actual-near-coercivity}
\end{equation}
Here $c_{\mathrm{ref}}$ is fixed before the branch. The $O(\delta)$ collar-state error,~\eqref{st:actual-profile-tangent} and Euler isentropy bound the other matrix errors, including the independent entropy gradient, by $C\delta(h_E+h_{\mathrm{sh}})$. They are absorbed under~\eqref{st:param-single-weak-condition} and~\eqref{st:param-core-radius}. Thus only the integrable $d^2$ remainder remains from this local comparison. On the collar and shock core, the same entrywise bounds applied to $\Delta\mathsf C$ control the absolute value of its pairing by an arbitrarily small share of $\mathscr D_{\mathrm{col}}+\mathscr D_{\mathrm{sh}}$ plus $C_{\mathrm{fix},\varepsilon}d^2(1+|\log d|)^N\mathscr E_0$. This also bounds the local contribution to $\mathfrak R_{\mathrm{actual}}$.

We next estimate the nonlocal differences. Choose $\xi_1<\sigma$ so that the supports of $\chi,\chi_v$ lie in $\xi\le\xi_1$. Lemma~\ref{res:wall-coefficients}, in particular~\eqref{st:actual-wall-norm-table}, supplies the squared spatial coefficient norms and the unsquared fixed-$r$ time norm on this interval. The latter is $O_{\mathrm{fix}}(d^{13/12}(1+|\log d|)^N)$ and hence integrable.
We first treat the mass and momentum defects in~\eqref{st:actual-potential-defect-exact}. For its $\mathfrak P$ term,~\eqref{st:ledger-physical-pair} and $\eta_a=q+\widetilde\rho s/c_p$ give
\begin{equation*}
 \left|\langle Y_{\chi_v},\mathcal I(\chi_v\mathfrak P\eta_a/{\widetilde{\rho}})\rangle_w\right|
 \le \varepsilon \mathscr D_{\mathrm{phys}}
       +C_{\mathrm{fix},\varepsilon}
           (d^{7/6}+d^2)(1+|\log d|)^N\mathscr E_0.
\end{equation*}
Here $\partial_r\widetilde{\mathfrak{s}}$ uses squared first-derivative kernels and $\mathcal L\widetilde u$ squared second-order kernels. For the residual coefficients use~\eqref{res:residual-coefficient-kernels}.
Since $\|\chi_v\partial_r\widetilde u\|_\infty\le C_{\mathrm{fix}}d$, the operator norm of $\mathcal I(\chi_v m_\rho(\partial_r\widetilde u) K_\chi/(\widetilde\rho c_p))$ is $O_{\mathrm{fix}}(d^{41/12}(1+|\log d|)^N)$. The terms $\mathcal I(\chi_v m_\rho V)$ and $\mathcal I(\chi_v F_m\eta_a/\widetilde\rho^2)$ use the squared-kernel bound $Cd^{29/6}(1+|\log d|)^N$; the local $m_\rho V_B$ term costs $Cd^{35/12}(1+|\log d|)^N\mathscr E_0$. After Young's inequality, these contributions are bounded by $\varepsilon\mathscr D_{\mathrm{phys}}+C_\varepsilon \mathfrak a(t)\mathscr E_0$.
The two similarity derivatives in the cutoff integral are $O_{\mathrm{fix}}(d^2(1+|\log d|)^N)$ by~\eqref{st:wall-time-symbol-audit}--\eqref{st:wall-time-chain-audit}; multiplication by $\partial_r\chi_v$ gives integrable kernel norms of the same order.

On $\operatorname{supp}\chi_v$, Lemma~\ref{res:acceleration-coefficients} gives $\|\mathcal A-\mathcal A_E\|_\infty\le Cd^2(1+|\log d|)^N$ and the coefficient norm~\eqref{st:acceleration-wall-kernel-audit}.
For the displayed geometric correction $\Delta J$, Lemma~\ref{res:shock-coefficient-moments} bounds its two coefficient norms by $C(1+|\log d|)^N(d^{3/2}+d^{19/12}+d^2)$. Together with the reference kernel bounds this gives
\begin{equation}
 \begin{aligned}
 &\|J_E\|_w\le C_{\mathrm{fix}} d\|Z\|_w,\qquad
 \|J_{\mathrm{sh}}\|_w\le C_{\mathrm{fix}} d^{1/2}\|Z\|_w,\\
 &\|\Delta J\|_w\le C_{\mathrm{fix}}(1+|\log d|)^N
                 (d^{3/2}+d^{19/12}+d^2)\|Z\|_w.
 \end{aligned}
 \label{st:actual-J-difference}
\end{equation}
Local multiplier differences such as $\Delta(\widetilde u/\widetilde\theta)$ paired with $J_{\mathrm{sh}}$ therefore cost $C_{\mathrm{fix}}d^{5/6+1/2}(1+|\log d|)^N\mathscr E_0=C_{\mathrm{fix}}d^{4/3}(1+|\log d|)^N\mathscr E_0$. For its heat-companion pairing with $\operatorname{div}_r K_\chi$, use~\eqref{st:heat-companion-J}. Since $\operatorname{div}_r K_\chi={\widetilde{\rho}}s-(1-\chi)G$, the physical part is bounded by
$\varepsilon \mathscr D_{\mathrm{phys}}+C_\varepsilon\delta d\mathscr D_{\mathrm{sh}}$.
The latter term is absorbed by increasing $r_0$; the $G$ part belongs to the listed gradient-kernel and compression budgets. The corresponding pairings of the actual $\Delta J$ and of local multiplier differences times $J_{\mathrm{sh}}$ have integrable norm squares. The rank-one operator ${\rb}^2r^{-2}$ generated by $J(t,{\rb})$ has the same kernel bound: its square replaces $\int r|c(r)|^2\,\dd r$ by ${\rb}^3\int |c(r)|^2/r^2\,\dd r$, which is no larger.

We next estimate the two entropy terms in $\mathfrak F$. With $\mathcal L_Af=\mathcal I(\mathcal Af/r)$, the pure entropy input is
\begin{equation*}
 \mathcal I\left\{\chi_v\frac{n}{{\widetilde{\rho}}c_p}
                  (\mathcal AK_\chi-2\mathcal L_AK_\chi)\right\}
 +\mathcal I\left\{\chi_v\frac{(\partial_r\widetilde u)^2}{{\widetilde{\rho}}c_p}K_\chi\right\},
 \qquad n=\partial_r {\widetilde{\rho}} /{\widetilde{\rho}}.
\end{equation*}
Its reference part is controlled by Lemma~\ref{st:euler-entropy-hardy} and the cross-tail bounds in Lemma~\ref{st:regional-compression}, so only coefficient differences remain. Let $c_R=n/{\widetilde{\rho}}=\partial_r {\widetilde{\rho}} /{\widetilde{\rho}}^2$, $c_{R,E}=\partial_r {\widebar{\rho}} /{\widebar{\rho}}^2$. Equation~\eqref{st:acceleration-wall-bound-audit} and wall kernel bounds give, on $\operatorname{supp}\chi_v$,
\begin{equation*}
 \begin{aligned}
 &\|\chi_v\Delta\mathcal A\|_\infty\le C_{\mathrm{fix}}d^2(1+|\log d|)^N,
 \qquad
 \|\chi_v\mathcal A\|_\infty+\|\chi_v(\partial_r\widetilde u)\|_\infty\le C_{\mathrm{fix}}d,\\
 &\|\mathcal I(\chi_v c_{R,E}\,\cdot)\|_{w\to w}\le C_{\mathrm{fix}},\qquad
 \|\mathcal I(\chi_v\Delta c_R\,\cdot)\|_{w\to w}
     \le C_{\mathrm{fix}}(d^{7/12}+d)(1+|\log d|)^N.
 \end{aligned}
\end{equation*}

The product decomposition $\Delta(c_R\mathcal A)=\Delta c_R\mathcal A+c_{R,E}\Delta\mathcal A$ gives local entropy operator norms $C d^{19/12}(1+|\log d|)^N$ and $C d^2(1+|\log d|)^N$. For the upper tail, the kernel in~\eqref{st:actual-J-difference}, now with input $K_\chi$, gives
\[
 \|\Delta\mathcal L_A\|_{w\to w}
 \le C_{\mathrm{fix}}(d^{3/2}+d^{19/12}+d^2)(1+|\log d|)^N.
\]
Composition with the bounded reference kernel preserves this order.
For $\mathcal I\{\chi_v\Delta c_R(\mathcal L_AK_\chi)\}$, decompose $\mathcal L_A$ into its Euler part of norm $O(d)$, shock tail of norm $O(d^{1/2})$ and the preceding corrections. The slowest product is $d^{7/12}d^{1/2}=d^{13/12}$. The shock contribution is an upper-integral tail; the local principal-shock term $\mathcal A K_\chi$ is absent from $\operatorname{supp}\chi_v$.

Splitting the difference between $(\partial_r\widetilde u)^2/\widetilde\rho$ and $(\partial_r\widebar u)^2/\widebar\rho$ into contributions from the velocity gradient and the reciprocal density gives kernel norms $O(d^{19/12}(1+|\log d|)^N)$ and $O(d^{11/6}(1+|\log d|)^N)$, respectively. Pairing all the pure entropy differences with the energy multiplier gives the bound
\begin{equation}
 C_{\mathrm{fix}}
 (d^{13/12}+d^{3/2}+d^{19/12}+d^{11/6}+d^2)
 (1+|\log d|)^N\mathscr E_0.
 \label{st:actual-entropy-input-difference-budget}
\end{equation}

On $\operatorname{supp}\chi_v$, $\chi=1$ and the lower integral does not reach the forward transition, so $\mathcal H_\chi=\mathcal P\mathcal R_K$. The cutoff and merged wall terms vanish; there is no shock-$J$ tail. The remaining inputs are physical variables, their derivatives and prescribed residuals. To transfer derivatives from these variables to the coefficients, set
\begin{equation*}
 \begin{aligned}
 a_T&=\frac{\partial_r \widetilde\theta}{\widetilde\theta^2},&
 a_V&=\frac{2\nu\partial_r \widetilde u +4\lambda\widetilde u/r}{\widetilde\theta},\\
 \mathfrak c_T&=\partial_r a_T +2a_T/r,&
 \mathfrak c_\Phi&=\frac{4\lambda\partial_r \widetilde u /r+8(\mu+\lambda)\widetilde u/r^2}{\widetilde\theta}
                    -\partial_r a_V -2a_V/r.
 \end{aligned}
\end{equation*}
The relevant lower integrals then satisfy
\begin{equation*}
 \mathcal P(a_T\partial_r T)=a_TT-\mathcal P(\mathfrak c_TT),\qquad
 \mathcal P(\Phi_{\mathrm{lin}}/{\widetilde{\theta}})=a_VV+\mathcal P(\mathfrak c_\Phi V).
\end{equation*}
The lower endpoints vanish by $(\partial_r {\widetilde{\theta}}) (t,{\rb})=0$ and $V(t,{\rb})=0$, respectively; $T(t,{\rb})=0$ is not used. Lemma~\ref{res:wall-coefficients} and the product rule give
\begin{equation*}
 \begin{aligned}
 &\|\chi_v a_T,\chi_v a_V,\chi_v(\partial_r\widetilde u)\|_\infty\le Cd,\qquad
   \int r|\chi_v(\partial_r\widetilde u)|^2\,\dd r\le C,\\
 &\left(\int_{{\rb}}^{r_z}r(|\mathfrak c_T|^2+|\mathfrak c_\Phi|^2)\,\dd r\right)^{1/2}
       \le C(d+d^{13/12})(1+|\log d|)^N,\\
 &\left(\int_{\rb}^{r_z}r|{\widetilde{\rho}}\partial_r {\widetilde{\mathfrak{s}}} |^2\,\dd r\right)^{1/2}
       \le C(d^{7/12}+d)(1+|\log d|)^N,\\
 &\left(\int_{\rb}^{r_z}r|\mathfrak T_\Theta|^2\,\dd r\right)^{1/2}
       \le C(d^{13/12}+d)(1+|\log d|)^N.
 \end{aligned}
\end{equation*}
Here $r_z$ is the front edge of $\operatorname{supp}\chi_v$, separated from the shock core. For the coefficient comparison, set the independent sources $f_\rho,f_m,f_E$ to zero in $\mathcal H_\chi$ and retain its terms depending on the perturbation. Composing $\mathcal I(\chi_v(\partial_r\widetilde u)\,\cdot)$ with the local terms gives norm $Cd$; for the double integrals use its bounded norm and the displayed $\mathcal P$ norms. Hence
\begin{equation*}
 \left|\left\langle Y_{\chi_v},
   \mathcal I\left(\chi_v\frac{(\partial_r\widetilde u)}{{\widetilde{\rho}}c_p}\mathcal H_\chi\right)
             \right\rangle_w\right|
 \le\varepsilon \mathscr D_{\mathrm{phys}}
  +C_{\mathrm{fix},\varepsilon}
           (d^{7/6}+d^2+d^{13/6})(1+|\log d|)^N\mathscr E_0.
\end{equation*}
Here $1/(\widetilde\rho c_p)$ is included in the outer kernel. The term $-F_mV/\widetilde\theta$ uses the residual squared-kernel bound; the prescribed-source terms remain in $\mathfrak R_{\mathrm{src}}$.

For the direct heat term $\kappa(\partial_r\widetilde u)\partial_rT/(\widetilde\rho c_p\widetilde\theta)$ in $\mathfrak F$, set $a_X=\chi_v(\partial_r\widetilde u)\kappa/({\widetilde{\rho}}c_p{\widetilde{\theta}})$. Upper integration by parts gives
\begin{equation*}
 \mathcal I(a_X\partial_r T)=-a_XT-\mathcal I((\partial_r a_X) T).
\end{equation*}
Since $\|a_X\|_\infty\le Cd$ and $\int r|\partial_r a_X |^2\,\dd r\le C(d^2+d^{13/6})(1+|\log d|)^N$, its energy pairing is also bounded by $\varepsilon \mathscr D_{\mathrm{phys}}
+C_\varepsilon(d^2+d^{13/6})(1+|\log d|)^N\mathscr E_0$. The direct viscous source in $n\mathcal F_B/{\widetilde{\rho}}$ in the acoustic potential is analogous: set $a_B=\nu\chi_v n/{\widetilde{\rho}}$ and use
\begin{equation*}
 \mathcal I(a_B\operatorname{div}_r V)
=-a_BV-\mathcal I\{(\partial_r a_B -2a_B/r)V\},
\end{equation*}
to obtain the same budget. Both upper-integral formulas use the decay at infinity.

For the entropy equation on the full support of $\chi$, the same integrations retain the cutoff derivatives:
\begin{equation*}
 \begin{aligned}
 \mathcal P(\chi a_T\partial_r T)
 &=\chi a_TT-\mathcal P\{(\chi\mathfrak c_T+(\partial_r \chi) a_T)T\},\\
 \mathcal P(\chi\Phi_{\mathrm{lin}}/{\widetilde{\theta}})
 &=\chi a_VV+\mathcal P\{(\chi\mathfrak c_\Phi-(\partial_r \chi) a_V)V\}.
 \end{aligned}
\end{equation*}
The heat boundary term again vanishes by $(\partial_r\widetilde\theta)(t,\rb)=0$. Terms involving $S_\chi$ are first reduced by~\eqref{st:actual-S-resolvent}; their reference parts satisfy the accumulated-moment tail estimate. We estimate the resolvent difference below.
The differentiated heat and viscous coefficients have squared kernel norm $C(d^{13/6}+d^2)(1+|\log d|)^N$ by~\eqref{st:actual-wall-norm-table}. The local multiplier differences cost $\varepsilon \mathscr D_{\mathrm{phys}}+C_\varepsilon d^{5/3}(1+|\log d|)^N\mathscr E_0$. Rear local gradient and material-derivative differences cost $C(d^{4/3}+d^2)(1+|\log d|)^N\mathscr E_0$. In the shock region use~\eqref{st:actual-near-coercivity} and $h_{\mathrm{sh}}^2\le C\delta^2h_{\mathrm{sh}}$.

For the entropy-resolvent difference, the integrating factor and its inverse are uniformly bounded, since $\int_{\rb}^\infty|\chi\partial_r\log\widetilde\theta|\,\dd r\le C_{\mathrm{fix}}$. For the coefficient difference
\begin{equation*}
 c_\Delta=\chi\bigl(\Delta(\beta/\widetilde\theta),\,
                       \Delta(\partial_r\log\widetilde\theta)\bigr),
\end{equation*}
the kernel bound and Cauchy's inequality give
\begin{equation*}
 \|\Delta S\|_w
 \le C_{\mathrm{fix}}
       \left(\int r|c_\Delta|^2\,\dd r\right)^{1/2}
            \|(B,\Phi_\chi,S_E)\|_w,
 \qquad
 |\Delta N|^2
 \le C_{\mathrm{fix}}
       \int r^2|c_\Delta|^2\,\dd r\;\mathscr E_0.
\end{equation*}
In the wall collar these differences satisfy
\begin{equation*}
 \int r|c_\Delta|^2\,\dd r
 \le C_{\mathrm{fix}}(1+|\log d|)^N(d^{7/6}+d^2),\qquad
 \int r^2|c_\Delta|^2\,\dd r
 \le C_{\mathrm{fix}}(1+|\log d|)^N(d^{1/6}+d).
\end{equation*}
Include multiplier differences through $\Delta(\partial_r\log\widetilde\theta)=(\partial_r \widetilde\theta -\partial_r \widebar\theta)/\widetilde\theta+(\partial_r \widebar\theta) (\widebar\theta-\widetilde\theta)/(\widetilde\theta\widebar\theta)$. The reference Volterra equation bounds $S_E$ uniformly in time.

The evolution of the resolvent also requires the difference of its integrating factors. On $\operatorname{supp}\chi$, set
\begin{equation*}
 \mathfrak m_\Theta(t;r,y)=
 \exp\!\left(-\int_y^r\chi\frac{\partial_s {\widetilde{\theta}}}{{\widetilde{\theta}}}\,\dd s\right),
 \qquad
 f=\log{\widetilde{\theta}}-\log{\widebar{\theta}},
\end{equation*}
and denote the reference factor by $\mathfrak m_{\Theta,E}$. Direct integration by parts gives
\begin{equation*}
 \log\frac{\mathfrak m_\Theta}{\mathfrak m_{\Theta,E}}
=-[\chi f]_y^r+\int_y^r(\partial_s \chi) f\,\dd s.
\end{equation*}
Since $\partial_s \chi$ is separated from the wall and shock core and has $d$-independent $L^1$ norm, $|\mathfrak m_\Theta-\mathfrak m_{\Theta,E}|\le C_{\mathrm{fix}}(1+|\log d|)^N d^{5/6}$. At fixed $r$ and $y$, the time derivative of the endpoint term is $O_{\mathrm{fix}}(d^{4/3}(1+|\log d|)^N)$. The integrals of $(\partial_s\chi)\partial_t f$ and $(\partial_t\partial_s\chi)f$ are both $O_{\mathrm{fix}}(d^2(1+|\log d|)^N)$. Together with $\partial_t\mathfrak m_{\Theta,E}=O_{\mathrm{fix}}(d)$, this gives
\begin{equation*}
 |\partial_t(\mathfrak m_\Theta-\mathfrak m_{\Theta,E})|
 \le C_{\mathrm{fix}}(1+|\log d|)^N d^{4/3}.
\end{equation*}
The factor difference controls the change of variables, while its time derivative controls the evolution terms, which carry physical derivatives or background gradients. Differentiation of the lower primitive also retains the moving endpoint:
\begin{equation*}
 \partial_t\mathcal P f
=\mathcal P(\partial_t f)-\frac{a{\rb}^2}{r^2}f(t,{\rb}).
\end{equation*}
Equation~\eqref{st:actual-transformed-list} retains this endpoint. Combine the wall terms by~\eqref{st:rank-merged}; the linear heat flux vanishes by $(\partial_rT)(t,\rb)=0$.

The same resolvent bounds control its tail in the shock dissipation:
\begin{equation}
 |\Delta N|^2\le C_{\mathrm{fix}}(1+|\log d|)^N(d^{1/6}+d)\mathscr E_0,
 \qquad
 \int h_{\mathrm{sh}}|\Delta S|^2r^2\,\dd r
       \le C_{\mathrm{fix}}(1+|\log d|)^N(d^{13/6}+d^3)\mathscr E_0.
 \label{st:actual-S-tail-difference}
\end{equation}
The coefficient moment gives the first bound. For the second, use $\Delta S=\Delta N/r^2$, $\int h_{\mathrm{sh}}\,\dd r=O(\delta)$ and $r^{-2}\le r_b(t)^{-2}=d^2/(a\nu)^2$ beyond the support of $\chi$. On that support, $h_{\mathrm{sh}}=O_{\mathrm{fix}}(e^{-c_{\delta}/d})$. The Euler pairing is $d\|\Delta S\|_w\|Z\|_w\le C_{\mathrm{fix}}d^{19/12}(1+|\log d|)^N\mathscr E_0$.

Finally, the cutoff differences preserve the regional estimates. On the acoustic cutoff the weight retains slope $k_1$, reaching $k_2$ only after $\chi_v=0$. State and derivative differences there are $O_{\mathrm{fix}}(d)$ and $O_{\mathrm{fix}}(d^2)$, with exponential shock tails, so the cutoff commutators have the preceding integrable bounds.
On the second transition interval, $\chi_v=0$, so we use the full matrix~\eqref{st:actual-compression-expanded}. The leading terms in the cutoff contribution to $H_s-wG$ are $-2{\widetilde{u}}wB/(r{\widetilde{\theta}})+2{\widetilde{u}}J/{\widetilde{\theta}}$, with no $(\partial_r \chi) \Pi$. The additional actual local matrix coefficient is $O_{\mathrm{fix}}(d^2(1+|\log d|)^N)$; multiplication by $\partial_r \chi=O_{\mathrm{fix}}(d)$ gives kernel norm $O_{\mathrm{fix}}(d^2(1+|\log d|)^N)$. Differences in the cutoff terms involving $V,T$ use kernel squares. Thus the actual correction on this transition adds only $\varepsilon \mathscr D_{\mathrm{phys}}
+C_{\mathrm{fix},\varepsilon}d^2(1+|\log d|)^N\mathscr E_0$.

The exact wall combination~\eqref{st:rank-merged} also applies to the actual temperature. It vanishes to the left of $I_\chi$. To the right, the temperature variation is $O(\delta)+O_{\mathrm{fix}}(d(1+|\log d|)^N)$, preserving the rank-one small factor after the branch and radius are chosen. The cross-shock part of $J$ and the $r^{-2}$ tail of $S_\chi$ remain controlled by the reference dissipation.

Substitute the preceding bounds into the coefficient part of the working identity. The slowest decay is $d^{13/12}$, from~\eqref{st:wall-time-integrated-audit} and the entropy product $d^{7/12}d^{1/2}$ in~\eqref{st:actual-entropy-input-difference-budget}. All remaining powers of $d$ are at least $7/6$. For $0<d\le d(0)\le1$, choosing the finitely many Young parameters with total share $\varepsilon\mathscr D_{\mathrm{low}}$ proves the stated bound. Its energy coefficient is integrable since $13/12>1$.
\end{proof}

\begin{lemma}\label{st:residual-composed-primitives}
For $c\in L^1(\dd r)$ and $f$ with finite absolute moment $\int_{\rb}^\infty |f(y)|y^{3/2}\,\dd y$, the primitive operators in~\eqref{mod:lower-primitive} and~\eqref{mod:primitives} satisfy
\begin{equation}\label{st:composed-primitive-moment}
 \|\mathcal P(c\mathcal Pf)\|_w+\|\mathcal I(c\mathcal Pf)\|_w
      +\|\mathcal P(c\mathcal If)\|_w
 \le C\|c\|_1\int_{\rb}^\infty |f(y)|y^{3/2}\,\dd y.
\end{equation}
For the prescribed NSF residuals, the source term in~\eqref{st:diffusion-remainder-budget} therefore satisfies
\[
 |\mathfrak R_{\mathrm{src}}|\le CB_{\mathrm{res}}(t)\sqrt{\mathscr E_0(t)}.
\]
\end{lemma}
\begin{proof}
The definitions give $y^{3/2}|\mathcal Qf(t,y)|\le\int_{\rb}^\infty|f(r)|r^{3/2}\,\dd r$ for $\mathcal Q=\mathcal P,\mathcal I$;~\eqref{res:two-primitive-inequalities} applied to $c\mathcal Qf$ proves~\eqref{st:composed-primitive-moment}. In~\eqref{st:specified-antiderivative-sources}, Hardy's inequality shows that $\mathcal T$ and $f\mapsto\mathcal P(f/r)$ are bounded on $L_w^2$. The coefficients $\partial_r \widetilde u,\beta,\partial_r \widetilde\theta,\partial_r \chi_v,\partial_r \chi$ have uniform $L^1$ norms by~\eqref{st:actual-wall-symbols}, exponential tails and fixed cutoff supports. For $\widetilde u/r$, use $\bar r_s/r_b=\sigma/a$ on the shell and exponential velocity decay beyond it. The bound $\int|\chi\partial_r \widetilde\theta /\widetilde\theta|\,\dd r\le C_{\mathrm{fix}}$ controls the resolvent factor and its inverse. Thus the energy upper bound~\eqref{st:low-positive-bound} and~\eqref{mod:resbound} give $\sqrt{\mathscr E_0[(f_\rho,f_m,f_E)]}\le CB_{\mathrm{res}}$. Since the frozen-background energy is a positive quadratic form, polarization and Cauchy--Schwarz yield
\[
 |\mathfrak R_{\mathrm{src}}|
 \le2\sqrt{\mathscr E_0}\sqrt{\mathscr E_0[(f_\rho,f_m,f_E)]}
 \le CB_{\mathrm{res}}\sqrt{\mathscr E_0}.\qedhere
\]
\end{proof}

\begin{lemma}\label{st:low-linear-closed}
Fix the weights, a sufficiently weak branch and sufficiently large $r_0$ as above. For the linear perturbation equations with the approximation residuals and $V(t,\rb)=(\partial_r T) (t,\rb)=0$,
\begin{equation}\label{st:low-linear-closed-estimate}
 \partial_t \mathscr E_0+c_0\mathscr D_{\mathrm{low}}
 \le \mathfrak a(t)\mathscr E_0+CB_{\mathrm{res}}(t)\mathscr E_0^{1/2},
 \qquad \mathfrak a,B_{\mathrm{res}}\in L^1(0,\infty).
\end{equation}
The constants are uniform in $t$ and $r_0$ above the fixed threshold.
\end{lemma}
\begin{proof}
Substitute the coefficient bound of Lemma~\ref{st:actual-comparison-bound} and the source bound of Lemma~\ref{st:residual-composed-primitives} into~\eqref{st:diffusion-remainder-budget}. Since the regional dissipations are included in $\mathscr D_{\mathrm{low}}$, this gives
\begin{equation}\label{st:ledger-single-budget}
 \begin{aligned}
 \partial_t\mathscr E_0+c\mathscr D_{\mathrm{low}}
 \le{}&(\varepsilon+C\delta^2+C_{\mathrm{fix}}r_b^{-1})\mathscr D_{\mathrm{low}}\\
 &+C_{\mathrm{fix},\varepsilon}
   \{r_b^{-2}+d^{13/12}(1+|\log d|)^N\}\mathscr E_0
       +CB_{\mathrm{res}}\sqrt{\mathscr E_0}.
 \end{aligned}
\end{equation}
Fix the weights, including $A_*$, and choose $\varepsilon<c/4$. Choose the branch by~\eqref{st:param-single-weak-condition} so that $C\delta^2<c/8$, then enlarge $r_0$ in~\eqref{st:param-core-radius}--\eqref{st:param-tail-radius} so that $C_{\mathrm{fix}}/r_0<c/8$. The dissipation term on the right is then absorbed. Since $r_b^{-2}=O(d^2)$, enlargement of the fixed constant in~\eqref{st:energy-coefficient} proves~\eqref{st:low-linear-closed-estimate}. The piston terms have already vanished in the working identities by $\Phi_\chi=K_\chi=V=\partial_rT=0$ and $\widetilde u=a$.

For $d_0=d(0)\le1$, the change of variables in~\eqref{res:time-integral}, with powers $13/12$ and $7/6$, gives
\begin{equation*}
 \int_0^\infty \mathfrak a(t)\,\dd t\le C_{\mathrm{fix}}d_0^{1/12}(1+|\log d_0|)^N,
 \qquad
 \int_0^\infty B_{\mathrm{res}}(t)\,\dd t
        \le C_{\mathrm{fix}}d_0^{1/6}(1+|\log d_0|)^N.
\end{equation*}
Spatial approximation and time averaging give the integrated inequality for strong solutions.
\end{proof}

\section{Nonlinear perturbation estimates}\label{st:nonlinear-section}\label{st:heat-trace-merge}\label{st:nonlinear-gradient-section}
Section~\ref{st:setting} supplies the linear compression and dissipation estimates under conditions on the background and the weights. We now work with the actual nonlinear perturbation and the full energy $\mathscr E_0$. A smallness assumption on the solution allows us to absorb the nonlinear fluxes after combining the wall heat terms. The resulting low-order estimate, together with derivative recovery, improves this assumption and closes the continuity argument.

\subsection{A priori assumption}
For the nonlinear perturbation put $s_v=\cv\vartheta/\widetilde\theta-\Rg q/\widetilde\rho$ and define
\begin{equation}\label{st:nonlinear-dissipation}
 \begin{aligned}
 \mathscr D_{\mathrm{phys}}^{\mathrm{nl}}&=\nu\|v\|_w^2+\kappa\|\vartheta,s_v\|_w^2
       +A_*\{\nu\|\partial_r v,v/r\|_w^2+\kappa\|\partial_r \vartheta \|_w^2\},\\
 \mathscr D&=\mathscr D_E+\mathscr D_{\mathrm{col}}+\mathscr D_{\mathrm{sh}}+\mathscr D_{\mathrm{out}}+\mathscr D_{\mathrm{phys}}^{\mathrm{nl}}.
 \end{aligned}
\end{equation}
In the fixed positive state neighborhood, $\mathscr D_{\mathrm{phys}}^{\mathrm{nl}}$ controls $\|U\|_w^2+\|\partial_r v,v/r,\partial_r \vartheta \|_w^2$.

Let a local strong solution in the class~\eqref{st:global-strong-class} satisfy the piston conditions. Work on an interval $[0,T]$ where it remains in the fixed small pointwise neighborhood in which the nonlinear extension of Lemma~\ref{st:low-positive-verified} applies. For sufficiently small $\epsilon>0$, impose
\begin{equation}\label{st:bootstrap}
 \sup_{0\le t\le T}\left(\sqrt{\mathscr E_0(t)}+\|U(t,\cdot)\|_{H_w^1}\right)\le\epsilon.
\end{equation}
Since $r_b(t)\ge r_0\ge1$,~\eqref{st:closure-weighted-sobolev} gives $\|U(t)\|_\infty\le r_b(t)^{-1}\|U(t)\|_{H_w^1}\le\epsilon$. Thus this a priori bound ensures the required pointwise neighborhood and positive bounds for $\rho,\theta$. The energy controls the physical variables and their primitives at zeroth order; the $H_w^1$ term supplies the pointwise control needed for nonlinear products. No smallness of $\|U\|_{H_w^2}$ or of the instantaneous dissipation is assumed. We estimate the time integral of $\mathscr D$ below.

We first estimate the low-order energy and dissipation, then recover the density, velocity and temperature derivatives. Combining these bounds gives the joint estimate and improves~\eqref{st:bootstrap} at the end of the section.

\subsection{Nonlinear low-order estimate}
The quadratic corrections to the linear variables~\eqref{st:linear-physical-variables} are
\begin{equation*}
 v_{\mathrm{nl}}=v-V=-\frac q{\widetilde\rho}v,\qquad
 \vartheta_{\mathrm{nl}}=\vartheta-T=-\frac q{\widetilde\rho}\vartheta
                       -\frac{\rho}{2\cv\widetilde\rho}v^2.
\end{equation*}
Set $Q_{\mathrm{nl}}=\rho v^2$ and $H_{\mathrm{nl}}=\rho\cp v\vartheta+\rho v^3/2$. The pressure satisfies $p-\widetilde p=p_L-(\gamma-1)Q_{\mathrm{nl}}/2$. Subtracting the linear conservative fluxes gives $f_\rho^{\mathrm{nl}}=0$ and
\begin{equation*}
 \begin{aligned}
 f_m^{\mathrm{nl}}&=-\tfrac{3-\gamma}{2}\operatorname{div}_r Q_{\mathrm{nl}}-(\gamma-1)Q_{\mathrm{nl}}/r
                              +\nu\partial_r(\operatorname{div}_r v_{\mathrm{nl}}),\\
 f_E^{\mathrm{nl}}&=\operatorname{div}_r \bigl[-\tfrac{3-\gamma}{2}\widetilde uQ_{\mathrm{nl}}-H_{\mathrm{nl}}
             +\widetilde u\mathfrak t(v_{\mathrm{nl}})+v_{\mathrm{nl}}\mathfrak t(\widetilde u)
             +v\mathfrak t(v)+\kappa\partial_r\vartheta_{\mathrm{nl}}\bigr].
 \end{aligned}
\end{equation*}
Here $\mathfrak t$ is defined in~\eqref{st:primitive-flux}. Set $c_s=\chi\beta/\widetilde\theta$ and $e_s=\chi\partial_r \widetilde\theta /\widetilde\theta^2$.

\begin{proposition}\label{st:nonlinear-sources}
Write $W_{\mathrm{nl}}=\mathcal I(Q_{\mathrm{nl}}/r)$ and use $b_{\mathrm{visc}}$ from~\eqref{st:actual-HL-RK-list}. After combining the wall heat fluxes, the nonlinear sources for $B,F$ are
\begin{align}
 \mathcal N_B&=-\tfrac{3-\gamma}{2} Q_{\mathrm{nl}}+2W_{\mathrm{nl}}+\nu\operatorname{div}_r v_{\mathrm{nl}},\label{st:NB}\\
 \mathcal N_F&=-H_{\mathrm{nl}}+\kappa\partial_r\vartheta_{\mathrm{nl}}+b_{\mathrm{visc}}v_{\mathrm{nl}}+v\mathfrak t(v)
       -2\widetilde u W_{\mathrm{nl}}+2a\frac{\rb^2}{r^2}W_{\mathrm{nl}}(t,\rb).\label{st:NF}
\end{align}
\end{proposition}
\begin{proof}
Applying $\mathcal T\mathcal P=-\mathcal I$ to $f_m^{\mathrm{nl}}$ gives~\eqref{st:NB}. In $\mathcal P(f_E^{\mathrm{nl}}-\widetilde u f_m^{\mathrm{nl}}-\beta\mathcal N_B)$ the geometric terms combine into $\operatorname{div}_r (-2\widetilde uW_{\mathrm{nl}}+b_{\mathrm{visc}}v_{\mathrm{nl}})$. The piston values $\widetilde u=a$, $v=v_{\mathrm{nl}}=0$ give the last term of~\eqref{st:NF}; the heat flux adds $-\kappa\rb^2\partial_r\vartheta_{\mathrm{nl}}(t,\rb)/r^2$.
The entropy source is
\begin{equation*}
 \mathcal N_F/\widetilde\theta+\mathcal P(c_s\mathcal N_B+e_s\mathcal N_F).
\end{equation*}
A wall heat-flux source in the $F$ equation is multiplied in the $K_\chi$ equation by
\begin{equation}\label{st:reaudit-heat-rank-transform}
 \mathfrak b_\chi(t,r)=\frac1{\widetilde\theta(t,r)}
            +\int_{\rb}^r\frac{\chi(ay/\rb)\partial_r\widetilde\theta(t,y)}
                                   {\widetilde\theta(t,y)^2}\,\dd y.
\end{equation}
The adiabatic boundary condition gives the following cancellation for every $r\ge r_b(t)$
\begin{equation*}
 -\kappa\frac{\rb^2}{r^2}
   [\partial_r T+\partial_r\vartheta_{\mathrm{nl}}](t,\rb)
   \begin{pmatrix}1\\ \mathfrak b_\chi(t,r)\end{pmatrix}
 =-\kappa\frac{\rb^2}{r^2}\partial_r \vartheta (t,\rb)
   \begin{pmatrix}1\\ \mathfrak b_\chi(t,r)\end{pmatrix}=0.\qedhere
\end{equation*}
\end{proof}

For the source estimates, put $\eta_1=\|U(t,\cdot)\|_{H_w^1}/r_b(t)$ and evaluate $\partial_X\mathscr E_{\mathrm{ac}},\partial_B\mathscr E_{\mathrm{ac}}$ from~\eqref{st:ac-functional-gradients} at the viscous coefficients. Define the multipliers
\begin{equation}\label{st:nonlinear-full-gradients}
 Z_Q=\frac{\partial_X\mathscr E_{\mathrm{ac}}+m_sgK_\chi}{\widetilde\rho\cp},\qquad
 \Lambda_B=\partial_B\mathscr E_{\mathrm{ac}}+c_s\mathcal I Z_Q,\qquad
 \Lambda_F=Z_Q/\widetilde\theta+e_s\mathcal I Z_Q.
\end{equation}
\begin{equation}\label{st:nonlinear-companion-gradients}
 \Gamma_B=-c_{\mathrm{th}}\operatorname{div}_r K_\chi+c_s\mathcal I[\partial_r(c_{\mathrm{th}} B)],\qquad
 \Gamma_F=\partial_r(c_{\mathrm{th}} B)/\widetilde\theta+e_s\mathcal I[\partial_r(c_{\mathrm{th}} B)].
\end{equation}
The following bounds will control their pairings with the nonlinear sources.

\begin{lemma}\label{st:nonlinear-gradient-budget}
For the constructed background and $\mathfrak a$ of~\eqref{st:energy-coefficient},
\begin{align}
 \|\Lambda_B,\Lambda_F\|_{H_w^1}&\le C\sqrt{\mathscr E_0},\qquad
 \|\partial_r\Lambda_B,\operatorname{div}_r \Lambda_F\|_w^2\le C\mathscr D+C\mathfrak a\mathscr E_0,\label{st:nonlinear-gradient-double-bound}\\
 \|\Gamma_B,\Gamma_F\|_w^2&\le C\mathscr D+C\mathfrak a\mathscr E_0,\qquad \Lambda_F(t,\rb)=0. \notag
\end{align}
\end{lemma}
\begin{proof}
For $\mathfrak n(c)$ defined above, the weighted kernels give $\|c\mathcal If\|_w^2\le\mathfrak n(c)^2\|f\|_w^2$ and $\|c\mathcal Pf\|_w^2\le\mathfrak n(c)^2\|f\|_w^2/3$.
Differentiate~\eqref{st:ac-functional-gradients} and~\eqref{st:nonlinear-full-gradients} using $\partial_r(c\mathcal If)=(\partial_r c)\mathcal If-cf$ and $\partial_r(c\mathcal Pf)=(\partial_r c-2c/r)\mathcal Pf+cf$. For the multipliers $\chi_v\partial_r \widetilde u$, $\chi_v\partial_r \widetilde\rho /\widetilde\rho^2$, $c_s,e_s$ and their bounded smooth state factors, the squared coefficient norm is
\begin{equation*}
 \mathfrak n(\partial_r c)^2+\mathfrak n(c/r)^2
 \le C(1+|\log d|)^N(d^2+d^{13/6})\le C\mathfrak a(t).
\end{equation*}
This follows from the second-derivative bounds in Lemma~\ref{res:wall-coefficients}, the product rule and the fixed similarity cutoffs.

For the local factors use $\phi=\mathcal Pq$ and the recovery identities~\eqref{st:nonlinear-recovery}, \eqref{st:linear-physical-variables} and~\eqref{st:entropy-correction-recovery}. Coercivity gives the first bound. For the second, use $F=\widetilde\theta(\Rg\Phi_\chi+\cv K_\chi/\cp+S_\chi)$. The differentiated kernels above, $r^{-2}=O(d^2)$, the wall bounds~\eqref{st:actual-wall-norm-table} and $h_{\mathrm{sh}}^2\le Ch_{\mathrm{sh}}$ give
\begin{equation*}
 \begin{aligned}
 \|\partial_r\Lambda_B,\operatorname{div}_r \Lambda_F\|_w^2
 &\le C\|U\|_w^2
       +C\int h_{\mathrm{sh}}(\Phi_\chi^2+B^2+K_\chi^2+S_\chi^2)r^2\,\dd r
       +C\mathfrak a\mathscr E_0\\
 &\le C\mathscr D+C\mathfrak a\mathscr E_0.
 \end{aligned}
\end{equation*}
The last step uses $\int h_{\mathrm{sh}}S_\chi^2r^2\,\dd r\le C\mathscr D_E+C\mathfrak a\mathscr E_0$ from~\eqref{st:moment-tail-physical} and~\eqref{st:actual-S-tail-difference}.

For the thermal companion, $\partial_r(c_{\mathrm{th}} B)=c_{\mathrm{th}}\widetilde\rho V+(\partial_r c_{\mathrm{th}})B-c_{\mathrm{th}}(\partial_r\widetilde u)\phi$ and $\mathcal I[\partial_r(c_{\mathrm{th}} B)]=-c_{\mathrm{th}} B$ since $c_{\mathrm{th}} B\to0$ at infinity. Hence~\eqref{st:nonlinear-companion-gradients} gives $\Gamma_B=-c_{\mathrm{th}}(\operatorname{div}_r K_\chi+c_s B)$ and $\Gamma_F=\partial_r(c_{\mathrm{th}} B)/\widetilde\theta-e_sc_{\mathrm{th}} B$, with the same dissipation bound. At the piston $X_\chi=K_\chi=0$, $\mathcal Pf=0$ and $e_s=0$, so $\Lambda_F(t,\rb)=0$.
\end{proof}

\begin{lemma}\label{st:nonlinear-closed}
Under the branch, weight and radius assumptions of Lemma~\ref{st:low-linear-closed}, a local strong solution remaining in the positive state neighborhood with sufficiently small $\eta_1$ satisfies
\begin{equation}\label{st:nonlinear-closed-estimate}
 \partial_t\mathscr E_0+(c_0-C\eta_1-C\rb^{-1/2}\sqrt{\mathscr E_0})\mathscr D
 \le \mathfrak a(t)\mathscr E_0+CB_{\mathrm{res}}(t)\sqrt{\mathscr E_0}.
\end{equation}
Here $\mathfrak a$ is enlarged by a fixed factor and $\mathfrak a,B_{\mathrm{res}}\in L^1(0,\infty)$.
Under~\eqref{st:bootstrap}, one also has
\begin{equation}
 \sup_{0\le t\le T}\mathscr E_0(t)+\int_0^T\mathscr D(t)\,\dd t
 \le C\left(\mathscr E_0(0)+\left[\int_0^T B_{\mathrm{res}}(t)\,\dd t\right]^2\right).
 \label{st:closure-low-integrated}
\end{equation}
\end{lemma}
\begin{proof}
Apply the acoustic, entropy and thermal multipliers defining~\eqref{st:low-full-functional} to the corrected primitive equations with sources~\eqref{st:NB}--\eqref{st:NF}, and integrate over $r_b(t)<r<\infty$. Use a subscript $*$ for the nonlinear source contributions. Since the mass equation has no nonlinear source, $(\partial_t X_\chi)_*=(\partial_t K_\chi)_*/(\widetilde\rho c_p)$. Using $\mathcal P^*=\mathcal I$ in the weighted pairing, we obtain the following contribution from the acoustic and entropy squares.
\[
 \langle\Lambda_B,\mathcal N_B\rangle_w
 +\langle\Lambda_F,\mathcal N_F\rangle_w.
\]
Differentiating the thermal cross term and integrating by parts gives
\begin{equation}\label{st:reaudit-companion-boundary}
 -\langle c_{\mathrm{th}}\operatorname{div}_r K_\chi,(\partial_t B)_*\rangle_w
     +\langle\partial_r(c_{\mathrm{th}} B),(\partial_t K_\chi)_*\rangle_w
     +\rb^2(c_{\mathrm{th}} B(\partial_t K_\chi)_*)(t,\rb).
\end{equation}
The endpoint heat term therefore vanishes:
\begin{equation*}
 \kappa\rb^2(c_{\mathrm{th}} B/\widetilde\theta)(t,\rb)(\partial_r T+\partial_r\vartheta_{\mathrm{nl}})(t,\rb)=0.
\end{equation*}
Thus the thermal companion contributes $\langle\Gamma_B,\mathcal N_B\rangle_w+\langle\Gamma_F,\mathcal N_F\rangle_w$, with the boundary heat terms cancelled before the linear and nonlinear contributions are separated.

For the physical energy, let $\mathscr Q^{[2]}$ and $\mathscr D^{[2]}$ be the quadratic expressions in~\eqref{st:audit-physical-quadratic-source}--\eqref{st:audit-physical-quadratic-dissipation}. Replacing their linear energy contribution by the exact relative-energy law~\eqref{st:relative-law} adds
\begin{equation}\label{st:nonlinear-physical-work}
 \begin{aligned}
 \mathfrak R_{\mathrm{phys}}^{\mathrm{nl}}={}&A_*\int
 [\mathscr Q_1+\mathscr Q_2-\mathscr Q^{[2]}(q,V,T)]r^2\,\dd r\\
 &+A_*\int\left[\mathscr D^{[2]}(V,T)
 -\nu((\partial_rv)^2+2v^2/r^2)
 -\kappa\widetilde\theta(\partial_r\ell_\theta)^2\right]r^2\,\dd r.
 \end{aligned}
\end{equation}
Apply the linear interior estimate of Lemma~\ref{st:low-linear-closed} and retain these nonlinear contributions. The prescribed residuals, including $\mathscr S$ in~\eqref{st:relative-sources}, are bounded by $CB_{\mathrm{res}}\sqrt{\mathscr E_0}$ as in Lemma~\ref{st:residual-composed-primitives}. Thus the working inequality is
\begin{equation}\label{st:nonlinear-working-energy}
 \partial_t\mathscr E_0+c_0\mathscr D_{\mathrm{low}}
 \le\mathfrak a\mathscr E_0+CB_{\mathrm{res}}\sqrt{\mathscr E_0}
 +\langle\Lambda_B+\Gamma_B,\mathcal N_B\rangle_w
 +\langle\Lambda_F+\Gamma_F,\mathcal N_F\rangle_w+\mathfrak R_{\mathrm{phys}}^{\mathrm{nl}}.
\end{equation}
Here $\mathscr D_{\mathrm{low}}$ still uses $(q,V,T)$ in its physical part, while $\mathscr E_0$ contains the full relative energy. The linear interior calculation is used only after the linear and nonlinear heat fluxes have been combined; it does not impose $\partial_rT=0$ separately. It remains to compare $\mathscr D_{\mathrm{low}}$ with $\mathscr D$ and estimate the three nonlinear terms on the right.

We first compare the physical dissipation in~\eqref{st:nonlinear-working-energy} with $\mathscr D$. For $r_0\ge1$ and $\eta_1\le1$, the corrections satisfy
\begin{equation}\label{st:nonlinear-recovery-estimates}
 \|v_{\mathrm{nl}},\vartheta_{\mathrm{nl}}\|_{H_w^j}
 \le C\eta_1\|v,\vartheta\|_{H_w^j},\qquad j=0,1.
\end{equation}
Indeed,~\eqref{st:closure-weighted-sobolev} gives $\|U\|_\infty\le C\eta_1$. The product rule applied to $(q/\widetilde\rho)v$, $(q/\widetilde\rho)\vartheta$ and $(\rho/\widetilde\rho)v^2$, with bounded background derivatives, proves~\eqref{st:nonlinear-recovery-estimates}; the zeroth-order estimate uses only this pointwise bound. Since $s-s_v=\cv(T-\vartheta)/\widetilde\theta$,
\begin{equation*}
 |\mathscr D_{\mathrm{phys}}(q,V,T)-\mathscr D_{\mathrm{phys}}^{\mathrm{nl}}(q,v,\vartheta)|
 \le C\eta_1\mathscr D_{\mathrm{phys}}^{\mathrm{nl}}.
\end{equation*}

We next estimate the two source pairings in~\eqref{st:nonlinear-working-energy}, using~\eqref{st:NB}--\eqref{st:NF} and Lemma~\ref{st:nonlinear-gradient-budget}. The gradient bounds and~\eqref{st:closure-weighted-sobolev} give $\sup_r r(|\Lambda_B|+|\Lambda_F|)\le C\sqrt{\mathscr E_0}$. For the local nondiffusive terms paired with $\Lambda_B,\Lambda_F$, this gives
\begin{equation*}
 \begin{aligned}
 &|\langle\Lambda_B,-\tfrac{3-\gamma}{2} Q_{\mathrm{nl}}\rangle_w
    +\langle\Lambda_F,-H_{\mathrm{nl}}+b_{\mathrm{visc}}v_{\mathrm{nl}}+v\mathfrak t(v)\rangle_w|\\
 &\quad\le C\sqrt{\mathscr E_0}
       \int (v^2+|qv|+|v\vartheta|+|v \partial_r v |)r\,\dd r
 \le C\rb^{-1}\sqrt{\mathscr E_0}\mathscr D.
 \end{aligned}
\end{equation*}
The remaining nondiffusive terms contain $W_{\mathrm{nl}}$ and its wall value. The kernel $\mathbf1_{r\le y}/y$ has $L_w^2$ norm at most $y^{1/2}/\sqrt3$, and $\|\rb^2/r^2\|_w=\rb^{3/2}$. Hence
\begin{equation*}
 \|W_{\mathrm{nl}}\|_w+\|\rb^2r^{-2}W_{\mathrm{nl}}(t,\rb)\|_w
 \le C\rb^{-3/2}\|v\|_w^2.
\end{equation*}
Their energy pairings are bounded by $C\rb^{-3/2}\sqrt{\mathscr E_0}\mathscr D$.

The two diffusive terms in the same $\Lambda$ pairings satisfy
\[
 \nu\langle\Lambda_B,\operatorname{div}_r v_{\mathrm{nl}}\rangle_w
 +\kappa\langle\Lambda_F,\partial_r\vartheta_{\mathrm{nl}}\rangle_w
 =-\nu\langle\partial_r\Lambda_B,v_{\mathrm{nl}}\rangle_w
 -\kappa\langle\operatorname{div}_r\Lambda_F,\vartheta_{\mathrm{nl}}\rangle_w.
\]
Consequently,
\[
 \left|\nu\langle\partial_r\Lambda_B,v_{\mathrm{nl}}\rangle_w
 +\kappa\langle\operatorname{div}_r\Lambda_F,\vartheta_{\mathrm{nl}}\rangle_w\right|
 \le C\eta_1\sqrt{\mathscr D}\sqrt{\mathscr D+\mathfrak a\mathscr E_0}
 \le C\eta_1(\mathscr D+\mathfrak a\mathscr E_0).
\]
Here $v_{\mathrm{nl}}(t,\rb)=\Lambda_F(t,\rb)=0$ removes the boundary terms;~\eqref{st:nonlinear-recovery-estimates} and~\eqref{st:nonlinear-gradient-double-bound} give the bound.

To bound the $\Gamma$ pairings, we use the sources without integration by parts. Hardy and Cauchy--Schwarz give
\begin{equation*}
 \|W_{\mathrm{nl}}\|_w\le C\|Q_{\mathrm{nl}}\|_w,
 \qquad \rb^{3/2}|W_{\mathrm{nl}}(t,\rb)|
       \le C\|v\|_\infty\|v\|_w.
\end{equation*}
Together with~\eqref{st:nonlinear-recovery-estimates} and Lemma~\ref{st:nonlinear-gradient-budget}, these give
\[
 \|\mathcal N_B,\mathcal N_F\|_w\le C\eta_1\sqrt{\mathscr D},\qquad
 |\langle\Gamma_B,\mathcal N_B\rangle_w
       +\langle\Gamma_F,\mathcal N_F\rangle_w|
 \le C\eta_1(\mathscr D+\mathfrak a\mathscr E_0),
\]
by Cauchy--Schwarz and Young's inequality.

It remains to estimate the physical contribution~\eqref{st:nonlinear-physical-work}. Taylor expansion of~\eqref{st:relative-sources} about the background leaves a cubic remainder bounded after integration by $C\eta_1\mathscr D_{\mathrm{phys}}^{\mathrm{nl}}$. For the thermal dissipation,
\begin{equation*}
 \kappa\widetilde\theta(\partial_r\ell_\theta)^2
 =\frac{\kappa\widetilde\theta}{(\widetilde\theta+\vartheta)^2}
 \left(\partial_r \vartheta -\frac{\partial_r \widetilde\theta }{\widetilde\theta}\vartheta\right)^2.
\end{equation*}
Its coefficient differs from $\kappa/\widetilde\theta$ by $O(\eta_1)$. The change from $(q,v,\vartheta)$ to $(q,V,T)$ is bounded by~\eqref{st:nonlinear-recovery-estimates}:
\begin{equation}\label{st:audit-physical-generator-recovery}
 \left|\int[\mathscr Q^{[2]}(U)-\mathscr Q^{[2]}(q,V,T)]r^2\,\dd r\right|
 +\left|\int[\mathscr D^{[2]}(v,\vartheta)-\mathscr D^{[2]}(V,T)]r^2\,\dd r\right|
 \le C\eta_1\mathscr D_{\mathrm{phys}}^{\mathrm{nl}}.
\end{equation}
Consequently, all terms in~\eqref{st:nonlinear-physical-work} satisfy
\begin{equation}\label{st:nonlinear-physical-work-bound}
 |\mathfrak R_{\mathrm{phys}}^{\mathrm{nl}}|\le C\eta_1\mathscr D_{\mathrm{phys}}^{\mathrm{nl}}.
\end{equation}

Substitute these four bounds and~\eqref{st:nonlinear-physical-work-bound} into~\eqref{st:nonlinear-working-energy}. The comparison following~\eqref{st:nonlinear-recovery-estimates} gives $\mathscr D_{\mathrm{low}}\ge(1-C\eta_1)\mathscr D$. Since $\rb\ge1$, both inverse-radius factors above are bounded by $\rb^{-1/2}$; enlarging $\mathfrak a$ by a fixed factor proves~\eqref{st:nonlinear-closed-estimate}. Spatial truncation and time averaging justify the tests.

Under~\eqref{st:bootstrap}, choose $\epsilon$ so that $C\eta_1+C\rb^{-1/2}\sqrt{\mathscr E_0}\le c_0/2$. Apply the integrating factor $e^{-\frac12\int_0^t\mathfrak a(\tau)\,\dd\tau}$ to $\sqrt{\mathscr E_0+\epsilon'}$ and let $\epsilon'\downarrow0$. Since $\mathfrak a\in L^1$, the resulting energy bound, substituted into the integrated dissipation inequality, proves~\eqref{st:closure-low-integrated}.
\end{proof}
The low-order estimate supplies the time-integrated physical dissipation. We next recover the density derivative and the uniform $H_w^1$ bound.

\subsection{First-order recovery and closure}\label{st:high-proof}
Put $z_u=\partial_t^{[a]}v$, $z_\vartheta=\partial_t^{[a]}\vartheta$ and record the low-order input
\begin{equation}
 \mathfrak d_0=\|U\|_w^2+\|\partial_r v,\partial_r \vartheta \|_w^2,\qquad
 \mathfrak L_0(T)=\sup_{0\le t\le T}\|U(t,\cdot)\|_w^2
                              +\int_0^T\mathfrak d_0(t)\,\dd t.
 \label{st:high-low-input}
\end{equation}
The residual input is
\begin{equation*}
 \mathfrak r_1(t)=\|M(t,\cdot)\|_{H_w^1}^2+\|F_m(t,\cdot),F_T(t,\cdot)\|_w^2.
\end{equation*}

For density regularity, retain $c_R=\partial_r\widetilde\rho/\widetilde\rho^2$ and set
\begin{equation*}
 \begin{aligned}
 K_\rho&=v+\nu(\partial_r \rho /\rho^2-c_R),\qquad
 \alpha_\rho=\Rg\rho\theta/\nu-2u/r,\\
 C_\rho&=2\nu c_R/r-\partial_r(\widetilde u+\nu c_R),\qquad
 S_\rho=F_m/\widetilde\rho+\nu\partial_r(M/\widetilde\rho^2).
 \end{aligned}
\end{equation*}
Mass conservation gives $\partial_t^{[u]}(\partial_r \rho /\rho^2)=-\mathcal Lu/\rho+(2u/r)\partial_r \rho /\rho^2$; the approximate state has the additional term $\partial_r(M/\widetilde\rho^2)$. Combining this identity with momentum yields
\begin{equation}\label{st:high-K}
 \partial_t^{[u]}K_\rho+\alpha_\rho K_\rho
   =(\alpha_\rho+C_\rho)v-\pi c_R-\Rg\partial_r \vartheta -S_\rho.
\end{equation}
The density derivative is recovered exactly by
\begin{equation}\label{st:high-qr}
 \partial_r q=\frac{\rho^2}{\nu}(K_\rho-v)+(\rho+\widetilde\rho)qc_R.
\end{equation}
Writing $J_\rho=\partial_rK_\rho$ and $Y_\rho=K_\rho-v$, differentiation gives
\begin{equation}\label{st:high-J}
 \begin{aligned}
 \partial_t^{[u]}J_\rho+(\alpha_\rho+\partial_r u)J_\rho
  ={}&(\alpha_\rho+C_\rho)\partial_r v+(\partial_r C_\rho)v\\
     &-(\partial_r\alpha_\rho)Y_\rho-\partial_r(\pi c_R)
       -\Rg\partial_r^2\vartheta-\partial_r S_\rho.
 \end{aligned}
\end{equation}
Differentiating the recovery identity also gives
\begin{equation}\label{st:high-qrr}
 \partial_r^2q=\frac{\rho^2}{\nu}(J_\rho-\partial_r v)
 +\frac{2\rho\partial_r\rho}{\nu}Y_\rho
 +(\partial_r\rho+\partial_r\widetilde\rho)qc_R
 +(\rho+\widetilde\rho)\bigl(c_R\partial_r q+q\partial_r c_R\bigr).
\end{equation}
These identities hold in distributions and will also be used for continuation.

\begin{proposition}\label{st:high-theorem}
Fix a weak shock branch and take $r_0$ sufficiently large. Assume that the perturbation has the regularity in~\eqref{st:global-strong-class} on $[0,T]$, with fixed positive lower and upper bounds for $\rho,\theta$, and suppose that $\sup_{[0,T]}\|U(t,\cdot)\|_{H_w^1}\le1$. Then
\begin{equation}
 \begin{aligned}
 &\sup_{0\le t\le T}\|U(t,\cdot)\|_{H_w^1}^2
  +\int_0^T \|\partial_r q,\partial_r^2 v,\partial_r^2 \vartheta,z_u,z_\vartheta\|_w^2\,\dd t\\
 &\qquad\le C\left(\|U(0,\cdot)\|_{H_w^1}^2+\mathfrak L_0(T)
                         +\int_0^T\mathfrak r_1(t)\,\dd t\right),
 \end{aligned}
 \label{st:high-final-estimate}
\end{equation}
where $C$ is independent of $T$ and $r_0$ above the chosen threshold.
\end{proposition}
\begin{proof}
Write
\begin{equation*}
 \mathfrak L_1(T)=\|U(0,\cdot)\|_{H_w^1}^2+\mathfrak L_0(T)
                         +\int_0^T\mathfrak r_1(t)\,\dd t.
\end{equation*}
The positive lower bounds and differentiated profile estimates of Section~\ref{res:profile-bounds} give bounded coefficients in~\eqref{st:high-K} and
$\|S_\rho\|_w\le C\|F_m,M,\partial_r M \|_w$. Since $u$ is bounded, increasing $r_0$ gives
\begin{equation*}
 \alpha_\rho=\Rg\rho\theta/\nu-2u/r\ge c>0.
\end{equation*}
For a transported scalar $w$, mass conservation and $u(t,r_b(t))=a$ give
\begin{equation}
 \partial_t\frac12\int_{r_b(t)}^\infty\rho w^2r^2\,\dd r
 =\int_{r_b(t)}^\infty\rho w \partial_t^{[u]}w\,r^2\,\dd r.
 \label{st:high-mass-chain}
\end{equation}
The wall-preserving flow gives the same identity for $w\in L_w^2$ with $\partial_t^{[u]}w\in L_t^1L_w^2$.
The mass identity~\eqref{st:high-mass-chain} and $|\pi|\le C(|q|+|\vartheta|)$ give
\begin{equation*}
 \partial_t\frac12\int_{r_b(t)}^\infty\rho K_\rho^2r^2\,\dd r
       +c\|K_\rho\|_w^2\le C(\mathfrak d_0+\mathfrak r_1).
\end{equation*}
The recovery identity~\eqref{st:high-qr} controls the initial $K_\rho$ norm by $\|U(0)\|_{H_w^1}$ and the density derivative by $K_\rho,q,v$. Integration yields
\begin{equation*}
 \sup_{0\le t\le T}\bigl(\|K_\rho(t)\|_w^2+\|\partial_r q(t)\|_w^2\bigr)
       +\int_0^T\|K_\rho,\partial_r q \|_w^2\,\dd t\le C\mathfrak L_1(T).
\end{equation*}

Next test the two parabolic equations in~\eqref{st:physical} by $z_u,z_\vartheta$. With $\mathscr E_v=\nu\|\partial_r v \|_w^2/2+\nu\|v/r\|_w^2$ and $\mathscr E_\theta=\kappa\|\partial_r \vartheta \|_w^2/2$, this gives
\begin{equation*}
 \begin{aligned}
 \partial_t\mathscr E_v+\int\rho z_u^2 r^2\,\dd r
 &=\langle f-\rho(u-a)\partial_r v-\partial_r \pi,z_u\rangle_w+a\nu\int r(\partial_r v)^2\,\dd r,\\
 \partial_t\mathscr E_\theta+\int\rho\cv z_\vartheta^2 r^2\,\dd r
 &=\langle f_\vartheta-\rho\cv(u-a)\partial_r \vartheta -p\operatorname{div}_r v,z_\vartheta\rangle_w
                                  +a\kappa\int r(\partial_r \vartheta)^2\,\dd r.
 \end{aligned}
\end{equation*}
The last terms come from $\partial_t^{[a]}(r^2)=2ar$; $z_u(t,\rb)=0$ almost everywhere and $\partial_r \vartheta (t,\rb)=0$ remove the boundary terms. Time averaging justifies the tests in~\eqref{st:global-strong-class}.

Since $\partial_r \pi =\Rg(\theta \partial_r q+\rho\partial_r \vartheta +(\partial_r\widetilde\theta)q+(\partial_r\widetilde\rho)\vartheta)$, equation~\eqref{st:fg} gives
\begin{equation*}
 \|\partial_r \pi \|_w^2\le C(\|\partial_r q \|_w^2+\mathfrak d_0),\qquad
 \|f\|_w^2\le C(\mathfrak d_0+\mathfrak r_1).
\end{equation*}
The velocity test gives
\[
 \partial_t\mathscr E_v+c\|z_u\|_w^2
 \le C(\|\partial_rq\|_w^2+\mathfrak d_0+\mathfrak r_1).
\]
The momentum equation~\eqref{st:physical} then recovers $\partial_r^2v$ from $z_u$, $\partial_r\pi$, $f$ and lower-order terms. Consequently,
\begin{equation}
 \|\partial_r^2 v \|_w^2\le C(\|z_u,\partial_r q \|_w^2+\mathfrak d_0+\mathfrak r_1).
 \label{st:high-audit-velocity-second}
\end{equation}
Hence
\begin{equation*}
 \sup_{0\le t\le T}\|\partial_r v(t)\|_w^2
       +\int_0^T\|z_u,\partial_r^2 v \|_w^2\,\dd t\le C\mathfrak L_1(T).
\end{equation*}

For the quadratic heating,~\eqref{st:closure-weighted-sobolev} gives
\begin{equation}
 \|(\partial_r v)^2\|_w^2\le 2r_b(t)^{-2}\|\partial_r v \|_w^3\|\partial_r^2 v \|_w
 \le r_b(t)^{-2}\|\partial_r v \|_w^2(\|\partial_r v \|_w^2+\|\partial_r^2 v \|_w^2).
 \label{st:first-heating-bound}
\end{equation}
Using $\|\partial_r v \|_w\le1$, $r_b\ge1$, and the bounded coefficients in~\eqref{st:heating}, we obtain
\begin{equation*}
 \|f_\vartheta\|_w^2\le C(\mathfrak d_0+\mathfrak r_1+\|\partial_r^2 v \|_w^2),\qquad
 \partial_t\mathscr E_\theta+c\|z_\vartheta\|_w^2
       \le C(\mathfrak d_0+\mathfrak r_1+\|\partial_r^2 v \|_w^2).
\end{equation*}
The velocity estimate supplies the heat source without $H_w^2$ smallness. The heat equation
\begin{equation}
 \kappa\mathcal L_0\vartheta=\rho\cv\{z_\vartheta+(u-a)\partial_r \vartheta \}+p\operatorname{div}_r v-f_\vartheta
 \label{st:high-thermal-elliptic}
\end{equation}
gives $\|\partial_r^2 \vartheta \|_w^2\le C(\|z_\vartheta,\partial_r^2 v \|_w^2+\mathfrak d_0+\mathfrak r_1)$. Hence
\begin{equation*}
 \sup_{0\le t\le T}\|\partial_r \vartheta (t)\|_w^2
       +\int_0^T\|z_\vartheta,\partial_r^2 \vartheta \|_w^2\,\dd t\le C\mathfrak L_1(T).
\end{equation*}
Combining the three bounds proves~\eqref{st:high-final-estimate}.
\end{proof}

The preceding low-order and derivative estimates yield the following joint bound.

\begin{proposition}\label{st:apriori-closed}
For the fixed weak branch and sufficiently large $r_0$, let a solution in the class~\eqref{st:global-strong-class} satisfy the piston conditions, the initial assumptions of Theorem~\ref{st:global-theorem}, and~\eqref{st:bootstrap} on $[0,T]$. Then
\begin{equation}\label{st:global-bound}
 \sup_{0\le t\le T}\!\left(\mathscr E_0(t)+\|U(t)\|_{H_w^1}^2\right)
 +\int_0^T\!\left(\mathscr D+\|\partial_r q,\partial_r^2(v,\vartheta),\partial_t^{[a]}(v,\vartheta)\|_w^2\right)\,\dd t
 \le C\mathfrak I_0,
\end{equation}
where $\mathfrak I_0$ is defined in~\eqref{st:global-input}, with $N$ sufficiently large, and $C$ is independent of $T$ and of $r_0$ above a fixed threshold. Taking $r_*$ large and $\varepsilon_*$ small improves the right-hand side of~\eqref{st:bootstrap} to $\epsilon/2$.
\end{proposition}
\begin{proof}
Choose the parameters in the order specified in the proof of Lemma~\ref{st:regional-compression} and take $r_0$ large enough for the preceding bounds to hold. Constants are uniform for all larger $r_0$. Apply~\eqref{res:time-integral} with $p=13/12,7/6,23/6$ to~\eqref{st:energy-coefficient}, \eqref{st:residual-budget} and~\eqref{st:high-residual-integrable}, respectively, with $n$ covering their logarithmic powers. Then $\int_0^\infty \mathfrak a\,\dd t\le C$, and choosing $N\ge2n$ in~\eqref{st:global-input} gives
\begin{equation*}
 \left(\int_0^\infty B_{\mathrm{res}}\,\dd t\right)^2
       +\int_0^\infty\mathfrak r_1\,\dd t
 \le C d_0^{1/3}(1+|\log d_0|)^N\le C\mathfrak I_0.
\end{equation*}
Energy coercivity,~\eqref{st:linear-physical-variables} and~\eqref{st:primitive-forward} give $\mathscr E_0(0)\le C\mathfrak I_0$. Thus~\eqref{st:closure-low-integrated} bounds both $\sup_{[0,T]}\mathscr E_0$ and $\int_0^T\mathscr D\,\dd t$ by $C\mathfrak I_0$. By~\eqref{st:low-positive-bound} and~\eqref{st:nonlinear-dissipation}, this controls~\eqref{st:high-low-input}; Proposition~\ref{st:high-theorem} proves~\eqref{st:global-bound}. If $C_0$ is its constant, choose $r_*$ large and then $\varepsilon_*$ small so that $2C_0\mathfrak I_0\le\epsilon^2/4$. Then
\begin{equation*}
 \sup_{0\le t\le T}\bigl(\sqrt{\mathscr E_0(t)}+\|U(t)\|_{H_w^1}\bigr)
 \le\sqrt{2C_0\mathfrak I_0}\le\epsilon/2.
\end{equation*}
\end{proof}

\section{Global existence and asymptotic behavior}\label{st:local-section}\label{st:closure-section}
We complete the proof of Theorem~\ref{st:global-theorem} by a continuity argument. By Lemma~\ref{st:local-theorem}, compatible initial data with positive density and temperature and an $H_w^2$ perturbation generate a unique local solution in the class~\eqref{st:global-strong-class}, with a lifespan uniform on bounded data sets with fixed positive lower bounds. Appendix~\ref{appendix:local-theory} gives the transport--parabolic construction for the radial weight and thermal Neumann condition. To continue the solution, we must show that the low-order estimate in Proposition~\ref{st:apriori-closed} rules out a finite-time loss of $H_w^2$ regularity.
The following criterion connects precisely the quantities controlled in Section~\ref{st:nonlinear-section} to the local restart theorem.

\begin{lemma}\label{st:finite-continuation}
Let a solution of Lemma~\ref{st:local-theorem} exist on $[0,T_*)$ with $T_*<\infty$ and the background of Proposition~\ref{mod:main} on the fixed weak branch. Suppose $\rho,\theta$ have positive lower bounds and
\begin{equation*}
 \sup_{t<T_*}\|U(t,\cdot)\|_{H_w^1}^2
       +\int_0^{T_*}\|\partial_r^2 v,\partial_r^2 \vartheta \|_w^2\,\dd t<\infty.
\end{equation*}
Then $\sup_{t<T_*}\|U(t,\cdot)\|_{H_w^2}<\infty$ and the solution extends beyond $T_*$.
\end{lemma}
The finite-time $H_w^2$ estimate and restart argument are proved in Appendix~\ref{appendix:local-theory}.

\begin{proof}[Proof of Theorem~\ref{st:global-theorem}]
Let $[0,T_*)$ be the maximal interval supplied by Lemma~\ref{st:local-theorem}. Initial smallness, Sobolev embedding, nonlinear coercivity and~\eqref{st:primitive-propagation} give~\eqref{st:bootstrap} for a short time. Proposition~\ref{st:apriori-closed} improves it to $\epsilon/2$. Continuity and Sobolev embedding therefore preserve both the bootstrap bound and positivity on $[0,T_*)$. If $T_*<\infty$,~\eqref{st:global-bound} gives the hypotheses of Lemma~\ref{st:finite-continuation}, contradicting maximality. Thus $T_*=\infty$. Local uniqueness and the regularity of the restarted solution give~\eqref{st:global-strong-class}.

Since $\mathscr D$ controls $\|U\|_w^2+\|\partial_r v,\partial_r \vartheta \|_w^2$, letting $T\to\infty$ in~\eqref{st:global-bound} gives~\eqref{st:quantitative-bound}. Finally,
\begin{equation*}
 \|U(t)\|_\infty^2\le\frac{2}{r_b(t)^2}\|U(t)\|_w\|\partial_rU(t)\|_w
                    \le\frac{C\mathfrak I_0}{r_b(t)^2},
\end{equation*}
which proves~\eqref{st:global-pointwise}.
\end{proof}

\begin{proof}[Proof of Corollary~\ref{st:exact-wall-asymptotics}]
Fix $K>0$ and write $L=\log d$. For $0\le\eta\le K$, we have $x=\sqrt d\,\eta$, and~\eqref{res:actual-phase} gives $\zeta\le-(\sigma-a)/(2d)$ for small $d$. Thus both cutoffs $\chi_w$ and $H_-$ equal one. Subtracting the common wall--outer terms in Section~\ref{res:actual-composite} leaves an Euler Taylor remainder $O(x^6)$ and the term $\chi_0 U_{\mathrm{rem}}$. The latter vanishes on $\eta\le1$, and on $1\le\eta\le K$ the truncation~\eqref{res:jet-criterion} gives
\begin{equation*}
 |\chi_0 U_{\mathrm{rem}}|\le C_K(dx^4+d^2x^2)(1+|L|+|\log x|)^M
 \le C_K d^3(1+|L|)^M.
\end{equation*}
The conservative shock correction $I-T_-$ is $O_K(e^{-c/d})$ by~\eqref{match:innertails} and Lemma~\ref{res:shock-profile-bounds}. Smoothness of the change to primitive variables preserves this bound.
The final lift~\eqref{res:exact-wall-lift} preserves pressure and changes temperature by $-g_\theta(d)\eta\chi_b(\eta)$. This change vanishes at the piston and is $O(d^{13/6}(1+|L|)^M)$ by~\eqref{res:wall-trace-bounds}. At fixed pressure, the entropy change is $\cp\log(\widetilde\theta/\widetilde\theta^*)$, of the same order.
Hence~\eqref{simple:entropy-synthesis} and~\eqref{wall:regular-basic} give, uniformly on $[0,K]$,
\begin{equation*}
 \begin{aligned}
 \widetilde{\mathfrak s}
 &=\mathfrak s_-+d^{5/6}\mathcal S_{5/6}(\eta)+d\mathcal S_1
      +O_K\bigl(d^{4/3}(1+|L|)^M\bigr),\\
 \widetilde p
 &=\widebar p(a)+d\bigl(p_1(a)-3\widebar\rho(a)\eta^2\bigr)
      +O_K\bigl(d^{3/2}(1+|L|)^M\bigr).
 \end{aligned}
\end{equation*}
The positive state bounds and~\eqref{st:global-pointwise} give $|\mathfrak s-\widetilde{\mathfrak s}|=O(d)$, proving~\eqref{st:exact-wall-entropy}.

For the exact temperature error $\vartheta=\theta-\widetilde\theta$, set $F(t,y)=(r_b(t)+y)\vartheta(t,r_b(t)+y)$ on the fixed half-line $y\ge0$. With $\|\cdot\|_2$ taken in $y$, differentiation at fixed $y$ gives
\begin{equation*}
 \|F(t)\|_2=\|\vartheta(t)\|_w,\qquad
 \|\partial_t F(t)\|_2\le\|\partial_t^{[a]}\vartheta(t)\|_w
                         +\frac{a}{r_b(t)}\|\vartheta(t)\|_w.
\end{equation*}
Since $r_b(t)\ge r_0>0$, \eqref{st:global-strong-class}--\eqref{st:quantitative-bound} yield $F\in H^1(0,\infty;L^2(0,\infty))$. Thus $\|F\|_2^2$ and its derivative $2\langle F,\partial_t F\rangle$ are integrable in time. The integrability of the derivative gives a finite limit for $\|F(t)\|_2^2$, and the integrability of $\|F(t)\|_2^2$ forces this limit to be zero. Since $\|\partial_r\vartheta(t)\|_w$ is uniformly bounded by~\eqref{st:quantitative-bound}, the radial inequality~\eqref{st:closure-weighted-sobolev} and $r_b(t)d(t)=a\nu$ give
\begin{equation*}
 \frac{\|\vartheta(t)\|_\infty^2}{d(t)^2}
 \le\frac{2}{(a\nu)^2}\,\|\vartheta(t)\|_w\,\|\partial_r\vartheta(t)\|_w
 \longrightarrow0
\end{equation*}
for each fixed solution.

At $r=r_b(t)$, the equation of state~\eqref{mod:exact-eos} and the two composite expansions above give
\begin{equation*}
 \begin{aligned}
 \cp\log\frac{\widetilde\theta}{\widebar\theta(a)}
 &=\widetilde{\mathfrak s}-\mathfrak s_-+\Rg\log\frac{\widetilde p}{\widebar p(a)}\\
 &=\mathcal S_{5/6}(0)d^{5/6}
   +\left(\mathcal S_1+\Rg\frac{p_1(a)}{\widebar p(a)}\right)d+o(d).
 \end{aligned}
\end{equation*}
Exponentiating contributes a quadratic remainder $O(d^{5/3})=o(d)$, and $\|\vartheta(t)\|_\infty=o(d)$ transfers both coefficients to the exact wall temperature. Finally, $\mathcal S_{5/6}=AY_{5/6}$ by~\eqref{simple:main-entropy}. Evaluating~\eqref{match:Yq} at $\eta=0$ gives the second line of~\eqref{st:exact-wall-temperature} by the beta integral. The assertion about~$\lambda$ follows from Lemma~\ref{match:Frobenius}.
\end{proof}

\appendix

\section{The scalar thermal matching inverse}\label{appendix:thermal-inverse}
We construct the thermal inverse and prove the differentiated bounds used in Lemma~\ref{res:profile-tail}.
\begin{proof}[Proof of Lemma~\ref{match:Aqinverse}]
Choose $Y_q,Z_q$ with the normalization~\eqref{match:thermal-basis-data}, so their coefficients prescribe the wall derivative and the slow tail independently.
Set $b_*=5/(4k_a)$. The variable $b_*\eta^2$ reduces $\mathscr A_qY=0$
to the confluent hypergeometric equation. The even solution with the stated
normalization and its companion obtained by reduction of order are
\begin{equation}\label{match:Yq}
 Y_q(\eta)=\frac{b_*^{q/5}}{\Gamma(q/5)}
  \int_0^1 e^{-b_*\eta^2t}t^{q/5-1}(1-t)^{-1/2-q/5}\,\dd t,
\end{equation}
\begin{equation*}
 Z_q(\eta)=Y_q(\eta)\int_\eta^\infty e^{-b_*t^2}Y_q(t)^{-2}\,\dd t.
\end{equation*}
The first integral converges for $0<q<5/2$. Integration by parts
verifies the homogeneous equation, and its even dependence on $\eta$
gives $Y_q'(0)=0$. Rescaling $t$ by $b_*\eta^2$ near the lower endpoint
gives $Y_q\sim\eta^{-\ell_q}$ and, by differentiating the integral,
\[
 |\partial_\eta^j\partial_q^m Y_q(\eta)|
 \le C_{j,m}\eta^{-\ell_q-j}(1+\log\eta)^m,\qquad \eta\ge2,
\]
locally uniformly in $q$ and $k_a$. In the integral for $Z_q$, the
upper limit $\infty$ removes the slow tail. Differentiation yields
\[
 Y_q Z_q'-Y_q' Z_q=-e^{-b_*\eta^2},
 \qquad Z_q'(0)=-1/Y_q(0).
\]
The Gaussian tail and $Y_q(t)^{-2}=O(t^{2\ell_q})$ give $\eta^{\ell_q}Z_q\to0$. Together with the nonzero Wronskian, this proves~\eqref{match:thermal-basis-data} and the basis property.

Expanding the integrand of~\eqref{match:Yq} at zero gives
\begin{equation}
 Y_q(\eta)=\eta^{-\ell_q}\sum_{n=0}^{J-1}c_n(q)\eta^{-2n}
          +O(\eta^{-\ell_q-2J}),\qquad
 c_0=1,\quad
 c_n=\frac{k_a(\ell_q+2n-2)(\ell_q+2n-1)}{5n}c_{n-1}.
 \label{match:Yq-series}
\end{equation}
Differentiating in $\eta$ lowers each remainder power by one; differentiating in $q$ adds at most one logarithm per derivative. The bounds are uniform for $q$ and $k_a$ in compact subsets of $(0,5/2)$ and $(0,\infty)$.

To construct a particular solution with zero wall derivative and zero
free slow coefficient, we first extract the terms forced by $f$ at
infinity. This makes the remaining source decay fast enough for the
integral from $\eta$ to $\infty$ in the variation-of-constants formula.
For a polynomial $p_*(\ell_\eta)$ with $\ell_\eta=\log\eta$, coefficient comparison uses
\begin{equation}
 \begin{aligned}
 \mathscr A_q[\eta^\beta p_*(\ell_\eta)]
 ={}&\eta^\beta\{(q+5\beta/2)p_*+(5/2)\partial_{\ell_\eta} p_* \}\\
 &+k_a\eta^{\beta-2}
       \{\beta(\beta-1)p_*+(2\beta-1)\partial_{\ell_\eta} p_* +\partial_{\ell_\eta}^2 p_* \}.
 \end{aligned}
 \label{match:powerrecursion}
\end{equation}
The first line determines the polynomial at each power after the
contributions from higher powers have been accounted for. At
$\beta=-\ell_q$ only the $\ell_\eta$ derivative remains at that power.
Integrating in $\ell_\eta$ with zero constant puts the forced logarithms
in $U_{\mathrm{tail}}$ and reserves the pure power for $c$.
Across $q_0=-5\beta/2$, the quotient
$(\eta^\beta-\eta^{-2q/5})/(q-q_0)$ tends to
$(2/5)\eta^\beta\log\eta$. This normalization also permits parameter
differentiation at resonance.

Multiply the resulting tail by a smooth cutoff equal to zero near
the wall and one for large $\eta$. Then its derivative at the wall is
zero and $f_*=f-\mathscr A_qU_{\mathrm{tail}}$ has the required decay at infinity.
For $\mathscr A_qU_*=f_*$, variation of constants with the displayed Wronskian gives the Green operator with zero wall derivative and zero free slow coefficient:
\begin{equation}
 \mathcal G_qf_*(\eta)=-\frac1{k_a}\left\{
 Y_q(\eta)\int_\eta^\infty Z_q(t)e^{b_*t^2}f_*(t)\,\dd t
 +Z_q(\eta)\int_0^\eta Y_q(t)e^{b_*t^2}f_*(t)\,\dd t
 \right\}.
 \label{match:Green}
\end{equation}
The lower endpoint in the second integral enforces the zero wall derivative. To verify~\eqref{match:inverse-symbol-bound} and the zero slow coefficient, estimate both terms in~\eqref{match:Green}. The factor $e^{b_*t^2}Z_q(t)$ controls convergence of the first integral. In the integral
defining $Z_q(\eta)$, $t=\eta+v/\eta$ gives
\[
 e^{b_*\eta^2}Z_q(\eta)\sim(2b_*)^{-1}\eta^{\ell_q-1},
 \qquad
 \left|\partial_\eta^j\bigl(e^{b_*\eta^2}Z_q(\eta)\bigr)\right|
 \le C_j\eta^{\ell_q-1-j},\qquad \eta\ge2.
\]
The first contribution in~\eqref{match:Green}, after $t=\eta v$, is $O(\eta^{-N}(1+\log\eta)^M)$ because $v^{\ell_q-N-1}(1+\log v)^M$ is integrable. For the second contribution, the region $t\le\eta/2$ is exponentially small, while $t=\eta-v/\eta$ near its upper endpoint gives $O(\eta^{-N-2}(1+\log\eta)^M)$. Differentiating these rescaled integrals lowers each algebraic bound by one power; derivatives of a smooth splitting cutoff remain exponentially small. Bounded-interval estimates follow from the ODE. This proves~\eqref{match:inverse-symbol-bound}, and $N>\ell_q$ gives zero slow coefficient.
Thus $U_{\mathrm{tail}}+\mathcal G_q f_*$ solves the original equation with both
free data zero. Adding $cY_q+gZ_q/Z_q'(0)$ imposes the prescribed data by~\eqref{match:thermal-basis-data}.
These identities give~\eqref{match:thermal-solution} and, applied to
the difference of two solutions, prove uniqueness. The solution is
therefore independent of the cutoff.
\end{proof}

\section{Energy matrices and quadratic expansions}\label{st:energy-algebra}
These formulas expand the local system~\eqref{st:actual-transformed-list} and the relative-energy identity~\eqref{st:relative-law}. Recall $\widetilde c^2=\gamma\Rg\widetilde\theta$, $\mathcal A=\partial_t^{[\widetilde u]}\widetilde u$, $\beta=\operatorname{div}_r\widetilde u$, $q_\chi=1-\chi$, and the temperature defect $\mathfrak T_\Theta$ from~\eqref{st:actual-entropy-defect}. The background equations give
\begin{equation*}
 \partial_t^{[\widetilde u]}\log\widetilde\rho=-\beta+M/\widetilde\rho,
 \qquad
 \partial_t^{[\widetilde u]}\log\widetilde\theta
       =-(\gamma-1)\beta+\mathfrak T_\Theta/\widetilde\theta.
\end{equation*}

\paragraph{Local compression matrix.}
For $Z=(\Phi_\chi,B,K_\chi)^{\mathsf T}$, use the symmetrizer $\mathsf H$ and transport matrix $\mathsf A_0$ introduced before~\eqref{st:regional-working-energy}.
Temporarily treat $S_\chi,J$, the nonlocal cutoff terms, diffusion and the residuals of the approximation as sources. The exact local hyperbolic system is $\partial_t Z+\mathsf A_0\partial_r Z=\mathsf QZ+\text{sources}$, with
\begin{equation*}
 \mathsf Q=
 \begin{pmatrix}
 -\beta+q_\chi\{(\gamma-1)\beta-\mathfrak T_\Theta/{\widetilde{\theta}}\}
       &-q_\chi\mathcal A/(\cp{\widetilde{\theta}})&\partial_r {\widetilde{u}} /\cp\\
 -2\widetilde c^2/r-\mathcal A-q_\chi \widetilde c^2\partial_r {\widetilde{\theta}} /{\widetilde{\theta}}
       &-2{\widetilde{u}}/r-q_\chi(\gamma-1)\beta&\mathcal A/\cp\\
 q_\chi(\widetilde c^2/{\widetilde{\theta}})\{\beta-\mathfrak T_\Theta/[(\gamma-1){\widetilde{\theta}}]\}
       &-q_\chi\mathcal A/{\widetilde{\theta}}&-2{\widetilde{u}}/r
 \end{pmatrix}.
\end{equation*}
The integrated energy identity is~\eqref{st:regional-working-energy}, with compression matrix~\eqref{st:actual-compression-definition}. In particular, $-2\widetilde c^2/r$ in $\mathsf Q_{21}$ cancels the radial measure derivative term by term. No independent zeroth-order $\widetilde c^2/r$ error remains.

For the next two quadratic forms only, use the normalized coordinates $b=\widetilde c\,\Phi_\chi$, $k_s=\sqrt{m_s{\widetilde{\theta}}/\cp}\,K_\chi$, as in~\eqref{st:collar-full-matrix}, and the coefficient ratios $\varepsilon_\theta=\mathfrak T_\Theta/{\widetilde{\theta}}$, $m_\rho=M/{\widetilde{\rho}}$, $n=\partial_r {\widetilde{\rho}} /{\widetilde{\rho}}$, $\ell_{\mathrm{T}}=\partial_r {\widetilde{\theta}} /{\widetilde{\theta}}$. Excluding weight derivatives, $Z^{\mathsf T}\mathsf CZ$ equals $g/({\widetilde{\rho}}{\widetilde{\theta}})$ times
\begin{equation}
 \begin{aligned}
 &\left[\frac{m_\rho}{2}
       -q_\chi\{(\gamma-1)\beta-\varepsilon_\theta\}\right]b^2
 +\left[-\frac{\gamma+1}{2}\beta+\frac{2{\widetilde{u}}}{r}
       +\frac{m_\rho+\varepsilon_\theta}{2}+q_\chi(\gamma-1)\beta\right]B^2
       \\
 &+\left[-\partial_r {\widetilde{u}} +\frac{m_\rho}{2}\right]k_s^2
 +\widetilde c\left[n+q_\chi\ell_{\mathrm{T}}
                +\{1+q_\chi(\gamma-1)\}\frac{\mathcal A}{\widetilde c^2}\right]b B\\
 &-\left[\sqrt{\frac{\gamma-1}{m_s}}\partial_r {\widetilde{u}}
      +q_\chi\sqrt{\frac{m_s}{\gamma-1}}
                          \{(\gamma-1)\beta-\varepsilon_\theta\}\right]b k_s
 -\frac{\mathcal A}{\widetilde c}
       \sqrt{\frac{\gamma-1}{m_s}}(1-m_sq_\chi)Bk_s.
 \end{aligned}
 \label{st:actual-compression-expanded}
\end{equation}
Each off-diagonal matrix entry is half the coefficient of the corresponding cross term in the quadratic form. Weight derivatives add
\begin{equation*}
 \frac1{{\widetilde{\rho}}{\widetilde{\theta}}}\left\{-\frac{\partial_t^{[\widetilde u]}g}{2}
              (b^2+B^2+k_s^2)-(\partial_r g)\widetilde c\,b B\right\}.
\end{equation*}
Identity~\eqref{st:actual-compression-expanded} holds for the full viscous approximation without any isentropic assumption.

\paragraph{Quadratic relative energy.}
With $s_v=\cv\vartheta/\widetilde\theta-\Rg q/\widetilde\rho$ as defined just before~\eqref{st:nonlinear-dissipation}, the quadratic part of $\mathscr Q_1+\mathscr Q_2$ in~\eqref{st:relative-sources} is
\begin{equation}
 \begin{aligned}
 \mathscr Q^{[2]}(q,v,\vartheta)={}&-\widetilde\rho(\partial_r\widetilde u)v^2
       -\widetilde\rho s_v\,v\partial_r\widetilde\theta
       -\nu\frac q{\widetilde\rho}v\mathcal L\widetilde u
       -(\gamma-1)\beta\left(\frac{\Rg\widetilde\theta}{2\widetilde\rho}q^2
              +\frac{\widetilde\rho\cv}{2\widetilde\theta}\vartheta^2\right)\\
 &+\frac{\vartheta}{\widetilde\theta}
       \left\{4\mu\left((\partial_r\widetilde u)(\partial_r v)
               +\frac{2\widetilde u\,v}{r^2}\right)
               +2\lambda\beta\operatorname{div}_r v\right\}
       -\frac{\vartheta^2}{2\widetilde\theta^2}\Phi(\widetilde u)\\
 &+\left(-\frac{q\vartheta}{\widetilde\rho\widetilde\theta}
              +\frac{(\gamma-1)q^2}{2\widetilde\rho^2}\right)
       \left[\Phi(\widetilde u)+\kappa\mathcal L_0\widetilde\theta\right].
 \end{aligned}
 \label{st:audit-physical-quadratic-source}
\end{equation}
The corresponding dissipation is
\begin{equation}
 \mathscr D^{[2]}(v,\vartheta)
 =\nu((\partial_r v)^2+2v^2/r^2)
  +\frac\kappa{\widetilde{\theta}}
       \left(\partial_r \vartheta -\frac{\partial_r {\widetilde{\theta}} }{{\widetilde{\theta}}}\vartheta\right)^2.
 \label{st:audit-physical-quadratic-dissipation}
\end{equation}

\section{Local solutions and continuation}\label{appendix:local-theory}
We record the local theory used in Section~\ref{st:local-section}, with the radial weight and thermal Neumann condition. The continuation argument then recovers finite-time $H_w^2$ control from the low-order bounds of Proposition~\ref{st:apriori-closed}.
On $[t_0,t_0+1]$, use $y=r-r_b(t)\ge0$ and set $\mathfrak r=y+r_b(t_0)$, $w_*=\mathfrak r^2$. In these coordinates, $\partial_t$ denotes differentiation at fixed $y$ and thus represents $\partial_t^{[a]}$ in the original variables. The material derivative $\partial_t^{[\widetilde u]}$ becomes $\partial_t+(\widetilde u-a)\partial_y$. With $r=y+r_b(t)$,
\begin{equation*}
 w_*\le r^2\le Cw_*,\qquad
 \|f\|_{H^j_{w_*}}\asymp\|\mathfrak r f\|_{H^j},\qquad 0\le j\le3,
\end{equation*}
uniformly for $r_b(t_0)\ge r_{b,*}>0$. Here $H^j_{w_*}$ uses~\eqref{st:Hnorm} with measure $w_*\,\dd y$. Set $V_D=\{f\in H^1_{w_*}:f(0)=0\}$ and $V_N=H^1_{w_*}$, with pivot $L^2_{w_*}$; the radial operators in these coordinates are denoted by $\operatorname{div}_{r(t)},\mathcal L_t,\mathcal L_{0,t}$.

The constructed background has fixed positive lower bounds for density and temperature and satisfies
\begin{equation}\label{st:local-background-input}
 \begin{aligned}
 &\widetilde W\in C([t_0,t_0+1];W^{3,\infty}),\qquad
   \partial_t^{[a]}\widetilde W\in C([t_0,t_0+1];W^{1,\infty}),\\
 &\partial_t^{[\widetilde u]}(\widetilde u,\widetilde\theta)
       \in C([t_0,t_0+1];W^{1,\infty}),\qquad
   \partial_t^{[a]}\partial_t^{[\widetilde u]}(\widetilde u,\widetilde\theta)
       \in C([t_0,t_0+1];L^\infty),\\
 &M\in C([t_0,t_0+1];H_w^2),\qquad (F_m,F_T)\in C([t_0,t_0+1];H_w^1),\qquad
   \partial_t^{[a]}(F_m,F_T)\in C([t_0,t_0+1];L_w^2).
 \end{aligned}
\end{equation}
These bounds, uniform in $t_0$ and sufficiently large $r_0$, follow from the differentiated profiles, Lemma~\ref{res:corner-lemma} and~\eqref{st:residual-conversion}; continuity after pullback follows from smoothness and uniform exponential tails. We use the equivalent fixed weight $w_*$ below.

\begin{lemma}\label{st:local-theorem}
Assume that the background satisfies the piston and far-field conditions in~\eqref{mod:bc}, the positive lower bounds above and~\eqref{st:local-background-input} on $[t_0,t_0+1]$. In this lemma, a subscript $0$ denotes evaluation at $t=t_0$. For data at $t_0$ with
\begin{equation*}
 (q_0,v_0,\vartheta_0)\in (H^2_{w_*})^3,\qquad
 v_0(0)=0,\quad\partial_y\vartheta_0(0)=0,\quad
 \rho_0\ge \underline\rho>0,\quad\theta_0\ge \underline\theta>0,
\end{equation*}
there is a unique solution on $[t_0,t_0+\tau]$ with $\rho\ge \underline\rho/2$, $\theta\ge \underline\theta/2$ and
\begin{equation}\label{st:local-solution-class}
 \begin{aligned}
 &(q,v,\vartheta)\in C_tH^2_{w_*},\qquad (v,\vartheta)\in L_t^2H^3_{w_*},\qquad \partial_t q \in C_tH^1_{w_*},\\
 &(\partial_t v,\partial_t \vartheta )\in C_tL^2_{w_*},\qquad \partial_t v \in L_t^2V_D,\quad\partial_t \vartheta \in L_t^2V_N.
 \end{aligned}
\end{equation}
Dependence on the data is continuous in this class. The lifespan is uniform for bounded $H^2_{w_*}$ data, fixed positive lower bounds, fixed $a,\nu,\kappa$, bounded background norms~\eqref{st:local-background-input} and $r_b(t_0)\ge r_{b,*}$.
\end{lemma}
\begin{proof}
We use the transport--parabolic iteration of Cho and Kim~\cite{ChoKim2006}, recording the adaptations needed for the radial weight and thermal Neumann condition. At fixed $y$, put $z_u=\partial_t v$ and $z_\vartheta=\partial_t\vartheta$. Their initial values are
\begin{equation}\label{st:local-initial-time}
 \begin{aligned}
 z_{u,0}&=\rho_0^{-1}(\nu\mathcal L_{t_0}v_0-\partial_y\pi_0+f_0)
            -(u(t_0,\cdot)-a)\partial_y v_0,\\
 z_{\vartheta,0}&=(\rho_0\cv)^{-1}(\kappa\mathcal L_{0,t_0}\vartheta_0-p_0\operatorname{div}_{r(t_0)}v_0+f_{\vartheta,0})
            -(u(t_0,\cdot)-a)\partial_y\vartheta_0.
 \end{aligned}
\end{equation}
Both belong to $L^2_{w_*}$; in particular, $\partial_yv_0\in L^\infty\cap L^2_{w_*}$ controls the quadratic heating. Thus no initial trace of $\partial_yz_\vartheta$ is required.

Given $u^n=\widetilde u+v^n$, solve the density equation along its wall-preserving flow, then solve the two parabolic equations in~\eqref{st:physical} with this density and the remaining coefficients frozen at the preceding iterate. For these linear problems, the operator
\[
 A_0=-\mathfrak r^{-2}\partial_y(\mathfrak r^2\partial_y)
\]
has form domain $V_D$ or $V_N$. The isometry $f\mapsto\mathfrak r f$ transforms it into $-\partial_y^2$, with Dirichlet condition or the Robin condition $\partial_y(\mathfrak r f)(0)=f(0)$. Its graph norm is uniformly equivalent to $H^2_{w_*}$. After adding the identity to the principal operator, the remaining terms are bounded from the form domain to $L^2_{w_*}$, and multiplication by $\rho^{-1}$ or $(\cv\rho)^{-1}$ is uniformly positive. Hence \cite[Theorem~4.2]{ArendtDierLaasriOuhabaz2014} supplies the linear solves. Smooth approximation justifies the differentiated estimates below, uniformly under spatial truncation.

Fix provisional bounds $C_1$ in $H^1_{w_*}$, $C_2$ in $H^2_{w_*}$ and $C_3$ for $\|(z_u^n,z_\vartheta^n)\|_{L^2_{w_*}}$, together with a positive density interval. The equations and weighted interpolation give
\begin{equation}\label{st:local-H2-recovery}
 \|v^{n+1},\vartheta^{n+1}\|_{H^2_{w_*}}
 \le C(C_1)\bigl(1+\|z_u^{n+1},z_\vartheta^{n+1}\|_{L^2_{w_*}}+C_2^{1/2}\bigr).
\end{equation}
To control the time derivatives, differentiate the parabolic equations and test by $z_u^{n+1},z_\vartheta^{n+1}$. The only differentiated heating term requiring a boundary check is
\[
 \left(2\nu\partial_yu^n+\frac{4\lambda u^n}{r}\right)\partial_yz_u^n.
\]
Regard it as an element of $V_N'$ by integrating the derivative onto the test function; $z_u^n(t,0)=0$ removes the boundary contribution. The same argument applies to $p^{n+1}\operatorname{div}_{r(t)}z_u^n$. The other products are controlled by the provisional bounds and~\eqref{st:local-background-input}. Gronwall's inequality yields
\begin{equation}\label{st:local-time-budget}
 \sup_{t_0\le s\le t}\|(z_u^{n+1},z_\vartheta^{n+1})(s)\|_{L^2_{w_*}}^2
 +c\int_{t_0}^t\|\partial_yz_u^{n+1},\partial_yz_\vartheta^{n+1}\|_{L^2_{w_*}}^2\,\dd s
 \le e^{C(C_2,C_3)(t-t_0)}\{C_0+C(C_2,C_3)(t-t_0)\},
\end{equation}
where $C_0$ depends only on the data. Differentiating the parabolic equations once in space then gives
\begin{equation}\label{st:local-H3-recovery}
 \|v^{n+1},\vartheta^{n+1}\|_{L_t^2H^3_{w_*}}
 \le C(C_1)\|\partial_yz_u^{n+1},\partial_yz_\vartheta^{n+1}\|_{L_t^2L^2_{w_*}}
                  +C(C_2,C_3)\sqrt\tau.
\end{equation}
The density equation has no incoming wall data since $u^n(t,0)=a$. Differentiating it twice introduces $-\rho^{n+1}\partial_y^3v^n$ as its only third-order term, and therefore
\begin{equation}\label{st:local-transport-bound}
 \begin{aligned}
 \sup_t\|q^{n+1}\|_{H^2_{w_*}}
 &\le e^{C(C_2)\tau}\left\{\|q_0\|_{H^2_{w_*}}+C(C_2)\tau
             +C(C_2)\sqrt\tau\,\|v^n\|_{L_t^2H^3_{w_*}}\right\},\\
 \|\partial_tq^{n+1}\|_{L_t^\infty H^1_{w_*}}&\le C(C_2).
 \end{aligned}
\end{equation}
Choose $C_3$ above the initial acceleration bounds, then $C_2$ large enough for~\eqref{st:local-H2-recovery}, and finally reduce $\tau$ in~\eqref{st:local-time-budget}--\eqref{st:local-transport-bound}. The iterates stay close to the data in $H^1_{w_*}$, so the provisional bounds and positivity persist. This choice is uniform under the assumptions of the lemma.

The difference equations give a contraction in $L_t^\infty L^2_{w_*}$ for the three variables and $L_t^2H^1_{w_*}$ for the parabolic variables. For the heating term, polarization and integration by parts give
\[
 \|\Phi(u^n)-\Phi(u^{n-1})\|_{V_N'}
 \le C(C_2)\|v^n-v^{n-1}\|_{L^2_{w_*}},
\]
with zero wall contribution because $v^n-v^{n-1}=0$ there. The density--acceleration products are likewise controlled in the first-order dual. Reducing $\tau$ makes the contraction factor $C(C_2,C_3)\tau$ smaller than one. Passing to the limit gives a unique solution with the stated bounds.

The differentiated weak equations give $\partial_tz_u\in L_t^2V_D'$ and $\partial_tz_\vartheta\in L_t^2V_N'$, retaining the initial values~\eqref{st:local-initial-time}. The Hilbert-triple embedding \cite[(1.3)]{ArendtDierLaasriOuhabaz2014} yields $(z_u,z_\vartheta)\in C_tL^2_{w_*}$, and the parabolic equations yield $(v,\vartheta)\in C_tH^2_{w_*}$. For density, use $J_\rho=\partial_yK_\rho$ from~\eqref{st:high-J}. Its wall-preserving transport equation has an $L_t^1L^2_{w_*}$ source and initial value $\partial_yK_\rho(t_0)$; the characteristic formula gives $J_\rho\in C_tL^2_{w_*}$. Equation~\eqref{st:high-qrr} and mass conservation now give $q\in C_tH^2_{w_*}$ and $\partial_tq\in C_tH^1_{w_*}$.

For convergent $H^2_{w_*}$ data, the difference estimate gives convergence in $C_tH^s_{w_*}$, $3/2<s<2$, hence uniform convergence of the coefficients and their first derivatives. The differentiated parabolic estimates and~\eqref{st:local-initial-time} give convergence of the accelerations in $C_tL^2_{w_*}\cap L_t^2H^1_{w_*}$. The characteristic formula for $J_\rho$, the recovery equations and~\eqref{st:local-H3-recovery} then give convergence in~\eqref{st:local-solution-class}, proving continuous dependence.
\end{proof}

\begin{proof}[Proof of Lemma~\ref{st:finite-continuation}]
Constants may depend on $T_*$, the initial $H_w^2$ norm, the assumed bound and~\eqref{st:local-background-input}, but not on $t<T_*$. By~\eqref{st:closure-weighted-sobolev},
\begin{equation*}
 \mathfrak b_1=1+\|\partial_r v,\partial_r \vartheta \|_\infty,\qquad
 \mathfrak b_1^2\le C(1+\|\partial_r v,\partial_r \vartheta \|_w\|\partial_r^2 v,\partial_r^2 \vartheta \|_w),
 \qquad \mathfrak b_1\in L^2(0,T_*).
\end{equation*}
The assumed bound gives $\sup_t\|Y_\rho\|_w<\infty$. The density contribution to $(\partial_r\alpha_\rho)Y_\rho$ in~\eqref{st:high-J} is controlled by $Y_\rho$ and $Y_\rho^2$, with
\begin{equation*}
 \|Y_\rho^2\|_w^2\le2r_b^{-2}\|Y_\rho\|_w^3\|J_\rho-\partial_r v \|_w
                   \le C(1+\|J_\rho\|_w).
\end{equation*}
The remaining coefficients cost $C\mathfrak b_1$. Set $\mathscr E_J=\frac12\int\rho J_\rho^2r^2\,\dd r$; testing by $\rho J_\rho$ and using~\eqref{st:high-mass-chain} gives
\begin{equation*}
 \partial_t\mathscr E_J\le C\mathfrak b_1^2(1+\mathscr E_J)
                     +C\|\partial_r^2 \vartheta,\partial_rS_\rho\|_w^2.
\end{equation*}
The initial regularity gives $J_\rho(0)\in L_w^2$. Since $S_\rho=F_m/\widetilde\rho+\nu\partial_r(M/\widetilde\rho^2)$,~\eqref{st:local-background-input} gives $\partial_rS_\rho\in L_t^2L_w^2$ on $[0,T_*)$. Gronwall's inequality, $\partial_r Y_\rho =J_\rho-\partial_r v$ and~\eqref{st:high-qr}--\eqref{st:high-qrr} yield
\begin{equation*}
 \sup_{t<T_*}\bigl(\|J_\rho\|_w+\|Y_\rho\|_\infty+\|\partial_r q \|_\infty+\|\partial_r^2 q \|_w\bigr)\le C.
\end{equation*}

For $z_u=\partial_t^{[a]}v$, $z_\vartheta=\partial_t^{[a]}\vartheta$, mass conservation and the pressure law give
\begin{equation*}
 \|\partial_t^{[a]}\rho\|_\infty\le C\mathfrak b_1,\qquad \|\partial_t^{[a]}q\|_w\le C,
 \qquad \|\partial_t^{[a]}\pi\|_w\le C(\mathfrak b_1+\|z_\vartheta\|_w).
\end{equation*}
Differentiating~\eqref{st:heating} gives
\begin{equation*}
 \begin{aligned}
 &\|\partial_t^{[a]}\{\Phi(u)-\Phi(\widetilde u)\}
       -(2\nu \partial_r u+4\lambda u/r)\partial_r z_u \|_w
 \le C\mathfrak b_1\|z_u\|_w+C\|v,\partial_r v \|_w,\\
 &|\langle \partial_t^{[a]}\{\Phi(u)-\Phi(\widetilde u)\},z_\vartheta\rangle_w|
 \le\varepsilon\|\partial_r z_u \|_w^2+C_\varepsilon \mathfrak b_1^2(1+\|z_u,z_\vartheta\|_w^2).
 \end{aligned}
\end{equation*}
Apply $\partial_t^{[a]}$ to~\eqref{st:physical}, test by $z_u,z_\vartheta$ and integrate $\partial_r(\partial_t^{[a]}\pi)$ by parts. For the products in~\eqref{st:fg}, use the preceding bounds and $\partial_t^{[a]}u=\partial_t^{[a]}\widetilde u+z_u$. With $\mathcal Y=\frac12\int\rho(z_u^2+\cv z_\vartheta^2)r^2\,\dd r$, Young's inequality and~\eqref{st:high-mass-chain} give
\begin{equation*}
 \partial_t\mathcal Y+c\|\partial_r z_u,\partial_r z_\vartheta \|_w^2
 \le C\mathfrak b_1^2(1+\mathcal Y)+C\|\partial_t^{[a]}F_m,\partial_t^{[a]}F_T\|_w^2.
\end{equation*}
The velocity test has zero wall trace. For heat, difference quotients at fixed $y=r-r_b(t)$ give
\begin{equation*}
 \langle \partial_t^{[a]}(\mathcal L_0\vartheta),\varphi\rangle_w
 =-\int_{\rb}^\infty (\partial_r z_\vartheta)(\partial_r\varphi)r^2\,\dd r
       -2a\int_{\rb}^\infty(\partial_r\vartheta)\varphi\,\dd r,
 \qquad \varphi\in H_w^1.
\end{equation*}
Time averaging therefore requires no trace of $\partial_r z_\vartheta$; the other radial commutators have bounded coefficients. Gronwall's inequality, together with~\eqref{st:local-initial-time} and~\eqref{st:local-background-input}, gives $\sup_{t<T_*}\|z_u,z_\vartheta\|_w\le C$. Recover $\partial_r^2 v$, then the heating and $\partial_r^2 \vartheta$, using~\eqref{st:high-audit-velocity-second}, \eqref{st:first-heating-bound} and~\eqref{st:high-thermal-elliptic}. Thus
\begin{equation*}
 \sup_{t<T_*}\|U(t)\|_{H_w^2}\le C.
\end{equation*}
Positivity and the uniform background bounds give a common restart lifespan by Lemma~\ref{st:local-theorem}. Restarting sufficiently close to $T_*$ therefore extends the solution beyond $T_*$. Continuity in $H_w^2$ preserves the piston traces, and uniqueness ensures that the solutions agree on the overlap.
\end{proof}

\section*{Acknowledgments}
The research of Feimin Huang was supported in part by the National Key R\&D Program of China (grant no.~2021YFA1000800) and the National Natural Science Foundation of China (grant no.~12288201).
Qian Yuan is supported in part by the National Natural Science Foundation of China (grant no.~12522113) and the CAS Project for Young Scientists in Basic Research (grant no.~YSBR-031).

\section*{AI Disclosure}
The mathematical ideas and arguments presented in this paper were developed through discussions between the authors and ChatGPT, with the authors taking the leading role in directing the research and critically evaluating the arguments.
ChatGPT provided auxiliary assistance with mathematical calculations, manuscript drafting, and literature searches.
The authors take full responsibility for the validity of the mathematical results, the accuracy of the references, and the final version of the manuscript.

\end{document}